\documentclass[11pt,a4paper]{article}
\usepackage[margin=25mm]{geometry}
\usepackage{amsmath,amssymb,amsthm,mathtools}
\usepackage[dvipsnames]{xcolor}
\usepackage[T1]{fontenc}
\usepackage{lmodern}
\usepackage{graphicx}
\usepackage{tikz}
\usetikzlibrary{positioning,arrows.meta}
\usepackage{hyperref}
\numberwithin{equation}{section}
\newtheorem{theorem}{Theorem}[section]
\newtheorem{proposition}[theorem]{Proposition}
\newtheorem{corollary}[theorem]{Corollary}
\newtheorem{lemma}[theorem]{Lemma}

\newtheorem*{theoremA}{Theorem A}
\newtheorem*{theoremB}{Theorem B}
\newtheorem*{theoremC}{Theorem C}
\newtheorem*{theoremD}{Theorem D}
\newtheorem*{theoremE}{Theorem E}
\theoremstyle{definition}
\newtheorem{definition}[theorem]{Definition}
\theoremstyle{remark}
\newtheorem{remark}[theorem]{Remark}

\newcommand{\R}{\mathbb R}
\newcommand{\T}{\mathbb T}
\newcommand{\Z}{\mathbb Z}
\newcommand{\dd}{\,\mathrm d}
\newcommand{\abs}[1]{\lvert #1\rvert}
\newcommand{\norm}[1]{\lVert #1\rVert}
\newcommand{\zh}{\hat z}
\newcommand{\Dz}{\Delta_z\eta}
\newcommand{\Nt}{\widetilde N}
\newcommand{\Hs}{\dot H^1_\sigma(\Omega)}
\newcommand{\Fx}{\mathfrak F}
\newcommand{\avg}{\mathop{\,\rlap{--}\!\!\int}\nolimits}
\newcommand{\SecRigid}{Section~\ref{sec:rigid}}
\newcommand{\SecMasses}{Section~\ref{fs:sec:B2}}
\DeclareMathAlphabet{\mathpzc}{OT1}{pzc}{m}{it}

\title{Sedimenting particle sheets in Stokes flow}
\author{Xingyu Li\thanks{Universit\`a degli Studi di Trieste, Dipartimento di Matematica, Informatica e Geoscienze, Italy.
Email: \texttt{xingyuli92@gmail.com}}}
\date{}

\begin{document}
\maketitle

\begin{abstract}
We study a sheet of small heavy particles settling in a viscous fluid. The sheet is
modeled by an interface which carries a surface mass density and moves with the Stokes single layer of its own
weight. We prove that this model is locally well-posed in Sobolev spaces for data of arbitrary size and that the flat
sheet is nonlinearly unstable: every wavelength grows at the rate $g\abs{m_0}/(4\mu)$, which is the long-wave limit of
Crowley's rate for a falling lattice.

We derive the model from point forces on a lattice of spacing $h$ and, using a periodic method of reflections, from
rigid spheres of radius $a\le\delta_0h$ in Stokes flow, and we show that the particles stay within $O(h)$ of the sheet on
the whole interval of existence. We also prove that the flat lattice of identical
particles is unstable at the continuum rate for every smooth perturbation outside the stable subspace whose amplitude
exceeds $\exp(-h^{-c})$.
\end{abstract}



\tableofcontents

\section{Introduction}

\subsection{The model}

Small heavy particles placed on a surface in a viscous fluid settle collectively. In the dilute regime, each particle
acts on the fluid as a point force and, on scales large compared with the interparticle distance $h$, the particles
form a \emph{sheet}, that is an interface $\Gamma(t)=\{y_3=\eta(t,x)\}$ carrying a mass $m(t,x)$ per unit horizontal
area. The fluid velocity is given by the Stokes single layer of the weight $-gm\,e_3$, the sheet moves with the fluid
and the mass is conserved along the sheet. In graph form, the system \eqref{eq:sys}
consists of a transport equation for the height $\eta$ and a continuity equation for $m$, driven by a velocity
\eqref{eq:v} which is a nonlocal operator of order $-1$ in $m$ and of order $0$ in $\eta$. In Section~\ref{sec:model},
we fix the frame (on $\R^2$ by renormalizing the background density, on $\T^2$ by the periodic Stokeslet; both give the
same velocity by Proposition~\ref{prop:frame}) and derive the energy identity (Proposition~\ref{prop:energy}).

\begin{figure}[t]
\centering
\includegraphics[width=\textwidth]{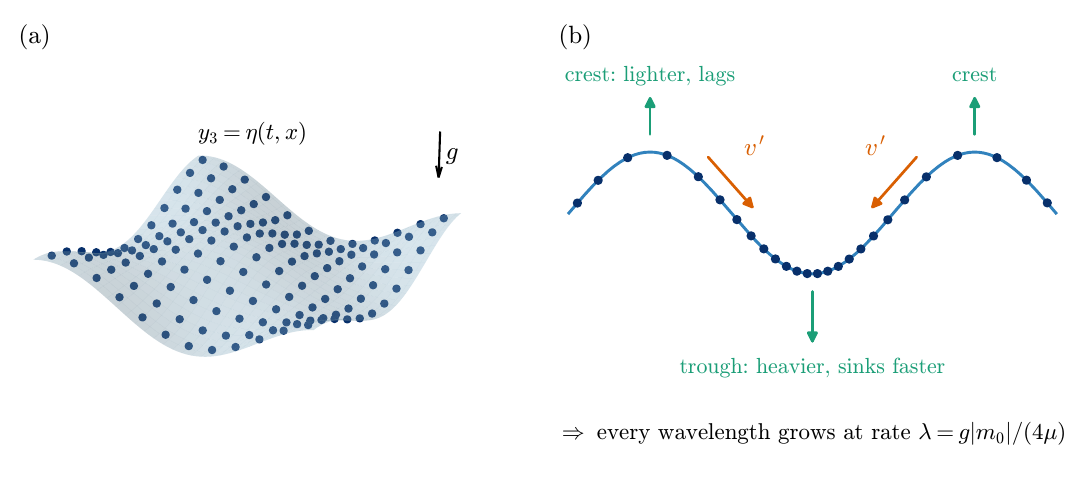}
\caption{(a) The particle sheet. Heavy particles are placed on a lattice of spacing $h$ along the interface
$y_3=\eta(t,x)$, which carries the mass density $m(t,x)$, and settle under gravity in a Stokes fluid. (b) The clumping
mechanism of Theorem~B, represented for the growing mode in the frame of the mean settling. The horizontal velocity
$v'=a_*m_0\mathcal R\eta$ carries mass from the crests to the troughs, which become heavier and sink
faster, $v_3=-a_*\abs D^{-1}\tilde m$, and are thus deepened. The two couplings scale like $\abs\xi^{\pm1}$, and the
growth rate is $\lambda=a_*\abs{m_0}$.}
\label{fig:model}
\end{figure}

The structure of the kernel is the same as for the contour dynamics of interfaces between two fluids of different
densities in Stokes flow, in the singular form considered by Li--Roulley--Scrobogna \cite{LRS}. Here, in contrast, the
density is carried by the interface and transported along it.

\subsection{Main results}

We present here simplified versions of our main results.

\begin{theoremA}[Well-posedness; Theorem~\ref{thm:lwp}, Proposition~\ref{prop:bkm}]
Let $s\ge4$ be an integer and consider data $(\eta_0,m_0+\tilde m_0)$ of arbitrary size, with
$(\eta_0,\tilde m_0)\in H^s\times(H^{s-1}\cap\dot H^{-1})$, either on $\R^2$, or on $\T^2$ with $\eta_0$ and
$\tilde m_0$ of zero mean. Then the sheet equations have a unique local solution. It persists as long as
$\norm\eta_{W^{2,\infty}\cap H^2}+\norm{\tilde m}_{W^{1,\infty}\cap L^2}$ is bounded (on $\T^2$: as long as
$\norm\eta_{W^{2,\infty}}+\norm{\tilde m}_{W^{1,\infty}}$ is bounded), it keeps the regularity of the data and the sign
of $m$ and, on $\T^2$, both means are conserved.
\end{theoremA}

The proof of Theorem~A uses the estimates of Section~\ref{sec:est}, not the paradifferential structure of
Section~\ref{sec:para}: the $\eta$-slot of the velocity is of order $0$, with an explicit odd symbol, and the $m$-slot is
of order $-1$. The couplings are thus bounded in $H^s\times H^{s-1}$, and neither a symmetrizer nor the positivity of
$m$ is needed.

\begin{theoremB}[Nonlinear Crowley instability; Theorems~\ref{thm:instab}, \ref{thm:instabgen}, \ref{thm:instabR2} and Remark~\ref{rem:instabgenR2}]
Consider the linearization about a flat sheet of density $m_0\ne0$. Then each wavevector $\xi\ne0$ has one growing and
one decaying mode, and the growing one grows at the rate $\lambda=g\abs{m_0}/(4\mu)$, independent of the wavenumber
(Proposition~\ref{prop:lin}). On $\T^2$ and on $\R^2$, the flat sheet is nonlinearly unstable: if $V$ is a smooth
perturbation (of zero mean on $\T^2$) outside the stable subspace of the linearization, there exist
$\theta_0,\varepsilon_0,d_0>0$ such that, for all
$\varepsilon\le\varepsilon_0$, the solution with data $\varepsilon V$ is at distance at least $d_0$ from the flat sheet
at the time $\lambda^{-1}\log(\theta_0/\varepsilon)$. Conversely, every perturbation of size $\varepsilon$ stays of size
$O(\varepsilon e^{\lambda t})$ up to the time $\lambda^{-1}\log(\theta_1/\varepsilon)$ (Corollary~\ref{cor:lifespan});
this time is therefore sharp up to an additive constant.
\end{theoremB}

The stable subspace is closed and of infinite codimension, and it contains no nonzero pure displacement and no nonzero
pure perturbation of the density. The rate $\lambda$ coincides with the long-wave limit of the growth rate obtained by Crowley \cite{Crowley76} for a
falling square lattice of spheres (see Remark~\ref{rem:crowleycheck}). Beyond the linear phase, we only have numerical
evidence (Remark~\ref{rem:sheetnum}, Figure~\ref{fig:sheet}). For one-dimensional data, the trough becomes a narrow
heavy finger which remains smooth over the computed times whereas, for two-dimensional data, the mass concentrates at a
point.

We now derive the sheet equations from particle systems.

\begin{theoremC}[Derivation from point forces; Theorem~\ref{thm:conv}, Corollary~\ref{cor:uncond}]
Place point forces of mass $m^0(\alpha_i)h^2$ at $(\alpha_i,\eta_0(\alpha_i))$, $\alpha_i\in h\Z^2$, on $\T^2$, and
let them interact through the periodic Stokeslet, without self-mobility. Then, on every interval $[0,T]$ on which the
continuum solution exists, the particles stay within $O(h)$ of the corresponding material points of the sheet.
The empirical measure converges in the bounded-Lipschitz distance at rate $O(h)$, and the error is $O(h^2)$
in a discrete $H^1$ norm, relative to a corrected trajectory $Y+hW$ which accounts for the lattice constant of the
punctured trapezoidal rule. The rate $O(h)$ is sharp: for positive density and $0<t\le t_0$, the distance is
at least $c\,th$ (Proposition~\ref{prop:sharp}).
\end{theoremC}

The data are only required to be smooth, not analytic: in contrast with the point-vortex method for vortex sheets,
where the Kelvin--Helmholtz instability forces analytic data \cite{CaflischLowengrub,HLK}, here the linearized operator
is bounded.

\begin{theoremD}[Derivation from rigid spheres; Theorem~\ref{fs:thm:main4}, Theorem~\ref{fs:thm:B2}]
Consider $n^2$ identical rigid spheres of radius $a$ and excess mass $\bar\rho h^2$, settling under gravity in
$\T^2\times\R$ (Stokes flow, no inertia; units with $\mu=1$), and initially placed on $\Gamma(0)$ with a spacing adapted
to $m^0$ by a Moser map. Then there exists $\delta_0>0$, depending only on the geometry of the sheet on $[0,T]$, such
that, if $a\le\delta_0h$, the spheres never touch on $[0,T]$ and, in the frame falling with their common
self-settling velocity $V_d=(\frac1{6\pi a}+c_K)Fe_3$, $F=-\bar\rho gh^2$, they stay within $O(h)$ of the sheet, and the
empirical measure converges in $W_1$ at rate $O(h)$. For spheres of masses $\rho(\alpha_i)h^2$ on the uniform lattice
and $c_0h^2\le a\le\delta_0h$, the self-settling is no longer uniform, and the spheres stay within $O(h)$ of
the sheet with differential settling \eqref{fs:eq:epssys}, where $\varepsilon=gh^2(\frac1{6\pi a}+c_K)$, and within
$O(h+h^2/a)$ of the sheet of Theorem~A.
\end{theoremD}

\begin{figure}[t]
\centering
\includegraphics[width=\textwidth]{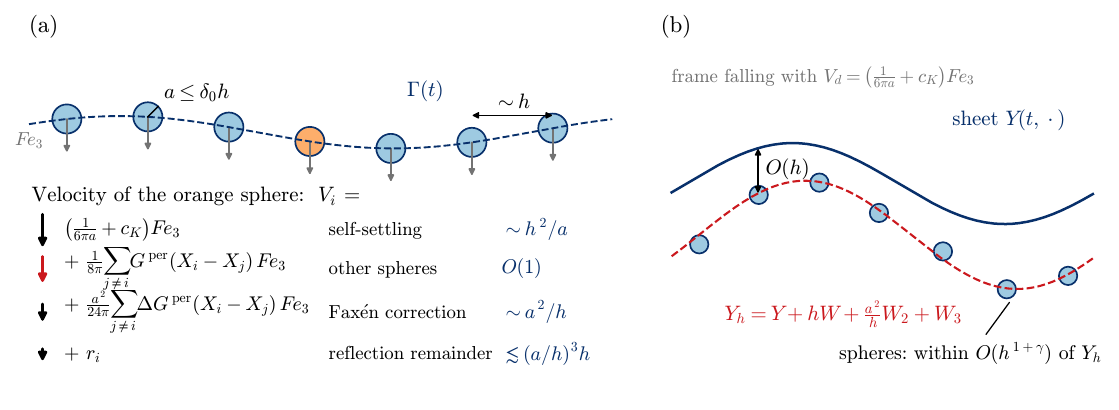}
\caption{Theorem~D (schematic; units with $\mu=1$). (a) Identical rigid spheres of radius $a\le\delta_0h$ and spacing
of order $h$ on the sheet, each of them carrying the force $Fe_3$, $\abs F\sim h^2$. The method of reflections
(Theorem~\ref{pr:thm:rpy}) splits the velocity of a sphere into its self-settling velocity, of size $h^2/a$, which is
the same for all spheres, the velocity induced by the other spheres seen as point forces, the Faxén correction, and a
remainder (the sizes are given up to logarithms of $h$). Only the second term survives in the limit. (b) In the frame
falling with the self-settling velocity, the spheres follow the comparison sheet $Y_h$, which lies at distance $O(h)$
from the continuum sheet $Y$. The three correction fields absorb the lattice sum, the Faxén term and the remainder.}
\label{fig:spheres}
\end{figure}

\begin{figure}[t]
\centering
\includegraphics[width=\textwidth]{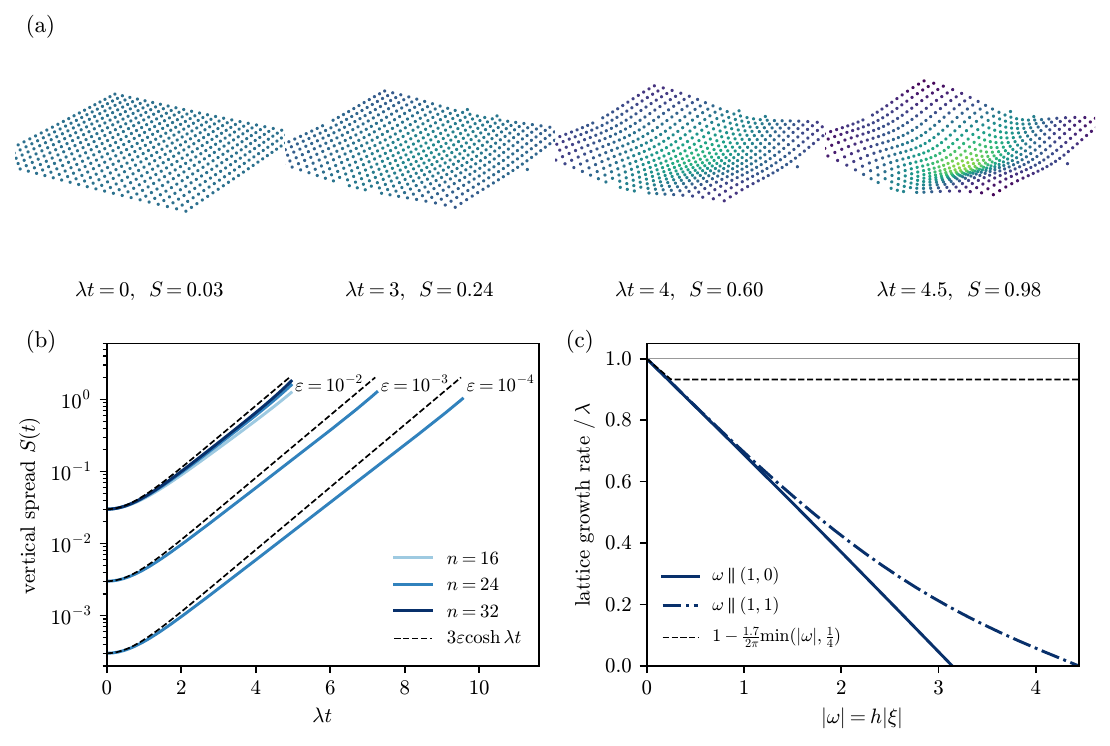}
\caption{Theorem~E for point forces (numerical illustration). (a) A lattice of $24^2$ identical point forces on
$\T^2\times\R$, displaced vertically by $\varepsilon\eta_*(\alpha_i)$, with $\eta_*=\cos\alpha_1+\frac12\cos\alpha_2$
and $\varepsilon=10^{-2}$, represented in the frame of the mean height (true aspect ratio; the color indicates the
height). The particles collect in the trough, which sinks faster. (b) The vertical spread $S(t)$ for three amplitudes
($n=24$) and three lattices ($\varepsilon=10^{-2}$), compared with $3\varepsilon\cosh\lambda t$, the spread of the
linearized continuum sheet. The growth is exponential, at a rate slightly below $\lambda$, and the deficit is of order
$h$ (Lemma~\ref{lem:disp}). (c) The growth rate $c_gm_0\abs{\mathcal S(\omega)}$ of the lattice mode with wavevector
$\xi=\omega/h$, divided by $\lambda$, along two directions of the Brillouin zone, together with the upper bound of
Lemma~\ref{lem:dispbound}: no lattice mode grows faster than the continuum sheet.}
\label{fig:pinstab}
\end{figure}

Figure~\ref{fig:spheres} illustrates the setting of Theorem~D and the role of the comparison sheet. Combining
Theorems~B, C and~D, we show that the particles inherit the instability: the flat square lattice of identical spheres
falls rigidly, and it is unstable at the continuum rate (see Figure~\ref{fig:pinstab} for a simulation of point forces
and the lattice dispersion relation).

\begin{theoremE}[Crowley instability of sedimenting particles; Theorems~\ref{thm:pinstab}, \ref{thm:pinstab2} and~\ref{thm:sinstab2}]
Let $m_0>0$, $\lambda=gm_0/(4\mu)$, and let $U_*=(\eta_*,\tilde m_*)$ be a smooth zero-mean perturbation outside the
stable subspace. Then there exist $c_*,d_1,\theta_0>0$, depending on $m_0$ and $U_*$, such that the following holds
for $h$ small and every $\varepsilon\in[h^{c_*},\theta_0]$. Identical point forces or identical rigid spheres
($a\le\delta_0h$), displaced from the flat square lattice by the smooth displacement of size $O(\varepsilon)$ which
realizes $\varepsilon U_*$ (for $\tilde m_*=0$, the vertical displacement $\varepsilon\eta_*(\alpha_i)$ of the $i$-th
particle), develop a vertical spread at least $d_1$ at the time $T_\varepsilon=\lambda^{-1}\log(\theta_0/\varepsilon)$
(for $\varepsilon$ below some $\varepsilon_0>0$ independent of $h$), without collisions, whereas the spread stays below
$C'\varepsilon e^{\lambda t}$ for $t\le T_\varepsilon$. For point forces, the same holds for every
$\varepsilon\in[\exp(-h^{-1/4}),\theta_0]$ and, for spheres with $a\le\delta_1h$, for every
$\varepsilon\in[\exp(-h^{-\gamma/4}),\theta_0]$, where $\gamma>0$ is the small exponent of
Proposition~\ref{fs:prop:W3}. This includes perturbations of the size of the lattice spacing.
\end{theoremE}

The rate $\lambda$ depends neither on the shape of the perturbation nor on $a$ or $h$.

The proof of Theorem~E combines the nonlinear instability of the continuum sheet with the two derivations: all norms stay small along the unstable solutions up to the instability time, and the constants of
Theorems~C and~D grow at most like $e^{CT}$, with $C$ depending only on the geometry of the sheet
(Proposition~\ref{prop:Tdep}). We are not aware of a previous rigorous proof of Crowley's clumping instability for
finite-size particles in Stokes flow.

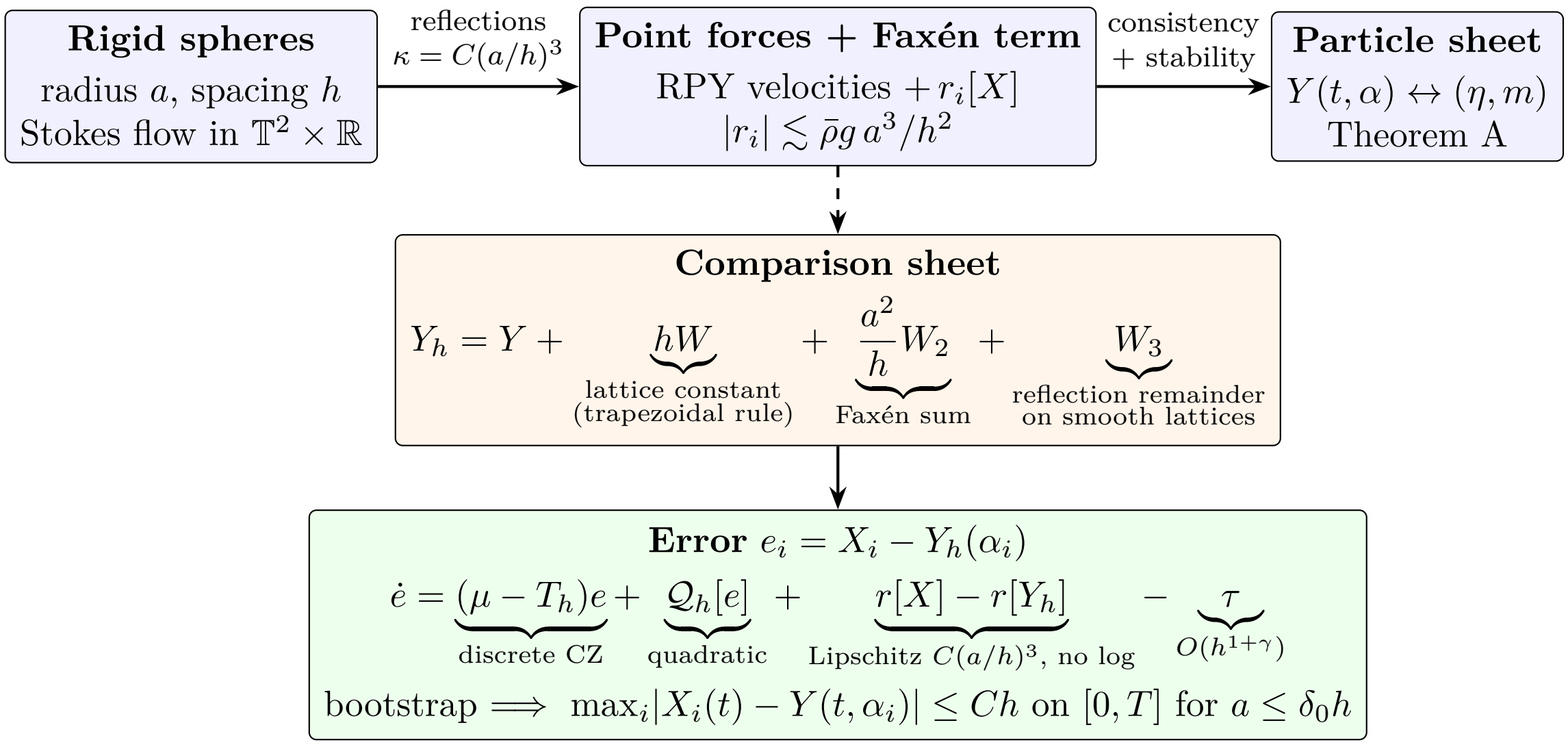
\begin{figure}[t]
\centering
\begin{tikzpicture}[
  box/.style={draw, rounded corners=2pt, align=center, inner sep=4pt, fill=#1, font=\small},
  box/.default=white,
  >={Stealth[length=2.2mm]}]
\node[box=blue!6] (S) at (-0.35,0) {\textbf{Rigid spheres}\\[2pt] radius $a$, spacing $h$\\ Stokes flow in $\T^2\times\R$};
\node[box=blue!6] (P) at (5.9,0) {\textbf{Point forces + Faxén term}\\[2pt] RPY velocities $+\,r_i[X]$\\ $\abs{r_i}\lesssim\bar\rho g\,a^3/h^2$};
\node[box=blue!6] (C) at (11.5,0) {\textbf{Particle sheet}\\[2pt] $Y(t,\alpha)\leftrightarrow(\eta,m)$\\ Theorem~A};
\draw[->, thick] (S) -- node[above, font=\scriptsize, align=center]{reflections\\ $\kappa=C(a/h)^3$} (P);
\draw[->, thick] (P) -- node[above, font=\scriptsize, align=center]{consistency\\ + stability} (C);
\node[box=orange!8] (Y) at (5.9,-2.45) {\textbf{Comparison sheet}\\[3pt]
$\displaystyle Y_h=Y+\underbrace{hW}_{\substack{\text{lattice constant}\\ \text{(trapezoidal rule)}}}+\underbrace{\frac{a^2}hW_2}_{\substack{\text{Faxén sum}}}+\underbrace{W_3}_{\substack{\text{reflection remainder}\\ \text{on smooth lattices}}}$};
\node[box=green!7] (E) at (5.9,-5.2) {\textbf{Error} $e_i=X_i-Y_h(\alpha_i)$\\[3pt]
$\displaystyle\dot e=\underbrace{(\mu-T_h)e}_{\text{discrete CZ}}+\underbrace{\mathcal Q_h[e]}_{\text{quadratic}}+\underbrace{r[X]-r[Y_h]}_{\text{Lipschitz } C(a/h)^3\text{, no log}}-\underbrace{\tau}_{O(h^{1+\gamma})}$\\[3pt]
bootstrap $\Longrightarrow\ \max_i\abs{X_i(t)-Y(t,\alpha_i)}\le Ch$ on $[0,T]$ for $a\le\delta_0h$};
\draw[->, thick, dashed] (P) -- (Y);
\draw[->, thick] (Y) -- (E);
\end{tikzpicture}
\caption{Structure of the proof of Theorem~D. The method of reflections reduces the rigid spheres to point forces with
the Faxén correction and a remainder $r$. Each discreteness effect of order $h$ is absorbed by a correction field
of the comparison sheet $Y_h$, and the error is controlled by a bootstrap argument, in which the linear part is a
discrete Calderón--Zygmund operator and the remainder only enters through a log-free Lipschitz bound.}
\label{fig:proof}
\end{figure}

The proof of Theorem~D relies on three ingredients (see Figure~\ref{fig:proof} for the way they fit together).

\begin{enumerate}
\item A \emph{periodic method of reflections for sheets} (Section~\ref{sec:reflections}). We re-prove the local lemmas
of Höfer \cite{Hofer21} in $\T^2\times\R$ and we analyze the zero horizontal mode, which has no analogue in $\R^3$.
Since $\sum_j\abs{X_i-X_j}^{-3}$ converges on a two-dimensional set, the reflections contract in an $\ell^\infty$-type
norm with constant $C(a/h)^3$, without using Calderón--Zygmund theory. The particle velocities coincide with
the periodic Rotne--Prager--Yamakawa velocities up to $O(a^3h^{-2}\log^2(1/h))$ (Theorem~\ref{pr:thm:rpy}).
\item A \emph{chain representation} of the reflection remainder, together with small-strain and $\ell^2$-Lipschitz
estimates (Section~\ref{fs:sec5}).
\item A \emph{structure theorem on smooth lattices}, according to which the remainder is a $C^2$ function of the label,
of size $\bar\rho g\,a^3h^{-2}$ and without logarithm (Theorem~\ref{fs:thm:stepi}), so that it can be absorbed by a
third correction field. Its dependence on the configuration is Lipschitz in the discrete $H^1$ norm with constant
$C(a/h)^3$ (Lemma~\ref{fs:lem:mixed}). We obtain this bound by a dipole decomposition of the
interaction, together with the $\ell^2$ bound of discrete Calderón--Zygmund operators. It only holds
on the set where $L\norm{D_he}_\infty\le1$, $L=1+\log(1/h)$: the logarithm is moved into this
threshold, which the bootstrap maintains since the residual is $O(h^{1+\gamma})$ for some $\gamma>0$.
\end{enumerate}

\subsection{Relation to the literature}

\paragraph{Crowley's instability.} In \cite{Crowley71}, Crowley studied a falling one-dimensional lattice of spheres
and, a few years later, the two-dimensional horizontal lattice \cite{Crowley76}. He observed that the clumps are much
larger than predicted by nearest-neighbor approximations, since distant neighbors matter in two dimensions (see Proposition~\ref{prop:lin} for the
continuum counterpart). Later, Lahiri and Ramaswamy
\cite{LahiriRamaswamy} proposed a phenomenological local theory of driven crystals with a growth rate proportional to
the wavenumber. The sheet equations can be seen as its nonlocal Stokeslet counterpart. More recently, the waves and the clumping of one-dimensional arrays were
revisited by Chajwa, Menon, Ramaswamy and Govindarajan \cite{Chajwa}. Clouds and drops of sedimenting particles are
unstable in a related way, as they leak particles, form tori and break up \cite{NitscheBatchelor,Machu,Metzger} (see
also the review of Guazzelli and Hinch \cite{GuazzelliHinch}). A sheet can be thought of as the two-dimensional,
spatially periodic analogue of such a cloud.

\paragraph{Rigorous mean-field limits.} Rigorous derivations of transport--Stokes systems from particles were obtained
by Jabin and Otto \cite{JabinOtto}, Höfer \cite{Hofer}, Mecherbet \cite{Mecherbet19}, and Höfer and Schubert \cite{HS}
(see also the references therein), but all of them assume a bulk density. Densities concentrated on lower-dimensional
sets are outside the scope of these results, as noted by Mecherbet and Sueur
\cite{MS}: for particles on a surface, the separation and density assumptions of those works fail, since the
minimal distance is $h\ll N^{-1/3}$ and the macroscopic density is a surface measure. The method of reflections in
general geometries was developed by Höfer and Velázquez \cite{HV} and by Höfer \cite{Hofer21}, building on the work of
Niethammer and Schubert \cite{NS}. In this paper, we use its local part and we replace its global part by the sheet
contraction. To our knowledge, no rigorous derivation of a sedimenting sheet from particles was
available.

\paragraph{Point-singularity methods and lattice sums.} The structure of the proof of Theorem~C, which combines
consistency with discrete stability, follows the convergence proofs of vortex methods by Beale and Majda
\cite{BealeMajda1,BealeMajda2} and of the point-vortex method by Goodman, Hou and Lowengrub \cite{GHL}. The $O(h)$
error of the punctured trapezoidal rule for a singularity of degree $-1$, with a zeta-type constant, is classical
\cite{Lyness,SidiIsraeli,MRT,WuMartinsson}, and our Lemma~\ref{lem:poisson} is a version of this expansion with smooth
dependence on parameters. The periodic Stokeslet goes back to Hasimoto \cite{Hasimoto}, whereas the doubly
periodic Stokeslet used here, periodic in two directions and free in the third, appears in Ishii \cite{Ishii} (we refer
to Pozrikidis \cite{Pozrikidis} for its computation).

\paragraph{Related free-boundary problems.} Gravity-driven interfaces with a bulk density jump have been studied by
Gancedo, Granero-Belinchón and Salguero \cite{GGS1}, Böhme and Matioc \cite{BM1}, and Grayer \cite{Grayer}. The Peskin
problem \cite{LinTong,MRS} is of a different nature: the elastic forces are of order $+1$ (parabolic), in contrast with
the order-$0$ structure considered here.

\subsection{Outline}

Section~\ref{sec:model} is devoted to the continuum model: we introduce the equations and the frame, prove the energy
identity and the linear instability, present the paradifferential structure (Section~\ref{sec:para}) and prove
Theorems~A and~B. In Section~\ref{sec:lattice}, we derive the sheet from point forces (Theorem~C). Then, in
Section~\ref{sec:reflections}, we develop the method of reflections for a
periodic array of spheres, and Section~\ref{sec:rigid} contains the derivation of the sheet from identical rigid spheres
(Theorem~D). In Section~\ref{sec:beyond}, we treat spheres of unequal masses (Section~\ref{fs:sec:B2}) and prove
the Crowley instability of the particle systems (Theorem~E, Sections~\ref{sec:pinstab}--\ref{sec:sinstab2}). Finally,
Appendix~\ref{pr:app:classical} contains the proofs of three classical facts used along the way. Numerical checks of
several statements are described in remarks, and the corresponding scripts are provided as supplementary code
(directory \texttt{anc}).

\paragraph{Notation.} We fix the following symbols throughout the paper.
\begin{itemize}
\item $m_0$ denotes the mean density of the sheet and $\tilde m=m-m_0$. The initial density is denoted by $m^0$ (or by
$\rho$, when it is used as a label density), and $(\eta_0,\tilde m_0)$ are the initial data.
\item $a_*=g/(4\mu)$ is the coupling constant and $a$ is the radius of the spheres.
\item $h=2\pi/n$ is the lattice spacing and, in Sections~\ref{sec:lattice}--\ref{sec:beyond}, $L=1+\log(1/h)$.
\item $W$, $W_2$, $W_3$ are the correction fields of the comparison sheets. The spaces $W_i$ and the operators $Q_i$,
$\mathsf L=\sum_iQ_i$ of the method of reflections only appear in Section~\ref{sec:reflections}; they are unrelated to
the kernel remainders $Q_j$ of Section~\ref{sec:model}.
\item $\mathcal E$ denotes energies and error sizes, and $\mathrm{Ext}$ the extension operator.
\item Forces acting on particles are vertical: $F$ (or $F_i$) is a scalar and $Fe_3$ is the force vector.
\item $\varepsilon$ denotes the size of a perturbation (Theorems~B and~E) and, in Section~\ref{fs:sec:B2}, the
differential-settling parameter. Small strains of a configuration are measured by $\vartheta$.
\item $\xi$ is a wavevector, except in Section~\ref{fs:sec:rdep}, where it denotes a displacement.
\item $a=\delta h$ with $\delta\le\delta_0$, whereas a prefix $\delta$ otherwise denotes a difference ($\delta\eta$,
$\delta r$, \dots).
\item $\tau$ is the consistency residual of a comparison sheet and $\bar\tau$ a bound for it.
\item $\abs d_\star=\min(\abs d_{\rm per},1)$, and the index $\nu$ counts reflections.
\item $\sigma$ is the surface density of the sheet and $\Sigma[u,p]$ the Stokes stress.
\end{itemize}

\section{The continuum model: well-posedness and instability}\label{sec:model}
\subsection{The equations}\label{sec:eqs}

\paragraph{Microscopic picture.} We consider $N$ small rigid spheres of radius $a$ and
excess mass $m_p$ (mass minus displaced fluid), arranged near a surface
in an unbounded fluid of viscosity $\mu$ and subject to gravity $-ge_3$.
Their inertia is neglected. In the dilute regime, each particle
exerts on the fluid the point force $-m_pg\,e_3$ and moves with the
velocity generated by the other particles, to which its own Stokes settling
velocity $V_s=m_pg/(6\pi\mu a)$ is added. If the particles lie on a surface $\Gamma$
with $h^{-2}$ particles per unit area, the mean-field limit replaces the point
forces by the surface force density $-g\sigma\,e_3\,\delta_\Gamma$, where
$\sigma=m_p/h^2$ is the excess mass per unit area. For identical particles, the
self-settling $V_s$ is a uniform vertical drift which only translates the
sheet and can be dropped. (For particles of different masses it is not uniform,
and this leads to the modified sheet of \SecMasses.) The derivation of the sheet
from point forces is carried out in Section~\ref{sec:lattice}, and the one from rigid
spheres in \SecRigid.

\paragraph{Continuum model.} The fluid velocity is given by the Stokes single layer
of the force density,
\[
u(y)=-\frac g{8\pi\mu}\int_\Gamma G(y-y')\,e_3\,\sigma(y')\dd S(y'),\qquad
G_{ij}(w)=\frac{\delta_{ij}}{\abs w}+\frac{w_iw_j}{\abs w^3},
\]
the sheet is transported by the fluid, and the mass carried by every material piece of
the sheet is conserved.

\paragraph{Graph formulation.} Let $\Gamma(t)=\{y_3=\eta(t,x)\}$, $x\in\R^2$
or $\T^2$, and let $m=\sigma\langle\nabla\eta\rangle$ be the mass per unit
\emph{horizontal} area. With $w=(\vartheta,X)\in\R^3$ and the kernel
\[
\mathcal G^1_{ij}(\vartheta,X)=\frac{\delta_{ij}+w_iw_j/(1+X^2)}{\sqrt{1+X^2}},
\]
the velocity of the sheet $v(x)=u(x,\eta(x))$ is
\begin{equation}\label{eq:v}
v_j(x)=-c_g\int\frac{\mathcal G^1_{3j}(\zh,\Dz(x))}{\abs z}\,m(x-z)\dd z ,
\end{equation}
with $c_g=g/(8\pi\mu)$, $\zh=z/\abs z$ and $\Dz(x)=(\eta(x)-\eta(x-z))/\abs z$. Since the horizontal projection of a material point of the sheet moves with the
horizontal velocity $v'=(v_1,v_2)$, mass conservation reduces to the
two-dimensional continuity equation, and the system can be written as
\begin{equation}\label{eq:sys}
\partial_t\eta+v'\cdot\nabla\eta=v_3,\qquad\partial_tm+\nabla\cdot(m\,v')=0,\qquad v=v[\eta,m]\text{ given by \eqref{eq:v}}.
\end{equation}

\paragraph{Background density.} For constant $m\equiv m_0$ on a flat sheet,
\eqref{eq:v} diverges on $\R^2$ since the integrand is $\abs z^{-1}$. This divergence comes from
the zero horizontal mode of the Stokeslet. Indeed, a uniform vertical force on a
plane is balanced by a pressure jump and the fluid does not move (the
sheet is permeable). We write $m=m_0+\tilde m$ and replace
$\mathcal G^1_{3j}(\zh,\Dz)$ by $\mathcal G^1_{3j}(\zh,\Dz)-\delta_{3j}$ in
the $m_0$ term. For decaying $\eta$ and integrable $\tilde m$ the vertical component is then
absolutely convergent (for $\tilde m\in\dot H^{-1}$ the $\tilde m$-part is read as $-a_*\abs D^{-1}\tilde m$, with $a_*=2\pi c_g=g/(4\mu)$); in the horizontal components the non-integrable
part of the integrand at infinity is $m_0\eta(x)\zh_j\abs z^{-2}$, which is odd, and
the integral is understood as $\lim_{R\to\infty}\int_{\abs z<R}$, or equivalently
with a radial cutoff $\psi(z/R)$ (all integrals over $\R^2$ below are meant in
this sense). On $\T^2$ we use the periodic Stokeslet whose zero mode carries
no velocity: for $w=(w',w_3)$,
\begin{equation}\label{eq:Gper}
G^{\rm per}(w)e_3=(2\pi)^{-2}\sum_{\xi\in\Z^2\setminus\{0\}}\widehat G(\xi,w_3)\,e^{i\xi\cdot w'},\qquad
\widehat G(\xi,w_3)=\int_{\R^2}G\big((z,w_3)\big)e_3\,e^{-i\xi\cdot z}\dd z ,
\end{equation}
the Fourier transform being taken in the sense of distributions in $z$;
for $w_3\ne0$ the series converges exponentially, and $G^{\rm per}$ is smooth off
$2\pi\Z^2\times\{0\}$ (Lemma~\ref{lem:kerdec}). The sheet velocity on $\T^2$ is
$v^{\rm per}(x)=-c_g\int_{\T^2}G^{\rm per}\big(\Phi(x,\zeta)\big)e_3\,m(x-\zeta)\dd\zeta$, with
$\Phi(x,\zeta)=(x,\eta(x))-(x-\zeta,\eta(x-\zeta))$. By Proposition~\ref{prop:frame} below, the
two conventions define the same frame.

\begin{lemma}[Flat sheets at two heights]\label{lem:flat}
For every $w_3\in\R$, $\int_{\R^2}\big(G((z,w_3))-G((z,0))\big)e_3\dd z=0$. The
horizontal components of the integrand are odd in $z$, and
\[\epsilon_R(w_3)=\int\psi(z/R)\big(G_{33}((z,w_3))-\abs z^{-1}\big)\dd z\]
satisfies
$\abs{\epsilon_R(w_3)}\le Cw_3^2/R$ for $R\ge2\abs{w_3}$, if $\psi$ is radial, $\psi=1$ on $B_{1/2}$.
\end{lemma}

\begin{proof}
Note first that $G_{j3}((z,w_3))=z_jw_3\abs{(z,w_3)}^{-3}$ for $j\ne3$, which is odd, whereas $G_{j3}((z,0))=0$.
For the vertical component, we have, with $r=\abs z$,
$2\pi\int_0^\infty r\big((r^2+w_3^2)^{-1/2}-r^{-1}\big)\dd r=-2\pi\abs{w_3}$ and
$2\pi\int_0^\infty rw_3^2(r^2+w_3^2)^{-3/2}\dd r=2\pi\abs{w_3}$; the integral is $0$. It converges
absolutely since $\abs{G_{33}((z,w_3))-\abs z^{-1}}\le Cw_3^2\abs z^{-3}$ for $\abs z\ge\abs{w_3}$, and
$\epsilon_R(w_3)=\int(\psi(z/R)-1)(G_{33}((z,w_3))-\abs z^{-1})\dd z$, and it remains to observe that the integrand vanishes
for $\abs z<R/2$ and is bounded by $Cw_3^2\abs z^{-3}$ elsewhere.
\end{proof}

\begin{proposition}[Choice of frame]\label{prop:frame}
\begin{enumerate}
\item \emph{($\R^2$.)} Let $\eta,\tilde m\in C_c^\infty(\R^2)$ and $m=m_0+\tilde m$. The force
density $f=-g\big(m\,\delta_\Gamma-m_0\,\delta_{\{y_3=0\}}\big)$ (with $\delta_\Gamma$ weighted by horizontal
area) is a compactly supported distribution. Let $u$ be the solution of
$-\mu\Delta u+\nabla p=f$, $\operatorname{div}u=0$ in $\R^3$ with $u\to0$ at infinity (unique by
Liouville's theorem). Then $u(x,\eta(x))$ is the renormalized velocity
\eqref{eq:v}.
\item \emph{($\T^2$.)} Let $\eta,m$ be smooth and $2\pi$-periodic. Then $v^{\rm per}$ is the
trace on $\Gamma$ of the unique solution $u$ in $\T^2\times\R$ of the Stokes system with
force $-gm\,\delta_\Gamma$ that tends to $0$ as $\abs{y_3}\to\infty$. Replacing the force by
$-g(m\,\delta_\Gamma-m_0\delta_{\{y_3=0\}})$, for any constant $m_0$, gives the same $u$.
\item \emph{(Periodic data in the $\R^2$ formula.)} Let $\eta,m$ be smooth and
$2\pi$-periodic, let $m_0$ be the mean of $m$, and let $v_R$ be \eqref{eq:v} with
the $m_0$ renormalization and the cutoff $\psi(z/R)$. Then
\[
\sup_x\abs{v_R(x)-v^{\rm per}(x)}\le\frac CR,\qquad C=C\big(\norm\eta_{C^1},\norm m_{L^\infty}\big),
\]
and the leading error is vertical:
\[
v_R-v^{\rm per}=-\frac{c_g}{(2\pi)^2}\,e_3\int_{\T^2}\epsilon_R\big(\eta(x)-\eta(x-\zeta)\big)m(x-\zeta)\dd\zeta+O(R^{-2}).
\]
\end{enumerate}
\end{proposition}

\begin{proof}
(1) Since $\eta$ and $\tilde m$ have compact support, the distribution
$m\delta_\Gamma-m_0\delta_{\{y_3=0\}}=\tilde m\delta_\Gamma+m_0(\delta_\Gamma-\delta_{\{y_3=0\}})$ is compactly supported as well, and
\[
u(y)=-c_g\int_{\R^2}\Big(G\big(y-(x',\eta(x'))\big)m(x')-m_0\,G\big(y-(x',0)\big)\Big)e_3\dd x',
\]
where the integrand is compactly supported in $x'$ (up to the integrable
singularities), is the Stokeslet potential of $f$. It is $O(\abs y^{-1})$ at
infinity, and a solution of the homogeneous Stokes system in $\R^3$ that tends
to $0$ at infinity vanishes. Now, at $y=(x,\eta(x))$ and with $x'=x-z$, the first term is
$G(\Phi(x,z))e_3m(x-z)$ whereas the second one is $m_0G((z,\eta(x)))e_3$. The renormalized
formula contains $m_0G((z,0))e_3$ in place of the latter and, by
Lemma~\ref{lem:flat}, the difference integrates to $0$ in the sense fixed above.

(2) The potential $u(y)=-c_g\int G^{\rm per}(y-(x',\eta(x')))e_3m(x')\dd x'$ solves the
system. By \eqref{eq:Gper}, its horizontal mean vanishes at every height
and, for $\abs{y_3}>\norm\eta_\infty$, its modes $\xi\ne0$ decay like $e^{-\abs\xi(\abs{y_3}-\norm\eta_\infty)}$. If
$\tilde u$ is another solution tending to $0$, the difference solves the
homogeneous system. Its modes $\xi\ne0$ are combinations of
$e^{\pm\abs\xi y_3}$ and $y_3e^{\pm\abs\xi y_3}$, and they vanish by the decay at both ends. Its zero mode
satisfies $\partial_3\bar u_3=0$ and $\partial_3^2\bar u'=0$; it is therefore affine in $y_3$ and, being bounded,
constant, hence $0$. For a flat sheet of constant density, the force has
only the zero mode, which is balanced by the pressure, and the velocity is
$0$. This gives the last claim.

(3) Since $\eta$ is periodic, we have $\Phi(x,\zeta+2\pi k)=\Phi(x,\zeta)+(2\pi k,0)$ and
$\Phi(x,\zeta)'=\zeta$. Folding $z=\zeta+2\pi k$, $\zeta\in[-\pi,\pi)^2$, we get
\[
\begin{gathered}
v_R(x)=-c_g\int_{[-\pi,\pi)^2}\Big(S_R\big(\Phi(x,\zeta)\big)m(x-\zeta)-S_R\big((\zeta,0)\big)m_0\Big)\dd\zeta,\\
S_R(w)=\sum_{k\in\Z^2}\psi\Big(\frac{w'+2\pi k}R\Big)G\big(w+(2\pi k,0)\big)e_3 .
\end{gathered}
\]
Let $\chi_3$ be as in Lemma~\ref{lem:kerdec} and
$\omega_R(z;w_3)=\psi(z/R)(1-\chi_3)G((z,w_3))e_3$. For $R$ large, $\psi=1$ on the support of
the cut-off terms, and $S_R(w)=\sum_k(\chi_3G)(w+(2\pi k,0))e_3+\sum_k\omega_R(w'+2\pi k;w_3)$.
By Poisson summation, the second sum is equal to $(2\pi)^{-2}\sum_\xi\widehat{\omega_R}(\xi)e^{i\xi\cdot w'}$.
Since $\abs{\partial_z^\gamma \omega_R}\le C\langle z\rangle^{-1-\abs\gamma}$ uniformly in $R$ (on the support of
$\nabla\psi(\cdot/R)$, $R^{-1}\le C\langle z\rangle^{-1}$), three integrations by parts give, for
$\xi\ne0$ and $\abs{w_3}\le L$, $\abs{\widehat{\omega_R}(\xi)}\le C\abs\xi^{-3}$ and
$\abs{\widehat{\omega_R}(\xi)-\widehat{\omega_\infty}(\xi)}\le C\abs\xi^{-3}R^{-2}$. The zero mode of $S_R$ is
$(2\pi)^{-2}A_R(w_3)e_3$, with $A_R(w_3)=\int\psi(z/R)G_{33}((z,w_3))\dd z$ (the horizontal
components vanish by oddness). Hence $S_R-(2\pi)^{-2}A_R(w_3)e_3\to S_\infty$ uniformly
for $\abs{w_3}\le L$, at rate $R^{-2}$, where $S_\infty$ is periodic in $w'$ with zero
mean and modes $(2\pi)^{-2}\big(\widehat{\chi_3G}(\xi,w_3)+\widehat{\omega_\infty}(\xi)\big)=(2\pi)^{-2}\widehat G(\xi,w_3)$; that
is, $S_\infty=G^{\rm per}e_3$ by \eqref{eq:Gper}. As the singular part $\sum_k\chi_3G$ is the
same for all $R$, the convergence is also uniform near the lattice.
Inserting this into the above formula, we obtain
\[
\begin{aligned}
v_R(x)={}&v^{\rm per}(x)+c_g\,m_0\!\int G^{\rm per}((\zeta,0))e_3\dd\zeta\\
&-\frac{c_g}{(2\pi)^2}e_3\int\Big(A_R\big(\eta(x)-\eta(x-\zeta)\big)m(x-\zeta)-A_R(0)m_0\Big)\dd\zeta+O(R^{-2}).
\end{aligned}
\]
The second term vanishes since $G^{\rm per}$ has zero horizontal mean. For the
third one, we write $A_R(w_3)=A_R(0)+\epsilon_R(w_3)$ and we note that $\int A_R(0)(m(x-\zeta)-m_0)\dd\zeta=0$ as $m_0$ is the
mean of $m$. There only remains the stated $\epsilon_R$ term, which is $O(R^{-1})$ by
Lemma~\ref{lem:flat}.
\end{proof}

\begin{remark}[The common frame]\label{rem:frame}
Both conventions describe the velocity of the Stokes flow driven by the
excess force relative to a flat sheet of uniform density, in the frame in
which the fluid far from the sheet is at rest. In particular, a flat uniform
sheet is stationary in this frame. Any other choice adds a uniform drift $c(t)e_3$ to $v$,
which leaves $v'$, the evolution of $m$ and $\eta-\bar\eta$ unchanged, but shifts
the mean $\bar\eta$ by $\int c$. This frame is also the one in which the energy
identity (Proposition~\ref{prop:energy}) holds without boundary terms, since on
$\T^2$ a drift $c$ would change $\frac{\dd}{\dd t}\int m\eta$ by $c\int m$. In this frame,
the mean of $\eta$ is conserved on $\T^2$, since the net flux through the sheet equals
the flux through a horizontal plane far away, which is $0$. The
renormalized particle sums of Section~\ref{sec:lattice}, on $\R^2$ and with
$G^{\rm per}$ on $\T^2$, discretize the same continuum velocity. The script
\texttt{verify\_sheet\_frame.py} confirms Lemma~\ref{lem:flat} up to the
truncation error and evaluates the $\R^2$ formula on periodic data
($\eta=0.4\sin x_1\cos x_2+0.25\cos(2x_1+x_2)$, $m=1+0.5\cos(x_1+0.3)\sin x_2$). For
$R=10,20,40$, the horizontal velocity is converged to $10^{-4}$, the vertical
one changes by $O(R^{-1})$, and the mean flux through the sheet is
$5.4\times10^{-2}$, $2.7\times10^{-2}$, $1.4\times10^{-2}$, decreasing like $R^{-1}$ toward $0$.
\end{remark}

\subsection{Energy identity}\label{sec:energy}

The potential energy of the particles is $g\int m\eta$.

\begin{proposition}[Energy identity]\label{prop:energy}
Let $(\eta,m)$ be a smooth solution of \eqref{eq:sys} on $\T^2$, and let $u$ be the fluid
velocity in $\T^2\times\R$ in the frame of Proposition~\ref{prop:frame}(2), i.e.\ the Stokes field of
the force $-gm\,\delta_\Gamma$ that tends to $0$ as $\abs{y_3}\to\infty$. Then
\[
\frac{\dd}{\dd t}\,g\!\int_{\T^2}m\,\eta\dd x=-\int_{\T^2\times\R}2\mu\abs{e(u)}^2\dd y\le0 .
\]
\end{proposition}

\begin{proof}
Using \eqref{eq:sys} and $\int\nabla\cdot(mv')\eta=-\int mv'\cdot\nabla\eta$ on $\T^2$, we have
$\frac{\dd}{\dd t}\int m\eta=\int\big(-\nabla\cdot(mv')\,\eta+m(v_3-v'\cdot\nabla\eta)\big)=\int m\,v_3$. For the dissipation, recall that $u$ is
smooth on each side of $\Gamma$ and continuous across it, and that its traction jumps by the force
density. Its horizontal modes $\xi\ne0$ decay exponentially as $\abs{y_3}\to\infty$, together with
those of the pressure, whereas its zero mode carries no velocity and the pressure zero mode is
constant on each side. We integrate $\nabla\cdot(\Sigma[u,p]u)$ over $\T^2\times(-R,R)\setminus\Gamma$. When
$R\to\infty$, the boundary terms at $y_3=\pm R$ tend to $p_\pm\int_{\T^2}u_3\dd x'=p_\pm\cdot(\text{flux})=0$, and
$\int2\mu\abs{e(u)}^2=\int_\Gamma(-gm\,e_3)\cdot u\,\frac{\dd S}{\langle\nabla\eta\rangle}=-g\int m\,v_3\dd x$, since $m$ is the mass per unit
horizontal area.
\end{proof}

On $\R^2$, the quantity $\int m\eta$ is not defined when $m_0\ne0$ and the flux of $u$ through a
horizontal plane need not vanish. An analogous identity for $\int\tilde m\eta$ holds under decay
assumptions.

\subsection{Linearization and the Crowley rate}\label{sec:lin}

\begin{proposition}[Linearization]\label{prop:lin}
Linearize \eqref{eq:sys} about $\eta=0$, $m=m_0$, and recall $a_*=g/(4\mu)$.
Then
\begin{equation}\label{eq:lin}
\partial_t\eta=-a_*\abs D^{-1}\tilde m,\qquad\partial_t\tilde m=-a_*\,m_0^2\abs D\eta .
\end{equation}
For every wave vector $\xi\neq0$ the modes grow or decay as
$e^{\pm\lambda t}$ with
\[
\lambda=a_*\abs{m_0}=\frac{g\abs{m_0}}{4\mu},
\]
independent of $\abs\xi$. The growing mode has
$\hat{\tilde m}=-\operatorname{sgn}(m_0)\,m_0\abs\xi\,\hat\eta$: the excess mass
sits in the troughs when $m_0>0$.
\end{proposition}

\begin{proof}
We expand $\mathcal G^1_{3j}(\vartheta,X)=\delta_{3j}+X\,\partial_X\mathcal G^1_{3j}(\vartheta,0)+O(X^2)$,
where $\partial_X\mathcal G^1_{3j}(\vartheta,0)=\vartheta_j$ for $j=1,2$ and $0$
for $j=3$ (with $\vartheta_3=0$). Using
the Fourier transform $\widehat{\abs z^{-1}}=2\pi/\abs\xi$, we find that the flat part of the $\tilde m$ term gives
$v_3=-\frac g{8\pi\mu}\int\abs z^{-1}\tilde m(x-z)\dd z=-a_*\abs D^{-1}\tilde m$ and no
horizontal velocity. The linear part of the $m_0$ term gives
\[
v_\alpha=-\frac{gm_0}{8\pi\mu}\int\frac{\zh_\alpha}{\abs z^2}\big(\eta(x)-\eta(x-z)\big)\dd z=\frac{gm_0}{8\pi\mu}\,2\pi\mathcal R_\alpha\eta=a_*\,m_0\,\mathcal R_\alpha\eta,
\]
since the convolution with $\zh_\alpha/\abs z^2$ is $2\pi\mathcal R_\alpha$ and
the $\eta(x)$ term vanishes by oddness. The background $m_0$ does not contribute to the linear vertical
velocity. Then, $\partial_t\eta=v_3$ and
$\partial_t\tilde m=-m_0\nabla\cdot v'=-a_*m_0^2\sum_\alpha\partial_\alpha\mathcal R_\alpha\eta=-a_*m_0^2\abs D\eta$.
It remains to observe that, in Fourier variables, the matrix
$\begin{pmatrix}0&-a_*\abs\xi^{-1}\\-a_*m_0^2\abs\xi&0\end{pmatrix}$ has eigenvalues
$\pm a_*\abs{m_0}$.
\end{proof}

\begin{remark}[Mechanism]
Let $m_0>0$. On a crest of the sheet ($\eta>0$), we have $\nabla\cdot v'=a_*m_0\abs D\eta>0$:
the background mass flows away from the crests into the troughs. The
troughs then become heavier and, since $v_3=-a_*\abs D^{-1}\tilde m$, sink faster,
which deepens them. This is the clumping mechanism of Crowley's instability
of falling particle lattices. Note that the instability does not depend on the sign
of $m_0$ (light particles rise and gather at the crests).
\end{remark}

\begin{remark}[Numerical check]
The coefficient $v'=a_*m_0\mathcal R\eta$ has been checked against the full nonlinear kernel \eqref{eq:v}
with the script \texttt{verify\_sheet\_linear.py} in the supplementary code. For
$\eta=\varepsilon e^{-(x_1^2+2x_2^2)}$, the relative error is
$4$--$10\times10^{-6}$ for $\varepsilon=10^{-3}$ and $4$--$9\times10^{-3}$ for
$\varepsilon=10^{-1}$, and the vertical velocity is $O(\varepsilon^2)$.
\end{remark}

\begin{remark}[Comparison with Crowley's lattice rate]\label{rem:crowleycheck}
For the square lattice with all neighbors, Crowley's growth rate \cite[Eqs.~(23), (25)]{Crowley76} is
$\beta=\pm2\alpha\{S(kd,ld)^2+S(ld,kd)^2\}^{1/2}$, with $\alpha=\frac34aU/d^2$ and the lattice sum
$S(kd,ld)=\frac1{2j}\sum_{n,p}n(n^2+p^2)^{-3/2}[e^{j(knd+lpd)}-1]$. As $kd,ld\to0$ the lattice sum tends to the
Fourier transform of $x_1/\abs x^3$, so $S\to\pi k/\sqrt{k^2+l^2}$ and $\beta\to2\pi\alpha=F/(4\mu d^2)$, where $U=F/(6\pi\mu a)$.
With $m_0g=F/d^2$ this equals $gm_0/(4\mu)$, so the rate of Proposition~\ref{prop:lin} is the
long-wave limit of Crowley's rate. On the lattice, the rate decreases when $kd$ is not small.
\end{remark}

\begin{remark}[Comparison with a bulk density jump]
For an interface between two fluids of different densities \cite{GGS1,LRS}, the linearization about the flat
interface is of order $-1$: with the heavy fluid on top, the growth rate is proportional to $1/\abs\xi$ and
unbounded at low frequencies. Here the rate is bounded, uniformly in
$\xi$, and the linear problem is well posed on $\R^2$ and on $\T^2$, in
$H^s\times(H^{s-1}\cap\dot H^{-1})$ for $(\eta,\tilde m)$. In the variables $(\eta,w)$ with $w=\abs D^{-1}\tilde m$ the
linear system is the constant matrix $\begin{pmatrix}0&-a_*\\-a_*m_0^2&0\end{pmatrix}$.
\end{remark}

\subsection{Paradifferential symbols}\label{sec:para}

This subsection identifies the principal symbols of the velocity. It explains why the problem is well posed, but the proofs only use the estimates of the next subsection. Recall that $c_g=g/(8\pi\mu)$ and $a_*=2\pi c_g=g/(4\mu)$, and write
\[
\mathcal G^1(\vartheta,X)=\mathcal G^1(\vartheta,0)+X\,G'(\vartheta)+Q(\vartheta,X),\qquad G'=\partial_X\mathcal G^1(\cdot,0),
\]
where $\abs{Q(\vartheta,X)}\le C_LX^2$ for $\abs X\le L$ and all functions are smooth
on $\mathbb S^1\times\R$. On $\R^2$ and with $m=m_0+\tilde m$, \eqref{eq:v} can be written as
\begin{equation}\label{eq:vsplit}
v=-a_*\abs D^{-1}\tilde m\,e_3+a_*\,m_0\,(\mathcal R\eta,0)+v^\natural,
\end{equation}
\[
v^\natural_j=-c_g\int\frac{\mathcal G^1_{3j}(\zh,\Dz)-\mathcal G^1_{3j}(\zh,0)}{\abs z}\,\tilde m(x-z)\dd z-c_g\,m_0\int\frac{Q_{3j}(\zh,\Dz)}{\abs z}\dd z .
\]
For decaying $\eta$, the second integral converges absolutely. Indeed, near $0$ its
kernel is $O(\abs z^{-1})$ and, for $\abs z>1$, it is
$O(\abs z^{-3}(\abs{\eta(x)}+\abs{\eta(x-z)})^2)$.
This splitting corresponds to the decomposition \eqref{eq:vdec} below, written in symbol form ($Q_{3j}$ is the function $Q_j$ there and
$v^\natural=v^B+v^Q$).

\begin{lemma}[Fourier transforms of homogeneous kernels]\label{lem:FThom}
Let $f\in C^\infty(\mathbb S^1)$ and $\vartheta_\xi=\xi^\perp/\abs\xi$. If $f$ is even, the Fourier transform of $f(\zh)\abs z^{-1}$ is
$2\pi f(\vartheta_\xi)\abs\xi^{-1}$. If $f$ is odd, the Fourier transform of the principal value $f(\zh)\abs z^{-2}$ is
$-\frac{i\pi}2\int_{\mathbb S^1}\operatorname{sgn}(\vartheta\cdot\xi)f(\vartheta)\dd\vartheta$.
\end{lemma}

\begin{proof}
We use the polar coordinates $z=r\vartheta$ and pair $\vartheta$ with $-\vartheta$. For even $f$, the transform is,
in the sense of distributions,
\[
\int_{\mathbb S^1}f(\vartheta)\int_0^\infty\cos(r\vartheta\cdot\xi)\dd r\dd\vartheta=\pi\int f(\vartheta)\delta(\vartheta\cdot\xi)\dd\vartheta=\frac{\pi(f(\vartheta_\xi)+f(-\vartheta_\xi))}{\abs\xi}.
\] For odd $f$, it is equal to $-i\int f(\vartheta)\int_0^\infty\sin(r\vartheta\cdot\xi)\frac{\dd r}r\dd\vartheta$, and the result follows from
$\int_0^\infty\sin(rt)\frac{\dd r}r=\frac\pi2\operatorname{sgn}t$. The truncations are controlled as in Lemma~\ref{lem:FTodd}.
\end{proof}

\begin{proposition}[Principal symbols]\label{prop:symbols}
Let $p=\nabla\eta(x)$, $\vartheta_\xi=\xi^\perp/\abs\xi$ and $m(x)=m_0+\tilde m(x)$. Then, with $\mathrm{Op}^{BW}$ the
paradifferential operator of a symbol (Bony--Weyl quantization),
\[
v_j=\mathrm{Op}^{BW}\big(a_j\big)\tilde m+\mathrm{Op}^{BW}\big(m\,b_j\big)\eta+(\text{lower order}),
\]
in the sense that the operators obtained by freezing $\Dz=p\cdot\zh$ and $m(x-z)=m(x)$ have
the symbols
\[
a_j(x,\xi)=-\frac{a_*}{\abs\xi}\,\mathcal G^1_{3j}\big(\vartheta_\xi,p\cdot\vartheta_\xi\big),\qquad
b_j(x,\xi)=-\frac{ia_*}4\int_{\mathbb S^1}\operatorname{sgn}(\vartheta\cdot\xi)\,\partial_X\mathcal G^1_{3j}(\vartheta,p\cdot\vartheta)\dd\vartheta .
\]
The symbol $a_j$ is real, even in $\xi$ and of order $-1$, whereas $b_j$ is purely
imaginary, odd in $\xi$ and of order $0$. At $p=0$, we have $a_j=-a_*\delta_{3j}/\abs\xi$,
$b_\alpha=-ia_*\xi_\alpha/\abs\xi$ (the symbol of $a_*\mathcal R_\alpha$) and $b_3=0$,
which recovers Proposition~\ref{prop:lin}.
\end{proposition}

\begin{proof}
\emph{$\tilde m$-slot.} The kernel $\mathcal G^1_{3j}(\zh,\Dz)/\abs z$ belongs to
the subcritical class with $n=1$ of~\cite{LRS}, and its principal symbol is obtained by
freezing $\Dz=p\cdot\zh$. Since $\mathcal G^1$ is jointly even, the angular function $\vartheta\mapsto\mathcal G^1_{3j}(\vartheta,p\cdot\vartheta)$
is even as well, and Lemma~\ref{lem:FThom}
gives the symbol $-c_g\,2\pi\,\mathcal G^1_{3j}(\vartheta_\xi,p\cdot\vartheta_\xi)/\abs\xi=a_j$.

\emph{$\eta$-slot.} The G\^ateaux derivative of $v_j$ in the direction $\dot\eta$ is
$-c_g\int\partial_X\mathcal G^1_{3j}(\zh,\Dz)\,\Delta_z\dot\eta\,\abs z^{-1}m(x-z)\dd z$.
Once we freeze $m(x-z)=m(x)$ and $\Dz=p\cdot\zh$, it becomes
$-c_g\,m(x)\int k(z)\big(\dot\eta(x)-\dot\eta(x-z)\big)\dd z$, where the kernel
$k(z)=\partial_X\mathcal G^1_{3j}(\zh,p\cdot\zh)/\abs z^2$ is odd, so that its principal value
integral vanishes. The operator is equal to $c_g\,m(x)\,(k*\dot\eta)(x)$, with symbol
$c_g\,m(x)\hat k(\xi)$, and Lemma~\ref{lem:FThom} gives
$\hat k(\xi)=-\frac{i\pi}2\int\operatorname{sgn}(\vartheta\cdot\xi)\,\partial_X\mathcal G^1_{3j}(\vartheta,p\cdot\vartheta)\dd\vartheta$.
(That the freezing errors are of lower order follows from the paradifferential
reduction of \cite[Thm.~5.7]{LRS}; we
only need Lemmas~\ref{lem:vel} and~\ref{lem:lipv}.) At $p=0$, we have
$\partial_X\mathcal G^1_{3\alpha}(\vartheta,0)=\vartheta_\alpha$,
$\partial_X\mathcal G^1_{33}(\vartheta,0)=0$, and
$\int\operatorname{sgn}(\vartheta\cdot\xi)\vartheta_\alpha\dd\vartheta=4\xi_\alpha/\abs\xi$.
\end{proof}

\begin{remark}[Numerical check]
The symbol $b_j$ on a tilted sheet has been compared with the exact linear
response of \eqref{eq:v} (\texttt{verify\_sheet\_symbol.py} in
the supplementary code). For $p=(0.6,0.3)$ and $\abs\xi=4,8,16$, the maximal
difference is $4.3\times10^{-2}$, $1.1\times10^{-2}$, $2.6\times10^{-3}$, which decays
like $\abs\xi^{-2}$.
\end{remark}

\paragraph{The principal system.} Since
$\nabla\cdot v'=\mathrm{Op}(i\xi\cdot a')\tilde m+\mathrm{Op}(i\xi\cdot(mb'))\eta+\dots$,
\eqref{eq:sys} takes the form
\begin{align*}
\partial_t\eta+v'\cdot\nabla\eta&=\mathrm{Op}^{BW}(a_3)\tilde m+\mathrm{Op}^{BW}(m\,b_3)\eta+\dots,\\
\partial_t\tilde m+v'\cdot\nabla\tilde m&=-m^2\,\mathrm{Op}^{BW}\big(i\xi\cdot b'\big)\eta-m\,\mathrm{Op}^{BW}(i\xi\cdot a')\tilde m+\dots .
\end{align*}
Here $i\xi\cdot b'=a_*\abs\xi\,c'(x,\xi)$, where
$c'=\frac1{4\abs\xi}\int\operatorname{sgn}(\vartheta\cdot\xi)\,\xi\cdot\partial_X\mathcal G^1_{3\,\cdot}(\vartheta,p\cdot\vartheta)\dd\vartheta$
is real and even, and $a_3=-a_*\,c(x,\xi)/\abs\xi$ with
$c=\mathcal G^1_{33}(\vartheta_\xi,p\cdot\vartheta_\xi)$. On the flat sheet, $c=c'=1$. In the variables
$(\eta,w)$, $w=\abs D^{-1}\tilde m$, the principal coupling is given by the matrix
$\begin{pmatrix}m\,b_3&-a_*c\\-a_*m^2c'&0\end{pmatrix}$, where $b_3=ia_*\beta_3$ is purely imaginary
($\beta_3$ is real, and $b_3=0$ on the flat sheet but not in general on a tilted one). Its eigenvalues are
$\frac{i}{2}a_*m\beta_3\pm a_*\abs m\sqrt{cc'-\beta_3^2/4}$, so that the frozen-coefficient dynamics grows at the
local rate $a_*\abs m\sqrt{(cc'-\beta_3^2/4)_+}\le a_*\abs m\sqrt{(cc')_+}$. The factor $c'$ is not positive in general. For instance, for $p\parallel\xi$ one finds
$c=1$, $c'=(1-\abs p^2)/(1+\abs p^2)^2$, and the frozen dynamics is then oscillatory where the slope
exceeds $1$ in the direction of $\xi$, i.e.\ steep parts of the sheet do not clump
along the tilt. In all cases, the entries are of order $0$: in
$H^s\times H^{s-1}$ for $(\eta,\tilde m)$, all couplings are bounded and
only the transport terms are unbounded, so that neither a
symmetrizer nor the positivity of $m$ is needed below.

\subsection{Estimates}\label{sec:est}

We use two classical results on
singular integrals (Theorems~\ref{thm:CM} and~\ref{thm:CMM}) and, on $\T^2$, Lemma~\ref{lem:kerdec}.
Recall that $\zh=z/\abs z$. For any function $f$, we write $\Delta_zf(x)=(f(x)-f(x-z))/\abs z$; $\Dz$ corresponds to
the case $f=\eta$. The pairs $(\eta,\tilde m)$ are taken in $Y^s=H^s\times(H^{s-1}\cap\dot H^{-1})$, and we define
\begin{equation}\label{eq:Mdef}
M(\eta,\tilde m)=\norm\eta_{W^{2,\infty}}+\norm\eta_{H^2}+\norm{\tilde m}_{W^{1,\infty}}+\norm{\tilde m}_{L^2},
\end{equation}
and we denote by $C(\cdot)$ non-decreasing functions. We will use throughout that $\abs{\Delta_zf}\le\norm{\nabla f}_{L^\infty}$, and
$\norm{\Delta_zf}_{L^p}\le\min(\norm{\nabla f}_{L^p},2\norm f_{L^p}/\abs z)$.

\subsubsection{Two classical theorems}

\begin{theorem}[Coifman--Meyer]\label{thm:CM}
Let $A:\R^2\to\R^N$ be Lipschitz, and let $F\in C^\infty(\R^N\times\mathbb S^1)$ be odd:
$F(-Y,-\vartheta)=-F(Y,\vartheta)$. Then the operator
\[
T_F[A]f(x)=\mathrm{p.v.}\!\int_{\R^2}F\Big(\frac{A(x)-A(x-z)}{\abs z},\zh\Big)\frac{f(x-z)}{\abs z^2}\dd z
\]
is bounded on $L^p(\R^2)$, $1<p<\infty$, with norm depending only on $p$, $\norm{\nabla A}_{L^\infty}$ and finitely
many derivatives of $F$ on $\{\abs Y\le\norm{\nabla A}_{L^\infty}\}\times\mathbb S^1$.
\end{theorem}

For $L^2$, this result is \cite[Thm.~9.11]{CMbook} (with the Lipschitz map $x\mapsto(A(x),x)$).
Since the kernel is a standard Calderón--Zygmund kernel, the $L^p$ bounds follow. The statement above is
the form used in \cite[Lemma~3.1]{MP2}.

\begin{theorem}[Coifman--McIntosh--Meyer \cite{CMM}]\label{thm:CMM}
For $A:\R\to\R$ Lipschitz and $n\ge0$, the Calderón commutator
\[
C_n[A]f(s)=\mathrm{p.v.}\int\Big(\frac{A(s)-A(s-\tau)}\tau\Big)^nf(s-\tau)\frac{\dd\tau}\tau
\]
satisfies
$\norm{C_n[A]}_{L^2(\R)\to L^2(\R)}\le C(1+n)^4\norm{A'}_{L^\infty}^n$.
\end{theorem}

\begin{corollary}[Small slopes]\label{cor:small}
Let $F(X,\vartheta)=\sum_{i}\varpi_i(\vartheta)k_i(X)$ be a finite sum with $\varpi_i\in C^\infty(\mathbb S^1)$, $k_i(X)=\sum_{n\ge1}k_{i,n}X^n$ with radius of
convergence larger than $\frac12$, $\varpi_i(-\vartheta)=\varsigma_i\varpi_i(\vartheta)$, $k_i(-X)=-\varsigma_ik_i(X)$. Then for
$\norm{\nabla\eta}_{L^\infty}\le\frac12$, the operator $T_F[\eta]$ of Theorem~\ref{thm:CM} with $N=1$ has
$L^2$ norm at most $C\norm{\nabla\eta}_{L^\infty}$.
\end{corollary}

\begin{proof}
By the parity assumptions, $\varpi_i(\mathrm{sgn}(\tau)\vartheta)k_i(\mathrm{sgn}(\tau)X)=\mathrm{sgn}(\tau)\varpi_i(\vartheta)k_i(X)$. Writing $z=\tau\vartheta$ with
$\vartheta$ in a half circle and $\tau\in\R$, we can express $T_F[\eta]f$ as an average over $\vartheta$ of the
one-dimensional operators $\sum_nk_{i,n}C_n[A_\vartheta]$ on the lines parallel to $\vartheta$, where
$A_\vartheta(s)=\eta(y+s\vartheta)$. By Theorem~\ref{thm:CMM}, $\norm{C_n[A_\vartheta]}\le C(1+n)^4\norm{\nabla\eta}_\infty^n\le C(1+n)^42^{-n}$ and,
since the radius of convergence exceeds $\frac12$, the series converges in
operator norm, with norm $\le C\norm{\nabla\eta}_\infty$. The result then follows from the Fubini theorem and the Minkowski inequality.
\end{proof}

\begin{lemma}[Bounded image]\label{lem:bimage}
Let $F$ be as in Theorem~\ref{thm:CM} with $N=1$ and $F(0,\vartheta)=0$, $\eta\in W^{2,\infty}\cap L^2$. Then
\[
\begin{gathered}
\norm{T_F[\eta]f}_{L^\infty}\le C\big(\norm{\nabla\eta}_\infty\big)\Big(\norm{\nabla^2\eta}_{L^\infty}\norm f_{L^\infty}+\norm f_{W^{1,\infty}}+\norm f_{L^2}\Big),\\
\norm{T_F[\eta]1}_{L^\infty}\le C\big(\norm{\nabla\eta}_\infty\big)\big(\norm{\nabla^2\eta}_{L^\infty}+\norm\eta_{L^\infty\cap L^2}\big).
\end{gathered}
\]
\end{lemma}

\begin{proof}
For $\abs z<1$, we write $f(x-z)=f(x)+(f(x-z)-f(x))$ and we note that the second part has kernel $O(\abs z^{-1})$.
Near $0$, we have $\Delta_z\eta=p\cdot\zh+O(\abs z\norm{\nabla^2\eta}_\infty)$ with $p=\nabla\eta(x)$. As $F(p\cdot\zh,\zh)$ is odd in $\zh$,
its principal value vanishes, and the remainder is $O(\abs z^{-1}\norm{\nabla^2\eta}_\infty)$. For
$\abs z>1$, the Cauchy--Schwarz inequality gives $\int\abs z^{-2}\abs{f(x-z)}\le\sqrt\pi\norm f_{L^2}$. For $f=1$, we use instead
$\abs{F(X,\vartheta)}\le C\abs X\le C(\abs{\eta(x)}+\abs{\eta(x-z)})\abs z^{-1}$, which is integrable against
$\abs z^{-2}$ on $\abs z>1$ (Cauchy--Schwarz for $\eta(x-z)$).
\end{proof}

\subsubsection{Estimates for the velocity}

We write $\mathcal G^1_{3j}(\vartheta,X)=\delta_{3j}+X\vartheta_j(1-\delta_{3j})+Q_j(\vartheta,X)$, where, explicitly,
$Q_3=(1+X^2)^{-1/2}+X^2(1+X^2)^{-3/2}-1$ and $Q_\alpha=\vartheta_\alpha\big(X(1+X^2)^{-3/2}-X\big)$. Each $Q_j$ is a finite
sum of products $\varpi(\vartheta)k(X)$ as in Corollary~\ref{cor:small}, multiplied by $X$. It is jointly
even and $\abs{Q_j}\le CX^2$. The renormalized velocity \eqref{eq:v} can then be written as
\begin{equation}\label{eq:vdec}
v=-a_*\abs D^{-1}\tilde m\,e_3+a_*\,m_0\,(\mathcal R\eta,0)+v^{B}+v^{Q},
\end{equation}
with $a_*=2\pi c_g$,
\[
\begin{gathered}
v^B_\alpha=-a_*\big(\eta\,\mathcal R_\alpha\tilde m-\mathcal R_\alpha(\eta\tilde m)\big),\qquad v^B_3=0,\\
v^Q_j=-c_g\int\frac{Q_j(\zh,\Dz)}{\abs z}\,m(x-z)\dd z,\qquad m=m_0+\tilde m .
\end{gathered}
\]
Here we used $\int\zh_\alpha\abs z^{-2}f(x-z)\dd z=2\pi\mathcal R_\alpha f$, where $\mathcal R_\alpha$ is the Riesz transform
of symbol $-i\xi_\alpha/\abs\xi$, as well as $\widehat{\abs z^{-1}}=2\pi\abs\xi^{-1}$. As above, the integral in $v^Q$ converges
absolutely since, near $0$, the kernel is $O(\abs z^{-1})$ and, for $\abs z>1$, it is
$O(\abs z^{-3}(\abs{\eta(x)}+\abs{\eta(x-z)})^2)$.

\begin{lemma}[Velocity]\label{lem:vel}
Let $s\ge1$ be an integer, $\eta\in H^s\cap W^{2,\infty}$, $\tilde m\in H^{s-1}\cap\dot H^{-1}\cap W^{1,\infty}$, and $M=M(\eta,\tilde m)$. Then
\[
\norm{v^B+v^Q}_{H^s}\le C(M,\abs{m_0})\,M\,\Big(\norm\eta_{H^s}+\norm{\tilde m}_{H^{s-1}}\Big),
\]
and therefore
$\norm v_{H^s}\le a_*\norm{\tilde m}_{H^{s-1}\cap\dot H^{-1}}+a_*\abs{m_0}\norm\eta_{H^s}+C(M,\abs{m_0})M(\norm\eta_{H^s}+\norm{\tilde m}_{H^{s-1}})$. If
$\norm{\nabla\eta}_{L^\infty}\le\frac12$, the constant can be taken independent of $\norm{\nabla\eta}_\infty$, and the factor
$M$ is then small when $(\eta,\tilde m)$ is small (quadratic remainder).
\end{lemma}

\begin{proof}
\emph{The commutator $v^B$.} Let $\abs\beta\le s$. By the Leibniz rule,
\[
\partial^\beta v^B_\alpha=-a_*\sum_{\beta'+\beta''=\beta}\binom\beta{\beta'}[\partial^{\beta'}\eta,\mathcal R_\alpha]\partial^{\beta''}\tilde m .
\]
If $\beta'=0$ and $\abs\beta=s$, we
write $\partial^\beta=\partial_k\partial^{\beta-e_k}$. The operator $f\mapsto[\eta,\mathcal R_\alpha\partial_k]f$ has kernel
$c\,\partial_k(\zh_\alpha\abs z^{-2})(\eta(x)-\eta(x-z))=c\,\varpi(\zh)\Dz\,\abs z^{-2}$, where $\varpi$ is even, and it is equal to $T_F[\eta]$ with
$F=\varpi(\vartheta)X$, which is odd. Since $[\eta,\mathcal R_\alpha]\partial_kf=[\eta,\mathcal R_\alpha\partial_k]f+\mathcal R_\alpha(\partial_k\eta\,f)$, we obtain from
Theorem~\ref{thm:CM} (and Corollary~\ref{cor:small} for small slopes) that the $L^2$ norm of this term is
$\le C\norm{\nabla\eta}_\infty\norm{\tilde m}_{H^{s-1}}$. If $\abs{\beta'}\ge1$, both $\partial^{\beta'}\eta\,\mathcal R_\alpha\partial^{\beta''}\tilde m$ and
$\mathcal R_\alpha(\partial^{\beta'}\eta\,\partial^{\beta''}\tilde m)$ are products of $\partial^{\beta'-e}\nabla\eta$ and a derivative of
order $\abs{\beta''}$ of $\tilde m$ or $\mathcal R\tilde m$, with total order $s-1$. The bound then follows from the Moser estimate
\[
\norm{\partial^\gamma f_1\,\partial^{\gamma'}f_2}_{L^2}\le C(\norm{f_1}_{L^\infty}\norm{f_2}_{H^{k}}+\norm{f_1}_{H^{k}}\norm{f_2}_{L^\infty}),\qquad\abs\gamma+\abs{\gamma'}=k,
\]
with $f_1=\nabla\eta$,
$f_2\in\{\tilde m,\mathcal R\tilde m\}$, $k=s-1$, together with $\norm{\mathcal R\tilde m}_{L^\infty}\le C\norm{\tilde m}_{W^{1,\infty}\cap L^2}$.

\emph{The term $v^Q$.} Let $\abs\beta\le s$. By the Leibniz rule and the Faà di Bruno formula, $\partial^\beta v^Q_j$ is a sum of terms of the form
\begin{equation}\label{eq:termQ}
-c_g\int\frac{(\partial_X^lQ_j)(\zh,\Dz)}{\abs z}\prod_{i=1}^l\Delta_z\partial^{\nu_i}\eta\ \partial^{\beta_2}m(x-z)\dd z,\qquad
\sum_i\abs{\nu_i}+\abs{\beta_2}=\abs\beta,\quad\abs{\nu_i}\ge1 .
\end{equation}
\begin{itemize}
\item[(a)] \emph{All derivatives on $\tilde m$} ($l=0$, $\abs{\beta_2}=s$). Since $\tilde m\in H^{s-1}$ only, we move one
derivative onto the kernel by writing $\partial^{\beta_2}\tilde m(x-z)=-\partial_{z_k}[\partial^{\beta_2-e_k}\tilde m(x-z)]$. The boundary
term on $\abs z=\varepsilon$ tends to $\partial^{\beta_2-e_k}\tilde m(x)\int_{\mathbb S^1}Q_j(\vartheta,p\cdot\vartheta)\vartheta_k\dd\vartheta=0$, since $Q_j$ is
jointly even. Using $\partial_{z_k}\Dz=\partial_k\eta(x-z)/\abs z-\Dz\,\zh_k/\abs z$, we get
\[
\partial_{z_k}\Big[\frac{Q_j(\zh,\Dz)}{\abs z}\Big]=\frac{\nabla_\vartheta Q_j\cdot(e_k-\zh_k\zh)-\partial_XQ_j\,\Dz\,\zh_k-Q_j\zh_k}{\abs z^2}+\frac{\partial_XQ_j}{\abs z^2}\,\partial_k\eta(x-z).
\]
Every coefficient is odd in $(\vartheta,X)$ and vanishes at $X=0$, and the term is a sum of
$T_F[\eta]\partial^{\beta_2-e_k}\tilde m$ and $T_F[\eta](\partial_k\eta\,\partial^{\beta_2-e_k}\tilde m)$, which are bounded by
$C\norm{\nabla\eta}_\infty\norm{\tilde m}_{H^{s-1}}$ (Theorem~\ref{thm:CM}; Corollary~\ref{cor:small} for small slopes).
\item[(b)] \emph{All derivatives inside one difference quotient} ($l=1$, $\nu_1=\beta$, $\abs\beta=s$). With
$\eta^{(\beta)}=\partial^\beta\eta$, the term is equal to $-c_g\big(\eta^{(\beta)}(x)\,T_{\partial_XQ_j}[\eta]m-T_{\partial_XQ_j}[\eta](\eta^{(\beta)}m)\big)$, where $\partial_XQ_j$ is odd and
vanishes at $X=0$. The second part is bounded by $C\norm{\nabla\eta}_\infty\norm{\eta^{(\beta)}}_{L^2}\norm m_{L^\infty}$. For the first one,
Lemma~\ref{lem:bimage} gives $\norm{T_{\partial_XQ_j}[\eta]m}_{L^\infty}\le C(\abs{m_0}+1)M$.
\item[(c)] \emph{Intermediate terms.} In all the other terms, every index satisfies $\abs{\nu_i}\le s-1$ and $\abs{\beta_2}\le s-1$. We put the
factor with the most derivatives in $L^2$ and the others in $L^\infty$ (by Gagliardo--Nirenberg
interpolation, which is uniform in $z$ since $\Delta_zf=\int_0^1\zh\cdot\nabla f(x-\tau z)\dd\tau$). Near $0$, the kernel is
$O(\abs z^{-1})$ and $\norm{\Delta_z\partial^\nu\eta}_{L^2}\le\norm{\nabla\partial^\nu\eta}_{L^2}$. For $\abs z>1$, the factor $\partial^l_XQ_j$ with
$l\le1$ is $O(\abs X^{2-l})$ and $\abs X\le(\abs{\eta(x)}+\abs{\eta(x-z)})/\abs z$. The integrals are then bounded
using the Young and Hölder inequalities, since $\abs z^{-3}\mathbf 1_{\abs z>1}\in L^1$ and $\abs z^{-2}\mathbf 1_{\abs z>1}\in L^{4/3}$.
\end{itemize}
In each case, one factor is bounded by $M$, which gives the claimed form.
\end{proof}

\begin{lemma}[Lipschitz bounds]\label{lem:lipv}
Let $s\ge4$ and $(\eta_i,\tilde m_i)\in Y^s$ with $\norm{(\eta_i,\tilde m_i)}_{Y^s}\le\Theta$, $i=1,2$.
\begin{enumerate}
\item $\norm{v[\eta_1,\tilde m_1]-v[\eta_2,\tilde m_2]}_{H^1}\le C\big(\norm{\eta_1-\eta_2}_{H^1}+\norm{\tilde m_1-\tilde m_2}_{L^2\cap\dot H^{-1}}\big)$, with $C=C(\Theta,\abs{m_0})$.
\item For every $k\ge1$, if $\norm{(\eta_i,\tilde m_i)}_{Y^{k+3}}\le \Theta_k$, then, with $C=C(\Theta_k,\abs{m_0})$,
\[
\norm{v[\eta_1,\tilde m_1]-v[\eta_2,\tilde m_2]}_{H^k}\le C\big(\norm{\eta_1-\eta_2}_{H^k}+\norm{\tilde m_1-\tilde m_2}_{H^{k-1}\cap\dot H^{-1}}\big).
\]
\end{enumerate}
\end{lemma}

\begin{proof}
Recall that the velocity is linear in $\tilde m$. For the $\tilde m$-part, we use the proof of Lemma~\ref{lem:vel} with the
roles of the factors exchanged: the coefficients built from $\eta$ (the functions $\partial^\beta\eta$ with
$\abs\beta\le s$ appearing after differentiation) are put in $L^\infty$, and $T_F[\eta](\tilde m_1-\tilde m_2)$ is estimated in $L^2$ by
Theorem~\ref{thm:CM}. The commutator part of $v^B$ is treated in the same way, and this part is bounded
by the norm of $\tilde m_1-\tilde m_2$ in $L^2\cap\dot H^{-1}$ (resp.\ $H^{k-1}\cap\dot H^{-1}$). For the $\eta$-part, we write the difference as $\int_0^1\partial_\eta v[\eta_\tau,\tilde m_2]\delta\eta\dd\tau$, with
$\delta\eta=\eta_1-\eta_2$ and $\eta_\tau=\eta_2+\tau\delta\eta$. By \eqref{eq:vdec}, we have
\[
\partial_\eta v[\eta,\tilde m]\delta\eta=a_*\,m_0(\mathcal R\delta\eta,0)-a_*\big(\delta\eta\,\mathcal R\tilde m-\mathcal R(\delta\eta\tilde m)\big)
-c_g\Big(\delta\eta\,T_{\partial_XQ}[\eta]m-T_{\partial_XQ}[\eta](\delta\eta m)\Big).
\]
This operator is of order $0$ in $\delta\eta$. In $H^k$, the derivatives falling on $\delta\eta$ give the same operators
applied to $\partial^\gamma\delta\eta$, whereas the derivatives falling on the coefficients give operators of the same form,
with an extra factor $\Delta_z\partial^\nu\eta$ in the kernel or $\partial^\nu m$ in the density. The former are
again of the form of Theorem~\ref{thm:CM}, with $A=(\eta,\partial^\nu\eta)$, which is Lipschitz when
$\eta\in W^{\abs\nu+1,\infty}$. Their $L^2$ (or $L^4$) bounds require $\eta\in W^{k+1,\infty}$ and $m\in W^{k,\infty}$, which
hold by Sobolev embedding for $(\eta,\tilde m)\in Y^{k+3}$. For $k=1$ and $s\ge4$, we use $\eta\in C^{2,\alpha}$ (from $H^4\subset C^{2,\alpha}$) and $\nabla m\in L^4$ in place of $L^\infty$
(via the $L^4$ bound of Theorem~\ref{thm:CM}). The only term that would require $\nabla^3\eta\in L^\infty$ is the
$m_0$-part of $\delta\eta\,\partial_x(T_{\partial_XQ}[\eta]m)$, with kernel factor $\Delta_z\partial\eta$. For this term, we write
$\Delta_z\partial\eta=\zh\cdot\nabla\partial\eta(x)+O(\abs z^\alpha)$. The principal part is odd in $z$, hence its principal
value vanishes, and the remainder gives an absolutely convergent integral.
\end{proof}

\paragraph{The periodic case.} On $\T^2$, the velocity is $v^{\rm per}$, defined before Lemma~\ref{lem:flat}. By
Lemma~\ref{lem:kerdec}, $G^{\rm per}(\Phi)e_3=\chi(z)G(\Phi)e_3+G^\sharp$ with $G^\sharp$ smooth. The local part is treated
as above, with the cut-off $\chi(z)$ in all kernels. Since these
operators are local on periodic functions, their $L^2(\T^2)$ bounds follow from the $\R^2$ bounds applied
to $\phi f$, where $\phi$ is a cut-off equal to $1$ on a neighborhood of a period cell, together
with Young's inequality for the kernel $(1-\chi)\abs z^{-2}$ on a bounded set. The linear
terms are the Fourier multipliers of Proposition~\ref{prop:lin}, as the modes $\xi\ne0$ of
$G^{\rm per}$ are those of $G$. The smooth part gives operators with smooth kernels,
whose $H^s$ bounds are tame by the chain rule. Thus Lemmas~\ref{lem:vel}
and~\ref{lem:lipv} hold on $\T^2$ for zero-mean $\tilde m$, with $\dot H^{-1}$ implied by $L^2$.

\subsection{Local well-posedness: proof of Theorem~A}\label{sec:lwp}

\begin{theorem}[Local well-posedness]\label{thm:lwp}
Let $s\ge4$ be an integer, $m_0\in\R$, and $(\eta_0,\tilde m_0)\in H^s(\R^2)\times\big(H^{s-1}\cap\dot H^{-1}\big)(\R^2)$,
of arbitrary size. Recall that $Y^s=H^s\times(H^{s-1}\cap\dot H^{-1})$. There is
$T>0$, depending only on $\norm{(\eta_0,\tilde m_0)}_{Y^s}$ and $\abs{m_0}$, and a
unique solution of \eqref{eq:sys} with
\[
(\eta,\tilde m)\in C\big([0,T];Y^{s'}\big)\cap L^\infty\big(0,T;Y^s\big)\quad\text{for all }s'<s .
\]
The solution extends as long as its $Y^4$ norm stays bounded (see Proposition~\ref{prop:bkm} for a weaker condition), and it
keeps the regularity of the data: if $(\eta_0,\tilde m_0)\in Y^{s'}$ for some $s'>s$, then
$(\eta,\tilde m)\in L^\infty(0,T';Y^{s'})$ on every interval $[0,T']$ on which it exists.
If $m_0+\tilde m_0\ge0$, then $m\ge0$ for all times. The same holds on $\T^2$
with the periodic kernel and zero-mean $\eta_0$, $\tilde m_0$ (for which $\dot H^{-1}$ is implied
by $L^2$); both means are conserved.
\end{theorem}

\begin{proof}
\emph{Energy estimate.} Let $\mathcal E=\norm\eta_{H^s}^2+\norm{\tilde m}_{H^{s-1}}^2+\norm{\abs D^{-1}\tilde m}_{L^2}^2$.
The last term is controlled through the divergence form of the
$m$-equation. Indeed, $\partial_t\abs D^{-1}\tilde m=-\abs D^{-1}\nabla\cdot(mv')$, hence
$\frac{\dd}{\dd t}\norm{\abs D^{-1}\tilde m}_{L^2}\le\norm{mv'}_{L^2}\le(\abs{m_0}+\norm{\tilde m}_{L^\infty})\norm{v'}_{L^2}$. For
$\abs\beta\le s$, we have
$\langle\partial^\beta(v'\cdot\nabla\eta),\partial^\beta\eta\rangle=-\frac12\int(\nabla\cdot v')\abs{\partial^\beta\eta}^2+\langle[\partial^\beta,v']\cdot\nabla\eta,\partial^\beta\eta\rangle$,
where the commutator is bounded by
$C(\norm{\nabla v'}_{L^\infty}\norm\eta_{H^s}+\norm{v'}_{H^s}\norm{\nabla\eta}_{L^\infty})$.
The source $v_3$ is bounded in $H^s$ by Lemma~\ref{lem:vel}. For $\tilde m$ in
$H^{s-1}$, the transport term is treated in the same way, and
$\norm{m\,\nabla\cdot v'}_{H^{s-1}}\le C\big((\abs{m_0}+\norm{\tilde m}_{L^\infty})\norm v_{H^s}+\norm{\tilde m}_{H^{s-1}}\norm{\nabla v}_{L^\infty}\big)$
by the tame product estimate ($s-1>1$). Using Lemma~\ref{lem:vel} and the
Sobolev embeddings ($H^s\subset W^{2,\infty}$, $H^{s-1}\subset W^{1,\infty}$), we obtain
\[
\frac{\dd}{\dd t}\mathcal E\le C(\mathcal E,\abs{m_0})\,\mathcal E .
\]

\emph{Existence.} We regularize the system with the Friedrichs mollifier $J_\varepsilon$ and consider
$\partial_t\eta=J_\varepsilon\big(v_3-v'\cdot\nabla J_\varepsilon\eta\big)$,
$\partial_t\tilde m=-J_\varepsilon\nabla\cdot\big(m\,v'\big)$ with $m=m_0+J_\varepsilon\tilde m$,
and $v=v[J_\varepsilon\eta,J_\varepsilon\tilde m]$. By Lemma~\ref{lem:lipv}(2), this is a Lipschitz ODE in
$Y^s$ (the loss of derivatives there is absorbed by $J_\varepsilon$). Moreover,
since $J_\varepsilon$ is self-adjoint and commutes with derivatives, the
energy estimate holds uniformly in $\varepsilon$ on a common interval
$[0,T]$.

\emph{Cauchy property, uniqueness.} For two solutions (or two
regularizations), let $\delta\eta$, $\delta m$ be the differences. The
$H^1\times(L^2\cap\dot H^{-1})$ energy of the differences contains transport terms, which are handled as
above, as well as the terms $\delta v'\cdot\nabla\eta_2$, $\delta v_3$, $\delta v'\cdot\nabla\tilde m_2$,
$m_2\nabla\cdot\delta v'$ and $\delta m\nabla\cdot v_1'$, which are all bounded by
$C\norm{\delta v}_{H^1}+C\norm{\delta m}_{L^2}$. By Lemma~\ref{lem:lipv}, we get
$\frac{\dd}{\dd t}(\norm{\delta\eta}_{H^1}^2+\norm{\delta m}_{L^2\cap\dot H^{-1}}^2)\le C(\norm{\delta\eta}_{H^1}^2+\norm{\delta m}_{L^2\cap\dot H^{-1}}^2)+C\varepsilon$
(the $\dot H^{-1}$ part again by the divergence form)
for the regularized problems, and the same inequality without the last term for two solutions.
This gives convergence in $C([0,T];Y^1)$, hence in
$C([0,T];Y^{s'})$ by interpolation, as well as uniqueness.

\emph{Sign and conservation.} Since $m$ solves a continuity equation with a
Lipschitz velocity, it is transported along characteristics and keeps
its sign; its integral is conserved. The mean of $\eta$ is conserved on
$\T^2$ because $\int\Nt\cdot v\dd x$, with $\Nt=(-\nabla\eta,1)$, is the flux of the fluid velocity through
one period of the sheet, which equals the flux through a horizontal plane
and vanishes in the frame of Remark~\ref{rem:frame}. The estimates hold on $\T^2$ by
the paragraph on the periodic case after Lemma~\ref{lem:lipv}.

\emph{Continuation and persistence.} In the energy estimate at level $s'\ge4$, the
constant multiplying $\mathcal E_{s'}$ depends only on $M(\eta,\tilde m)$, $\norm{\nabla v}_{L^\infty}$ and $\abs{m_0}$, since
Lemma~\ref{lem:vel} and the commutator and product estimates are tame. As these
quantities are bounded by $C(\mathcal E_4)$, we get $\frac{\dd}{\dd t}\mathcal E_{s'}\le C(\mathcal E_4,\abs{m_0})\mathcal E_{s'}$, so that $\mathcal E_{s'}$ stays finite as
long as $\mathcal E_4$ does. This yields both the continuation criterion and the
persistence of regularity.
\end{proof}

The continuation criterion of Theorem~\ref{thm:lwp} can be stated in terms of the quantity $M$ of
\eqref{eq:Mdef}, which involves only two derivatives of $\eta$ and one of $\tilde m$ in $L^\infty$. We use the following estimate.

\begin{lemma}[Lipschitz bound for the velocity]\label{lem:gradv}
Let $\eta\in W^{2,\infty}\cap H^2$ and $\tilde m\in W^{1,\infty}\cap L^2\cap\dot H^{-1}$. Then $\norm{\nabla v}_{L^\infty}+\norm{v'}_{L^\infty}\le C(M,\abs{m_0})$, with
$M=M(\eta,\tilde m)$. The same holds on $\T^2$ for $v^{\rm per}$.
\end{lemma}

\begin{proof}
We use \eqref{eq:vdec} as well as the bound $\norm{\mathcal R_\alpha f}_{L^\infty}\le C\norm f_{W^{1,\infty}\cap L^2}$. The latter follows by splitting the kernel
at $\abs z=1$ and by using the cancellation $\abs{f(x-z)-f(x)}\le\abs z\norm{\nabla f}_\infty$ near $0$, and the Cauchy--Schwarz
inequality together with $\abs z^{-2}\mathbf 1_{\abs z>1}\in L^2$ far away.

\emph{Linear terms.} Note that $\nabla\abs D^{-1}\tilde m$ consists of Riesz transforms of $\tilde m$ and that
$\nabla\mathcal R_\alpha\eta=\mathcal R_\alpha\nabla\eta$. These terms, as well as $\mathcal R_\alpha\eta$, are all bounded by $CM$.

\emph{The commutator $v^B$.} The function $v^B_\alpha=-a_*(\eta\mathcal R_\alpha\tilde m-\mathcal R_\alpha(\eta\tilde m))$ is bounded by $CM^2$. Furthermore,
$\partial_kv^B_\alpha=-a_*\big(\partial_k\eta\,\mathcal R_\alpha\tilde m+[\eta,\mathcal R_\alpha\partial_k]\tilde m\big)$, and
$[\eta,\mathcal R_\alpha\partial_k]=cT_F[\eta]$ with $F=\varpi(\vartheta)X$ odd and $F(0,\cdot)=0$ (proof of Lemma~\ref{lem:vel}). The first
term is bounded by $CM^2$, and the second by
$C(\norm{\nabla\eta}_\infty)M^2$ by Lemma~\ref{lem:bimage}.

\emph{The term $v^Q$.} Its kernel and the kernels of its first derivatives are absolutely integrable,
so that we can differentiate under the integral. By \eqref{eq:termQ} with $\abs\beta\le1$, $\partial^\beta v^Q_j$ is a sum of terms of the form
\[
-c_g\int\frac{Q_j(\zh,\Dz)}{\abs z}\partial^\beta\tilde m(x-z)\dd z,\qquad
-c_g\int\frac{\partial_XQ_j(\zh,\Dz)}{\abs z}\,\Delta_z\partial^\beta\eta\ m(x-z)\dd z\quad(\abs\beta=1).
\]
Since $\abs{\Dz}\le\min(\norm{\nabla\eta}_\infty,2\norm\eta_\infty/\abs z)$, $\abs{Q_j(\vartheta,X)}\le CX^2$ and $\abs{\partial_XQ_j(\vartheta,X)}\le C\abs X$
for $\abs X\le\norm{\nabla\eta}_\infty$, the kernels are bounded by $C(M)\abs z^{-1}$ for $\abs z\le1$ and by $C(M)\abs z^{-3}$ for $\abs z>1$, where we also used
$\abs{\Delta_z\partial\eta}\le\min(\norm{\nabla^2\eta}_\infty,2\norm{\nabla\eta}_\infty/\abs z)$. The result then follows since both bounds are integrable and $\abs m\le\abs{m_0}+M$, $\abs{\nabla\tilde m}\le M$.

On $\T^2$, the local part of $G^{\rm per}$ is treated in the same way, and the smooth part $G^\sharp$
contributes $C(\abs{m_0}+M)$.
\end{proof}

\begin{proposition}[Continuation criterion]\label{prop:bkm}
Let $s\ge4$ be an integer and let $(\eta,\tilde m)$ be the solution of Theorem~\ref{thm:lwp} on its maximal interval
$[0,T^*)$. If $T^*<\infty$, then
\[
\sup_{t<T^*}M\big(\eta(t),\tilde m(t)\big)=\infty .
\]
On $\T^2$, this means that $\sup_{t<T^*}\big(\norm{\eta(t)}_{W^{2,\infty}}+\norm{\tilde m(t)}_{W^{1,\infty}}\big)=\infty$.
\end{proposition}

\begin{proof}
Let $\mathcal E=\mathcal E_4$ be the energy of the proof of Theorem~\ref{thm:lwp} with $s=4$. In that proof, every term of
$\frac{\dd}{\dd t}\mathcal E$ is bounded by $C\mathcal E$, where $C$ depends only on $\abs{m_0}$, $M$ and $\norm{\nabla v}_{L^\infty}$: the transport
commutators are bounded by $C(\norm{\nabla v'}_\infty\mathcal E^{1/2}+\norm{v'}_{H^4}\norm{\nabla\eta}_\infty)\mathcal E^{1/2}$, the sources and the product term
$m\nabla\cdot v'$ by $C(\abs{m_0}+M)(\norm v_{H^4}+\norm{\nabla v}_\infty\mathcal E^{1/2})\mathcal E^{1/2}$, and $\frac{\dd}{\dd t}\norm{\abs D^{-1}\tilde m}_{L^2}$ by
$(\abs{m_0}+M)\norm{v'}_{L^2}$. By Lemma~\ref{lem:vel}, $\norm v_{H^4}\le C(M,\abs{m_0})\mathcal E^{1/2}$ and, by Lemma~\ref{lem:gradv}, $\norm{\nabla v}_\infty\le C(M,\abs{m_0})$.
Hence, if $M\le K$ on $[0,T^*)$, then $\frac{\dd}{\dd t}\mathcal E\le C(K,\abs{m_0})\mathcal E$ (the inequality is derived for smooth solutions and extended
by approximation, using $H^{s'}\subset W^{2,\infty}$ for $s'>3$ and convergence in $C([0,T'];Y^{s'})$), so that $\mathcal E$ is bounded on $[0,T^*)$. By
Theorem~\ref{thm:lwp} with $s=4$, the solution starting at any time $t_0<T^*$ exists on $[t_0,t_0+T_1]$, where $T_1>0$
depends only on the bound for $\mathcal E$. For $t_0>T^*-T_1$, this contradicts the maximality of $T^*$ (the
higher regularity persists by Theorem~\ref{thm:lwp}). On $\T^2$, it suffices to note that $\norm\eta_{H^2}\le2\pi\norm\eta_{W^{2,\infty}}$ and $\norm{\tilde m}_{L^2}\le2\pi\norm{\tilde m}_{L^\infty}$.
\end{proof}

\begin{remark}
The criterion is not of Beale--Kato--Majda type in the strict sense, since it requires a bound on $M$ and not
on its time integral. This comes from the fact that the constants in Lemma~\ref{lem:vel} depend nonlinearly on $M$. Whether
$\int_0^{T^*}M\dd t<\infty$ suffices is an open question. The solution can only break down through the curvature of the sheet or the gradient of the density; we do not
know whether the slope alone controls the solution.
\end{remark}

\subsection{Nonlinear Crowley instability: proof of Theorem~B}\label{sec:instab}

We start with the periodic case. On $\T^2$ and for zero-mean data, the means of $\eta$ and $\tilde m$ are conserved
(Theorem~\ref{thm:lwp}), and we use the homogeneous norms
\[
\mathcal N_s(\eta,\tilde m)^2=m_0^2\norm{\nabla^s\eta}_{L^2}^2+\norm{\nabla^{s-1}\tilde m}_{L^2}^2,\qquad
\norm{\nabla^kf}_{L^2}^2=\sum_{\abs\gamma=k}\binom k\gamma\norm{\partial^\gamma f}_{L^2}^2=\sum_\xi\abs\xi^{2k}\abs{\hat f(\xi)}^2 .
\]
For $s\ge1$ and $m_0\ne0$, Poincaré's inequality implies that $\mathcal N_s$ is equivalent to the $Y^s$ norm on zero-mean functions. For $s=0$, $\nabla^{-1}$ has to be understood as $\abs D^{-1}$. We first compute the exact growth rate of the linearized flow in these norms.

\begin{lemma}[Exact linear rate]\label{lem:rate}
Let $\lambda=a_*\abs{m_0}$. For every $s\ge0$ the linearized system \eqref{eq:lin} satisfies
$\mathcal N_s(e^{tL_0}U_0)\le e^{\lambda t}\mathcal N_s(U_0)$. Equality holds for the growing modes
$\eta=\cos(\xi\cdot x)$, $\tilde m=-\abs{m_0}\abs\xi\cos(\xi\cdot x)$.
\end{lemma}

\begin{proof}
On the Fourier side, \eqref{eq:lin} can be written as $\partial_t\hat\eta=-a_*\abs\xi^{-1}\hat m$, $\partial_t\hat m=-a_*m_0^2\abs\xi\hat\eta$. Then,
\[
\frac{\dd}{\dd t}\Big(m_0^2\abs\xi^{2s}\abs{\hat\eta}^2+\abs\xi^{2s-2}\abs{\hat m}^2\Big)=-4a_*m_0^2\abs\xi^{2s-1}\mathrm{Re}(\bar{\hat\eta}\hat m)
\le2\lambda\Big(m_0^2\abs\xi^{2s}\abs{\hat\eta}^2+\abs\xi^{2s-2}\abs{\hat m}^2\Big),
\]
and equality holds if and only if $\hat m=-\abs{m_0}\abs\xi\hat\eta$.
\end{proof}

\begin{theorem}[Nonlinear Crowley instability]\label{thm:instab}
Let $m_0\neq0$, $s\ge4$, $\xi_*\in\Z^2\setminus\{0\}$, and let $U_*=(\eta_*,\tilde m_*)$ be the growing mode
$\eta_*=\cos(\xi_*\cdot x)$, $\tilde m_*=-\abs{m_0}\abs{\xi_*}\cos(\xi_*\cdot x)$. There are $\theta_0>0$ and $d_0>0$ such that for every
$\varepsilon\in(0,\theta_0]$ the solution with data $\varepsilon U_*$ exists on $[0,T_\varepsilon]$, $T_\varepsilon=\lambda^{-1}\log(\theta_0/\varepsilon)$, and
$\norm{\eta(T_\varepsilon)}_{L^2}\ge d_0$.
\end{theorem}

\begin{proof}
Let $U=(\eta,\tilde m)$ and write \eqref{eq:sys} as $\partial_tU=L_0U+\mathcal F(U)$, where
\[
\mathcal F(U)=\Big(v^B_3+v^Q_3-v'\cdot\nabla\eta,\ -m_0\nabla\cdot(v^{B\prime}+v^{Q\prime})-\nabla\cdot(\tilde m\,v')\Big),
\]
by \eqref{eq:vdec}. Let $\delta_1>0$ be small and let us work on the maximal interval on which
$\mathcal N_s(U)\le\delta_1$. On this interval, $M(\eta,\tilde m)\le C\delta_1$ and $\norm{\nabla\eta}_\infty\le\frac12$, and Lemma~\ref{lem:vel} gives
$\norm{v^B+v^Q}_{H^s}\le C\mathcal N_s^2$ and $\norm v_{H^s}\le C\mathcal N_s$.

\emph{Energy inequality with the sharp rate.} We apply $\nabla^s$ to the $\eta$-equation and
$\nabla^{s-1}$ to the $\tilde m$-equation, and we take the inner products defining $\mathcal N_s^2$. By
Lemma~\ref{lem:rate}, the linear part contributes at most $2\lambda\mathcal N_s^2$. The nonlinear
terms can be bounded as follows.
\begin{itemize}
\item The terms $\langle\nabla^s(v^B_3+v^Q_3),\nabla^s\eta\rangle$ and $m_0\langle\nabla^{s-1}\nabla\cdot(v^B+v^Q)',\nabla^{s-1}\tilde m\rangle$ are at most
$C\mathcal N_s^3$.
\item The transport term gives
$\langle\nabla^s(v'\cdot\nabla\eta),\nabla^s\eta\rangle=-\frac12\int(\nabla\cdot v')\abs{\nabla^s\eta}^2+\langle[\nabla^s,v'\cdot]\nabla\eta,\nabla^s\eta\rangle$. The commutator
is bounded by $C(\norm{\nabla v'}_{L^\infty}\norm{\nabla^s\eta}_{L^2}+\norm{\nabla^sv'}_{L^2}\norm{\nabla\eta}_{L^\infty})$ (Leibniz rule and
Gagliardo--Nirenberg), and the term is $\le C\mathcal N_s^3$.
\item We write $\nabla\cdot(\tilde mv')=v'\cdot\nabla\tilde m+\tilde m\nabla\cdot v'$. The transport part is treated in $\dot H^{s-1}$ in the same
way, using $\norm{\nabla\tilde m}_{L^\infty}\le C\norm{\tilde m}_{H^{s-1}}$ ($s-1\ge3$). The product part is bounded by
$C(\norm{\tilde m}_{H^{s-1}}\norm{\nabla\cdot v'}_{L^\infty}+\norm{\tilde m}_{L^\infty}\norm v_{H^s})$.
\end{itemize}
We obtain $\frac{\dd}{\dd t}\mathcal N_s\le\lambda\mathcal N_s+C_{\rm nl}\mathcal N_s^2$.

\emph{Bootstrap.} A comparison with the solution to $y'=\lambda y+C_{\rm nl}y^2$, $y(0)=\varepsilon\mathcal N_s(U_*)$, gives
\[
\mathcal N_s(U(t))\le\frac{\varepsilon\mathcal N_s(U_*)e^{\lambda t}}{1-C_{\rm nl}\varepsilon\mathcal N_s(U_*)(e^{\lambda t}-1)/\lambda}\le2\varepsilon\mathcal N_s(U_*)e^{\lambda t}
\quad\text{if}\quad C_{\rm nl}\varepsilon\mathcal N_s(U_*)e^{\lambda t}\le\lambda/2 .
\]
For $t\le T_\varepsilon$, the last condition reads $C_{\rm nl}\theta_0\mathcal N_s(U_*)\le\lambda/2$, and we also require $2\theta_0\mathcal N_s(U_*)\le\delta_1$. Both conditions hold
for $\theta_0$ small enough. By the continuation criterion of Theorem~\ref{thm:lwp}, the solution
then exists on $[0,T_\varepsilon]$, and $\mathcal N_s(U(t))\le2\varepsilon\mathcal N_s(U_*)e^{\lambda t}$ on this interval.

\emph{Duhamel.} We have $U(t)=\varepsilon e^{\lambda t}U_*+\int_0^te^{(t-\tau)L_0}\mathcal F(U(\tau))\dd\tau$. In the norm $\mathcal N_0$,
$\mathcal N_0(e^{tL_0}V)\le e^{\lambda t}\mathcal N_0(V)$ (Lemma~\ref{lem:rate}) and
\[
\mathcal N_0(\mathcal F(U))\le\abs{m_0}\norm{v^B_3+v^Q_3-v'\cdot\nabla\eta}_{L^2}+\norm{m_0(v^B+v^Q)'+\tilde mv'}_{L^2}\le C\mathcal N_s(U)^2,
\]
since $\abs D^{-1}\nabla\cdot$ is bounded on $L^2$. Then,
\[
\mathcal N_0\big(U(t)-\varepsilon e^{\lambda t}U_*\big)\le C\int_0^te^{\lambda(t-\tau)}\big(2\varepsilon\mathcal N_s(U_*)e^{\lambda\tau}\big)^2\dd\tau\le C_{\rm Du}\varepsilon^2e^{2\lambda t}.
\]
At $t=T_\varepsilon$, we have $\varepsilon e^{\lambda T_\varepsilon}=\theta_0$. Since $\abs{m_0}\norm\eta_{L^2}\le\mathcal N_0(U)$ and $\norm{\eta_*}_{L^2}=\sqrt2\pi$, we finally get
\[
\norm{\eta(T_\varepsilon)}_{L^2}\ge\theta_0\sqrt2\pi-C_{\rm Du}\theta_0^2/\abs{m_0}\ge\theta_0\pi/\sqrt2=:d_0
\]
for $\theta_0$ small.
\end{proof}

\begin{remark}
\begin{enumerate}
\item All growing modes have the rate $\lambda$, and
$\lambda$ bounds the growth of every solution in $\mathcal N_s$. Since, in addition, the growing and decaying parts are orthogonal,
we do not need a high-order approximate solution (as in Grenier's method \cite{Grenier}), either for the eigenvector data above or for the
general data of Theorem~\ref{thm:instabgen}.
\item The proof above relies on the equivalence between $\mathcal N_s$ and the $Y^s$ norm (Poincaré's inequality on $\T^2$),
which fails on $\R^2$. On $\R^2$, the bootstrap is run instead in the norm $\widetilde{\mathcal N}_s$ defined before Theorem~\ref{thm:instabR2}.
\item Theorem~\ref{thm:lwp} does not require $m>0$ (the couplings are bounded
in $H^s\times H^{s-1}$): positivity is propagated, and vacuum ($m=0$ on an open
set) is allowed.
\end{enumerate}
\end{remark}

The bootstrap in the proof of Theorem~\ref{thm:instab} uses the data only through $\mathcal N_s(U(0))$. It therefore
gives a lower bound on the time during which a general small perturbation of the flat sheet stays
small, and Theorem~\ref{thm:instab} shows that this bound is sharp.

\begin{corollary}[Time of stability of the flat sheet]\label{cor:lifespan}
Let $m_0\ne0$ and let $s\ge4$ be an integer. There are $\theta_1>0$ and $C\ge1$ such that for all data
$U_0=(\eta_0,\tilde m_0)\in Y^s(\T^2)$ with zero mean and $\varepsilon:=\mathcal N_s(U_0)\in(0,\theta_1]$ the solution exists on $[0,T^\flat_\varepsilon]$,
$T^\flat_\varepsilon=\lambda^{-1}\log(\theta_1/\varepsilon)$, and
\[
\mathcal N_s\big(U(t)\big)\le2\varepsilon e^{\lambda t}\qquad(0\le t\le T^\flat_\varepsilon).
\]
In particular, $\norm{\eta(t)}_{W^{1,\infty}}+\norm{\tilde m(t)}_{L^\infty}\le C\varepsilon e^{\lambda t}$ on this interval. Conversely, for the data $\varepsilon U_*$ of
Theorem~\ref{thm:instab}, $\norm{\eta(T_\varepsilon)}_{L^2}\ge d_0$ at $T_\varepsilon=\lambda^{-1}\log(\theta_0/\varepsilon)$. Thus, for each fixed $d\in(0,d_0]$, the
worst-case time during which a perturbation with $\mathcal N_s(U_0)=\varepsilon$ stays below $d$ is $\lambda^{-1}\log(1/\varepsilon)+O_d(1)$.
\end{corollary}

\begin{proof}
We repeat the bootstrap step of the proof of Theorem~\ref{thm:instab}, with $\varepsilon\mathcal N_s(U_*)$ replaced by $\varepsilon=\mathcal N_s(U_0)$.
On the maximal interval where $\mathcal N_s(U)\le\delta_1$, we have $\frac{\dd}{\dd t}\mathcal N_s\le\lambda\mathcal N_s+C_{\rm nl}\mathcal N_s^2$, so that
$\mathcal N_s(U(t))\le2\varepsilon e^{\lambda t}$ as long as $C_{\rm nl}\varepsilon e^{\lambda t}\le\lambda/2$. For $t\le T^\flat_\varepsilon$, this holds if
$\theta_1\le\min(\lambda/(2C_{\rm nl}),\delta_1/2)$, and then $\mathcal N_s(U)\le2\theta_1\le\delta_1$. The continuation criterion of
Theorem~\ref{thm:lwp} then gives existence on $[0,T^\flat_\varepsilon]$. The pointwise bound follows from Poincar\'e's inequality and the
Sobolev embedding, since $s\ge4$. The converse statement is Theorem~\ref{thm:instab}.
\end{proof}

\begin{remark}
By Theorem~\ref{thm:instab}, the rate $\lambda$ in Corollary~\ref{cor:lifespan} cannot be improved. The zero-mean condition is
not a restriction, since a nonzero mean of $\eta_0$ can be removed by a vertical translation and the mean of $m$ is $m_0$ by
definition. Whether the solution exists for all times, or develops a singularity after the perturbation
has become of size one, is not addressed here.
\end{remark}

\paragraph{General perturbations.} The data of Theorem~\ref{thm:instab} are exact growing modes. We now prove that the same argument gives the
instability for every perturbation whose growing part does not vanish. For zero-mean $U=(\eta,\tilde m)$, let
\[
P_\pm U=\tfrac12\big(\eta\mp\abs{m_0}^{-1}\abs D^{-1}\tilde m,\ \tilde m\mp\abs{m_0}\abs D\eta\big).
\]
By the Fourier form of \eqref{eq:lin} in the proof of Lemma~\ref{lem:rate}, $P_++P_-=1$ and $L_0P_\pm=\pm\lambda P_\pm$, hence $e^{tL_0}U=e^{\lambda t}P_+U+e^{-\lambda t}P_-U$, and $P_+U=0$ if and
only if $\tilde m=\abs{m_0}\abs D\eta$. The ranges of
$P_+$ and $P_-$ are orthogonal for every $\mathcal N_s$. Indeed, the range of $P_\pm$ consists of the pairs
$(\eta,\mp\abs{m_0}\abs D\eta)$, and
\[
m_0^2\abs\xi^{2s}+\abs\xi^{2s-2}(-\abs{m_0}\abs\xi)(\abs{m_0}\abs\xi)=0 .
\]

\begin{theorem}[Instability for general perturbations]\label{thm:instabgen}
Let $m_0\ne0$, let $s\ge4$ be an integer, and let $V=(\eta_V,\tilde m_V)\in Y^s(\T^2)$ have zero mean and $P_+V\ne0$, that is,
$\tilde m_V\ne\abs{m_0}\abs D\eta_V$. Let $\eta_+$ be the first component of $P_+V$. There are $\theta_0,\varepsilon_0,d_0>0$, depending on $V$, with $\varepsilon_0\le\theta_0$, such that for every
$\varepsilon\in(0,\theta_0]$ the solution with data $\varepsilon V$ exists on $[0,T_\varepsilon]$, $T_\varepsilon=\lambda^{-1}\log(\theta_0/\varepsilon)$, with
$\mathcal N_s(U(t))\le2\varepsilon\mathcal N_s(V)e^{\lambda t}$ there, and
\[
\norm{\eta(T_\varepsilon)}_{L^2}\ge d_0\qquad\text{for }\varepsilon\le\varepsilon_0 .
\]
If $P_-V=0$, one may take $\varepsilon_0=\theta_0$. The set of admissible $V$ is open and dense in the zero-mean subspace of $Y^s$, and it
contains every $V\ne0$ with $\tilde m_V=0$ (a pure displacement of the sheet) and every $V\ne0$ with $\eta_V=0$ (a pure
perturbation of the density).
\end{theorem}

\begin{proof}
As in Corollary~\ref{cor:lifespan}, for
$C_{\rm nl}\theta_0\mathcal N_s(V)\le\lambda/2$ and $2\theta_0\mathcal N_s(V)\le\delta_1$, the bootstrap step of the proof of Theorem~\ref{thm:instab}, run in $\mathcal N_s$, gives existence on $[0,T_\varepsilon]$ and $\mathcal N_s(U(t))\le2\varepsilon\mathcal N_s(V)e^{\lambda t}$. In the
Duhamel step, we have $e^{tL_0}\varepsilon V=\varepsilon e^{\lambda t}P_+V+\varepsilon e^{-\lambda t}P_-V$ and, as before, we obtain, with a constant
$C_{\rm Du}$ that depends only on $m_0$ and $s$ (and not on $V$ or $\theta_0$),
\[
\mathcal N_0\big(U(t)-\varepsilon e^{\lambda t}P_+V-\varepsilon e^{-\lambda t}P_-V\big)\le C_{\rm Du}\mathcal N_s(V)^2\varepsilon^2e^{2\lambda t}.
\]
At $t=T_\varepsilon$, since $\abs{m_0}\norm\eta_{L^2}\le\mathcal N_0(U)$, it follows that
\[
\norm{\eta(T_\varepsilon)}_{L^2}\ge\theta_0\norm{\eta_+}_{L^2}-\varepsilon\abs{m_0}^{-1}\mathcal N_0(P_-V)-C_{\rm Du}\abs{m_0}^{-1}\mathcal N_s(V)^2\theta_0^2 .
\]
Note that $\eta_+\ne0$, since $P_+V=(\eta_+,-\abs{m_0}\abs D\eta_+)$. We decrease $\theta_0$ so that the last term is at most
$\frac14\theta_0\norm{\eta_+}_{L^2}$, and we fix $\varepsilon_0\le\theta_0$ such that $\varepsilon_0\mathcal N_0(P_-V)\le\frac14\abs{m_0}\theta_0\norm{\eta_+}_{L^2}$. Then,
$\norm{\eta(T_\varepsilon)}_{L^2}\ge\frac12\theta_0\norm{\eta_+}_{L^2}=:d_0$ for $\varepsilon\le\varepsilon_0$. The condition $P_+V\ne0$ is open, since $P_+$ is bounded on
$Y^s$, and dense, since its complement is a proper closed subspace. If $\tilde m_V=0$ then $\eta_+=\frac12\eta_V$, and if $\eta_V=0$ then
$\eta_+=-\frac12\abs{m_0}^{-1}\abs D^{-1}\tilde m_V$.
\end{proof}

\begin{remark}
If $P_+V=0$, the linearized solution decays like $e^{-\lambda t}$. Such data form the
stable subspace of the linearization, and we do not study the nonlinear evolution near it. For general
perturbations on $\R^2$ see Remark~\ref{rem:instabgenR2}.
\end{remark}

\paragraph{Instability on $\R^2$.} On $\R^2$, there is no Poincaré inequality and the homogeneous norm $\mathcal N_s$ does
not control the low frequencies. We therefore add the norm $\mathcal N_0$, which is also amplified by at
most $e^{\lambda t}$ by the linear flow (Lemma~\ref{lem:rate} with $s=0$) and which is in any case the norm of the Duhamel step. Let
\[
\widetilde{\mathcal N}_s(U)^2=\mathcal N_0(U)^2+\mathcal N_s(U)^2=m_0^2\big(\norm\eta_{L^2}^2+\norm{\nabla^s\eta}_{L^2}^2\big)+\norm{\abs D^{-1}\tilde m}_{L^2}^2+\norm{\nabla^{s-1}\tilde m}_{L^2}^2 .
\]
For $m_0\ne0$, $\widetilde{\mathcal N}_s$ is equivalent to the norm of $Y^s=H^s\times(H^{s-1}\cap\dot H^{-1})$ on $\R^2$. This follows from the Plancherel theorem, since
$1+\abs\xi^{2s}\simeq(1+\abs\xi^2)^s$ and $\abs\xi^{-2}+\abs\xi^{2s-2}\simeq\abs\xi^{-2}+(1+\abs\xi^2)^{s-1}$.

\begin{theorem}[Nonlinear Crowley instability on $\R^2$]\label{thm:instabR2}
Let $m_0\ne0$, let $s\ge4$ be an integer, let $\eta_*\in H^s(\R^2)$, $\eta_*\ne0$, and $\tilde m_*=-\abs{m_0}\abs D\eta_*$, so that
$U_*=(\eta_*,\tilde m_*)\in Y^s$ and $e^{tL_0}U_*=e^{\lambda t}U_*$. There are $\theta_0>0$ and $d_0>0$ such that for every
$\varepsilon\in(0,\theta_0]$ the solution with data $\varepsilon U_*$ exists on $[0,T_\varepsilon]$, $T_\varepsilon=\lambda^{-1}\log(\theta_0/\varepsilon)$,
$\widetilde{\mathcal N}_s(U(t))\le2\varepsilon\widetilde{\mathcal N}_s(U_*)e^{\lambda t}$ there, and $\norm{\eta(T_\varepsilon)}_{L^2}\ge d_0$. There is also $\theta_1>0$ such that for all data $U_0\in Y^s$ with
$\varepsilon=\widetilde{\mathcal N}_s(U_0)\in(0,\theta_1]$ the solution exists on $[0,\lambda^{-1}\log(\theta_1/\varepsilon)]$ and satisfies $\widetilde{\mathcal N}_s(U(t))\le2\varepsilon e^{\lambda t}$
there, as in Corollary~\ref{cor:lifespan}.
\end{theorem}

\begin{proof}
The fact that $U_*$ is an eigenvector with eigenvalue $\lambda$ follows from the Fourier form of \eqref{eq:lin} in the
proof of Lemma~\ref{lem:rate}. Indeed, $\partial_t\hat\eta=-a_*\abs\xi^{-1}\hat{\tilde m}=\lambda\hat\eta$ and $\partial_t\hat{\tilde m}=-a_*m_0^2\abs\xi\hat\eta=\lambda\hat{\tilde m}$ when
$\hat{\tilde m}=-\abs{m_0}\abs\xi\hat\eta$. Since $\abs D^{-1}\tilde m_*=-\abs{m_0}\eta_*\in L^2$ and $\nabla^{s-1}\tilde m_*\in L^2$, we have $U_*\in Y^s$.

We write $\partial_tU=L_0U+\mathcal F(U)$ as in the proof of Theorem~\ref{thm:instab}, and we work on the maximal interval on
which $\widetilde{\mathcal N}_s(U)\le\delta_1$. On this interval, $M(\eta,\tilde m)\le C\widetilde{\mathcal N}_s(U)$ by Sobolev embedding ($s\ge4$) and $\norm{\nabla\eta}_\infty\le\frac12$, and
Lemma~\ref{lem:vel} on $\R^2$ gives $\norm{v^B+v^Q}_{H^s}\le C\widetilde{\mathcal N}_s^2$ and $\norm v_{H^s}\le C\widetilde{\mathcal N}_s$.

\emph{The norm $\mathcal N_s$.} The computation carried out in the proof of Theorem~\ref{thm:instab} applies on $\R^2$, except that
$\norm v_{H^s}$, $\norm{\nabla v'}_{L^\infty}$, $\norm{\nabla\eta}_{L^\infty}$ and $\norm{\tilde m}_{W^{1,\infty}}$ are now bounded by $C\widetilde{\mathcal N}_s$ instead of $C\mathcal N_s$. The linear
part contributes at most $2\lambda\mathcal N_s^2$ by Lemma~\ref{lem:rate} (Plancherel on $\R^2$), and every nonlinear term is
bounded by $C\widetilde{\mathcal N}_s^2\mathcal N_s$.

\emph{The norm $\mathcal N_0$.} By Lemma~\ref{lem:rate} with $s=0$, the linear part of $\frac{\dd}{\dd t}\mathcal N_0(U)^2$ is at most
$2\lambda\mathcal N_0^2$, and the nonlinear part is $2\langle U,\mathcal F(U)\rangle_{\mathcal N_0}\le2\mathcal N_0(U)\mathcal N_0(\mathcal F(U))$. As in the Duhamel step of
the proof of Theorem~\ref{thm:instab}, $\mathcal N_0(\mathcal F(U))\le C\big(\norm{v^B+v^Q}_{L^2}+\norm{v'}_{L^2}(\norm{\nabla\eta}_\infty+\norm{\tilde m}_\infty)\big)\le C\widetilde{\mathcal N}_s^2$, since the
second component of $\mathcal F(U)$ is a divergence and $\abs D^{-1}\nabla\cdot$ is bounded on $L^2$.

Combining the two previous estimates, we get $\frac{\dd}{\dd t}\widetilde{\mathcal N}_s\le\lambda\widetilde{\mathcal N}_s+C_{\rm nl}\widetilde{\mathcal N}_s^2$. The bootstrap and the Duhamel step of the proof of
Theorem~\ref{thm:instab} now apply, with $\mathcal N_s$ replaced by $\widetilde{\mathcal N}_s$, together with the continuation criterion of
Theorem~\ref{thm:lwp} on $\R^2$ and $e^{tL_0}U_*=e^{\lambda t}U_*$. They give the bound on $\widetilde{\mathcal N}_s(U)$ as well as
\[
\norm{\eta(T_\varepsilon)}_{L^2}\ge\theta_0\norm{\eta_*}_{L^2}-C_{\rm Du}\theta_0^2/\abs{m_0}\ge\tfrac12\theta_0\norm{\eta_*}_{L^2}=:d_0
\]
for $\theta_0$ small. The statement for general data follows from the bootstrap step alone, as in Corollary~\ref{cor:lifespan}.
\end{proof}

\begin{remark}[General perturbations on $\R^2$]\label{rem:instabgenR2}
Theorem~\ref{thm:instabgen} holds on $\R^2$ for every $V\in Y^s(\R^2)$ with $P_+V\ne0$ (no mean condition), with
$\widetilde{\mathcal N}_s$ in place of $\mathcal N_s$. Indeed, for $V\in Y^s(\R^2)$, one has $\abs D^{-1}\tilde m_V\in H^s$, since
$\abs D^{-1}\tilde m_V\in L^2$ and $\nabla^{s-1}\tilde m_V\in L^2$, as well as $\abs D\eta_V\in H^{s-1}$ with $\abs D^{-1}\abs D\eta_V=\eta_V\in L^2$. Thus $P_\pm$ are
bounded on $Y^s(\R^2)$. Their ranges are orthogonal for $\mathcal N_0$ and for $\mathcal N_s$, hence for $\widetilde{\mathcal N}_s$. The bootstrap
step of the proof of Theorem~\ref{thm:instabR2} applies in the norm $\widetilde{\mathcal N}_s$, and its Duhamel step holds with
$e^{tL_0}V=e^{\lambda t}P_+V+e^{-\lambda t}P_-V$ as in the proof of Theorem~\ref{thm:instabgen}.
\end{remark}

\begin{remark}
On $\R^2$, the condition $\abs D^{-1}\tilde m\in L^2$ is necessary for $v_3\in L^2$, and it is propagated by the
divergence form of the $m$-equation. The growing data $\tilde m_*=-\abs{m_0}\abs D\eta_*$ are not compactly supported even if
$\eta_*$ is, but they decay like $O(\abs x^{-3})$ (and precisely like $\abs x^{-3}$ if $\int\eta_*\ne0$). If $m_0>0$ and $s\ge4$, then $m_0+\varepsilon\tilde m_*>0$ for $\varepsilon$ small. On $\R^2$, the perturbation can also be localized at any scale, and not only below
the period. Indeed, the linear flow preserves the shape of $U_*$: for $\eta_*$ concentrated near a point, $\eta$ stays
concentrated there during the linear phase, up to the $O(\varepsilon^2e^{2\lambda t})$ Duhamel error.
\end{remark}

\begin{figure}[t]
\centering
\includegraphics[width=\textwidth]{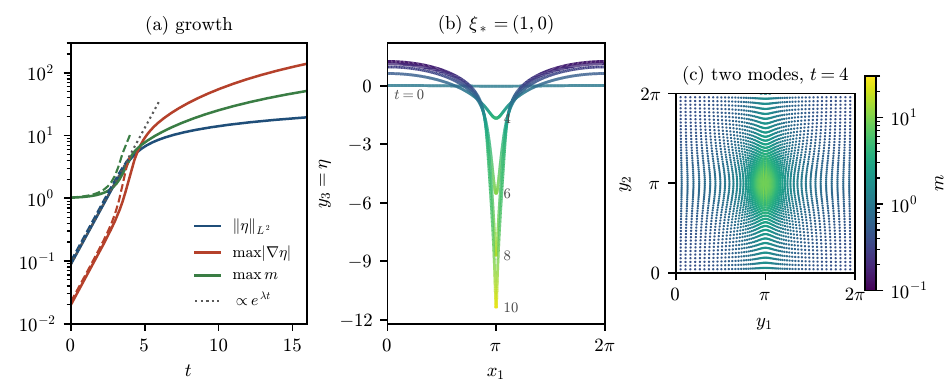}
\caption{Nonlinear evolution from growing-mode data on $\T^2$ ($a_*=m_0=1$, so $\lambda=1$; $\varepsilon=0.02$).
(a) $\norm\eta_{L^2}$, $\max\abs{\nabla\eta}$ and $\max m$ for $\xi_*=(1,0)$ (solid; spectral, $1024$ points) and for
$\eta_0=\varepsilon(\cos x_1+\frac12\cos x_2)$ (dashed; corrected lattice, $n=64$, $t\le4$); dotted: $e^{\lambda t}$. (b) The sheet for
$\xi_*=(1,0)$ at $t=0,4,6,8,10$, colored by $m$. (c) Horizontal particle positions for the two-mode data at
$t=4$, colored by $m$.}
\label{fig:sheet}
\end{figure}

\begin{remark}[Numerical experiments]\label{rem:sheetnum}
We computed solutions on $\T^2$ from growing-mode data, in units with $a_*=m_0=1$, in which $\lambda=1$, and with $\varepsilon=0.02$ (Figure~\ref{fig:sheet}).
For $x_2$-independent data, the $w_2$-integral of $G^{\rm per}e_3$ is the periodic two-dimensional Stokeslet, and we solve
\eqref{eq:lagsheet} with a spectrally accurate quadrature. For general data, we use the lattice sum \eqref{eq:particles}
without self-mobility, where $G^{\rm per}$ is evaluated by Ewald summation and the lattice term $h\rho Z(\nabla Y)$ of
Proposition~\ref{prop:consist} is subtracted. The lattice scheme reproduces the rate $\lambda$ for $\xi_*=(1,0)$ and $(2,1)$
up to $10^{-3}$, and its errors decrease like $h$ without the subtraction and like $h^2$ with it, as in
Theorem~\ref{thm:conv}.

For $\xi_*=(1,0)$, the trough develops into a narrow finger that carries the excess mass. Up to $t=16$, the
computation is resolved (spectral runs with $1024$ and $2048$ points differ by $3\times10^{-4}$) and the sheet remains a
graph. Over $t\in[10,16]$, the quantities $\max\abs{\nabla\eta}$, $\max m$ and $\norm\eta_{W^{2,\infty}}$ grow algebraically, roughly like $t^2$, $t^{3/2}$
and $t^{9/2}$. We see no indication of a singularity in finite time, although the computation does not exclude one at
later times.

For $\eta_0=\varepsilon(\cos x_1+\frac12\cos x_2)$ and $\tilde m_0=-\abs D\eta_0$, the mass concentrates at a point rather than along the trough line, and
$\max m$ grows much faster than in the $x_2$-independent case. However, the lattice computation loses resolution near
$t=4.3$ (the horizontal map of the particles ceases to be orientation preserving at all resolutions $n=32,48,64$), and we cannot
tell whether this concentration occurs in finite time.

In view of Proposition~\ref{prop:bkm}, a singularity would show up as a blow-up of $\norm\eta_{W^{2,\infty}}+\norm{\tilde m}_{W^{1,\infty}}$, and the
second experiment suggests that point concentration of the density is the more likely scenario. The computations
can be reproduced with the scripts \texttt{sheet\_lib.py} and \texttt{sheet\_sim.py} of the supplementary code.
\end{remark}

\section{Derivation from point forces}\label{sec:lattice}

\subsection{The particle system}

Let $h>0$ and consider particles placed at the lattice points $\alpha_i=hi$, $i\in\Z^2$
(on $\T^2$: $i\in(\Z/n\Z)^2$, $h=2\pi/n$). The particle $i$ has radius $a$ and excess mass
$m_i=\rho(\alpha_i)h^2$, where $\rho$ is a smooth positive density. In the dilute point-force (Stokeslet) model, the particles evolve according to
\begin{equation}\label{eq:particles}
\dot X_i=-c_g\sum_{j\ne i}G(X_i-X_j)\,e_3\,m_j-\frac{m_ig}{6\pi\mu a}\,e_3,\qquad X_i(0)=Y_0(\alpha_i),
\end{equation}
where $Y_0$ is the initial sheet and the sum is renormalized on $\R^2$ as
in Section~\ref{sec:model} (on $\T^2$, $G$ is replaced by the periodic Stokeslet). The
last term is the self-mobility (the isolated Stokes velocity), of size
$\rho h^2/a$. In this section, we study the \emph{point-force system without
self-mobility}, i.e.\ \eqref{eq:particles} without its last term: our results concern
the discrete Stokeslet dynamics. For identical particles,
the dropped term is a uniform drift which can be removed by a change of frame. This corresponds to the
setting of \SecRigid, where the spacing encodes the density. For particles
of different masses, it is a differential settling of size $h^2/a$, which is
treated in \SecMasses\ (see also Remark~\ref{rem:diffsettle}). Finite-size
corrections (Faxén terms, higher reflections) are treated in \SecRigid\ as well.

\subsection{Lagrangian form of the sheet equation}

We label the sheet by $\alpha$ and we denote by $Y(t,\alpha)\in\R^3$ the position of the
material point $\alpha$. The mass per unit label area $\rho(\alpha)$ does not
depend on time, and the sheet evolves according to
\begin{equation}\label{eq:lagsheet}
\partial_tY(t,\alpha)=-c_g\int G\big(Y(t,\alpha)-Y(t,\beta)\big)\,e_3\,\rho(\beta)\dd\beta .
\end{equation}
The integral converges absolutely when $Y(t,\cdot)$ is bi-Lipschitz, since then
$\abs G\le C\abs{\alpha-\beta}^{-1}$ on a two-dimensional parameter domain. For a
graph sheet, \eqref{eq:lagsheet} is equivalent to \eqref{eq:sys}, where $m(t,\cdot)$ is
the push-forward of $\rho$ by the horizontal projection $\alpha\mapsto Y'(t,\alpha)$
and $\eta(t,Y'(t,\alpha))=Y_3(t,\alpha)$. The particle system \eqref{eq:particles}
can be viewed as the discretization of \eqref{eq:lagsheet} by the punctured trapezoidal rule, which is
the analogue for sheets of the point vortex method.

\subsection{Consistency and the lattice correction}

\paragraph{Setting for the rest of the section.} From now on, we work on $\T^2$, with
labels $\alpha\in\T^2$, $h=2\pi/n$, lattice $\alpha_i=hi$, $i\in(\Z/n\Z)^2$, and
sheets $Y(\alpha)=(\alpha,0)+\tilde Y(\alpha)$ with $\tilde Y$ $2\pi$-periodic, hence
$Y(\alpha+2\pi m)=Y(\alpha)+(2\pi m,0)$ for $m\in\Z^2$. We call $Y$ \emph{admissible}
with constants $(c_Y,C_k)$ if
\[
\abs{Y(\alpha)-Y(\beta)}\ge c_Y\abs{\alpha-\beta}\quad\text{for all }\alpha,\beta\in\R^2,\qquad
\norm{\tilde Y}_{C^k}\le C_k ,
\]
and we write $\Phi(\alpha,\zeta)=Y(\alpha)-Y(\alpha-\zeta)$. All the constants below depend only
on $c_Y$, on finitely many $C_k$ and on finitely many derivatives of $\rho$. Without loss of generality, we assume that
$c_Y\le1$.

\paragraph{The periodic Stokeslet.} Let $G(w)=\abs w^{-1}I+\abs w^{-3}w\otimes w$, with
pressure $P(w)$: $-\Delta(Gc)+\nabla(P\cdot c)=8\pi\,c\,\delta_0$ and $\operatorname{div}(Gc)=0$ for $c\in\R^3$. The
periodic Stokeslet $G^{\rm per}e_3$ is defined by \eqref{eq:Gper}, in the frame
of Proposition~\ref{prop:frame}. Its modes $\xi\ne0$ are those of the free
Stokeslet, and the mode $\xi=0$ carries no velocity, since the horizontally
averaged force $8\pi(2\pi)^{-2}e_3\delta(w_3)$ is balanced by a pressure jump
across $\{w_3=0\}$. The pressure $P^{\rm per}$ is defined mode by mode. For $\xi\ne0$, its horizontal Fourier
coefficient is the one of the free pressure $P\cdot e_3$, and its zero mode is
$\frac2\pi\mathbf 1_{\{w_3>0\}}$, and $\partial_3$ of the zero mode balances the averaged force. Thus $(G^{\rm per}e_3,P^{\rm per})$ solves, in the sense of distributions,
$-\Delta u+\nabla p=8\pi e_3\sum_m\delta_{(2\pi m,0)}$, $\operatorname{div}u=0$ in $\R^3$.

\begin{lemma}[Local structure of the periodic Stokeslet]\label{lem:kerdec}
Let $\chi_3\in C_c^\infty(\R^3)$ be radial, equal to $1$ on $B_{r_0}$ and supported
in $B_{2r_0}$, with $r_0=c_Y\pi/16$. Then
\[
G^\sharp_3(w)=G^{\rm per}(w)e_3-\sum_{m\in\Z^2}\big(\chi_3G\big)\big(w-(2\pi m,0)\big)e_3
\]
is smooth on $\R^3$ and $2\pi$-periodic in $w'$. Consequently, there is a radial
nonincreasing $\chi\in C_c^\infty(\R^2)$, equal to $1$ on $\abs\zeta\le r_1$ and supported
in $\abs\zeta<\pi/4$, with $r_1>0$ depending only on $c_Y$ and $C_1$, such that for
all $\alpha$ and $\abs\zeta\le\pi$
\begin{equation}\label{eq:kerdec}
G^{\rm per}\big(\Phi(\alpha,\zeta)\big)e_3=\chi(\zeta)\,G\big(\Phi(\alpha,\zeta)\big)e_3+G^\sharp(\alpha,\zeta),
\end{equation}
with $G^\sharp$ smooth and $2\pi$-periodic in both variables, and with $C^k$
norms bounded in terms of the admissibility constants. The same holds for
$\nabla G^{\rm per}$, with $G$ replaced by $\nabla G$.
\end{lemma}

\begin{proof}
Let $(u,p)$ be $(G^{\rm per}e_3,P^{\rm per})$ minus the sum of the cut-off free
Stokeslets $\big(\chi_3Ge_3,\chi_3P\cdot e_3\big)(\cdot-(2\pi m,0))$. Since $\chi_3=1$ near each
lattice point, the Dirac masses cancel and
$-\Delta u+\nabla p=f$, $\operatorname{div}u=f_{\rm div}$, where
$f=\sum_m\big(2\nabla\chi_3\cdot\nabla(Ge_3)+(\Delta\chi_3)Ge_3-(P\cdot e_3)\nabla\chi_3\big)(\cdot-(2\pi m,0))$ and
$f_{\rm div}=-\sum_m(\nabla\chi_3\cdot Ge_3)(\cdot-(2\pi m,0))$ are smooth, being supported where
$r_0\le\abs{w-(2\pi m,0)}\le2r_0$. Taking the divergence, we find that $\Delta p=\operatorname{div}f+\Delta f_{\rm div}$ is
smooth, hence $p$ is smooth by Weyl's lemma. Then $\Delta u=\nabla p-f$ is smooth, and so
is $u$. This proves the first claim.

For the second one, we fix $\alpha$ and $\abs\zeta\le\pi$, and we use the lift
$Y(\alpha-\zeta-2\pi m)=Y(\alpha-\zeta)-(2\pi m,0)$. The $m$-th term of the sum, evaluated at
$\Phi(\alpha,\zeta)$, is then equal to $(\chi_3G)(Y(\alpha)-Y(\alpha-\zeta-2\pi m))e_3$. By admissibility,
$\abs{Y(\alpha)-Y(\alpha-\zeta-2\pi m)}\ge c_Y\abs{\zeta+2\pi m}\ge c_Y(2\pi-\pi)\ge2r_0$ for $m\ne0$, so that only
$m=0$ contributes, and this term vanishes unless $\abs\zeta<2r_0/c_Y=\pi/8$. We choose
$r_1=\min(r_0/C_1',\pi/16)$, where $C_1'$ bounds $\abs{\nabla Y}$, so that
$\abs{\Phi(\alpha,\zeta)}<r_0$ for $\abs\zeta<r_1$. Then, $\chi_3(\Phi)-\chi(\zeta)$ vanishes for
$\abs\zeta<r_1$ and for $\abs\zeta\ge\pi/4$, and on $r_1\le\abs\zeta\le\pi/4$ the function
$G(\Phi(\alpha,\zeta))$ is smooth since $\abs\Phi\ge c_Yr_1$. Therefore,
$G^\sharp(\alpha,\zeta)=(\chi_3(\Phi)-\chi(\zeta))G(\Phi)e_3+G^\sharp_3(\Phi)$ is smooth. The periodicity in $\zeta$
follows from \eqref{eq:kerdec} itself, whose left-hand side is periodic, once
$\chi(\zeta)G(\Phi)$ is extended periodically. Finally, the proof for $\nabla G^{\rm per}$ is the
same, with $(\nabla\chi_3)G$ added to the smooth part.
\end{proof}

\begin{lemma}[Polar structure]\label{lem:polar}
Let $Y$ be admissible. Then $\Phi(\alpha,s\theta)=s\,\Psi(\alpha,s,\theta)$ for $s\in\R$, $\theta\in\mathbb S^1$,
where $\Psi(\alpha,s,\theta)=\int_0^1\nabla Y(\alpha-ts\theta)\theta\dd t$ is smooth, $\abs\Psi\ge c_Y$,
$\Psi(\alpha,0,\theta)=\nabla Y(\alpha)\theta$ and $\Psi(\alpha,-s,-\theta)=-\Psi(\alpha,s,\theta)$. Let
$K\in C^\infty(\R^3\setminus\{0\})$ be homogeneous of degree $d$ with $K(-w)=(-1)^pK(w)$,
and $\varrho\in C^\infty(\T^2)$. Then for $s>0$
\[
K\big(\Phi(\alpha,s\theta)\big)\varrho(\alpha-s\theta)=s^d\,H(\alpha,s,\theta),\qquad
H(\alpha,s,\theta)=K\big(\Psi(\alpha,s,\theta)\big)\varrho(\alpha-s\theta),
\]
where $H$ is smooth on $\R^2\times\R\times\mathbb S^1$, periodic in $\alpha$, and
$H(\alpha,-s,-\theta)=(-1)^pH(\alpha,s,\theta)$. In particular:
\begin{enumerate}
\item for every $N$,
\[
H=\sum_{k<N}s^kH_k(\alpha,\theta)+s^NH^{(N)}(\alpha,s,\theta),
\]
where $H^{(N)}$ is smooth, $H_k(\alpha,-\theta)=(-1)^{p+k}H_k(\alpha,\theta)$, and
$H_0(\alpha,\theta)=K(\nabla Y(\alpha)\theta)\varrho(\alpha)$;
\item if $F$ is smooth on $[0,s_0)\times\mathbb S^1$ and $f(s\theta)=s^\nu F(s,\theta)$, then for $0<\abs\zeta<s_0$
we have $\abs{\partial_\zeta^\gamma f(\zeta)}\le C_\gamma\abs\zeta^{\nu-\abs\gamma}$.
\end{enumerate}
All bounds are uniform in $\alpha$, also for $\alpha$-derivatives.
\end{lemma}

\begin{proof}
The formula for $\Psi$ follows from the fundamental theorem of calculus along
$t\mapsto Y(\alpha-ts\theta)$, and both the smoothness and the symmetry can be read off from it. For
$s\ne0$, we have $\abs\Psi=\abs\Phi/\abs s\ge c_Y$ by admissibility, and this also holds at
$s=0$ by continuity. For $s>0$, $K(s\Psi)=s^dK(\Psi)$. Moreover, $H$ is smooth since $K$ is smooth on
$\{\abs w\ge c_Y\}$, and the identities $K(-\Psi)=(-1)^pK(\Psi)$, $\varrho(\alpha-(-s)(-\theta))=\varrho(\alpha-s\theta)$ give the
symmetry of $H$. Part (1) is Taylor's formula in $s$ with integral remainder, and
the parity of $H_k$ follows by comparing the coefficients in
$H(\alpha,-s,-\theta)=(-1)^pH(\alpha,s,\theta)$. For (2), we use $\partial_{\zeta_k}=\theta_k\partial_s+s^{-1}\theta^\perp_k\partial_\theta$
and we note that each application lowers the power of $s$ by at most one.
\end{proof}

\begin{lemma}[Odd kernels of degree $-2$]\label{lem:FTodd}
Let $\Omega\in C(\mathbb S^1)$ be odd, and let $\phi\in C_c^\infty(\R^2)$ be radial, nonincreasing in
$\abs\zeta$, with $\phi(0)=1$. Then the limit
\[
\mathfrak m_\phi(\xi)=\lim_{\varepsilon\to0}\int_{\abs\zeta>\varepsilon}\phi(\zeta)\,\Omega(\zeta/\abs\zeta)\,\abs\zeta^{-2}e^{-i\zeta\cdot\xi}\dd\zeta
\]
exists for every $\xi\in\R^2$, and $\abs{\mathfrak m_\phi(\xi)}\le4\pi\norm\Omega_{L^\infty}$.
\end{lemma}

\begin{proof}
Write $\phi(\zeta)=\bar\phi(\abs\zeta)$. Using polar coordinates, replacing $\theta$ by $-\theta$ and
averaging (recall that $\Omega$ is odd), we find that the integral over $\abs\zeta>\varepsilon$ is equal to
$-i\int_{\mathbb S^1}\Omega(\theta)\int_\varepsilon^\infty\bar\phi(r)\sin(r\,\theta\cdot\xi)\,r^{-1}\dd r\dd\theta$. With
$\mathcal S(r)=\operatorname{Si}(r\,\theta\cdot\xi)-\operatorname{Si}(\varepsilon\,\theta\cdot\xi)$ and an integration by parts, the inner
integral can be written as $-\int_\varepsilon^\infty\bar\phi'(r)\mathcal S(r)\dd r$, which converges as $\varepsilon\to0$ to
$-\int_0^\infty\bar\phi'(r)\operatorname{Si}(r\,\theta\cdot\xi)\dd r$. Since $\abs{\operatorname{Si}}\le\operatorname{Si}(\pi)<2$ and
$\int_0^\infty\abs{\bar\phi'}=\bar\phi(0)=1$, the inner integral is bounded by $2$, uniformly in
$\theta$ and $\varepsilon$.
\end{proof}

For sequences indexed by the lattice, we write $\norm e_{\ell^2_h}^2=h^2\sum_i\abs{e_i}^2$,
$(D_h^ke)_i=(e_{i+k}-e_i)/h$ for $k\in\{(1,0),(0,1)\}$, and
$\norm e_{H^1_h}=\norm e_{\ell^2_h}+\sum_k\norm{D_h^ke}_{\ell^2_h}$.

\begin{lemma}[Lattice sums of homogeneous functions]\label{lem:poisson}
Let $\kappa$ be homogeneous of degree $d\in\{-1,0\}$ on $\R^2\setminus\{0\}$, with
$\kappa|_{\mathbb S^1}\in C^\infty$, and let $\chi$ be as above. Then
\[
h^2\sum_{j\in\Z^2\setminus\{0\}}\chi(hj)\kappa(hj)-\int_{\R^2}\chi\kappa=h^{2+d}\,Z_\kappa+O(h^\infty),\qquad
Z_\kappa=\sum_{\ell\in\Z^2\setminus\{0\}}\widehat{\tilde\kappa}(2\pi\ell)-\int\kappa\,\chi_1,
\]
where $\chi_1$ is a radial nonincreasing cutoff equal to $1$ near $0$ and supported in $\abs\zeta<\frac12$,
$\tilde\kappa=\kappa(1-\chi_1)$, and the series converges absolutely; $Z_\kappa$
does not depend on $\chi_1$, depends linearly on $\kappa$, and is bounded by
$C\norm{\kappa}_{C^4(\mathbb S^1)}$. For $\kappa(\zeta)=\abs\zeta^{-1}$, $Z_\kappa=4\zeta(\frac12)\beta(\frac12)$ (where $\zeta$ is the Riemann zeta function and $\beta$ the
Dirichlet beta function).
\end{lemma}

\begin{proof}
By homogeneity, $h^2\sum_{j\ne0}\chi(hj)\kappa(hj)=h^{2+d}\sum_{j\ne0}\psi(j)\kappa(j)$ and
$\int\chi\kappa=h^{2+d}\int\psi\kappa$, where $\psi=\chi(h\,\cdot)$ is a cutoff at scale
$R=1/h$. Since $\chi_1(j)=0$ for $j\ne0$, the lattice sum is equal to
$\sum_{j\in\Z^2}(\psi\tilde\kappa)(j)$, and Poisson summation turns it into
$\sum_\ell\widehat{\psi\tilde\kappa}(2\pi\ell)$. The function $\tilde\kappa$ is smooth
and satisfies $\abs{\partial^\gamma\tilde\kappa(\zeta)}\le C_\gamma\langle\zeta\rangle^{d-\abs\gamma}$, so that
$\abs{\widehat{\psi\tilde\kappa}(\xi)}\le C_N\abs\xi^{-N}$ for $\abs\xi\ge\pi$, uniformly in
$h$, and $\widehat{\psi\tilde\kappa}(2\pi\ell)\to\widehat{\tilde\kappa}(2\pi\ell)$ with error
$O(h^\infty)$ for $\ell\ne0$ (it suffices to integrate by parts in the region where $\psi$ is
not constant). For $h$ small, the term $\ell=0$ is equal to $\int\psi\tilde\kappa=\int\psi\kappa-\int\kappa\chi_1$.
Subtracting $\int\psi\kappa$ gives the claim, where we note that $N=4$ derivatives
make the series converge in two dimensions. The independence of $\chi_1$
follows by comparing two cutoffs, whose difference is a smooth compactly
supported function vanishing at the lattice points $j\ne0$ and near $0$. For
$\abs\zeta^{-1}$, the value coincides with the analytic continuation of the
Epstein zeta function $\sum_{j\ne0}\abs j^{-2s}=4\zeta(s)\beta(s)$ at $s=\frac12$ (see~\cite{BGMWZ}). Indeed, let
$\kappa_s=\abs\zeta^{-2s}$ and $\tilde\kappa_s=\kappa_s(1-\chi_1)$. For $\Re s>1$, Poisson summation gives
$\sum_{j\ne0}\abs j^{-2s}=\sum_{\ell\ne0}\widehat{\tilde\kappa_s}(2\pi\ell)+\int\kappa_s(1-\chi_1)$. This integral continues analytically
to $-\int\kappa_s\chi_1$ for $\Re s<1$ (integrate by parts in $r=\abs\zeta$), and the series is analytic in $s$. Consequently, both sides
continue analytically to $\Re s<1$, where the right-hand side is $Z_{\kappa_s}$, and they agree at $s=\frac12$.
\end{proof}

\begin{proposition}[Consistency]\label{prop:consist}
Let $Y$ be admissible, $\rho\in C^\infty(\T^2)$, and for $\alpha\in\T^2$ (not only
lattice points) let
\[
S_h(\alpha)=h^2\sum_{j\ne0}G^{\rm per}\big(Y(\alpha)-Y(\alpha-hj)\big)e_3\,\rho(\alpha-hj),\qquad
I(\alpha)=\int_{\T^2}G^{\rm per}\big(Y(\alpha)-Y(\beta)\big)e_3\,\rho(\beta)\dd\beta .
\]
Then $S_h(\alpha)-I(\alpha)=h\,\rho(\alpha)\,Z(\nabla Y(\alpha))+\Upsilon_h(\alpha)$ with
\[
\sup_\alpha\abs{\Upsilon_h(\alpha)}+\sup_\alpha\abs{\nabla_\alpha \Upsilon_h(\alpha)}\le Ch^2,
\]
where $Z(A)=Z_\kappa$ for $\kappa(\zeta)=G(A\zeta)e_3$, and $C$ depends on the admissibility
constants and on $\norm\rho_{C^k}$ for some fixed $k$. The map $A\mapsto Z(A)$ is smooth on
$\{A\in\R^{3\times2}:\abs{A\theta}>0\ \forall\theta\}$.
\end{proposition}

\begin{proof}
For a function $\Xi$ on $\T^2$ which is integrable and continuous on
$\T^2\setminus\{0\}$, let
\[
E_h[\Xi]=h^2\sum_{j\in(\Z/n\Z)^2\setminus0}\Xi(hj)-\int_{\T^2}\Xi .
\] Then
$S_h(\alpha)-I(\alpha)=E_h[f(\alpha,\cdot)]$ with
$f(\alpha,\zeta)=G^{\rm per}(\Phi(\alpha,\zeta))e_3\rho(\alpha-\zeta)$ and, by Lemma~\ref{lem:kerdec},
\[
f=\chi f_0+f^\sharp,\qquad f_0(\alpha,\zeta)=G\big(\Phi(\alpha,\zeta)\big)e_3\,\rho(\alpha-\zeta),\qquad
f^\sharp(\alpha,\zeta)=G^\sharp(\alpha,\zeta)\rho(\alpha-\zeta),
\]
with $f^\sharp$ smooth on $\T^2\times\T^2$.

\emph{(a) Smooth part.} For smooth periodic $\Xi$, Poisson summation gives
$h^2\sum_{j}\Xi(hj)-\int \Xi=\sum_{\ell\ne0}(2\pi)^2\hat \Xi_{\ell n}=O(h^\infty)$, where $\hat \Xi_\ell$ are the Fourier
coefficients. In particular, $E_h[f^\sharp(\alpha,\cdot)]=-h^2f^\sharp(\alpha,0)+O(h^\infty)$, with all
$\alpha$-derivatives.

\emph{(b) Expansion.} We apply Lemma~\ref{lem:polar} with $K=Ge_3$ ($d=-1$, $p=0$),
$\varrho=\rho$ and $N=2$. It gives, for $\zeta=s\theta$, $s>0$,
\[
\begin{gathered}
f_0=\kappa_{-1}+\kappa_0+r,\qquad\kappa_{-1}(\alpha,\zeta)=s^{-1}H_0(\alpha,\theta)=\rho(\alpha)\,G(\nabla Y(\alpha)\zeta)e_3,\\
\kappa_0=H_1(\alpha,\theta),\qquad r=s\,H^{(2)}(\alpha,s,\theta).
\end{gathered}
\]
Here $\kappa_0$ is homogeneous of degree $0$ and odd in $\zeta$ ($p+k=1$) and, by
Lemma~\ref{lem:polar}(2), $\abs{\partial_\alpha^{\gamma'}\partial_\zeta^\gamma r(\alpha,\zeta)}\le C_{\gamma',\gamma}\abs\zeta^{1-\abs\gamma}$ for
$\abs\zeta<\pi/4$. Since $\chi$ is supported in $\abs\zeta<\pi/4$, the functions $\chi\kappa_{-1}$,
$\chi\kappa_0$, $\chi r$ can be regarded as functions on $\R^2$, and applying $E_h$ to them amounts to taking
the difference between the punctured sum over $h\Z^2$ and the integral
over $\R^2$.

\emph{(c) Homogeneous terms.} By Lemma~\ref{lem:poisson}, we have
$E_h[\chi\kappa_{-1}(\alpha,\cdot)]=h\,Z_{\kappa_{-1}(\alpha,\cdot)}+O(h^\infty)=h\rho(\alpha)Z(\nabla Y(\alpha))+O(h^\infty)$, and
$E_h[\chi\kappa_0(\alpha,\cdot)]=h^2Z_{\kappa_0(\alpha,\cdot)}+O(h^\infty)=O(h^\infty)$, since for odd $\kappa$
both the lattice sum and the integral in Lemma~\ref{lem:poisson} vanish. Note that the
errors $O(h^\infty)$ depend only on $\sup_\alpha\norm{H_k(\alpha,\cdot)}_{C^N(\mathbb S^1)}$.

\emph{(d) Remainder.} Let $\Xi=\chi r(\alpha,\cdot)$, extended by $\Xi(0)=0$, which is
continuous and supported in $\abs\zeta<\pi/4$. We claim that
$\abs{\hat \Xi(\xi)}\le C\abs\xi^{-3}$. To prove it, let $\phi\in C_c^\infty(B_2)$ be equal to $1$ on $B_1$ and split
$\Xi=\phi(\abs\xi\,\cdot)\Xi+(1-\phi(\abs\xi\,\cdot))\Xi$. The first part has $L^1$ norm
$\le C\int_{\abs\zeta<2/\abs\xi}\abs\zeta\dd\zeta\le C\abs\xi^{-3}$. For the second one, we integrate by parts four
times with the operator $i\abs\xi^{-2}\xi\cdot\nabla$, which fixes $e^{-i\zeta\cdot\xi}$. The integrand is then
bounded by $\abs\xi^{-4}\sum_{\gamma_1+\gamma_2=4}\abs{\partial^{\gamma_1}(1-\phi(\abs\xi\zeta))}\abs{\partial^{\gamma_2}\Xi}$. On the support,
$\abs\zeta\ge1/\abs\xi$, and $\abs{\partial^{\gamma_1}(1-\phi(\abs\xi\zeta))}\le C\abs\xi^{\abs{\gamma_1}}\le C'\abs\zeta^{-\abs{\gamma_1}}$ when
$\gamma_1\ne0$ (since then $\abs\zeta\le2/\abs\xi$). Consequently, the integrand is bounded by
$C\abs\xi^{-4}\abs\zeta^{-3}$ on $\abs\zeta\ge1/\abs\xi$, whose integral is $C\abs\xi^{-3}$. In particular, the
periodization of $\Xi(h\,\cdot)$ has absolutely summable Fourier coefficients, and
Poisson summation applies and, as $\Xi(0)=0$,
\[
E_h[\Xi]=h^2\sum_{j\in\Z^2}\Xi(hj)-\int \Xi=\sum_{\ell\ne0}\hat \Xi(2\pi\ell/h)=O\Big(\sum_{\ell\ne0}\frac{h^3}{\abs\ell^3}\Big)=O(h^3).
\]

\emph{(e) Conclusion and derivatives.} By (a)--(d), we have
$\Upsilon_h(\alpha)=-h^2f^\sharp(\alpha,0)+E_h[\chi r(\alpha,\cdot)]+O(h^\infty)=O(h^2)$. For the derivative, note that
$E_h$ is linear and commutes with $\nabla_\alpha$, since the sum is finite and
$\abs{\nabla_\alpha f(\alpha,\zeta)}\le C\abs\zeta^{-1}$ is integrable. The function $\nabla_\alpha f$ can be decomposed as
$\chi(\nabla_\alpha\kappa_{-1}+\nabla_\alpha\kappa_0+\nabla_\alpha r)+\nabla_\alpha f^\sharp$, where $\nabla_\alpha\kappa_{-1}$, $\nabla_\alpha\kappa_0$ are
homogeneous of degrees $-1,0$, the second one being still odd, and $\nabla_\alpha r$ satisfies
the bounds in (b). Repeating (a)--(d) and using
$Z_{\nabla_\alpha\kappa_{-1}}=\nabla_\alpha Z_{\kappa_{-1}}$ (by linearity and continuity of $\kappa\mapsto Z_\kappa$ in
$C^4(\mathbb S^1)$), we obtain $\nabla_\alpha \Upsilon_h=O(h^2)$. The same linearity and continuity,
together with the smoothness of $A\mapsto G(A\,\cdot)e_3|_{\mathbb S^1}$ into $C^4(\mathbb S^1)$ on the stated set, give the
smoothness of $Z$.
\end{proof}

For the flat configuration $\iota=\binom I0$, one has $Z(\iota)=Z\,e_3$ with $Z=4\zeta(\frac12)\beta(\frac12)=-3.90026\ldots$. Indeed, in this case
$\kappa(\zeta)=G((\zeta,0))e_3=\abs\zeta^{-1}e_3$, and Lemma~\ref{lem:poisson} applies.

\begin{remark}[Numerical check]
The script \texttt{verify\_sheet\_lattice.py} in the supplementary code
computes the renormalized discrete velocity of a particle on a curved,
inhomogeneous sheet ($\eta=0.5e^{-(x_1^2+2x_2^2)}$,
$m=1+0.6e^{-((x_1-0.3)^2+x_2^2)}$) and the continuum velocity, and compares
$(v^h-v)/h$ with the prediction $-c_g\big(m\,Z(\nabla Y)-m_0Z(\iota)\big)$ (the flat
lattice is subtracted on both sides). The computed value is $Z=-3.90026$.
At two points with slopes $\abs p\approx0.5$ and for $h=0.2,0.1,0.05$, the
three components of $(v^h-v)/h$ agree with the prediction up to
$3\times10^{-3}$, $7\times10^{-4}$ and $2\times10^{-4}$ (relative to values of order
$1$), which is consistent with an $O(h^2)$ remainder.
\end{remark}

The $O(h)$ term is a smooth velocity field
$w_h(\alpha)=-c_g\,h\,\rho(\alpha)Z(\nabla Y(\alpha))$ along the sheet. The discreteness
of the lattice thus changes the settling velocity of each particle by an amount
proportional to the label density $\rho$ and depending on the deformation gradient $\nabla Y$
(tilt and in-plane strain of the lattice). It can be viewed as a lattice correction of Hasimoto type. Since $Z$ is
homogeneous of degree $-1$, an isotropic stretch by a factor $r$ gives $h\rho Z(\nabla Y)=hr\,m\,Z(\iota)$, where
$m$ is the local mass density: the correction scales with the local spacing $hr$. It is uniform
when $\nabla Y$ and $\rho$ are constant, and it is then a Galilean drift.

\subsection{Discrete singular integrals}

The error equation involves discrete singular integral operators. For a kernel $\mathcal M(\alpha,\beta)$ ($3\times3$ matrices) on $\T^2\times\T^2$, let
\[
(T_h[\mathcal M]e)_i=h^2\sum_{j\ne i}\mathcal M(\alpha_i,\alpha_j)\,e_j .
\]
We say that $\mathcal M$ is of \emph{class $\mathcal C_{-2}$} if, for
$\abs{\alpha-\beta}<\pi/2$,
\[
\mathcal M(\alpha,\beta)=\mathcal M_0(\alpha;\alpha-\beta)+\mathcal M_1(\alpha,\beta),
\]
where $\mathcal M_0(\alpha;\zeta)$ is odd and homogeneous of degree $-2$ in $\zeta$, smooth in
$(\alpha,\zeta/\abs\zeta)$, and $\abs{\mathcal M_1(\alpha,\beta)}\le C\abs{\alpha-\beta}^{-1}$, while $\mathcal M$ is
bounded for $\abs{\alpha-\beta}\ge\pi/2$ (on the torus). Its \emph{constants} are
$\sup_\alpha\norm{\abs\zeta^2\mathcal M_0(\alpha;\cdot)}_{C^9(\mathbb S^1)}$, the constant $C$, and the bound of the far part.

A kernel is of \emph{geometric type} if
\begin{equation}\label{eq:geomtype}
\mathcal M(\alpha,\beta)=\chi(\alpha-\beta)\,K\big(\Phi(\alpha,\alpha-\beta)\big)\varrho(\beta)+\mathcal M^\sharp(\alpha,\beta),
\end{equation}
with $Y$ admissible, $K$ smooth on $\R^3\setminus\{0\}$, odd and homogeneous of degree
$-2$, $\varrho$ smooth and $\mathcal M^\sharp$ smooth on $\T^2\times\T^2$. By
Lemma~\ref{lem:polar} ($d=-2$, $p=1$, $N=1$), we have, with $\zeta=\alpha-\beta=s\theta$,
$\mathcal M=\chi(\zeta)\big(s^{-2}H_0(\alpha,\theta)+s^{-1}H^{(1)}(\alpha,s,\theta)\big)+\mathcal M^\sharp$, where $H_0$ is odd in $\theta$. In particular, a
kernel of geometric type is of class $\mathcal C_{-2}$, with $\mathcal M_0=s^{-2}H_0$ and
$\mathcal M_1=(\chi-1)s^{-2}H_0+\chi s^{-1}H^{(1)}+\mathcal M^\sharp$ ($\abs{\mathcal M_1}\le C\abs\zeta^{-1}$ since $\chi=1$ on
$\abs\zeta\le r_1$). By Lemma~\ref{lem:kerdec}, the kernel
$\nabla G^{\rm per}(\Phi(\alpha,\alpha-\beta))[\,\cdot\,]e_3\,\rho(\beta)$ is of geometric type, where $K$ is given by the
entries of $\nabla G$.

\begin{lemma}[Discrete Calderón--Zygmund bound]\label{lem:dcz}
If $\mathcal M$ is of class $\mathcal C_{-2}$, then
$\norm{T_h[\mathcal M]e}_{\ell^2_h}\le C\norm e_{\ell^2_h}$ and the multiplier
$\mu_i=h^2\sum_{j\ne i}\mathcal M(\alpha_i,\alpha_j)$ satisfies $\abs{\mu_i}\le C$, with $C$ depending
only on the constants of $\mathcal M$ in the class $\mathcal C_{-2}$, not on $h$.
\end{lemma}

\begin{proof}
\emph{Weakly singular and far parts.} By Schur's test,
$\sup_ih^2\sum_{j\ne i}\abs{\alpha_i-\alpha_j}^{-1}\le C$ gives the bound for $\mathcal M_1$, and the
bounded far part can be treated directly.

\emph{Frozen homogeneous kernels.} Let $\kappa(\zeta)=\Omega(\zeta/\abs\zeta)\abs\zeta^{-2}$ with
$\Omega$ odd and smooth, and consider the convolution
$(K_he)_i=h^2\sum_{j\ne i}\chi(\alpha_i-\alpha_j)\kappa(\alpha_i-\alpha_j)e_j=\sum_{k\ne0}\chi(hk)\kappa(k)e_{i-k}$,
where we used the homogeneity. On the discrete torus, this operator is diagonalized by the discrete
Fourier transform, with symbol
$\mathfrak s(\xi)=\sum_{k\ne0}\chi(hk)\kappa(k)e^{-ik\cdot\xi}$, $\xi\in[-\pi,\pi]^2$. As in the proof
of Lemma~\ref{lem:poisson}, Poisson summation gives
$\mathfrak s(\xi)=\sum_\ell\widehat{\psi\tilde\kappa}(\xi+2\pi\ell)$ with $\psi=\chi(h\,\cdot)$. The terms
$\ell\ne0$ are bounded by $C\norm\Omega_{C^4}\abs{\xi+2\pi\ell}^{-4}$. For $\ell\ne0$, this follows from four integrations by parts, since $\psi\tilde\kappa$ is smooth with
$\abs{\partial^\gamma(\psi\tilde\kappa)}\le C\norm\Omega_{C^4}\langle\zeta\rangle^{-2-\abs\gamma}$ uniformly in $h$, because
$\abs{\partial^\gamma\psi}\le Ch^{\abs\gamma}\le C'\langle\zeta\rangle^{-\abs\gamma}$ on the support of $\partial^\gamma\psi$, and
$\abs{\xi+2\pi\ell}\ge\pi\abs\ell_\infty$ for $\xi\in[-\pi,\pi]^2$. For $h\le h_0$, $\psi\chi_1=\chi_1$ and the term $\ell=0$ is equal to
$\widehat{\psi\kappa}(\xi)-\widehat{\chi_1\kappa}(\xi)$, where both terms are understood as the principal values
of Lemma~\ref{lem:FTodd}. Since $\psi$ and $\chi_1$ are radial and nonincreasing,
that lemma bounds both principal values by $4\pi\norm\Omega_\infty$. We obtain
$\sup\abs{\mathfrak s}\le C\norm\Omega_{C^4(\mathbb S^1)}$ and $\norm{K_h}_{\ell^2_h\to\ell^2_h}\le C\norm\Omega_{C^4}$.
Note that $\mathfrak s(0)=0$, since $\Omega$ is odd and the lattice is symmetric.

\emph{Variable coefficients.} We expand
$\abs\zeta^2\mathcal M_0(\alpha;\zeta)=\sum_{\ell\ \rm odd}c_\ell(\alpha)e^{i\ell\theta}$, $\zeta=\abs\zeta(\cos\theta,\sin\theta)$,
where $\sup_\alpha\abs{c_\ell(\alpha)}\le C_N(1+\abs\ell)^{-N}$. Then,
$T_h[\chi\mathcal M_0]e=\sum_\ell c_\ell(\alpha_i)\,(K_h^{(\ell)}e)_i$ with
$\Omega_\ell=e^{i\ell\theta}$ and $\norm{\Omega_\ell}_{C^4}\le C(1+\abs\ell)^4$, so that the series converges
in operator norm for $N=7$. The multiplier $\mu_i$ is equal to
$\sum_\ell c_\ell(\alpha_i)\mathfrak s_\ell(0)=0$ for the $\mathcal M_0$ part, plus bounded
contributions of $\mathcal M_1$ and the far part.
\end{proof}

\begin{lemma}[Derivatives]\label{lem:dczD}
Let $\mathcal M$ be of geometric type \eqref{eq:geomtype}. Then for $k\in\{(1,0),(0,1)\}$,
\[
D_h^k\big(T_h[\mathcal M]e\big)=T_h[\mathcal M^{(h)}_k]\,e+T_h[\tau_{hk}\mathcal M]\,D_h^ke,\qquad
\mathcal M^{(h)}_k(\alpha,\beta)=\frac{\mathcal M(\alpha+hk,\beta+hk)-\mathcal M(\alpha,\beta)}h,
\]
with $\tau_{hk}\mathcal M(\alpha,\beta)=\mathcal M(\alpha+hk,\beta+hk)$. The kernels $\mathcal M^{(h)}_k$ and $\tau_{hk}\mathcal M$ are
of class $\mathcal C_{-2}$ with constants uniform in $h$, and so is
$\partial_{\alpha}^\gamma\big[\mathcal M(\alpha,\alpha-\zeta)\big]$ (derivative at fixed $\zeta$) for every multi-index $\gamma$. Hence
$\norm{T_h[\mathcal M]e}_{H^1_h}\le C\norm e_{H^1_h}$, and the multiplier $\mu$ of $\mathcal M$ satisfies
$\abs{D_h^k\mu_i}\le C$.
\end{lemma}

\begin{proof}
For the identity, we write $(T_h[\mathcal M]e)_{i+k}=h^2\sum_{j\ne i}\mathcal M(\alpha_i+hk,\alpha_j+hk)e_{j+k}$
(shift $j\mapsto j+k$) and we use
$\mathcal M(\alpha_i+hk,\alpha_j+hk)e_{j+k}-\mathcal M(\alpha_i,\alpha_j)e_j=h\mathcal M^{(h)}_k(\alpha_i,\alpha_j)e_j+h\,\tau_{hk}\mathcal M(\alpha_i,\alpha_j)(D_h^ke)_j$.

With $\zeta=\alpha-\beta=s\theta$, the shift $(\alpha,\beta)\mapsto(\alpha+hk,\beta+hk)$ keeps $\zeta$ fixed. By
Lemma~\ref{lem:polar}, $\mathcal M(\alpha,\alpha-\zeta)=\chi(\zeta)s^{-2}H(\alpha,s,\theta)+\mathcal M^\sharp(\alpha,\alpha-\zeta)$, where $H$ is
smooth and $H(\alpha,0,\cdot)$ is odd. Therefore,
\[
\mathcal M^{(h)}_k(\alpha,\alpha-\zeta)=\chi(\zeta)\,s^{-2}\int_0^1(k\cdot\nabla_\alpha H)(\alpha+thk,s,\theta)\dd t+\text{smooth},
\]
which has the same form, with $H$ replaced by
$\tilde H=\int_0^1(k\cdot\nabla_\alpha H)(\alpha+thk,\cdot,\cdot)\dd t$. Note that $\tilde H$ is smooth with bounds uniform in
$h$, and that $\tilde H(\alpha,0,\cdot)$ is odd. Writing $\tilde H=\tilde H(\alpha,0,\theta)+s\tilde H^{(1)}$, we find that this kernel is of class
$\mathcal C_{-2}$ as in the discussion after \eqref{eq:geomtype}. The same applies
to $\tau_{hk}\mathcal M$ (replace $H$ by $H(\cdot+hk,\cdot,\cdot)$) and to $\partial_\alpha^\gamma[\mathcal M(\alpha,\alpha-\zeta)]$
(replace $H$ by $\partial_\alpha^\gamma H$). The bounds then follow from Lemma~\ref{lem:dcz} applied to
$e$ and to $D_h^ke$, and from the fact that $D_h^k\mu_i=h^2\sum_{j\ne i}\mathcal M^{(h)}_k(\alpha_i,\alpha_j)$ is the multiplier of
$\mathcal M^{(h)}_k$.
\end{proof}

\begin{lemma}[Quadratic terms]\label{lem:quad}
For an admissible $Y$ and $e=(e_i)$ with $\norm{D_he}_{\ell^\infty}\le c_Y/8$, let
\[
\begin{gathered}
\mathcal Q_h[e]_i=-c_gh^2\sum_{j\ne i}\Big(G^{\rm per}(Y_{ij}+e_{ij})-G^{\rm per}(Y_{ij})-\nabla G^{\rm per}(Y_{ij})e_{ij}\Big)e_3\,\rho_j,\\
Y_{ij}=Y(\alpha_i)-Y(\alpha_j),\qquad e_{ij}=e_i-e_j .
\end{gathered}
\]
Then $\norm{\mathcal Q_h[e]}_{\ell^2_h}\le C\norm{D_he}_{\ell^\infty}\norm e_{H^1_h}$ and
$\norm{\mathcal Q_h[e]}_{H^1_h}\le C\abs{\log h}\norm{D_he}_{\ell^\infty}\norm e_{H^1_h}$.
\end{lemma}

\begin{proof}
Let $\abs w_{\rm per}$ denote the distance from $w$ to
$2\pi\Z^2\times\{0\}$. By Lemma~\ref{lem:kerdec}, we have
$\abs{\nabla^kG^{\rm per}(w)}\le C\abs w_{\rm per}^{-1-k}$ for $k\le3$ and $\abs{w_3}$ bounded. For
$i\in(\Z/n\Z)^2$ and $l\ne0$, let $l$ be the representative with $\abs{l_1},\abs{l_2}\le n/2$,
so that $\abs{hl}=\abs{\alpha_i-\alpha_{i-l}}_{\T^2}$, and let $w_{i,l}=e_i-e_{i-l}$.

\emph{Path bound.} Going from $i-l$ to $i$, first in direction $(1,0)$ and then
in direction $(0,1)$, we obtain a lattice path $\{p_1(i,l),\dots,p_{\abs l_1}(i,l)\}$ with
$p_q(i,l)=i-\pi_q(l)$ for fixed offsets $\pi_q(l)$, and
\[
\abs{w_{i,l}}\le h\sum_{q=1}^{\abs l_1}\abs{(D_he)_{i-\pi_q(l)}}\le h\abs l_1\norm{D_he}_\infty\le\tfrac{\sqrt2}8c_Y\abs{hl}.
\]
Since $\abs{Y_{i,i-l}}_{\rm per}\ge c_Y\abs{hl}$ by admissibility, the segment from $Y_{i,i-l}$ to
$Y_{i,i-l}+w_{i,l}$ stays at distance $\ge\frac{c_Y}2\abs{hl}$ from the lattice.

\emph{$\ell^2$ bound.} Taylor's formula gives
$\abs{G^{\rm per}(Y+w)-G^{\rm per}(Y)-\nabla G^{\rm per}(Y)w}\le C\abs w^2\abs{hl}^{-3}\le C\norm{D_he}_\infty\abs w\,\abs{hl}^{-2}$, so that
\[
\abs{\mathcal Q_h[e]_i}\le C\norm{D_he}_\infty\sum_{l\ne0}\abs l^{-2}\,h\sum_{q=1}^{\abs l_1}\abs{(D_he)_{i-\pi_q(l)}} .
\]
By Minkowski's inequality and the translation invariance of $\norm\cdot_{\ell^2_h}$, we get
\[
\norm{\mathcal Q_h[e]}_{\ell^2_h}\le C\norm{D_he}_\infty\norm{D_he}_{\ell^2_h}\,h\sum_{0<\abs l\le n}\abs l^{-2}\abs l_1,
\]
and it remains to note that
$h\sum_{0<\abs l\le n}\abs l^{-1}\le Chn=C'$.

\emph{$H^1$ bound.} We write $\mathcal Q_h[e]_i=h^2\sum_{l\ne0}F(\alpha_i,l;w_{i,l})$ with
$F(\alpha,l;w)=-c_g\big(G^{\rm per}(\Phi_l+w)-G^{\rm per}(\Phi_l)-\nabla G^{\rm per}(\Phi_l)w\big)e_3\rho(\alpha-hl)$,
$\Phi_l=Y(\alpha)-Y(\alpha-hl)$. Then $h(D_h^k\mathcal Q_h[e])_i$ is the sum over $l$ of
$h^2\big(F(\alpha_{i+k},l;w_{i+k,l})-F(\alpha_i,l;w_{i+k,l})\big)+h^2\big(F(\alpha_i,l;w_{i+k,l})-F(\alpha_i,l;w_{i,l})\big)$.
For the first group, $\abs{\partial_\alpha\Phi_l}=\abs{\nabla Y(\alpha)-\nabla Y(\alpha-hl)}\le C\abs{hl}$. Thus
$\abs{\partial_\alpha F}\le C\abs w^2\abs{hl}^{-4}\abs{hl}+C\abs w^2\abs{hl}^{-3}$, and the group is $h$ times a
term which can be bounded in the same way as $\mathcal Q_h$. For the second group, we have
$w_{i+k,l}-w_{i,l}=h\big((D_h^ke)_i-(D_h^ke)_{i-l}\big)$ and
$\abs{\partial_wF}\le C\abs w\abs{hl}^{-3}\le C\norm{D_he}_\infty\abs{hl}^{-2}$, so that, after division by $h$, it is
bounded by $C\norm{D_he}_\infty\sum_{l\ne0}\abs l^{-2}\big(\abs{(D_he)_i}+\abs{(D_he)_{i-l}}\big)$. Since
$\sum_{0<\abs l\le n}\abs l^{-2}\le C\log n$, its $\ell^2_h$ norm is at most
$C\abs{\log h}\norm{D_he}_\infty\norm{D_he}_{\ell^2_h}$.
\end{proof}

\begin{lemma}[Discrete Sobolev inequality]\label{lem:dsob}
$\norm e_{\ell^\infty}\le C\abs{\log h}^{1/2}\norm e_{H^1_h}$ and
$\norm{D_he}_{\ell^\infty}\le Ch^{-1}\norm{D_he}_{\ell^2_h}$.
\end{lemma}

\begin{proof}
Using the discrete Fourier transform on $(\Z/n\Z)^2$ and
$\abs{(2/h)\sin(h\xi_k/2)}\ge(2/\pi)\abs{\xi_k}$ for $\abs{h\xi_k}\le\pi$, we get
$\norm e_\infty\le\sum_\xi\abs{\hat e(\xi)}\le\big(\sum_{\abs\xi\le n}(1+\abs\xi^2)^{-1}\big)^{1/2}C\norm e_{H^1_h}$, and
the sum is $O(\log n)$. The second inequality follows from
$\max_i\abs{f_i}\le h^{-1}\norm f_{\ell^2_h}$.
\end{proof}

\subsection{From Eulerian solutions to Lagrangian sheets}

Theorem~\ref{thm:conv} below compares the particles with a smooth admissible
solution of \eqref{eq:lagsheet}. We show here that every smooth solution of
\eqref{eq:sys} on $\T^2$ provides such a solution, on its whole interval of existence.
Throughout this subsection, \eqref{eq:lagsheet} is taken with $G^{\rm per}$, and the sheet
velocity on $\T^2$ is $v^{\rm per}$ of Section~\ref{sec:model}, in the frame of
Proposition~\ref{prop:frame}.

\begin{lemma}[Persistence of regularity]\label{lem:persist}
Let $(\eta_0,\tilde m_0)\in Y^s$ for all $s$, and let $(\eta,\tilde m)$ be the solution of
Theorem~\ref{thm:lwp} on a maximal interval $[0,T^*)$, defined by the $Y^4$
norm. Then $(\eta,\tilde m)\in C^1([0,T];Y^s)$ for all $s$ and all $T<T^*$.
\end{lemma}

\begin{proof}
In the energy estimate of Theorem~\ref{thm:lwp} at level $s\ge4$, the
constant multiplying $\mathcal E_s=\norm\eta_{H^s}^2+\norm{\tilde m}_{H^{s-1}}^2+\norm{\abs D^{-1}\tilde m}_{L^2}^2$ depends
only on $\norm\eta_{W^{2,\infty}}$, $\norm{\tilde m}_{W^{1,\infty}\cap L^2}$, $\norm{\nabla v}_{L^\infty}$ and $\abs{m_0}$, since the
commutator and product estimates, as well as Lemma~\ref{lem:vel}, are tame.
By Sobolev embedding, these quantities are bounded by $C(\mathcal E_4)$. Hence,
$\frac{\dd}{\dd t}\mathcal E_s\le C(\mathcal E_4,\abs{m_0})\mathcal E_s$, also uniformly for the regularized problems, and
$\mathcal E_s$ stays bounded on $[0,T]$. Thus $(\eta,\tilde m)\in L^\infty(0,T;Y^s)$ for every $s$, and
it belongs to $C([0,T];Y^{s})$ by the interpolation step of Theorem~\ref{thm:lwp} applied
with $s+1$. The time derivative $\partial_t(\eta,\tilde m)$ is given by \eqref{eq:sys} in terms of
$(\eta,\tilde m)$ and $v$, and it is continuous in time with values in $Y^{s-1}$ by
Lemmas~\ref{lem:vel} and~\ref{lem:lipv} (and their versions at higher
order).
\end{proof}

\begin{proposition}[Eulerian and Lagrangian sheets]\label{prop:eullag}
Let $(\eta,m)$, $m=m_0+\tilde m$, be a solution of \eqref{eq:sys} on $\T^2$ with
$(\eta,\tilde m)\in C^1([0,T];Y^s)$ for all $s$, and $v=v^{\rm per}[\eta,m]$. Let $X(t,\alpha)$ be
the flow of $v'$ on $\R^2$, $X(0,\alpha)=\alpha$, and set
\[
Y(t,\alpha)=\big(X(t,\alpha),\,\eta(t,X(t,\alpha))\big),\qquad\rho(\alpha)=m(0,\alpha).
\]
Then:
\begin{enumerate}
\item $X(t,\cdot)$ is a diffeomorphism of $\R^2$ with $X(t,\alpha+2\pi k)=X(t,\alpha)+2\pi k$, and
$Y(t,\alpha+2\pi k)=Y(t,\alpha)+(2\pi k,0)$;
\item $m(t,X(t,\alpha))\det\nabla X(t,\alpha)=\rho(\alpha)$, and $Y(t)_\#(\rho\dd\alpha)=\mu_t$, where
\[
\int f\dd\mu_t=\int_{\T^2}f(x,\eta(t,x))\,m(t,x)\dd x
\]
is the mass distribution of the sheet;
\item $Y\in C^1([0,T];C^k)$ for every $k$, and $Y$ solves \eqref{eq:lagsheet} with
density $\rho$;
\item $Y(t)$ is admissible for every $t\in[0,T]$, with
$c_Y=\exp\big(-\int_0^T\norm{\nabla v'}_{L^\infty}\big)$ and $C_k$ bounded in terms of $T$ and
$\sup_{t\le T}\norm{(\eta,\tilde m)(t)}_{Y^{k+3}}$.
\end{enumerate}
Conversely, if $Y=(X,Y_3)\in C^1([0,T];C^2)$ solves \eqref{eq:lagsheet} with density
$\rho$ and $X(t,\cdot)$ is a diffeomorphism, then $\eta(t,\cdot)=Y_3(t,X(t,\cdot)^{-1})$ and
$m(t,\cdot)=(\rho/\det\nabla X(t))\circ X(t,\cdot)^{-1}$ solve \eqref{eq:sys}.
\end{proposition}

\begin{proof}
By Lemma~\ref{lem:vel} and Sobolev embedding, $v\in C([0,T];C^k)$ for all $k$.
The field $v$ is also $2\pi$-periodic.

(1) The flow exists globally on $[0,T]$ and is a diffeomorphism since
$v'$ is bounded and Lipschitz. As $X(t,\alpha+2\pi k)$ and $X(t,\alpha)+2\pi k$ solve
the ODE with the same initial value, they coincide. The claim for $Y$ then
follows from the periodicity of $\eta$.

(2) By the Liouville formula, $\partial_t\det\nabla X=(\nabla\cdot v')(X)\det\nabla X$, so that
$\partial_t\big(m(X)\det\nabla X\big)=\big(\partial_tm+v'\cdot\nabla m+m\nabla\cdot v'\big)(X)\det\nabla X=0$ by
the second equation of \eqref{eq:sys}. The push-forward identity follows from the
change of variables $x=X(t,\beta)$.

(3) The first component of $\partial_tY$ is $v'(X)$. For the second one, we have
$\partial_t\big(\eta(t,X)\big)=\big(\partial_t\eta+v'\cdot\nabla\eta\big)(t,X)=v_3(t,X)$ by the first
equation of \eqref{eq:sys}. Therefore, $\partial_tY(t,\alpha)=v(t,X(t,\alpha))$, and
\[
v(t,X(t,\alpha))=-c_g\int_{\mathcal D}G^{\rm per}\Big(\big(X(\alpha),\eta(X(\alpha))\big)-\big(x',\eta(x')\big)\Big)e_3\,m(x')\dd x'
\]
over any fundamental domain $\mathcal D$, since the integrand is periodic in $x'$. We take
$\mathcal D=X(t,\mathcal D_0)$, which is a fundamental domain by~(1), and we substitute $x'=X(t,\beta)$,
$\beta\in\mathcal D_0$. By~(2), $m(x')\dd x'=\rho(\beta)\dd\beta$, and $(x',\eta(x'))=Y(t,\beta)$, and we recover
\eqref{eq:lagsheet}. For the regularity, we have $X-\mathrm{id}\in C^1([0,T];C^k)$, which follows by differentiating the
ODE $k$ times, giving $\partial_t\nabla^jX=\nabla v'(X)\nabla^jX+P_j$, where $P_j$ is a polynomial
in $\nabla^iX$, $i<j$, and in derivatives of $v'$ of order $\le j$, and by applying Gronwall's
inequality. The regularity of $Y_3=\eta(t,X)$ then follows from the chain rule.

(4) The backward flow $X(t,\cdot)^{-1}$ is the time-$t$ map of a flow of a field
with the same Lipschitz constant, so that
$\abs{X(t,\alpha)-X(t,\beta)}\ge e^{-\int_0^t\norm{\nabla v'}_\infty}\abs{\alpha-\beta}$, and
$\abs{Y(\alpha)-Y(\beta)}\ge\abs{X(\alpha)-X(\beta)}$. The bound on $C_k$ follows from~(3), together with
$\norm{v}_{C^{k+1}}\le C\norm v_{H^{k+3}}$.

The converse follows by reading the same computations backwards: $\eta$ and $m$ satisfy
the transport and continuity equations with the velocity $\partial_tY\circ X^{-1}$, and
the change of variables in~(3) shows that this velocity is $v^{\rm per}[\eta,m]$.
\end{proof}

\subsection{Convergence: proof of Theorem~C}

We first construct the lattice correction. Let $Y$ be a smooth solution of \eqref{eq:lagsheet} on $[0,T]$, admissible
uniformly in $t$, and let $W$ solve the linear equation
\begin{equation}\label{eq:Wcorr}
\begin{aligned}
\partial_tW(\alpha)={}&-c_g\int\nabla G^{\rm per}\big(Y(\alpha)-Y(\beta)\big)\big(W(\alpha)-W(\beta)\big)e_3\,\rho(\beta)\dd\beta\\
&-c_g\,\rho(\alpha)\,Z(\nabla Y(\alpha)),\qquad W(0)=0 .
\end{aligned}
\end{equation}
\begin{lemma}[The correction equation]\label{lem:Wwp}
Let $L[Y]W(\alpha)=-c_g\int\nabla G^{\rm per}(Y(\alpha)-Y(\beta))\big(W(\alpha)-W(\beta)\big)e_3\,\rho(\beta)\dd\beta$. For
every $k\ge0$, $\norm{L[Y]W}_{H^k(\T^2)}\le C_k\norm W_{H^k}$, with $C_k$ depending on the
admissibility constants. Consequently, \eqref{eq:Wcorr} has a unique
solution $W\in C^1([0,T];H^k)$ for every $k$, and $W$ is in particular smooth.
\end{lemma}

\begin{proof}
Let $\mathcal M(\alpha,\beta)=-c_g\nabla G^{\rm per}(\Phi(\alpha,\alpha-\beta))[\,\cdot\,]e_3\rho(\beta)$, which is a kernel of geometric
type. For smooth $W$, the integral converges absolutely since
$\abs{\mathcal M}\abs{W(\alpha)-W(\beta)}\le C\abs{\alpha-\beta}^{-1}$, and
$L[Y]W=\mu W-TW$ with $\mu(\alpha)=\mathrm{p.v.}\int\mathcal M(\alpha,\beta)\dd\beta$ and
$TW(\alpha)=\mathrm{p.v.}\int\mathcal M(\alpha,\beta)W(\beta)\dd\beta$.

\emph{$L^2$.} As in Lemma~\ref{lem:dcz}, we expand
$\abs\zeta^2\mathcal M_0(\alpha;\zeta)=\sum_{\ell\ \rm odd}c_\ell(\alpha)e^{i\ell\theta}$. The operator
$f\mapsto\mathrm{p.v.}\int\chi(\zeta)e^{i\ell\theta}\abs\zeta^{-2}f(\alpha-\zeta)\dd\zeta$ on $\T^2$ has Fourier multiplier
$\mathfrak m_\chi(\xi)$, $\xi\in\Z^2$, of Lemma~\ref{lem:FTodd} with $\Omega=e^{i\ell\theta}$, bounded by $4\pi$.
Hence the $\mathcal M_0$ part of $T$ has norm $\le4\pi\sum_\ell\sup\abs{c_\ell}\le C$. The $\mathcal M_1$ part
is bounded by Schur's test, and $\mu$ is bounded since the p.v.\ integral of
$\chi\mathcal M_0$ vanishes ($\mathcal M_0$ is odd).

\emph{$H^k$.} In the variable $\zeta=\alpha-\beta$, we have $TW(\alpha)=\mathrm{p.v.}\int\mathcal M(\alpha,\alpha-\zeta)W(\alpha-\zeta)\dd\zeta$,
so that, by the Leibniz rule, $\partial_\alpha^\gamma TW$ is a sum of terms
$\mathrm{p.v.}\int\partial_\alpha^{\gamma_1}[\mathcal M(\alpha,\alpha-\zeta)](\partial^{\gamma_2}W)(\alpha-\zeta)\dd\zeta$, and similarly
$\partial^\gamma\mu=\mathrm{p.v.}\int\partial_\alpha^\gamma[\mathcal M(\alpha,\alpha-\zeta)]\dd\zeta$. (Differentiation under the p.v.\ is
justified on $\abs\zeta>\varepsilon$, uniformly in $\varepsilon$.) By Lemma~\ref{lem:dczD}, the kernels
$\partial_\alpha^{\gamma_1}[\mathcal M(\alpha,\alpha-\zeta)]$ are of class $\mathcal C_{-2}$, and the $L^2$ step applies to
each term. Hence, $L[Y]$ is bounded on $H^k$ and, by density, this extends to
all $W\in H^k$.

\emph{Solution.} The map $t\mapsto L[Y(t)]$ is continuous into $\mathcal L(H^k)$, since $H$ in
Lemma~\ref{lem:polar} depends smoothly on $Y$, and the forcing
$-c_g\rho Z(\nabla Y)$ lies in $C([0,T];H^k)$ by Proposition~\ref{prop:consist}. The
linear ODE in the Banach space $H^k$ then has a unique solution in
$C^1([0,T];H^k)$. The solutions for different $k$ coincide, and the Sobolev embedding
gives the smoothness in $\alpha$.
\end{proof}

We define the corrected sheet $Y_h=Y+hW$.

\begin{theorem}[Convergence of the falling lattice]\label{thm:conv}
Let $X_i$ solve \eqref{eq:particles} without the self-mobility term, with
$X_i(0)=Y(0,\alpha_i)$. There are $h_0,C>0$, depending on $T$ and on the
admissibility constants of $Y$, such that for $h\le h_0$
\[
\sup_{t\le T}\norm{X(t)-Y_h(t,\alpha_\cdot)}_{H^1_h}\le Ch^2,\qquad
\sup_{t\le T}\max_i\abs{X_i(t)-Y(t,\alpha_i)}\le Ch .
\]
In particular, the empirical measures $\sum_im_i\delta_{X_i(t)}$ converge to
$Y(t,\cdot)_\#\rho\dd\alpha$ in the bounded-Lipschitz distance
$d_{\rm BL}(\nu_1,\nu_2)=\sup\{\int f\dd(\nu_1-\nu_2):\norm f_{L^\infty}+\operatorname{Lip}f\le1\}$, at rate $O(h)$.
(The total masses $h^2\sum_i\rho(\alpha_i)$ and $\int\rho$ differ slightly, which is why $W_1$ is not the appropriate distance.)
\end{theorem}

\begin{proof}
\emph{Consistency.} By Proposition~\ref{prop:consist} applied to $Y_h$ (which
is admissible for $h$ small, with $\nabla Y_h=\nabla Y+O(h)$ and
$Z(\nabla Y_h)=Z(\nabla Y)+O(h)$), the lattice velocity of the exact positions
$Y_h(\alpha_i)$ is
$-c_g\big(I[Y_h](\alpha_i)+h\rho(\alpha_i)Z(\nabla Y(\alpha_i))\big)+O(h^2)$, with $O(h^2)$ also for
the discrete derivatives. Next, we expand $I[Y+hW]=I[Y]+h\,\partial_YI[Y]W+h^2I^{(2)}$ with
$I^{(2)}=\int_0^1(1-t)\partial_Y^2I[Y+thW](W,W)\dd t$. The kernel of $\partial^2_YI$ is given by
$\nabla^2G^{\rm per}(\Phi)\big(W(\alpha)-W(\beta)\big)^{\otimes2}e_3\rho(\beta)=O(\abs{\alpha-\beta}^{-1})$, and by
Lemma~\ref{lem:polar} the same bound holds after one $\alpha$-derivative at fixed
$\alpha-\beta$. Thus $I^{(2)}$ and $\nabla I^{(2)}$ are bounded. Since $\partial_YI[Y]W=-L[Y]W/c_g$, we obtain, using
\eqref{eq:lagsheet} (with $G^{\rm per}$) and \eqref{eq:Wcorr},
\[
\partial_tY_h(\alpha_i)=-c_g\sum_{j\ne i}G^{\rm per}\big(Y_h(\alpha_i)-Y_h(\alpha_j)\big)e_3\,m_j+\tau_i,
\qquad\norm\tau_{H^1_h}\le Ch^2 ,
\]
that is, $Y_h(\alpha_\cdot)$ solves the particle system up to a residual $\tau$
of size $O(h^2)$ in $H^1_h$.

\emph{Error equation.} Let $e_i=X_i-Y_h(\alpha_i)$; then $e(0)=0$. Subtracting the two systems, we get
\[
\dot e_i=\mu_ie_i-\big(T_h[\mathcal M]e\big)_i+\mathcal Q_h[e]_i-\tau_i,\qquad
\mathcal M(\alpha,\beta)=-c_g\nabla G^{\rm per}\big(Y_h(\alpha)-Y_h(\beta)\big)(\cdot)\,e_3\,\rho(\beta),
\]
where $\mu_i=h^2\sum_{j\ne i}\mathcal M(\alpha_i,\alpha_j)$. Note that $\mathcal M$ is of class $\mathcal C_{-2}$ since $\nabla G$
is odd and homogeneous of degree $-2$, $Y_h$ is admissible, and
\eqref{eq:kerdec} holds.

\emph{Bootstrap.} Let $T_1\le T$ be maximal with
$\norm{D_he(t)}_{\ell^\infty}\le\min(c_{Y_h}/8,\abs{\log h}^{-1})$ on $[0,T_1]$ (Lemma~\ref{lem:quad} is applied to $Y_h$, and
$c_{Y_h}\ge c_Y/2$ for $h\le h_0$). On this interval,
Lemmas~\ref{lem:dcz}, \ref{lem:dczD} and~\ref{lem:quad} give
\[
\frac{\dd}{\dd t}\norm e_{H^1_h}\le C\norm e_{H^1_h}+\norm\tau_{H^1_h},
\]
so that $\norm{e(t)}_{H^1_h}\le Ce^{CT}h^2$. By Lemma~\ref{lem:dsob}, we then have
$\norm{D_he}_{\ell^\infty}\le Ch^{-1}\norm e_{H^1_h}\le Ch$, which is smaller than the
bootstrap threshold for $h\le h_0$. We conclude that $T_1=T$. Then,
$\max_i\abs{e_i}\le C\abs{\log h}^{1/2}h^2$ by Lemma~\ref{lem:dsob}, and the second estimate follows from
$\abs{Y_h-Y}=h\abs W\le Ch$. The lower bound
$\abs{X_i-X_j}\ge\frac{c_Y}2\abs{\alpha_i-\alpha_j}$ also shows that the particles do not collide.

\emph{Measures.} Let $\square_i$ be the lattice cell centered at $\alpha_i$; these cells tile $\T^2$. For $f$ with
$\norm f_{L^\infty}+\operatorname{Lip}f\le1$,
\[
\Big|\sum_im_if(X_i)-\int f(Y)\rho\dd\alpha\Big|\le\sum_i\Big(\abs{m_i}\abs{X_i-Y(\alpha_i)}
+\int_{\square_i}\abs\rho\,\abs{Y(\alpha_i)-Y(\alpha)}\dd\alpha+\Big|m_i-\int_{\square_i}\rho\Big|\Big),
\]
which is at most $C(\max_i\abs{X_i-Y(\alpha_i)}+h)$, since $Y$ is Lipschitz, $\sum_i\abs{m_i}\le C$ and
$\abs{m_i-\int_{\square_i}\rho}\le Ch^3$ for each of the $Ch^{-2}$ cells, whatever the sign of $\rho$.
\end{proof}

The rate $O(h)$ for the positions in Theorem~\ref{thm:conv} is attained. Indeed, the forcing $-c_g\rho Z(\nabla Y)$ of the lattice correction $hW$ is
nonzero from $t=0$ on, whereas the remaining error is $O(h^2)$ up to a logarithm.

\begin{proposition}[The rate $h$ is sharp]\label{prop:sharp}
In the setting of Theorem~\ref{thm:conv}, let $Y$ be the Lagrangian sheet of Proposition~\ref{prop:eullag}, so that
$Y(0,\alpha)=(\alpha,\eta_0(\alpha))$ and $\rho=m(0,\cdot)$, and assume $\rho>0$. There are $t_0,c,h_0>0$ such that
\[
\max_i\abs{X_i(t)-Y(t,\alpha_i)}\ge c\,t\,h\qquad(0\le t\le t_0,\ h\le h_0).
\]
More precisely, $X_i(t)-Y(t,\alpha_i)=hW(t,\alpha_i)+O(t\abs{\log h}^{1/2}h^2)$ uniformly in $i$ and $t\le T$, and
$W(t)=-tc_g\rho Z(\nabla Y(0))+O(t^2)$ in every $C^k$ norm.
\end{proposition}

\begin{proof}
Recall from the proof of Theorem~\ref{thm:conv} that $e(0)=0$ and $\frac{\dd}{\dd t}\norm e_{H^1_h}\le C\norm e_{H^1_h}+\norm\tau_{H^1_h}$ with $\norm\tau_{H^1_h}\le Ch^2$, so that
$\norm{e(t)}_{H^1_h}\le Cte^{CT}h^2$, and $\max_i\abs{e_i(t)}\le Ct\abs{\log h}^{1/2}h^2$ by Lemma~\ref{lem:dsob}. This gives the first
expansion. By Lemma~\ref{lem:Wwp}, $\norm{\partial_tW}_{H^k}\le C$, hence $\norm{W(t)}_{H^k}\le Ct$ and
$\norm{L[Y]W(t)}_{H^k}\le Ct$. We also have $\norm{\rho Z(\nabla Y(t))-\rho Z(\nabla Y(0))}_{H^k}\le Ct$, since $A\mapsto Z(A)$ is smooth
(Proposition~\ref{prop:consist}) and $\partial_t\nabla Y$ is bounded. Integrating \eqref{eq:Wcorr} in time then gives the second expansion
in $H^k$, and thus in $C^k$ by Sobolev embedding.

Now let $\alpha_0$ be a maximum point of $\eta_0$. Then $\nabla Y(0,\alpha_0)=\iota$ is the flat configuration, and
$Z(\nabla Y(0,\alpha_0))=Z(\iota)=Ze_3$ with $Z=-3.90026\ldots\ne0$. We choose a lattice point $\alpha_i$ with $\abs{\alpha_i-\alpha_0}\le h$. Since $\norm{\nabla W(t)}_\infty\le Ct$, we have
\[
\abs{W(t,\alpha_i)}\ge tc_g\rho(\alpha_0)\abs Z-Ct^2-Cth ,
\]
and therefore $\abs{X_i(t)-Y(t,\alpha_i)}\ge th\big(c_g\rho(\alpha_0)\abs Z-Ct-Ch-C\abs{\log h}^{1/2}h\big)\ge\frac12c_g\rho(\alpha_0)\abs Z\,th$ for
$t\le t_0$ and $h\le h_0$.
\end{proof}

\begin{remark}
At a maximum of $\eta_0$, the correction $hW$ is vertical to first order in $t$. For a flat sheet of uniform
density, it is a uniform vertical drift, which can be removed by a translation. If $\rho Z(\nabla Y(0))$ is not constant on $\T^2$, the same argument shows
that the error is of exact order $th$ also modulo translations, that is, $\min_{b\in\R^3}\max_i\abs{X_i(t)-Y(t,\alpha_i)-b}\ge c\,th$ for
$t\le t_0$, $h\le h_0$, with $t_0,c$ depending on $d_*$ below. Indeed, consider $\alpha_1,\alpha_2$ such that
$\abs{c_g\rho Z(\nabla Y(0))(\alpha_1)-c_g\rho Z(\nabla Y(0))(\alpha_2)}=d_*>0$, as well as lattice points within $h$ of them. Then, for every $b$,
$\max_i\abs{hW(\alpha_i)-b}\ge\frac12h(td_*-Ct^2-Cth)$. In this case, the cloud of particles differs in shape from the continuum sheet at order $h$
(through $\nabla Y$ and $\rho$).
\end{remark}

\begin{remark}
\begin{enumerate}
\item The proof only uses that the linearized operator is of order~$0$
(Lemmas~\ref{lem:dcz}--\ref{lem:dczD}), and the exponential instability of the
sheet enters through the constant $e^{CT}$. The argument therefore works
in Sobolev-type norms, unlike vortex methods for vortex sheets, where the
Kelvin--Helmholtz instability requires analytic data.
\item The correction $hW$ captures the lattice effect at order $h$. Without it,
the particles would follow $Y$ only to order $h$, and the bootstrap would not
close. The field $W$ is driven by the
lattice constants $Z(\nabla Y)$.
\end{enumerate}
\end{remark}

\begin{corollary}[Particles follow the continuum sheet]\label{cor:uncond}
Let $\eta_0$ and $m^0=m_0+\tilde m_0$ be smooth on $\T^2$, with $\tilde m_0$ of zero mean,
and let $(\eta,m)$ be the solution of \eqref{eq:sys} on its maximal interval
$[0,T^*)$. Place particles at $X_i(0)=(\alpha_i,\eta_0(\alpha_i))$ with masses
$m_i=m^0(\alpha_i)h^2$, and let them evolve by \eqref{eq:particles} with the periodic
Stokeslet and without the self-mobility term. For every $T<T^*$ there are
$h_0,C>0$ such that for $h\le h_0$ and $t\le T$
\[
\max_i\Big|X_i(t)-\big(X(t,\alpha_i),\eta(t,X(t,\alpha_i))\big)\Big|\le Ch,\qquad
d_{\rm BL}\Big(\sum_im_i\delta_{X_i(t)},\mu_t\Big)\le Ch,
\]
where $X$ is the flow of $v'$ and $\mu_t$ the mass distribution of the sheet
(Proposition~\ref{prop:eullag}). No sign condition on $m^0$ is required.
\end{corollary}

\begin{proof}
The system \eqref{eq:sys} and the particle dynamics involve $\eta$ only through the differences
$\eta(x)-\eta(y)$: a vertical shift of the sheet and of all particles commutes with both. We can
then assume that $\eta_0$ has zero mean, as required in Theorem~\ref{thm:lwp}.
By Lemma~\ref{lem:persist}, the solution belongs to $C^1([0,T];Y^s)$ for all $s$. By
Proposition~\ref{prop:eullag}, $Y(t,\alpha)=(X(t,\alpha),\eta(t,X(t,\alpha)))$ is a smooth
admissible solution of \eqref{eq:lagsheet} on $[0,T]$, with $\rho=m^0$ and
$Y(0,\alpha_i)=(\alpha_i,\eta_0(\alpha_i))=X_i(0)$. The result then follows from Theorem~\ref{thm:conv} and
$Y(t)_\#(\rho\dd\alpha)=\mu_t$.
\end{proof}

\begin{remark}
The time $T$ can be any time before the continuum solution leaves $Y^4$. However, the
constant $C$ grows like $e^{C'T}$, where $C'$ is determined by the
Lipschitz constants of the linearized particle dynamics and not by the
instability rate $\lambda=a_*\abs{m_0}$. Observing the nonlinear Crowley instability of
Theorem~\ref{thm:instab} in the particle system, which requires times
$\sim\lambda^{-1}\log(1/\varepsilon)$, therefore requires $Ce^{C'T}h\ll\varepsilon$ with $T=\lambda^{-1}\log(1/\varepsilon)$, that is,
$h\ll\varepsilon^{1+C'/\lambda}$, or $\varepsilon\ge h^{c_*}$ for a small $c_*>0$; this is carried out in Theorem~\ref{thm:pinstab}. Replacing $C'$ by $\lambda+\delta$, which allows
much smaller perturbations, requires the dispersion relation of the lattice; see
Sections~\ref{sec:pinstab2} and~\ref{sec:sinstab2}.
\end{remark}

\begin{remark}[Self-mobility and unequal masses]\label{rem:diffsettle}
If the self-mobility is kept, the particle $i$ has the extra velocity $-\frac{g h^2}{6\pi\mu a}\rho(\alpha_i)e_3$, where
$\rho$ is the \emph{label} density, which is constant along material points. In Eulerian
variables, this velocity is $-\varepsilon q\,e_3$ with $\varepsilon\approx gh^2/(6\pi\mu a)$ (the parameter of \SecMasses, which also contains the
periodic correction $c_K$) and $q=\rho\circ X^{-1}$ is transported by $v'$. About a flat uniform sheet, $q\equiv m_0$ is constant and the term is a uniform drift, which does
not change the order of the coupling. For unequal masses, this term is not small at the accuracy $O(h)$ unless
$a\gg h$, and the particles follow instead the modified sheet of \SecMasses,
at distance $O(h^2/a)$ from the sheet of Theorem~\ref{thm:conv}.
\end{remark}

\begin{remark}[Relation to the literature]
Theorem~\ref{thm:conv} is a deterministic mean-field limit for
particles concentrated on a surface, a case listed as open by
Mecherbet and Sueur \cite[\S2.4]{MS}, whose rigorous
mean-field results, like those of Höfer \cite{Hofer} and of Höfer and Schubert \cite{HS}, assume
bulk densities. On
every fixed time interval, the lattice follows the continuum sheet, whose
instability is described by Theorem~\ref{thm:instab}; this connects Crowley's lattice instability with the continuum model.
\end{remark}

\section{The method of reflections in a periodic setting}\label{sec:reflections}
This section transfers the method of reflections of \cite{Hofer21} from $\R^3$ to $\Omega=\T^2\times\R$, for spheres concentrated near a sheet.

\subsection{Setting}\label{pr:sec:setting}

\paragraph{Geometry.} Let $\Omega=\T^2\times\R$, $\T^2=\R^2/2\pi\Z^2$, and let
$\abs x_{\rm per}$ denote the distance from $x\in\R^3$ to the lattice $\Lambda=2\pi\Z^2\times\{0\}$.
We consider $N$ balls $B_i=B_a(X_i)\subset\Omega$ (one period) and we make the
following assumptions.
\begin{itemize}
\item[(A1)] $\abs{X_i-X_j}_{\rm per}\ge6a$ for $i\ne j$, and $a\le1/16$.
\item[(A2)] (sheet-type density) There are $h\in(0,1]$ and $C_S$ such that
$\abs{X_i-X_j}_{\rm per}\ge h$ for $i\ne j$, and
$\#\{j:\abs{X_j-X_i}_{\rm per}\le r\}\le C_S(r/h)^2$ for all $i$ and $r\ge h$.
\item[(A3)] $\abs{(X_i)_3}\le H$ for all $i$.
\end{itemize}
By (A2) and (A3), we have $N\le C h^{-2}$ with $C=C(C_S,H)$. In the application,
$X_i$ is a perturbed lattice on a smooth sheet and $a\le\delta_0h$; then (A1)
follows from (A2) as soon as $\delta_0\le1/16$ (we then have $a\le h/16\le1/16$ and $\abs{X_i-X_j}_{\rm per}\ge h\ge16a\ge6a$). Throughout, the constants $C$ depend only on
$C_S$ and $H$, and never on $a$, $h$, $N$ or the configuration otherwise.
We set the viscosity $\mu=1$.

\paragraph{Function space and zero modes.} Let $\Hs$ be the space of
$w\in L^2_{\rm loc}(\Omega;\R^3)$ with $\nabla w\in L^2(\Omega)$ and $\operatorname{div}w=0$, modulo
constants, endowed with the inner product $(w,\varphi)=\int_\Omega\nabla w:\nabla\varphi$. For
$w\in\Hs$, the horizontal mean
$\bar w(x_3)=(2\pi)^{-2}\int_{\T^2}w(x',x_3)\dd x'$ (the \emph{zero mode}) satisfies
$\partial_3\bar w_3=\overline{\operatorname{div}w}=0$. Hence $\bar w_3$ is a constant, the flux of $w$
through horizontal planes, and $\bar w'\in\dot H^1(\R)$. By Poincaré's inequality on $\T^2$, the nonzero modes of $w$
lie in $L^2(\Omega)$.

\begin{definition}[Frame]\label{pr:def:frame}
A representative of $w\in\Hs$ is \emph{normalized} if $\bar w_3=0$ and, in
case $\bar w'$ has limits at $\pm\infty$, $\bar w'(+\infty)+\bar w'(-\infty)=0$.
\end{definition}

Any field considered below whose forcing is supported in $\{\abs{x_3}\le H+1\}$ has
$\bar w'$ constant for $\abs{x_3}>H+1$, since $\partial_3^2\bar w'=0$ there and
$\partial_3\bar w'\in L^2$; the normalization therefore applies to it. This normalization corresponds to the frame of
Proposition~\ref{prop:frame}: the net vertical flux vanishes and,
horizontally, the fluid far above and far below moves with opposite
velocities. These velocities are equal (and then $0$) unless the particles
carry horizontal stresslets; see Remark~\ref{pr:rem:shear}.

\paragraph{Projections.} As in \cite[\S2.2]{Hofer21}, we let
$W_i=\{w\in\Hs:ew=0\text{ in }B_i\}$ and $W=\bigcap_iW_i$, we denote by $P_i$ the
orthogonal projection onto $W_i$, and we set $Q_i=1-P_i$ and $\mathsf L=\sum_{i=1}^NQ_i$. We denote by $P$ the
orthogonal projection onto $W$, and $ew=\frac12(\nabla w+\nabla w^T)$. For a ball $B$
and $w\in H^1(B)$, we define its rigid part by
\[
R_B[w](x)=\avg_{\partial B}w+\tfrac12\Big(\avg_B\operatorname{curl}w\Big)\times(x-x_B)
\]
so that $w-R_B[w]$ has zero boundary mean and zero mean
curl.

\subsection{The periodic Stokeslet}\label{pr:sec:green}

Let $G(w)=\abs w^{-1}I+\abs w^{-3}w\otimes w$; then $(8\pi)^{-1}Gb$ is the velocity field generated by
a point force $b\in\R^3$ (recall that $\mu=1$). For every column $\beta\in\{1,2,3\}$, we define,
as in \eqref{eq:Gper},
\begin{equation}\label{pr:eq:Gper}
G^{\rm per}(w)e_\beta=(2\pi)^{-2}\sum_{\xi\in\Z^2\setminus\{0\}}\widehat G(\xi,w_3)e_\beta\,e^{i\xi\cdot w'},\qquad
\widehat G(\xi,w_3)=\int_{\R^2}G((z,w_3))e^{-i\xi\cdot z}\dd z .
\end{equation}
The function $(8\pi)^{-1}G^{\rm per}e_\beta$ is the velocity of the forcing
$e_\beta\big(\sum_{m}\delta_{(2\pi m,0)}-(2\pi)^{-2}\delta(w_3)\big)$, that is, of the lattice of point forces
with the horizontal average removed, and its zero mode vanishes.

\begin{lemma}[Structure and bounds]\label{pr:lem:G}
Let $\chi_3\in C_c^\infty(B_{1/2})$ be radial with $\chi_3=1$ on $B_{1/4}$.
\begin{enumerate}
\item $G^{\rm per}e_3-\sum_m(\chi_3G)(\cdot-(2\pi m,0))e_3$ is smooth on $\R^3$.
\item For $\alpha\in\{1,2\}$,
$G^{\rm per}e_\alpha-\sum_m(\chi_3G)(\cdot-(2\pi m,0))e_\alpha-\frac1\pi\abs{w_3}e_\alpha$ is smooth on
$\R^3$.
\item For $k=0,1$ and all columns, $\abs{\nabla^kG^{\rm per}(w)}\le C\abs w_{\rm per}^{-1-k}$
for $w\notin\Lambda$ (for $k=1$ and the horizontal columns, off the plane $\{w_3=0\}$, where $\abs{w_3}$ has a kink). For the column $e_3$, this also holds for $k=2,3$.
\end{enumerate}
\end{lemma}

\begin{proof}
The first point is Lemma~\ref{lem:kerdec}, since the cut-off used there differs from $\chi_3$ by a function which vanishes near $0$ and only adds a smooth term. For (2), let
$U=G^{\rm per}e_\alpha-\frac1\pi\abs{w_3}e_\alpha$. As $-\partial_3^2(-\frac1\pi\abs{w_3})=\frac2\pi\delta(w_3)$
and $8\pi(2\pi)^{-2}=\frac2\pi$, the field $-\frac1\pi\abs{w_3}e_\alpha$ is the velocity, normalized by $8\pi$, of the
horizontally uniform force $8\pi(2\pi)^{-2}e_\alpha\delta(w_3)$, which has been removed in $G^{\rm per}e_\alpha$. Thus $U$ is the
velocity of the forcing $8\pi e_\alpha\sum_m\delta_{(2\pi m,0)}$ (with a suitable pressure), and the argument of
Lemma~\ref{lem:kerdec} (cut-off Stokeslets, then Weyl's lemma for the pressure and the
velocity) shows that $U-\sum_m\chi_3G(\cdot-(2\pi m,0))e_\alpha$ is smooth.

For (3), consider first $\abs{w_3}\le2$. Points (1) and (2) give the bounds near the lattice, where
$\abs{\nabla^kG}\le C\abs w^{-1-k}$, whereas away from it the function is bounded together with its
first derivative and $\abs w_{\rm per}\le C$. The kink
$\frac1\pi\abs{w_3}$ is only Lipschitz, which is why we claim only $k\le1$ for the
horizontal columns. For $\abs{w_3}\ge2$, by the explicit partial Fourier transform of the Stokeslet,
each mode in \eqref{pr:eq:Gper} is of the form
$\big(p_0(\hat\xi)+p_1(\hat\xi)\abs\xi\abs{w_3}\big)\abs\xi^{-1}e^{-\abs\xi\abs{w_3}}$ with bounded $p_0,p_1$. The
series and its derivatives are therefore $O(e^{-\abs{w_3}/2})\le C\abs w_{\rm per}^{-1-k}$.
\end{proof}

\subsection{Single-sphere estimates in $\Omega$}\label{pr:sec:local}

\begin{lemma}[Extension; {\cite[Lemma~3.6]{Hofer21}}, {\cite[Lemma~4.6]{NS}}]\label{pr:lem:ext}
Let $\theta>1$, $r>0$, and $w\in W^{1,2}_\sigma(B_r(x))$ with
$\avg_{\partial B_r(x)}w=0=\avg_{B_r(x)}\operatorname{curl}w$. There is $\mathrm{Ext}\,w\in W^{1,2}_\sigma(\R^3)$ with
$\operatorname{supp}\mathrm{Ext}\,w\subset B_{\theta r}(x)$, $\mathrm{Ext}\,w=w$ in $B_r(x)$ and
$\norm{\nabla\mathrm{Ext}\,w}_{L^2}\le C_\theta\norm{ew}_{L^2(B_r(x))}$.
\end{lemma}

When $\theta r<\pi$, the ball $B_{\theta r}(x)$ is disjoint from its periodic translates, and
$B_{\theta r}(x)$ is isometric to its image in $\Omega$. Then $\mathrm{Ext}\,w$, extended by $0$, belongs to
$\Hs$ and satisfies the same bound. We will use it with $\theta=3$ and $r=a\le1/16$.

\begin{lemma}[{periodic version of \cite[Lemma 3.2]{Hofer21}}]\label{pr:lem:32}
For $w\in W_i^\perp$, $\norm w_{\Hs}\le C\norm{ew}_{L^2(B_i)}$. Consequently, for all $z\in\Hs$,
$\norm{Q_iz}\le C\norm{ez}_{L^2(B_i)}$ and $\norm{\mathsf Lz}\le C\norm{ez}_{L^2(\cup_iB_i)}$.
\end{lemma}

\begin{proof}
Let $\varphi=\mathrm{Ext}(w|_{B_i}-R_{B_i}[w])\in\Hs$. Then $e(w-\varphi)=0$ in $B_i$, hence $w-\varphi\in W_i$
and $(w,w-\varphi)=0$. This gives $\norm w^2=(w,\varphi)\le\norm w\norm\varphi$, and
$\norm w\le\norm\varphi\le C\norm{ew}_{L^2(B_i)}$. The second claim follows since $eQ_iz=ez$ in $B_i$.
For the third one, since the $B_i$ are disjoint,
$(\mathsf Lz,\varphi)=\sum_i(Q_iz,Q_i\varphi)\le C\sum_i\norm{ez}_{L^2(B_i)}\norm{e\varphi}_{L^2(B_i)}\le C\norm{ez}_{L^2(\cup B_i)}\norm\varphi$.
\end{proof}

\begin{lemma}[Stokes outside the ball]\label{pr:lem:stokes}
If $w\in W_i^\perp$, then $w$ is a weak solution of the Stokes system in $\Omega\setminus\overline{B_i}$.
It is smooth there and satisfies the interior estimate
$\abs{\nabla w(x)}\le Cr^{-1}\sup_{B_r(x)}\abs{w-c}$ for every $c\in\R^3$ and every ball
$B_r(x)\subset\Omega\setminus\overline{B_i}$ with $r\le1$.
\end{lemma}

\begin{proof}
Any divergence-free $\varphi\in C_c^\infty(\Omega\setminus\overline{B_i})$ belongs to $W_i$, hence $\int\nabla w:\nabla\varphi=0$.
Since $r\le1<\pi$, the ball $B_r(x)$ is isometric to a ball of $\R^3$, and we can apply
Lemma~\ref{pr:lem:interior}, recalling that
the system is invariant under $w\mapsto w-c$.
\end{proof}

\begin{lemma}[Representation]\label{pr:lem:rep}
Let $w\in\Hs$, $x\in\Omega$, $\beta\in\{1,2,3\}$, and let $\varrho_\varepsilon$ be a standard mollifier. Let
$\Gamma_{\varepsilon}=(G^{\rm per}e_\beta)*\varrho_\varepsilon(\cdot-x)$ be the field generated by the forcing
$8\pi e_\beta\big(\varrho_\varepsilon(\cdot-x)-(2\pi)^{-2}\bar\varrho_\varepsilon(\cdot_3-x_3)\big)$, where $\bar\varrho_\varepsilon$ is the
horizontal integral of $\varrho_\varepsilon$. Then $\Gamma_\varepsilon\in\Hs$ and
\[
(w,\Gamma_\varepsilon)=8\pi\Big((w_\beta*\varrho_\varepsilon)(x)-(\bar w_\beta*\bar\varrho_\varepsilon)(x_3)\Big).
\]
At Lebesgue points, $(w,\Gamma_\varepsilon)\to8\pi\big(w_\beta(x)-\bar w_\beta(x_3)\big)$.
\end{lemma}

\begin{proof}
Since the forcing has no zero mode, neither does $\Gamma_\varepsilon$. Its modes $\xi\ne0$ are smooth
and decay like $e^{-\abs\xi\abs{y_3-x_3}/2}$ at the point $y$, and the same holds for the pressure $p_\varepsilon$,
whose zero mode is constant. We integrate by parts on $\T^2\times(-R,R)$ and
let $R\to\infty$. The boundary terms vanish, because $\nabla\Gamma_\varepsilon$ and $p_\varepsilon-\bar p_\varepsilon$ decay
exponentially whereas $\abs{\bar w(y_3)}\le C(1+\abs{y_3})^{1/2}$ and the nonzero modes of $w$
are in $L^2$. The pressure term vanishes since $\operatorname{div}w=0$, and we are left
with the pairing of $w$ with the forcing.
\end{proof}

\begin{lemma}[Zero mode of a dipole field]\label{pr:lem:zero}
Let $w\in W_i^\perp$, $E=\norm{ew}_{L^2(B_i)}$, and let $A_i(s)$ be the area of
$B_i\cap\{x_3=s\}$. Then $\partial_3\bar w'=A_i\nu$ with $\int A_i\abs\nu^2\le CE^2$. In particular,
$\partial_3\bar w'=0$ outside $[(X_i)_3-a,(X_i)_3+a]$, its total variation satisfies
$\int_\R\abs{\partial_3\bar w'}\le Ca^{3/2}E$ and, for the normalized representative,
$\sup\abs{\bar w}\le Ca^{3/2}E$.
\end{lemma}

\begin{proof}
For $\gamma\in C_c^\infty(\R)$, let $\psi'=\gamma$ and $\varphi=\psi(x_3)e_\alpha$. This field is
divergence free and $\nabla\varphi=\gamma(x_3)e_\alpha\otimes e_3\in L^2$, so that $\varphi\in\Hs$ and
$\abs{e\varphi}^2=\frac12\gamma^2$. Since $w\perp W_i\ni P_i\varphi$, we get from Lemma~\ref{pr:lem:32} that
\[
(2\pi)^2\Big|\int_\R\partial_3\bar w_\alpha\,\gamma\Big|=\abs{(w,\varphi)}=\abs{(w,Q_i\varphi)}\le\norm w\norm{Q_i\varphi}
\le CE\,\norm{e\varphi}_{L^2(B_i)}=CE\Big(\tfrac12\int_\R A_i\gamma^2\Big)^{1/2}.
\]
By duality in $L^2(A_i\dd s)$, this implies $\partial_3\bar w_\alpha=A_i\nu$ with $\int A_i\nu^2\le CE^2$, and the Cauchy--Schwarz inequality then gives
$\int\abs{\partial_3\bar w'}\le(\int A_i)^{1/2}(\int A_i\nu^2)^{1/2}=\abs{B_i}^{1/2}CE$. Recall that $\bar w_3=0$. Outside the slab, $\bar w'$
is constant, with values $c_\pm$ satisfying $c_++c_-=0$ and
$\abs{c_+-c_-}\le\int\abs{\partial_3\bar w'}$, and thus $\abs{\bar w'}\le\frac32\int\abs{\partial_3\bar w'}$.
\end{proof}

\begin{lemma}[{periodic version of \cite[Lemma 4.4]{Hofer21}}]\label{pr:lem:44}
Let $w\in W_i^\perp$ be normalized, $E=\norm{ew}_{L^2(B_i)}$, and $d=\abs{x-X_i}_{\rm per}$.
\begin{enumerate}
\item If $d\ge2a$, then $\abs{w(x)-\bar w(x_3)}\le Ca^{3/2}Ed^{-2}$, hence
$\abs{w(x)}\le Ca^{3/2}E(d^{-2}+1)$.
\item If $d\ge5a$, then $\abs{\nabla w(x)}\le Ca^{3/2}E\min(d,1)^{-3}$.
\end{enumerate}
\end{lemma}

\begin{proof}
For (1), let $\Gamma_\varepsilon$ be as in Lemma~\ref{pr:lem:rep}, with $\varepsilon<d-a$; then $\Gamma_\varepsilon$ is Lipschitz on
$\overline{B_i}$ (it is smooth, except across the plane $\{y_3=x_3\}$ when the column is horizontal, and we only
use $\norm{e\Gamma_\varepsilon}_{L^\infty(B_i)}$). We set $\Xi=\mathrm{Ext}(\Gamma_\varepsilon|_{B_i}-R_{B_i}[\Gamma_\varepsilon])$. Then $\Gamma_\varepsilon-\Xi$ is rigid in $B_i$; it
lies in $W_i$ and is thus orthogonal to $w$. By Lemmas~\ref{pr:lem:ext} and~\ref{pr:lem:32},
\[
\abs{(w,\Gamma_\varepsilon)}=\abs{(w,\Xi)}\le CE\,\norm{e\Gamma_\varepsilon}_{L^2(B_i)}\le CE\,\abs{B_i}^{1/2}\sup_{y\in B_i}\abs{\nabla G^{\rm per}(y-x)}\le Ca^{3/2}Ed^{-2},
\]
where, in the last step, we used Lemma~\ref{pr:lem:G}(3) with $k=1$ and $\abs{y-x}_{\rm per}\ge d-a\ge d/2$. It remains to let $\varepsilon\to0$ and
to use Lemma~\ref{pr:lem:rep}, the bound on $\nabla G^{\rm per}$ being uniform in $\varepsilon$. The second
bound of (1) then follows from Lemma~\ref{pr:lem:zero}.

For (2), let $r=\min(d/4,1/4)$. Then $B_r(x)\subset\Omega\setminus\overline{B_i}$, and every $y\in B_r(x)$ satisfies
$\abs{y-X_i}_{\rm per}\ge3d/4\ge2a$. We apply Lemma~\ref{pr:lem:stokes} with $c=\bar w(x_3)$. Using~(1)
and Lemma~\ref{pr:lem:zero}, we have
\[
\abs{w(y)-c}\le\abs{w(y)-\bar w(y_3)}+\abs{\bar w(y_3)-\bar w(x_3)}\le Ca^{3/2}E(d^{-2}+1),
\]
and therefore $\abs{\nabla w(x)}\le Cr^{-1}a^{3/2}E(d^{-2}+1)\le Ca^{3/2}E\min(d,1)^{-3}$.
\end{proof}

\begin{remark}[Why the zero mode does not spoil the decay]
Taken alone, the zero mode $\bar w$ has a gradient of size up to $a^2\abs{ew}$
in the slab $\abs{x_3-(X_i)_3}<a$, which does not decay horizontally. This is why Lemma~\ref{pr:lem:44}(2) does not
estimate the nonzero and zero modes separately: the full field $w$ is a
Stokes solution near $x$, with small oscillation there, and only the total
variation of $\bar w$ enters, through the constant $c$. The
estimate thus keeps the dipole rate $d^{-3}$, and no slab interaction of
order $(a/h)^2$ appears.
\end{remark}

\begin{lemma}[{periodic version of \cite[Lemma 3.1]{Hofer21}}]\label{pr:lem:31}
Let $w\in W_i^\perp$ be normalized and $E=\norm{ew}_{L^2(B_i)}$. Then
$\abs{\avg_{\partial B_i}w}\le Ca^{3/2}E$.
\end{lemma}

\begin{proof}
Let $\tilde\Gamma=\avg_{x\in\partial B_i}G^{\rm per}(\cdot-x)e_\beta\dd S(x)$ be the single-layer field of a uniform
surface force on $\partial B_i$ with the zero mode removed, which lies in $\Hs$.
Averaging Lemma~\ref{pr:lem:rep} over $x\in\partial B_i$ (and mollifying the layer), we
get $(w,\tilde\Gamma)=8\pi\avg_{\partial B_i}(w_\beta-\bar w_\beta(x_3))\dd S$. For $y\in B_i$ and $x\in\partial B_i$, we
have $\abs{y-x}\le2a<1/4$, hence $\chi_3(y-x)=1$, and Lemma~\ref{pr:lem:G} gives
$G^{\rm per}=G+K$ there, where $K$ is Lipschitz and $\abs{\nabla K}\le C$. By Lemma~\ref{pr:lem:sphere}, the free part
$\avg_{\partial B_i}G(y-x)\dd S(x)=\frac4{3a}I$ is constant for $y\in B_i$. Hence $\tilde\Gamma=\mathrm{const}+k$ in $B_i$, with
$\abs{\nabla k}\le C$, and we obtain as in Lemma~\ref{pr:lem:44}(1) that
$\abs{(w,\tilde\Gamma)}\le CE\norm{ek}_{L^2(B_i)}\le Ca^{3/2}E$. The result follows since
$\abs{\bar w}\le Ca^{3/2}E$ by Lemma~\ref{pr:lem:zero}.
\end{proof}

\subsection{The reflection series and the RPY expansion}\label{pr:sec:sheet}

To measure the strain on the particles, we introduce, for $z\in\Hs$ with $ez\in L^2(\cup B_i)$,
\[
\mathcal N(z)=\max_i\abs{B_i}^{-1/2}\norm{ez}_{L^2(B_i)} .
\]

\begin{proposition}[Contraction]\label{pr:prop:contr}
Under (A1)--(A3), for all such $z$,
\[
\mathcal N\big((1-\mathsf L)z\big)\le\kappa\,\mathcal N(z),\qquad\kappa=C_*\Big(\frac ah\Big)^3 .
\]
\end{proposition}

\begin{proof}
In $B_j$, we have $eQ_jz=ez$, hence $e(1-\mathsf L)z=-\sum_{i\ne j}eQ_iz$. For $x\in B_j$ and $i\ne j$, we have
$\abs{x-X_i}_{\rm per}\ge\abs{X_i-X_j}_{\rm per}-a\ge\frac56\abs{X_i-X_j}_{\rm per}\ge5a$. We can then apply Lemma~\ref{pr:lem:44}(2)
to the normalized representative of $Q_iz$ (recall that gradients do not depend on
the representative), which gives
$\abs{B_j}^{-1/2}\norm{eQ_iz}_{L^2(B_j)}\le Ca^{3/2}\norm{ez}_{L^2(B_i)}\min(\abs{X_i-X_j}_{\rm per},1)^{-3}\le Ca^3\mathcal N(z)\min(\abs{X_{ij}}_{\rm per},1)^{-3}$.
Summing over the dyadic shells $h2^k\le\abs{X_{ij}}_{\rm per}<h2^{k+1}$, which
by (A2) contain at most $C_S4^{k+1}$ points, we obtain
$\sum_{i\ne j}\min(\abs{X_{ij}}_{\rm per},1)^{-3}\le C h^{-3}\sum_k2^{-k}+CN\le Ch^{-3}$.
\end{proof}

The rate $(a/h)^3$ is the sheet analogue of $\phi_0$ in \cite{Hofer21}. In three
dimensions, the sum $\sum_j\abs{X_{ij}}^{-3}$ diverges logarithmically, which is why \cite{Hofer21} needs
Calderón--Zygmund theory; on a sheet, it converges.

\begin{definition}[The mobility problem]\label{pr:def:mob}
Let $F_i\in\R$ and consider the vertical forces $F_ie_3$. For $\varphi\in\Hs$, let
$\langle f,\varphi\rangle=\sum_iF_i\,e_3\cdot\avg_{\partial B_i}\big(\varphi-\bar\varphi_3e_3\big)$. This quantity is well defined on the
quotient, and it is bounded by the trace inequality and Poincaré's inequality on
$\T^2\times(-H-1,H+1)$. The \emph{solution} is the normalized $v\in W$ such that
$(v,\varphi)=\langle f,\varphi\rangle$ for all $\varphi\in W$. It exists and is unique by the Riesz
theorem, and $v=Pu$, where $u\in\Hs$ solves $(u,\varphi)=\langle f,\varphi\rangle$ for all
$\varphi\in\Hs$. Physically, $v$ is the Stokes flow outside the spheres which is rigid
inside them, with force $F_ie_3$ and zero torque on $B_i$. The subtraction of $\bar\varphi_3$ accounts for
the uniform vertical force balanced by the pressure jump; cf.\
Proposition~\ref{prop:frame}. The particle velocity is
$V_i=\avg_{\partial B_i}v$, that is, the translation part of the rigid motion $v|_{B_i}$.
\end{definition}

By Lemma~\ref{pr:lem:rep}, we have $u=\sum_ju_j$, where
\[
u_j(x)=\frac1{8\pi}\avg_{y\in\partial B_j}G^{\rm per}(x-y)e_3F_j\dd S(y),\qquad\bar u=0 .
\]
Note that the column $G^{\rm per}e_3$ is the velocity of the forcing $8\pi e_3\sum_m\delta_{(2\pi m,0)}$ minus the
horizontally uniform sheet $8\pi(2\pi)^{-2}e_3\delta(w_3)$. This sheet is a pure gradient,
$\frac2\pi e_3\delta(w_3)=\nabla\big(\frac2\pi\mathbf 1_{\{w_3>0\}}\big)$, and can be absorbed
into the pressure. Then, $G^{\rm per}e_3$, with a suitably modified pressure, is a Stokes solution off $\Lambda$, and the
interior regularity argument of Lemma~\ref{pr:lem:interior} shows that it is biharmonic there. The mean value formula
$\avg_{\partial B_a(c)}\phi=\phi(c)+\frac{a^2}6\Delta\phi(c)$ for biharmonic $\phi$ (Lemma~\ref{pr:lem:pizzetti})
then gives, for
$x\notin B_j$,
\[
u_j(x)=\frac1{8\pi}\Big(1+\frac{a^2}6\Delta\Big)G^{\rm per}(x-X_j)e_3F_j .
\]

\begin{theorem}[Periodic RPY approximation]\label{pr:thm:rpy}
Assume (A1)--(A3), $\kappa\le\frac12$, and $F_i=F$ for all $i$ (identical
particles). Then $v_k=(1-\mathsf L)^ku\to v$ in $\Hs$, and
\[
V_i=\Big(\frac F{6\pi a}+c_K F\Big)e_3+\frac1{8\pi}\sum_{j\ne i}\Big(1+\frac{a^2}3\Delta\Big)G^{\rm per}(X_i-X_j)\,Fe_3+r_i,
\]
\[
\abs{r_i}\le C\,\abs F\,\frac{a^3}{h^4}\big(1+\log(1/h)\big)^2 .
\]
Here,
$c_K=\frac1{8\pi}\avg_{\partial B_i}\avg_{\partial B_i}K(x-y)e_3\cdot e_3\,\dd S\dd S$ (with $K=G^{\rm per}-G$ near $0$) is the
same for all $i$. In particular, for $F=-\bar\rho gh^2$, the error satisfies
$\abs{r_i}\le C\abs{\bar\rho}g\,a^3h^{-2}(1+\log(1/h))^2$.
\end{theorem}

\begin{remark}[The value of $c_K$]\label{pr:rem:cK}
Near $0$, the column $Ke_3$ is smooth and biharmonic (Lemma~\ref{pr:lem:G}), and the mean value
formula of Lemma~\ref{pr:lem:pizzetti}, applied in $x$ and in $y$, gives $c_K=\frac1{8\pi}K_{33}(0)+O(a^2)$. On the vertical axis,
we have $G_{33}(0,t)=2/\abs t$, and the partial Fourier series of $G^{\rm per}$ yields
\[
G^{\rm per}_{33}(0,t)=\frac1{2\pi}\sum_{\xi\in\Z^2\setminus\{0\}}e^{-\abs\xi\abs t}\Big(\frac1{\abs\xi}+\abs t\Big).
\]
It follows that $K_{33}(0)=\lim_{t\to0}\big(G^{\rm per}_{33}(0,t)-2/\abs t\big)=Z/(2\pi)$, where
$Z=4\zeta(\tfrac12)\beta(\tfrac12)=-3.90026\dots$ is the renormalized lattice sum $\sum'_{m\in\Z^2}\abs m^{-1}$, that is, the
constant $Z$ of Section~\ref{sec:lattice} (here $\zeta$ denotes the Riemann zeta function and $\beta$ the
Dirichlet beta function). Thus, with $\mu=1$ and period $2\pi$,
\[
c_K=\frac{Z}{16\pi^2}+O(a^2)\approx-0.02470+O(a^2).
\]
The script \texttt{verify\_cK.py} of the supplementary code evaluates the series and gives $G^{\rm per}_{33}(0,t)-2/t=-0.62002$,
$-0.62056$, $-0.62070$, $-0.62074$ for $t=0.2,0.1,0.05,0.025$, to be compared with $Z/(2\pi)=-0.62075$. The sign means that
the periodic images and the removed zero mode slightly reduce the self-settling speed. More precisely, an isolated sphere would
settle with $F/(6\pi a)$ and a sphere of the sheet with $F/(6\pi a)+c_KF$, where $c_KF>0$ for $F<0$.
\end{remark}

\begin{proof}
\emph{Convergence.} By Lemma~\ref{pr:lem:32}, we have
$\norm{v_k-v_{k+1}}=\norm{\mathsf L(1-\mathsf L)^ku}\le C\norm{e(1-\mathsf L)^ku}_{L^2(\cup B_i)}\le C(N\abs{B})^{1/2}\kappa^k\mathcal N(u)$. Therefore, $v_k$
converges in $\Hs$ to some $v_\infty$, with $\mathcal N(v_\infty)=\lim\mathcal N(v_k)=0$, that is,
$v_\infty\in W$. Since $u-v_\infty=\sum_k\mathsf L(1-\mathsf L)^ku$ lies in the closure of
$\sum_i\operatorname{ran}Q_i\subset W^\perp$, we have $v_\infty=Pu=v$.

\emph{Normalization.} Every term of the series ($u$ and each $Q_jz$) has $\partial_3\bar w'$ supported in
$\abs{x_3}\le H+a$. On this subspace, the constants $c_\pm=\pm\frac12\int\partial_3\bar w'$ at $x_3\to\pm\infty$ are
continuous in the norm of $\Hs$ (by the Cauchy--Schwarz inequality on the slab), and so are the averages over $\partial B_i$
(by the Poincaré inequality on the slab and the trace inequality). Normalizing each term is thus a linear
operation with this continuity, and the normalized series converges since $\sup\abs{\bar w}\le Ca^{3/2}E$
termwise by Lemma~\ref{pr:lem:zero}. We then obtain
\begin{equation}\label{pr:eq:Vexp}
V_i=\avg_{\partial B_i}u-\sum_{k\ge0}\sum_j\avg_{\partial B_i}Q_j(1-\mathsf L)^ku .
\end{equation}

\emph{The zeroth term.} For $j\ne i$, we have $\avg_{\partial B_i}u_j=\frac1{8\pi}(1+\frac{a^2}6\Delta)^2G^{\rm per}(X_{ij})e_3F_j$ by
Lemma~\ref{pr:lem:pizzetti} applied twice, and $(1+\frac{a^2}6\Delta)^2=1+\frac{a^2}3\Delta$ on
biharmonic functions. For $j=i$, we write $G^{\rm per}=G+K$ on
$\partial B_i-\partial B_i\subset B_{2a}$. The free part gives
$\frac1{8\pi}\cdot\frac4{3a}Fe_3=\frac F{6\pi a}e_3$ by Lemma~\ref{pr:lem:sphere} (the Stokes velocity of a sphere
under uniform traction), and the remaining part gives $c_KFe_3$ (its horizontal part vanishes; see the proof of
Corollary~\ref{pr:cor:unequal}).

\emph{Size of the strain.} On $B_i$, we have $\abs{eu_i}\le C\abs F$, since $K$ is smooth
for the column $e_3$. For $j\ne i$ and $x\in B_i$, Lemma~\ref{pr:lem:G}(3) with $k=1,3$ and
$\abs{X_{ij}}\ge6a$ yield
$\abs{\nabla u_j(x)}\le C\abs F\abs{X_{ij}}_{\rm per}^{-2}$. Using (A2) and summing over dyadic shells, we obtain
$\mathcal N(u)\le C\abs F\big(1+\sum_{j\ne i}\abs{X_{ij}}_{\rm per}^{-2}\big)\le C\abs Fh^{-2}(1+\log(1/h))$.

\emph{The reflection terms.} Let $z=(1-\mathsf L)^ku$. Then $\mathcal N(z)\le\kappa^k\mathcal N(u)$ and
$E_j=\norm{ez}_{L^2(B_j)}\le Ca^{3/2}\mathcal N(z)$. For $j=i$, Lemma~\ref{pr:lem:31} gives
$\abs{\avg_{\partial B_i}Q_iz}\le Ca^3\mathcal N(z)$. For $j\ne i$, we apply Lemma~\ref{pr:lem:44}(1) on
$\partial B_i$, where $\abs{x-X_j}_{\rm per}\ge5a$, and get
$\abs{\avg_{\partial B_i}Q_jz}\le Ca^3\mathcal N(z)(\abs{X_{ij}}_{\rm per}^{-2}+1)$. Summing over $j$ with the help of (A2),
we obtain $\sum_j\abs{\avg_{\partial B_i}Q_jz}\le Ca^3h^{-2}(1+\log(1/h))\mathcal N(z)$, and it remains to sum over $k$, using
$\kappa\le\frac12$:
\[
\abs{r_i}\le Ca^3h^{-2}(1+\log(1/h))\,\mathcal N(u)\le C\abs F\,a^3h^{-4}(1+\log(1/h))^2 .\qedhere
\]
\end{proof}

\begin{corollary}[Unequal vertical forces]\label{pr:cor:unequal}
Assume (A1)--(A3) and $\kappa\le\frac12$, and let $F_i\in\R$ be arbitrary, with
$\bar F=\max_i\abs{F_i}$. Then
\[
\begin{gathered}
V_i=\Big(\frac1{6\pi a}+c_K\Big)F_ie_3+\frac1{8\pi}\sum_{j\ne i}\Big(1+\frac{a^2}3\Delta\Big)G^{\rm per}(X_i-X_j)\,F_je_3+r_i,\\
\abs{r_i}\le C\,\bar F\,\frac{a^3}{h^4}\big(1+\log(1/h)\big)^2 ,
\end{gathered}
\]
with the same constant $c_K$, and $\abs{c_K}\le C$ for $a\le1/16$. In addition, $u$, $v$, $V$ and $r$ depend
linearly on $(F_j)$.
\end{corollary}

\begin{proof}
Definition~\ref{pr:def:mob} and the representation $u=\sum_ju_j$ allow for arbitrary
vertical forces. Since $f$, $u$, $v=Pu$ and every term $(1-\mathsf L)^ku$ are linear in $(F_j)$, so
are $V$, the RPY part and $r$. In the proof of Theorem~\ref{pr:thm:rpy}, the identity
$F_i=F$ is only used to write the self term as a common multiple of $F$. Here, the
zeroth term gives $(\frac1{6\pi a}+c_K)F_ie_3$ for $j=i$ and the stated sum for $j\ne i$. In
the estimate of the size of the strain, $\abs F$ has to be replaced by $\bar F$, and the rest of the proof is
unchanged. Next, $c_K$ is a translation invariant average of $K$ over $\partial B_i\times\partial B_i$,
and $\abs K\le C$ on $B_{2a}$ (Lemma~\ref{pr:lem:G}(1)). The self term is vertical: its horizontal
component is the average of $K_{\alpha3}(x-y)$ over $\partial B_i\times\partial B_i$, which vanishes because
$K_{\alpha3}$ is odd under $w_3\mapsto-w_3$ (as $G_{\alpha3}$ and $G^{\rm per}_{\alpha3}$ are) and the product of spheres is invariant under the
reflection $(x_3,y_3)\mapsto(2X_{i,3}-x_3,2X_{i,3}-y_3)$.
\end{proof}

\begin{remark}[Consequences]\label{pr:rem:shear}
\begin{enumerate}
\item The self term $F/(6\pi a)+c_KF$ is the same for all particles; it is a
uniform vertical drift, which can be removed by a Galilean change of frame.
This is why we use identical spheres in Section~\ref{sec:rigid}.
\item The Faxén part $\frac{a^2}{3}\Delta G^{\rm per}$ is of order $a^2/h$; it is treated in Section~\ref{fs:sec2}. The remainder is $O(a^3h^{-2}\log^2(1/h))$, which is $\ll h/\abs{\log h}$ as soon
as $a\ll h\abs{\log h}^{-1}$.
\item Both logarithms are artifacts of the crude bounds
$\sum_j\abs{X_{ij}}^{-2}\le Ch^{-2}\log(1/h)$. In the first one, the strain $eu$ on $B_i$ is, for
a smooth sheet, a discrete $\mathcal C_{-2}$ multiplier, which is bounded without a
logarithm by Lemma~\ref{lem:dcz}. In the second one, the
leading part of $\avg_{\partial B_i}Q_ju$ is the explicit simple dipole \cite[(4.2)]{Hofer21},
that is, an odd kernel of degree $-2$ with coefficients $\avg_{B_j}eu$ which vary
smoothly along the sheet. Both refinements require the configuration to be a
smooth perturbation of a lattice, as in the bootstrap of Theorem~\ref{thm:conv}; this is carried out in Section~\ref{fs:sec6}.
\item In $\Omega$, the stresslets of the particles produce a horizontal zero
mode which is constant above and below the sheet, with a jump $J$
satisfying $\abs J\le C\sum_ia^{3/2}\norm{ez}_{L^2(B_i)}\le CNa^3\mathcal N(z)$ (Lemma~\ref{pr:lem:zero}). With the normalization of
Definition~\ref{pr:def:frame}, the far fluid above and below then moves with velocity
$\pm J/2$; this is a physical shear of the fluid across a sheet of
particles under strain, and its effect on the particles is contained in
$r_i$ (Lemma~\ref{pr:lem:31} and the bound on $\bar w$).
\item The discrete $H^1$ bounds for $r_i$ needed in the bootstrap, i.e.\ the smooth dependence
of $r_i$ on the configuration, are proved in Section~\ref{fs:sec5}.
\end{enumerate}
\end{remark}

\subsection*{What is taken from \cite{Hofer21} and what is new}

Instead of citing them, we prove in Appendix~\ref{pr:app:classical} the
mean value formula for biharmonic functions, the interior gradient
estimate for the Stokes system and the velocity of a sphere under uniform
surface force. Besides the extension lemma, the other standard tools we use are Weyl's lemma, de Rham's theorem, the trace and Poincaré inequalities, and the Riesz representation theorem.
Since they are local, the extension lemma \cite[Lemma~3.6]{Hofer21}
(\cite[Lemma~4.6]{NS}) and the orthogonal-projection setup of
\cite[\S2.2]{Hofer21} are used verbatim.
We re-prove in $\Omega$ the following results: \cite[Lemma~3.2]{Hofer21} (Lemma~\ref{pr:lem:32}); \cite[Lemma~4.4]{Hofer21} (Lemma~\ref{pr:lem:44}), by a representation formula with the
zero-mode-free periodic Stokeslet together with an interior estimate, instead of the
$\R^3$ fundamental solution; \cite[Lemma~3.1]{Hofer21} (Lemma~\ref{pr:lem:31}), now with
an $O(a^{3/2}E)$ error instead of $0$; and \cite[Theorem~2.1]{Hofer21}
(Proposition~\ref{pr:prop:contr} and the convergence step in the proof of Theorem~\ref{pr:thm:rpy}).
The zero-mode analysis (Lemma~\ref{pr:lem:zero}), the horizontal
kink of $G^{\rm per}$ (Lemma~\ref{pr:lem:G}(2)), the sheet contraction
(Proposition~\ref{pr:prop:contr}) and the periodic RPY expansion with
remainder (Theorem~\ref{pr:thm:rpy}) are, to our knowledge, not in \cite{Hofer21}.
We do not use \cite[Theorem~2.5]{Hofer21} and \cite[Corollary~2.8]{Hofer21} (Corollary~2.7 in the arXiv version), since their norms are
infinite for a periodic sheet and Corollary~2.8 would lose $h^{-2/q}$.

\section{Derivation from rigid spheres}\label{sec:rigid}
We now replace the point forces of Section~\ref{sec:lattice} by rigid spheres of radius $a$ in Stokes flow, and use the reflection theory of Section~\ref{sec:reflections}.

\subsection{The particle system and the Faxén term}\label{fs:sec1}

\paragraph{The particle system.} We consider identical spheres of radius $a$
and excess mass $\bar\rho h^2$, at positions $X_i(t)$, $i\in(\Z/n\Z)^2$, $h=2\pi/n$, in
$\Omega=\T^2\times\R$, with $\mu=1$ and $c_g=g/(8\pi)$. Each sphere carries the force
$Fe_3$, $F=-\bar\rho gh^2$, so that $\frac1{8\pi}Fe_3=-c_g\bar\rho h^2e_3$. By Theorem~\ref{pr:thm:rpy}, the centers satisfy, in the frame
moving with the uniform drift $\big(\frac F{6\pi a}+c_KF\big)e_3$,
\begin{equation}\label{fs:eq:ode}
\dot X_i=-c_g\bar\rho h^2\sum_{j\ne i}G^{\rm per}(X_i-X_j)e_3-\frac{c_g\bar\rho a^2}3\,\Fx_i[X]+r_i[X],
\qquad
\Fx_i[X]=h^2\sum_{j\ne i}\Delta G^{\rm per}(X_i-X_j)e_3 ,
\end{equation}
where $\abs{r_i}\le C\bar\rho g\,a^3h^{-2}(1+\log(1/h))^2$, as long as (A1)--(A3) of Section~\ref{sec:reflections} hold and $\kappa\le\frac12$. The
first term is the point-force system of Section~\ref{sec:lattice} with constant label
density $\rho\equiv\bar\rho$, and we will refer to the second one as the \emph{Faxén term}. Recall that
$\Delta G(w)=2\abs w^{-3}I-6\abs w^{-5}w\otimes w$, since $G=2\abs w^{-1}I-\nabla\nabla\abs w$ and $\Delta\abs w=2\abs w^{-1}$. In
particular, $\Delta G((j,0))e_3=2\abs j^{-3}e_3$.

\begin{lemma}[The kernel]\label{fs:lem:kernel}
$\Delta G^{\rm per}e_3=\sum_m\chi_3\Delta G(\cdot-(2\pi m,0))e_3+\text{smooth}$, and for every $k\ge0$,
$\abs{\nabla^k\Delta G^{\rm per}(w)e_3}\le C_k\abs w_{\rm per}^{-3-k}$.
\end{lemma}

\begin{proof}
Apply $\Delta$ to Lemma~\ref{pr:lem:G}(1). The terms in which a derivative falls on
$\chi_3$ are supported in annuli where $G$ is smooth; near the
lattice, the bounds then follow from $\abs{\nabla^k\Delta G}\le C\abs w^{-3-k}$. Away from the lattice, the proof of Lemma~\ref{pr:lem:G}(3) provides the smoothness and the exponential decay of all the derivatives
of the column $e_3$ (since the column $e_3$ has no kink, there is no
restriction on $k$).
\end{proof}

\begin{lemma}[The Faxén sum on a smooth sheet]\label{fs:lem:faxsum}
Let $Y$ be admissible in the sense of Section~\ref{sec:lattice}, with $\Phi(\alpha,\zeta)=Y(\alpha)-Y(\alpha-\zeta)$, and let
\[
S^\Delta_h(\alpha)=h^2\sum_{j\ne0}\Delta G^{\rm per}\big(\Phi(\alpha,hj)\big)e_3 .
\]
\begin{enumerate}
\item $\sup_\alpha\abs{S^\Delta_h}+\sup_\alpha\abs{\nabla_\alpha S^\Delta_h}\le Ch^{-1}$.
\item $S^\Delta_h(\alpha)=h^{-1}Z_\Delta(\nabla Y(\alpha))+R^\Delta_h(\alpha)$ with $\sup\abs{R^\Delta_h}+\sup\abs{\nabla_\alpha R^\Delta_h}\le C$, where
\[
Z_\Delta(A)=\sum_{j\in\Z^2\setminus\{0\}}\Delta G(Aj)\,e_3
\]
is an absolutely convergent lattice sum, smooth in $A$ on
$\{A\in\R^{3\times2}:\abs{A\theta}\ge c_Y\ \forall\theta\in\mathbb S^1\}$. For a flat sheet,
$Z_\Delta=2\sum_{j\ne0}\abs j^{-3}e_3=8\zeta(\tfrac32)\beta(\tfrac32)\,e_3\approx18.067\,e_3$.
\end{enumerate}
The constants depend only on the admissibility constants.
\end{lemma}

\begin{proof}
(1) The index $j$ runs over $(\Z/n\Z)^2$ with the representative
$\abs{j_k}\le n/2$, and $\abs{hj}\le\pi\sqrt2$. For $m\in\Z^2$, we have
$\Phi(\alpha,hj)-(2\pi m,0)=Y(\alpha)-Y(\alpha-hj-2\pi m)$, and admissibility then yields
$\abs{\Phi(\alpha,hj)}_{\rm per}\ge c_Y\min_m\abs{hj+2\pi m}=c_Y\abs{hj}$, while
$\abs{\nabla_\alpha\Phi(\alpha,\zeta)}=\abs{\nabla Y(\alpha)-\nabla Y(\alpha-\zeta)}\le C\abs\zeta$. We then deduce from Lemma~\ref{fs:lem:kernel} that
\[
\abs{\Delta G^{\rm per}(\Phi(\alpha,hj))}\le C\abs{hj}^{-3},\qquad\abs{\nabla_\alpha[\Delta G^{\rm per}(\Phi(\alpha,hj))]}\le C\abs{hj}^{-4}\abs{hj},
\]
and it remains to note that $h^2\sum_{j\ne0}\abs{hj}^{-3}=h^{-1}\sum_{j\ne0}\abs j^{-3}$.

(2) As in Lemma~\ref{lem:kerdec}, with $\Delta G$ in place of $G$ (Lemma~\ref{fs:lem:kernel}), we can write
\[
\Delta G^{\rm per}(\Phi(\alpha,\zeta))e_3=\chi(\zeta)\Delta G(\Phi(\alpha,\zeta))e_3+f^\sharp(\alpha,\zeta),
\]
with $f^\sharp$ smooth on $\T^2\times\T^2$.
The contribution $h^2\sum_{j\ne0}f^\sharp(\alpha,hj)$ of the smooth part is bounded together with its $\alpha$-derivative. For the
main part, we apply Lemma~\ref{lem:polar} with $K=\Delta Ge_3$ (degree $d=-3$, even, $p=0$) and
$N=3$, which gives, for $\zeta=s\theta$ and $s>0$,
\[
\Delta G(\Phi(\alpha,\zeta))e_3=s^{-3}H_0(\alpha,\theta)+s^{-2}H_1(\alpha,\theta)+s^{-1}H_2(\alpha,\theta)+H^{(3)}(\alpha,s,\theta),
\]
where $H_0(\alpha,\theta)=\Delta G(\nabla Y(\alpha)\theta)e_3$, $H_1(\alpha,\cdot)$ is odd, and all the functions are smooth, with
bounds uniform in $\alpha$ which also hold for their $\alpha$-derivatives. We treat the four terms
separately.
\begin{itemize}
\item By homogeneity, the contribution of $s^{-3}H_0$ is
\[
h^2\sum_{j\ne0}\chi(hj)\Delta G(\nabla Y(\alpha)hj)e_3=h^{-1}Z_\Delta(\nabla Y(\alpha))-h^{-1}\sum_{j\ne0}\big(1-\chi(hj)\big)\Delta G(\nabla Y(\alpha)j)e_3 .
\]
The
last sum runs over $\abs j\ge r_1/h$ and is bounded by $C\sum_{\abs j\ge r_1/h}\abs j^{-3}\le Ch$; its
contribution is therefore $O(1)$, and the same holds after differentiation in $\alpha$.
\item Since the term $s^{-2}H_1$ is odd and homogeneous and since $\chi$ is radial, its sum
over the symmetric punctured lattice vanishes identically.
\item $\big|h^2\sum_{j\ne0}\chi(hj)\abs{hj}^{-1}H_2\big|\le Ch^2\sum_{0<\abs j\le n}\abs{hj}^{-1}\le C$.
\item $\big|h^2\sum_{j\ne0}\chi(hj)H^{(3)}\big|\le C(2\pi)^2\sup\abs{H^{(3)}}$.
\end{itemize}
The same bounds hold for the $\alpha$-derivatives. The function $Z_\Delta$ is
smooth, since $\abs{\nabla_A^k[\Delta G(Aj)]}\le C_k\abs j^{-3}$ on the stated set, and the flat value is obtained from
$\Delta G((j,0))e_3=2\abs j^{-3}e_3$ together with the Epstein zeta function
$\sum_{j\ne0}\abs j^{-2s}=4\zeta(s)\beta(s)$ at $s=\frac32$.
\end{proof}

\begin{remark}[Numerical check]
The script \texttt{verify\_faxen.py} evaluates $S^\Delta_h$ on the graph
sheet $\eta=0.5e^{-(x_1^2+2x_2^2)}$ in $\R^2$, using the free kernel and a truncation radius of
$12$. At two points with slopes $\abs{\nabla\eta}\approx0.5$, the quantity
$\abs{hS^\Delta_h-Z_\Delta(\nabla\eta)}/h$ equals $12.7$, $13.1$, $13.3$, $13.4$ and $11.8$, $12.0$, $12.2$, $12.2$
for $h=0.2,0.1,0.05,0.025$, which is consistent with $S^\Delta_h=h^{-1}Z_\Delta+O(1)$, as predicted by Lemma~\ref{fs:lem:faxsum}(2).
The computed flat value is $18.060$, and the difference with
$18.067$ comes from the truncation of the lattice sum at $\abs{j_k}\le1500$.
\end{remark}

\begin{lemma}[The Faxén term along perturbations]\label{fs:lem:faxlip}
Let $Y$ be admissible, $X_i=Y(\alpha_i)+e_i$, and $\norm{D_he}_{\ell^\infty}\le c_Y/8$. Then
\[
\norm{\Fx[X]-\Fx[Y(\alpha_\cdot)]}_{\ell^2_h}\le Ch^{-1}\norm{D_he}_{\ell^2_h},\qquad
\norm{D_h\big(\Fx[X]-\Fx[Y(\alpha_\cdot)]\big)}_{\ell^2_h}\le Ch^{-2}\norm{D_he}_{\ell^2_h}.
\]
\end{lemma}

\begin{proof}
We follow the proof of Lemma~\ref{lem:quad}, with the notation
$w_{i,l}=e_i-e_{i-l}$ and $\Phi_l=Y(\alpha)-Y(\alpha-hl)$. The path bound established there gives
$\abs{w_{i,l}}\le h\sum_q\abs{(D_he)_{i-\pi_q(l)}}\le\frac{\sqrt2}8c_Y\abs{hl}$, so that the segment from $\Phi_l$ to $\Phi_l+w_{i,l}$
stays at distance $\ge\frac{c_Y}2\abs{hl}$ from the lattice. Lemma~\ref{fs:lem:kernel} then yields
$\abs{\Delta G^{\rm per}(\Phi_l+w)-\Delta G^{\rm per}(\Phi_l)}\le C\abs w\abs{hl}^{-4}$, and consequently
\[
\abs{\Fx_i[X]-\Fx_i[Y]}\le C\sum_{l\ne0}h^2\abs{hl}^{-4}\,h\sum_{q=1}^{\abs l_1}\abs{(D_he)_{i-\pi_q(l)}} .
\]
By Minkowski's inequality and translation invariance, the $\ell^2_h$ norm of the right-hand side is bounded
by
\[
C\norm{D_he}_{\ell^2_h}\,h^{-1}\sum_{l\ne0}\abs l^{-4}\abs l_1\le Ch^{-1}\norm{D_he}_{\ell^2_h}.
\]

For the discrete derivative, we write
\[
\Fx_i[X]-\Fx_i[Y]=h^2\sum_l\mathcal G(\alpha_i,l;w_{i,l}),
\]
with
$\mathcal G(\alpha,l;w)=\Delta G^{\rm per}(\Phi_l+w)e_3-\Delta G^{\rm per}(\Phi_l)e_3$, and we split
$hD_h^k$ as in Lemma~\ref{lem:quad}.
\begin{itemize}
\item In the first group, the increment is in $\alpha$. As
$\abs{\partial_\alpha\Phi_l}\le C\abs{hl}$, we have $\abs{\partial_\alpha\mathcal G}\le C\abs w\abs{hl}^{-4}$, and this group is
bounded by $h$ times the previous bound.
\item In the second group, the increment is in $w$, with
$w_{i+k,l}-w_{i,l}=h\big((D_h^ke)_i-(D_h^ke)_{i-l}\big)$ and $\abs{\partial_w\mathcal G}\le C\abs{hl}^{-4}$. After division
by $h$, this group is bounded by $C\sum_lh^2\abs{hl}^{-4}\big(\abs{(D_he)_i}+\abs{(D_he)_{i-l}}\big)$, whose $\ell^2_h$ norm is at
most $Ch^{-2}\sum_{l\ne0}\abs l^{-4}\norm{D_he}_{\ell^2_h}$.\qedhere
\end{itemize}
\end{proof}

\subsection{The Faxén term in the error equation}\label{fs:sec2}

Let $Y$ be the Lagrangian sheet with uniform labels of Lemma~\ref{fs:lem:uniformlabels}, $\rho\equiv\bar\rho$, let
$Y_h$ be the comparison trajectory, and let $e_i=X_i-Y_h(\alpha_i)$. Compared to the error equation
of Theorem~\ref{thm:conv}, the Faxén term adds
\[
-\frac{c_g\bar\rho a^2}3\Big(\Fx[Y_h(\alpha_\cdot)]+\big(\Fx[X]-\Fx[Y_h(\alpha_\cdot)]\big)\Big).
\]
The first part has to be treated as a residual, and the second one as a perturbation of the linear
operator.

\begin{proposition}[Size of the Faxén term]\label{fs:prop:fallback}
Let $Y_h$ be an admissible comparison sheet. Then $\norm{\Fx[Y_h(\alpha_\cdot)]}_{H^1_h}\le Ch^{-1}$, and the Faxén term at
the comparison sheet is bounded by $Ca^2h^{-1}$ in $H^1_h$. Along perturbations
$X=Y_h(\alpha_\cdot)+e$ with $\norm{D_he}_\infty\le c_Y/8$,
\[
\frac{c_g\bar\rho a^2}3\norm{\Fx[X]-\Fx[Y_h]}_{H^1_h}\le C\big(a^2h^{-1}+a^2h^{-2}\big)\norm e_{H^1_h}\le C(a/h)^2\norm e_{H^1_h}.
\]
\end{proposition}

\begin{proof}
By Lemma~\ref{fs:lem:faxsum}(1) applied to $Y_h$ (admissible for $h$ small),
$\abs{\Fx_i[Y_h]}=\abs{S^\Delta_h(\alpha_i)}\le Ch^{-1}$, and the mean value theorem gives $\abs{(D_h\Fx[Y_h])_i}\le\sup\abs{\nabla_\alpha S^\Delta_h}\le Ch^{-1}$.
As the lattice has $(2\pi/h)^2$ points and
$\norm\cdot_{\ell^2_h}\le2\pi\sup\abs\cdot$, we obtain $\norm{\tau^{\rm F}}_{H^1_h}\le Ca^2h^{-1}$ for the Faxén part $\tau^{\rm F}=-c_g\bar\rho\frac{a^2}3\Fx[Y_h]$ of the residual. The estimate on the perturbation is
Lemma~\ref{fs:lem:faxlip} multiplied by $c_g\bar\rho a^2/3$.
\end{proof}

\begin{proposition}[The second correction field]\label{fs:prop:W2}
Let $W_2$ solve the linear equation
\begin{equation}\label{fs:eq:W2}
\begin{aligned}
\partial_tW_2(\alpha)={}&-c_g\bar\rho\int\nabla G^{\rm per}\big(Y(\alpha)-Y(\beta)\big)\big(W_2(\alpha)-W_2(\beta)\big)e_3\dd\beta\\
&-\frac{c_g\bar\rho}3Z_\Delta\big(\nabla Y(\alpha)\big),\qquad W_2(0)=0 .
\end{aligned}
\end{equation}
By Lemma~\ref{lem:Wwp}, it has a unique solution, smooth in $\alpha$ and $C^1$ in $t$
(the operator is the same and the forcing is smooth by Lemma~\ref{fs:lem:faxsum}). Let
$Y_h=Y+hW+\frac{a^2}hW_2$, and assume $a\le\delta_0h$. Then the total residual of the
point-force part and the Faxén part, evaluated on $Y_h$, is
$O(h^2+a^2)$ in $H^1_h$. In particular, it is $\ll h/\abs{\log h}$.
\end{proposition}

\begin{proof}
Let us write $\bar h=h+a^2/h\le2h$, and note that the admissibility constants of $Y_h$ are those of $Y$
up to $O(\bar h)$.

\emph{Point-force part.} By Proposition~\ref{prop:consist} applied to $Y_h$, the lattice
velocity at $Y_h(\alpha_i)$ is
$-c_g\big(I[Y_h]+h\bar\rho Z(\nabla Y_h)\big)(\alpha_i)+O(h^2)$, where the error is $O(h^2)$ for the discrete derivatives as well.
Expanding as in the proof of Theorem~\ref{thm:conv}, we have
\[
I[Y_h]=I[Y]+\partial_YI[Y]\Big(hW+\frac{a^2}hW_2\Big)+O(\bar h^2),\qquad Z(\nabla Y_h)=Z(\nabla Y)+O(\bar h).
\]

\emph{Faxén part.} By Lemma~\ref{fs:lem:faxsum}(2),
$-\frac{c_g\bar\rho a^2}3\Fx[Y_h]=-\frac{c_g\bar\rho a^2}{3h}Z_\Delta(\nabla Y)+O\big(\frac{a^2}h\bar h+a^2\big)$, and the same bounds hold for
$\nabla_\alpha$.

\emph{Cancellation.} By \eqref{eq:lagsheet} (with $G^{\rm per}$), \eqref{eq:Wcorr} and \eqref{fs:eq:W2}, the terms of order
$1$, $h$ and $a^2/h$ cancel against $\partial_tY_h$. The remaining terms are
$O(h^2+\bar h^2+\frac{a^2}h\bar h+a^2)=O(h^2+a^2)$ in $C^1$ in $\alpha$, and then in $H^1_h$ by the mean value
theorem.
\end{proof}

\begin{remark}[Physical meaning]
For a flat sheet, the Faxén term is the uniform velocity
$-\frac{c_g\bar\rho a^2}{3h}\cdot18.067\,e_3$, which speeds up the settling and can be removed by a
Galilean change of frame. On a curved sheet,
$Z_\Delta(\nabla Y)$ depends on the local tilt, and the Faxén term is a differential
settling; its size relative to the lattice correction
$h\bar\rho Z(\nabla Y)$ of Section~\ref{sec:lattice} is $(a/h)^2$.
\end{remark}

\subsection{Initial data and the particle dynamics}\label{fs:sec3}

\begin{lemma}[A Moser map on $\T^2$]\label{fs:lem:moser}
Let $m^0\in C^\infty(\T^2)$, $m^0>0$, and $\bar\rho=(2\pi)^{-2}\int_{\T^2}m^0$. There is a smooth diffeomorphism
$X_0$ of $\R^2$ with $X_0(\alpha+2\pi k)=X_0(\alpha)+2\pi k$ and
\[
m^0\big(X_0(\alpha)\big)\det\nabla X_0(\alpha)=\bar\rho .
\]
\end{lemma}

\begin{proof}
We use Moser's method. Let $\varrho_s=(1-s)\bar\rho+sm^0$, $s\in[0,1]$; then $\varrho_s\ge\min(\bar\rho,\min m^0)>0$.
Let $\psi$ be the periodic solution of $\Delta\psi=\bar\rho-m^0$, which exists since the right-hand
side has zero mean, and set $u_s=\nabla\psi/\varrho_s$. Then $\partial_s\varrho_s+\operatorname{div}(\varrho_su_s)=(m^0-\bar\rho)+\Delta\psi=0$.
Consider the flow $\Upsilon_s$ of the smooth periodic field $u_s$, with $\Upsilon_0=\mathrm{id}$. By the
Liouville formula, $\partial_s\big(\varrho_s(\Upsilon_s)\det\nabla\Upsilon_s\big)=\big(\partial_s\varrho_s+u_s\cdot\nabla \varrho_s+\varrho_s\operatorname{div}u_s\big)(\Upsilon_s)\det\nabla\Upsilon_s=0$.
Consequently, $\varrho_s(\Upsilon_s)\det\nabla\Upsilon_s=\varrho_0=\bar\rho$, and $X_0=\Upsilon_1$ has the claimed property. This map commutes
with the translations by $2\pi\Z^2$ since $u_s$ is periodic.
\end{proof}

\begin{lemma}[The Lagrangian sheet with uniform labels]\label{fs:lem:uniformlabels}
Let $\eta_0,m^0\in C^\infty(\T^2)$ with $m^0>0$. Let $(\eta,m)$ be the solution of \eqref{eq:sys} on $[0,T]$, $T<T^*$, which is smooth by Lemma~\ref{lem:persist}. Let $X^E$ be the flow of
$v'$ with $X^E(0,x)=x$, and $X_0$ as in Lemma~\ref{fs:lem:moser}. Then
\[
Y(t,\alpha)=\Big(X^E\big(t,X_0(\alpha)\big),\ \eta\big(t,X^E(t,X_0(\alpha))\big)\Big)
\]
is smooth, admissible on $[0,T]$ with
$c_Y\ge\norm{\nabla X_0^{-1}}_\infty^{-1}\exp(-\int_0^T\norm{\nabla v'}_\infty)$, and solves \eqref{eq:lagsheet} (with
$G^{\rm per}$) with the constant label density $\rho\equiv\bar\rho$. Moreover $Y(t)_\#(\bar\rho\dd\alpha)=\mu_t$, the
mass distribution of the sheet, and $Y(0,\alpha)=(X_0(\alpha),\eta_0(X_0(\alpha)))$.
\end{lemma}

\begin{proof}
Let $\hat Y(t,x)=(X^E(t,x),\eta(t,X^E(t,x)))$ be the Lagrangian sheet of Proposition~\ref{prop:eullag}, with labels $x$ and density $m^0(x)$; then $Y(t,\alpha)=\hat Y(t,X_0(\alpha))$.
We perform the substitution $x'=X_0(\beta)$ in the integral of \eqref{eq:lagsheet} for $\hat Y$. Since
$m^0(x')\dd x'=m^0(X_0(\beta))\det\nabla X_0(\beta)\dd\beta=\bar\rho\dd\beta$, we obtain the equation for $Y$ with
density $\bar\rho$. Admissibility follows from that of $\hat Y$ (Proposition~\ref{prop:eullag}(4))
and $\abs{X_0(\alpha)-X_0(\beta)}\ge\norm{\nabla X_0^{-1}}_\infty^{-1}\abs{\alpha-\beta}$. The push-forward identity is obtained by composing
Proposition~\ref{prop:eullag}(2) with the same change of variables.
\end{proof}

\begin{lemma}[Configurations near the sheet satisfy (A1)--(A3) of {Section~\ref{sec:reflections}}]\label{fs:lem:A123}
Let $Y$ be admissible with $\abs{Y_3}\le H_0$, and let $X_i=Y(\alpha_i)+e_i$ with
$\norm{D_he}_\infty\le c_Y/8$ and $\norm e_\infty\le1$. Then for $i\ne j$, with $l$ the minimal
representative of $i-j$,
\[
\abs{X_i-X_j}_{\rm per}\ge\tfrac{c_Y}2\abs{hl}.
\]
In particular, (A2) of Section~\ref{sec:reflections} holds with $h_A=c_Yh/2$ and $C_S$ absolute, (A3) holds
with $H=H_0+1$, and (A1) holds if $a\le c_Yh/12$.
\end{lemma}

\begin{proof}
For $m\in\Z^2$, we have
$X_i-X_j-(2\pi m,0)=Y(\alpha_i)-Y(\alpha_j+2\pi m)+e_i-e_j$. Admissibility gives
$\abs{Y(\alpha_i)-Y(\alpha_j+2\pi m)}\ge c_Y\abs{\alpha_i-\alpha_j-2\pi m}\ge c_Y\abs{hl}$, while summing $D_he$ along a monotone
lattice path gives $\abs{e_i-e_j}\le h\abs l_1\norm{D_he}_\infty\le\frac{\sqrt2}8c_Y\abs{hl}$. The counting
condition then follows from $\#\{l:\abs{hl}\le2r/c_Y\}\le C(r/h_A)^2$ for $r\ge h_A$. For (A3) and (A1), note that
$\abs{(X_i)_3}\le H_0+\norm e_\infty$, and $\frac{c_Y}2h\ge6a$ if $a\le c_Yh/12$.
\end{proof}

\begin{lemma}[Well-posedness of the rigid-sphere dynamics]\label{fs:lem:ode}
On the open set $\mathcal O_a$ of configurations with $\abs{X_i-X_j}_{\rm per}>4a$ for $i\ne j$, the
particle velocities $X\mapsto V[X]$ of Definition~\ref{pr:def:mob} are smooth, and
the system $\dot X_i=V_i[X]$ has a unique $C^1$ solution as long as it stays in a
compact subset of $\mathcal O_a$.
\end{lemma}

\begin{proof}
We fix the representatives of $\Hs$ by requiring zero mean over the slab
$D=\T^2\times(H+2,H+3)$, which lies far from all the particles. This identifies $\Hs$
with a closed subspace of $H^1_{\rm loc}$, which is a Hilbert space for the inner product
$(\cdot,\cdot)$.

Let us fix $X\in\mathcal O_a$ and $\psi\in C_c^\infty(B_{2a})$ with $\psi=1$ on $B_{a}$ and
$\abs{\nabla\psi}\le2/a$. For $Y$ with $\abs{Y_i-X_i}<a/4$, we define
$T_Y(x)=x+\sum_i\psi(x-X_i)(Y_i-X_i)$. As the balls $B_{2a}(X_i)$ are disjoint, $T_Y$ is a smooth
diffeomorphism of $\Omega$ which is equal to the identity near $D$ and to the translation by
$Y_i-X_i$ on $B_a(X_i)$. It depends affinely on $Y$. Let
$\mathcal P_Y\varphi=\big(J^{-1}\nabla T_Y\,\varphi\big)\circ T_Y^{-1}$, with $J=\det\nabla T_Y$, be the Piola transform. It maps
divergence-free fields to divergence-free fields and preserves the normalization
on $D$. It also maps fields that are rigid on $B_a(X_i)$ to fields rigid on
$B_a(Y_i)$, since $\nabla T_Y=I$ and $T_Y$ is a translation there, and it preserves the
flux through horizontal planes. Thus $\mathcal P_Y:W_X\to W_Y$ is an isomorphism, and
the functional of Definition~\ref{pr:def:mob} satisfies $\langle f_Y,\mathcal P_Y\varphi\rangle=\langle f_X,\varphi\rangle$.

We deduce that the solution $v_Y\in W_Y$ is equal to $\mathcal P_Yv$, where $v\in W_X$ solves
$b_Y(v,\varphi)=\langle f_X,\varphi\rangle$ for all $\varphi\in W_X$, with $b_Y(v,\varphi)=(\mathcal P_Yv,\mathcal P_Y\varphi)$.
After the change of variables $x=T_Y(z)$, the coefficients of $b_Y$ are
polynomials in the first and second derivatives of $T_Y$, divided by powers
of $J$, and $Y\mapsto b_Y$ is smooth with values in the bounded bilinear forms on $W_X$.
As $b_X=(\cdot,\cdot)$ is coercive, $b_Y$ is coercive for $Y$ close to $X$, and
the Lax--Milgram theorem implies that $v=v(Y)$ is smooth in $Y$, as a map into $W_X$.

\emph{Frame normalization.} The velocities of Definition~\ref{pr:def:mob} are defined with the normalized
representative of Definition~\ref{pr:def:frame}, and not with the one of zero mean on $D$. These two representatives
differ by a constant vector $c(v_Y)$, where $v_Y=\mathcal P_Yv(Y)$, whose components are
$\bar v_{Y,3}$ and $\frac12(\bar v_Y'(H+2)+\bar v_Y'(-H-2))$, the horizontal means on the planes $x_3=\pm(H+2)$. These planes
lie outside the support of $T_Y-\mathrm{id}$. Hence $v_Y=v(Y)$ on them, and $c(v_Y)=c(v(Y))$ is a continuous linear
functional (a trace) of $v(Y)\in W_X\subset H^1_{\rm loc}$. It follows that
\[
V_i[Y]=\avg_{\partial B_a(Y_i)}\mathcal P_Yv(Y)-c(v(Y))=\avg_{\partial B_a(X_i)}v(Y)-c(v(Y))
\]
is smooth in $Y$ for $\abs{Y_i-X_i}<a/4$.

\emph{Conclusion.} Since $X\in\mathcal O_a$ is arbitrary, $V$ is smooth on $\mathcal O_a$, and in particular locally Lipschitz
(the slab $D$, and $H$, may depend on $X$, but the normalized velocities do not
depend on this choice). The Picard--Lindelöf theorem and the standard continuation
argument then give a unique $C^1$ solution as long as it stays in a compact subset of $\mathcal O_a$.
\end{proof}

\subsection{The error equation and the bootstrap}\label{fs:sec:boot}\label{fs:sec4}

\paragraph{Standing assumptions (H).} Let $\eta_0,m^0\in C^\infty(\T^2)$ with $m^0>0$, let $(\eta,m)$ be the
solution of \eqref{eq:sys} on its maximal interval $[0,T^*)$, and fix $T<T^*$. As the system and the particle dynamics are invariant under $\eta\mapsto\eta+c$ (with all
particles shifted by $ce_3$), we can assume that $\eta_0$ has zero mean, as in Theorem~\ref{thm:lwp}. Let $X_0$, $\bar\rho$ and $Y$ be
as in Lemmas~\ref{fs:lem:moser} and~\ref{fs:lem:uniformlabels}, and let $W$ be the solution of \eqref{eq:Wcorr} with
$\rho\equiv\bar\rho$. Consider $n^2$ identical rigid spheres, $h=2\pi/n$, of radius $a$ and excess mass
$\bar\rho h^2$, settling under gravity in $\T^2\times\R$ (Stokes flow, Definition~\ref{pr:def:mob}), with
initial centers
\[
X_i(0)=Y(0,\alpha_i)=\big(X_0(\alpha_i),\eta_0(X_0(\alpha_i))\big).
\]
Let $V_d=\frac F{6\pi a}+c_KF$, $F=-\bar\rho gh^2$, be the uniform drift of Theorem~\ref{pr:thm:rpy}, and let $\mu_t$
be the mass distribution of the sheet, $\int\varphi\dd\mu_t=\int\varphi(x,\eta(t,x))m(t,x)\dd x$. We write $L=1+\log(1/h)$.

\paragraph{Comparison sheet and error.} Let $Y_h=Y+hW+\mathcal Z$ with $\mathcal Z\in C^1([0,T];C^{k_*})$, $\mathcal Z(0)=0$,
$\sup_t\norm{\mathcal Z}_{C^{k_*}}\le h^{1/2}$, which is admissible for $h$ small. Set $e_i=X_i-V_dte_3-Y_h(\alpha_i)$, so that
$e(0)=0$. The \emph{bootstrap set} is the set of times at which
\begin{equation}\label{fs:eq:boot}
\norm{D_he}_\infty\le\theta:=\min\big(c_Y/8,(C_qL)^{-1}\big),\qquad\norm e_\infty\le c_Yh/16 ,
\end{equation}
where $C_q\ge1$ is the constant of Lemma~\ref{lem:quad}. Here and below, $c_Y$ denotes a common lower bound for
the admissibility constants of $Y$ and $Y_h$. Since $\norm{Y_h-Y}_{C^1}\le Ch^{1/2}$, one can take $c_Y/2$ of the constant of $Y$ for $h$
small. The quadratic bound of Lemma~\ref{lem:quad} reads
\[
\norm{\mathcal Q_h[e]}_{H^1_h}\le C_qL\norm{D_he}_\infty\norm e_{H^1_h}.
\]

\begin{lemma}[The error equation]\label{fs:lem:erreq}
Assume (H), $a\le c_Yh/28$ and $C_*(2a/(c_Yh))^3\le\frac12$. On an interval of the bootstrap set,
the spheres do not touch, the configuration satisfies (A1$'$) of
Section~\ref{fs:sec:rdep} and (A1)--(A3) of Section~\ref{sec:reflections} with $h_A=c_Yh/2$, and
\[
\dot e=\big(\mu e-T_h[\mathcal M]e\big)+\mathcal Q_h[e]-\frac{c_g\bar\rho a^2}3\big(\Fx[X]-\Fx[Y_h]\big)+\big(r[X]-r[Y_h]\big)-\tau,
\]
where the first two terms are the linear and quadratic parts of the point-force
system around $Y_h$, and
\[
\tau_i=\partial_tY_h(\alpha_i)-\Big(-c_g\bar\rho h^2\sum_{j\ne i}G^{\rm per}(Y_h(\alpha_i)-Y_h(\alpha_j))e_3-\frac{c_g\bar\rho a^2}3\Fx_i[Y_h]+r_i[Y_h]\Big)
\]
is the residual of the comparison sheet. Moreover
\[
\norm{\mu e-T_h[\mathcal M]e}_{H^1_h}+\norm{\mathcal Q_h[e]}_{H^1_h}+\frac{c_g\bar\rho a^2}3\norm{\Fx[X]-\Fx[Y_h]}_{H^1_h}\le C_0\norm e_{H^1_h},
\]
with $C_0$ depending only on the admissibility constants of $Y_h$.
\end{lemma}

\begin{proof}
By Lemma~\ref{fs:lem:A123} applied to $Y_h$, on the bootstrap set
$\abs{X_i-X_j}_{\rm per}\ge\frac{c_Y}2\abs{hl}\ge14a$ and (A1)--(A3) of Section~\ref{sec:reflections} hold with $h_A=c_Yh/2$, and
$\kappa=C_*(a/h_A)^3\le\frac12$ by assumption. The separation bound shows that the spheres do not touch; the dynamics is well posed
by Lemma~\ref{fs:lem:ode}, and Theorem~\ref{pr:thm:rpy} provides \eqref{fs:eq:ode}. The uniform drift
cancels since only the differences $X_i-X_j$ enter, and the equation is obtained by subtracting $\partial_tY_h$.
For the bounds, we use Lemmas~\ref{lem:dcz}--\ref{lem:dczD} for the linear part, Lemma~\ref{lem:quad}
and \eqref{fs:eq:boot} for the quadratic part, and Proposition~\ref{fs:prop:fallback} for the
Faxén difference.
\end{proof}

\begin{proposition}[Bootstrap]\label{fs:prop:boot}
Assume (H) and the conditions of Lemma~\ref{fs:lem:erreq}. Suppose that on every
interval of the bootstrap set
\[
\norm{r[X]-r[Y_h]}_{H^1_h}\le\Lambda\norm e_{H^1_h},\qquad\norm\tau_{H^1_h}\le\bar\tau ,
\]
for constants $\Lambda,\bar\tau\ge0$. Let $\mathcal E=T\bar\tau e^{(C_0+\Lambda)T}$. If
\begin{equation}\label{fs:eq:close}
C_qL\,\mathcal E/h\le\tfrac12\min(1,C_qLc_Y/8),\qquad C_sL^{1/2}\mathcal E\le c_Yh/32,
\end{equation}
with $C_s$ the constant of Lemma~\ref{lem:dsob}, then the bootstrap set is all of $[0,T]$. The
spheres do not touch on $[0,T]$, and
\[
\begin{gathered}
\max_i\abs{X_i(t)-V_dte_3-Y_h(t,\alpha_i)}\le C_sL^{1/2}\mathcal E,\\
W_1\Big(\sum_i\bar\rho h^2\delta_{X_i(t)-V_dte_3},\mu_t\Big)\le C\big(\norm{Y_h-Y}_\infty+L^{1/2}\mathcal E+h\big).
\end{gathered}
\]
\end{proposition}

\begin{proof}
On the bootstrap set, the separation is at least $14a$ (Lemma~\ref{fs:lem:A123}), and the configuration stays in a compact
subset of the admissible set and the solution of \eqref{fs:eq:ode} can be continued (Lemma~\ref{fs:lem:ode}).
Let $T_1\le T$ be maximal such that $[0,T_1]$ is included in the bootstrap set, and note that $T_1>0$ since $e(0)=0$. On
$[0,T_1]$, Lemma~\ref{fs:lem:erreq} gives $\frac{\dd}{\dd t}\norm e_{H^1_h}\le(C_0+\Lambda)\norm e_{H^1_h}+\bar\tau$, which implies $\norm e_{H^1_h}\le \mathcal E$.
By Lemma~\ref{lem:dsob}, $\norm{D_he}_\infty\le h^{-1}\norm e_{H^1_h}$ and $\norm e_\infty\le C_sL^{1/2}\norm e_{H^1_h}$. By
\eqref{fs:eq:close}, both inequalities in \eqref{fs:eq:boot} then hold at $T_1$ with constants halved,
and maximality gives $T_1=T$. For the measures, we couple $\bar\rho h^2\delta_{X_i-V_dte_3}$ with the restriction of $\bar\rho\dd\alpha$ to
the lattice cell of $\alpha_i$, pushed forward by $Y(t)$. As $Y(t)$ is Lipschitz and
$Y(t)_\#(\bar\rho\dd\alpha)=\mu_t$ (Lemma~\ref{fs:lem:uniformlabels}), we obtain $W_1\le C(\max_i\abs{X_i-V_dte_3-Y(\alpha_i)}+h)$.
\end{proof}

\begin{remark}[The crude regime]
Take $\mathcal Z=0$. In view of the crude bound $\norm r_{H^1_h}\le(2\pi+8\pi h^{-1})\max\abs{r_i}\le C\bar\rho g\,a^3h^{-3}L^2$ (from Theorem~\ref{pr:thm:rpy}) and Proposition~\ref{fs:prop:fallback}, one can move $r[X]$ and $r[Y_h]$ into the forcing, that is,
apply Proposition~\ref{fs:prop:boot} with $\Lambda=0$ and $\bar\tau=C(h^2+a^2/h+a^3h^{-3}L^2)$. Then
\eqref{fs:eq:close} holds for $a\le c_1h^{4/3}L^{-1}$ with a small $c_1(T)$. This argument already gives
convergence in this range, and it uses the reflection theory of
Section~\ref{sec:reflections} only through $\abs{r_i}$. The restriction on $a$ is removed in Sections~\ref{fs:sec:rdep} and~\ref{fs:sec:log}.
\end{remark}

\subsection{Regularity of the reflection remainder}\label{fs:sec:rdep}\label{fs:sec5}

The crude regime (remark after Proposition~\ref{fs:prop:boot}) only uses $\abs{r_i}$ and
estimates $D_hr$ by $2\abs r/h$. We now show that the dependence of $r$ on the configuration
avoids this loss. Two facts are used. First, neighboring particles see
almost the same configuration: shifting the labels by one lattice step is a
\emph{small strain} of the configuration, so that $\abs{r_{i+k}-r_i}=O(hR)$, where $R$
is the size of $r$. Second, $r$ is Lipschitz in $\ell^2_h$ along arbitrary small
displacements, with the natural constant $O(R/h)$ (moving one neighbor by
$\xi$ changes the interaction by a relative amount $\xi/h$).

Throughout this section, $L=1+\log(1/h)$. The configurations are assumed to satisfy (A2) and (A3)
of Section~\ref{sec:reflections} with $h_A\sim h$, as well as the stronger separation condition
\[
\text{(A1$'$)}\qquad\abs{X_i-X_j}_{\rm per}\ge14a\quad(i\ne j),
\]
so that every configuration on a segment $X+s\xi$ considered below still
satisfies $\abs{X_i-X_j}_{\rm per}\ge7a$, and then (A1). Along such segments, the separation constant
of (A2) may drop from $h_A$ to $h_A/2$, which multiplies the lattice sums $\sum_ja^3\abs{d_{ij}}_\star^{-3}$ by at most $8$.
We write $\kappa=C_*(a/h)^3$, with $C_*$ chosen so large that $\kappa$ bounds these sums
for all the configurations on the segments, and we assume $\kappa\le\frac12$, which holds when $a\le\delta_0h$ with
$\delta_0$ small. Condition (A3) is used only up to vertical translations, under which $\Omega$, the
mobility problem and $r$ are invariant, and it suffices that $\abs{(X_i-X_j)_3}$ is bounded.
All the constants depend only on the constants in (A1$'$), (A2)
and (A3).

\subsubsection{Interaction operators}

Let $B=B_a(0)$, let $\mathcal S=\{ew|_B:w\in W^{1,2}_\sigma(B)\}$, and for $g\in\mathcal S$ let
$N(g)=\abs B^{-1/2}\norm g_{L^2(B)}$. By Korn's rigidity, a divergence-free field on $B$ with zero rigid
part is determined by its strain. For $g\in\mathcal S$, the
field $w_g=Q_0\mathrm{Ext}(g)$, where $Q_0$ is the projection of Section~\ref{sec:reflections} for the single ball
$B$ centered at $0$, is therefore well defined, and we normalize it as in Definition~\ref{pr:def:frame}. For $d\in\Omega$ with $\abs d_{\rm per}\ge7a$, we introduce the following operators and fields:
\begin{itemize}
\item $A(d)g=(ew_g)(\cdot+d)|_B\in\mathcal S$, the strain induced in a ball at $d$;
\item $\mathsf B(d)g=\avg_{\partial B_a(d)}w_g$, the velocity induced at a ball at $d$;
\item $\mathsf Sg=\avg_{\partial B}w_g$, the self term;
\item $U(d)=e(u_0)(\cdot+d)|_B$ and $U_{\rm self}=e(u_0)|_B$, with
$u_0=\frac1{8\pi}\avg_{\partial B}G^{\rm per}(\cdot-y)Fe_3\dd S(y)$ the single-sphere field.
\end{itemize}
Write $\abs d_\star=\min(\abs d_{\rm per},1)$.

\begin{lemma}[Bounds]\label{fs:lem:ops}
For $\abs d_{\rm per}\ge7a$:
\[
\begin{gathered}
N(A(d)g)\le Ca^3\abs d_\star^{-3}N(g),\qquad N(\partial_dA(d)g)\le Ca^3\abs d_\star^{-4}N(g),\\
\abs{\mathsf B(d)g}\le Ca^3\big(\abs d_\star^{-2}+1\big)N(g),\qquad\abs{\partial_d\mathsf B(d)g}\le Ca^3\abs d_\star^{-3}N(g),\qquad\abs{\mathsf Sg}\le Ca^3N(g),\\
N(U(d))\le C\abs F\abs d_\star^{-2},\qquad N(\partial_dU(d))\le C\abs F\abs d_\star^{-3},\qquad N(U_{\rm self})\le C\abs F .
\end{gathered}
\]
\end{lemma}

\begin{proof}
Let $E_g=\norm g_{L^2(B)}=\abs B^{1/2}N(g)$, so that $a^{3/2}E_g\le Ca^3N(g)$. Recall from Lemma~\ref{pr:lem:44}(2) that
$\abs{\nabla w_g(x)}\le Ca^{3/2}E_g\min(\abs x_{\rm per},1)^{-3}$ for $\abs x_{\rm per}\ge5a$. As every derivative of $w_g$ is
again a Stokes solution in $\Omega\setminus\overline B$, we can apply Lemma~\ref{pr:lem:interior} to $\partial_kw_g$ on
$B_{r/2}(x)$, with $r=\min(\abs x_{\rm per}/4,1/4)$. Since the points of
$B_{r/2}(x)$ are at periodic distance $\ge\frac78\abs x_{\rm per}\ge5a$ from $0$, we obtain
$\abs{\nabla^2w_g(x)}\le Ca^{3/2}E_g\min(\abs x_{\rm per},1)^{-4}$ for $\abs x_{\rm per}\ge6a$. The points of $B_a(d)$ satisfy
$\abs x_{\rm per}\ge\frac67\abs d_{\rm per}\ge6a$. The bounds for $A$ and $\partial_dA$ then follow from
$N(A(d)g)\le\sup_{B_a(d)}\abs{\nabla w_g}$ and $\partial_dA(d)g=(\nabla ew_g)(\cdot+d)$. For $\mathsf B$, we use Lemma~\ref{pr:lem:44}(1), $\sup\abs{\bar w_g}\le Ca^{3/2}E_g$ (Lemma~\ref{pr:lem:zero}) and
$\partial_d\mathsf B(d)g=\avg_{\partial B_a(d)}\nabla w_g$. The estimate on the self term is Lemma~\ref{pr:lem:31}. The field $u_0$ is given
outside $B$ by $\frac1{8\pi}(1+\frac{a^2}6\Delta)G^{\rm per}Fe_3$; Lemma~\ref{fs:lem:kernel} and Lemma~\ref{pr:lem:G}(3) bound its derivatives of order $1$ and $2$ by $C\abs F$ times
$\abs x_{\rm per}^{-2}$ and $\abs x_{\rm per}^{-3}$, respectively. Inside $B$, $e(u_0)$ comes from the smooth part $K$
in the proof of Theorem~\ref{pr:thm:rpy}.
\end{proof}

\begin{lemma}[Chain representation]\label{fs:lem:chain}
Let $X$ satisfy $\abs{X_i-X_j}_{\rm per}\ge7a$ for $i\ne j$, (A2) with constant $h_A/2$, and (A3), and write $d_{ij}$ for the minimal image of
$X_i-X_j$. Define $g^{(0)}_i=U_{\rm self}+\sum_{j\ne i}U(d_{ij})$ and
$g^{(\nu+1)}_i=-\sum_{j\ne i}A(d_{ij})g^{(\nu)}_j$. Then $g^{(\nu)}_i$ is the strain of $(1-\mathsf L)^\nu u$ on $B_i$
(translated to $0$), where $\mathsf L=\sum_jQ_j$ is the operator of Section~\ref{sec:reflections}, and
\[
r_i=-\sum_{\nu\ge0}\Big(\mathsf Sg^{(\nu)}_i+\sum_{j\ne i}\mathsf B(d_{ij})g^{(\nu)}_j\Big),
\]
and $\max_iN(g^{(\nu)}_i)\le\kappa^\nu N_0$ with $N_0=C\abs Fh^{-2}L$ and $\kappa=C_*(a/h)^3$.
\end{lemma}

\begin{proof}
We first observe that $Q_jz$ depends on $z$ only through $ez|_{B_j}$, since $z-\mathrm{Ext}(z|_{B_j}-R_{B_j}[z])$ is rigid on $B_j$
and hence lies in $W_j$. By translation covariance of the periodic Stokes
system, we have $eQ_jz|_{B_i}=A(d_{ij})(ez|_{B_j})$ and $\avg_{\partial B_i}Q_jz=\mathsf B(d_{ij})(ez|_{B_j})$ for $j\ne i$, as well as
$\avg_{\partial B_i}Q_iz=\mathsf S(ez|_{B_i})$. It suffices to insert these relations into \eqref{pr:eq:Vexp} and to use
$e(1-\mathsf L)z|_{B_i}=-\sum_{j\ne i}eQ_jz|_{B_i}$. The bound on $N(g^{(\nu)})$ follows from Proposition~\ref{pr:prop:contr}
together with the bound on $\mathcal N(u)$ in the proof of Theorem~\ref{pr:thm:rpy}.
\end{proof}

\subsubsection{Small strains and $\ell^2$-Lipschitz bounds}

Let $R=C_R\abs Fa^3h^{-4}L^2$ denote the bound of Theorem~\ref{pr:thm:rpy}, $\abs{r_i}\le R$.

\begin{lemma}[Small strains]\label{fs:lem:strain}
Let $X$ satisfy (A1$'$), (A2), (A3). Let $\xi$ be a displacement with
$\abs{\xi_i-\xi_j}\le\vartheta\abs{d_{ij}}$ for all $i\ne j$, where $\vartheta\le\frac12$. Then
$\abs{r_i[X+\xi]-r_i[X]}\le C\vartheta R$ for all $i$.
\end{lemma}

\begin{proof}
Along $X+s\xi$, $s\in[0,1]$, every $d_{ij}$ changes by at most $\vartheta\abs{d_{ij}}\le\frac12\abs{d_{ij}}$, and the
segment from $d_{ij}$ to $d'_{ij}$ stays at periodic distance $\ge\frac12\abs{d_{ij}}\ge7a$ from the
lattice. Lemma~\ref{fs:lem:ops} and the mean value theorem then give
$N(U(d'_{ij})-U(d_{ij}))\le C\abs F\abs{d_{ij}}_\star^{-3}\vartheta\abs{d_{ij}}\le C\vartheta\abs F\abs{d_{ij}}_\star^{-2}$, where we used $\abs{d_{ij}}/\abs{d_{ij}}_\star\le C(H)$. Similarly,
$\norm{A(d'_{ij})-A(d_{ij})}\le C\vartheta a^3\abs{d_{ij}}_\star^{-3}$ and
$\abs{\mathsf B(d'_{ij})g-\mathsf B(d_{ij})g}\le C\vartheta a^3\abs{d_{ij}}_\star^{-2}N(g)$. Let $\delta g^{(\nu)}=g'^{(\nu)}-g^{(\nu)}$. As (A2) implies
$\sum_{j\ne i}\abs{d_{ij}}_\star^{-2}\le Ch^{-2}L$ and $\sum_{j\ne i}a^3\abs{d_{ij}}_\star^{-3}\le\kappa$, we have
\[
\max N(\delta g^{(0)})\le C\vartheta N_0,\qquad\max N(\delta g^{(\nu+1)})\le\kappa\max N(\delta g^{(\nu)})+C\vartheta\kappa^{\nu+1}N_0 ,
\]
which implies $\max N(\delta g^{(\nu)})\le C(\nu+1)\kappa^\nu\vartheta N_0$. Subtracting the chain representations, we obtain
\[
\abs{\delta r_i}\le\sum_\nu\Big(Ca^3\big(1+h^{-2}L\big)\max N(\delta g^{(\nu)})+C\vartheta a^3h^{-2}L\max N(g^{(\nu)})\Big)\le C\vartheta a^3h^{-2}LN_0\le C\vartheta R.\qedhere
\]
\end{proof}

For sequences $g=(g_i)$ let $\norm g_2=(h^2\sum_iN(g_i)^2)^{1/2}$, and for displacements
$\norm\xi_2=\norm\xi_{\ell^2_h}$.

\begin{lemma}[$\ell^2$-Lipschitz bound]\label{fs:lem:l2lip}
Let $X$ satisfy (A1$'$), (A2), (A3), with $h_A$ the constant in (A2), assume $(a/h)^3L\le1$, and let $\xi$
satisfy $\norm\xi_\infty\le h_A/4$. Then
\[
\norm{r[X+\xi]-r[X]}_{\ell^2_h}\le C\abs F\,a^3h^{-5}L\,\norm\xi_{\ell^2_h}=C\frac R{hL}\norm\xi_{\ell^2_h}.
\]
\end{lemma}

\begin{proof}
In this case, $\abs{d'_{ij}-d_{ij}}\le\abs{\xi_i}+\abs{\xi_j}\le\frac12\abs{d_{ij}}$. The segments thus stay at distance $\ge7a$, and
the derivative bounds of Lemma~\ref{fs:lem:ops} apply with $\abs{d_{ij}}_\star$. We will use Schur's test
for kernels $K_{ij}$ on the lattice: when $\abs{K_{ij}}$ is symmetric, the operator norm on $\ell^2_h$ is bounded by
$\sup_i\sum_j\abs{K_{ij}}$. Using (A2) and dyadic shells, we have
\[
\sum_{j\ne i}\abs{d_{ij}}_\star^{-2}\le Ch^{-2}L,\qquad\sum_{j\ne i}\abs{d_{ij}}_\star^{-3}\le Ch^{-3},\qquad\sum_{j\ne i}\abs{d_{ij}}_\star^{-4}\le Ch^{-4}.
\]
\emph{Initial strains.} Since $N(\delta g^{(0)}_i)\le C\abs F\sum_j\abs{d_{ij}}_\star^{-3}(\abs{\xi_i}+\abs{\xi_j})$, we get
$\norm{\delta g^{(0)}}_2\le C\abs Fh^{-3}\norm\xi_2$.

\emph{Recursion.} We have
$\delta g^{(\nu+1)}_i=-\sum_j\big(A(d'_{ij})\delta g^{(\nu)}_j+(A(d'_{ij})-A(d_{ij}))g^{(\nu)}_j\big)$. The first sum has a kernel
bounded by $Ca^3\abs{d_{ij}}_\star^{-3}$, and its norm for $\norm\cdot_2$ is thus $\le\kappa$, while the second one is bounded by
$Ca^3\kappa^\nu N_0\sum_j\abs{d_{ij}}_\star^{-4}(\abs{\xi_i}+\abs{\xi_j})$. Consequently,
\[
\norm{\delta g^{(\nu+1)}}_2\le\kappa\norm{\delta g^{(\nu)}}_2+C\kappa^\nu a^3h^{-4}N_0\norm\xi_2 .
\]
As $a^3h^{-4}N_0=C\abs Fh^{-3}(a/h)^3L\le C\abs Fh^{-3}$ (for $(a/h)^3L\le1$), we obtain
$\norm{\delta g^{(\nu)}}_2\le C(\nu+1)\kappa^{\max(\nu-1,0)}\abs Fh^{-3}\norm\xi_2$.

\emph{Remainder.} By the chain representation, we have
\[
\norm{\delta r}_{\ell^2_h}\le\sum_\nu\Big(Ca^3\norm{\delta g^{(\nu)}}_2+Ca^3h^{-2}L\norm{\delta g^{(\nu)}}_2+Ca^3h^{-3}\kappa^\nu N_0\norm\xi_2\Big)
\le C\abs Fa^3h^{-5}L\norm\xi_2 .
\]
For the middle term, we applied Schur's test with the kernel $a^3(\abs{d_{ij}}_\star^{-2}+1)$, and for the last one we used
$\abs{\mathsf B(d'_{ij})-\mathsf B(d_{ij})}\le Ca^3\abs{d_{ij}}_\star^{-3}(\abs{\xi_i}+\abs{\xi_j})$.
\end{proof}

\begin{proposition}[$H^1_h$ bound for the reflection remainder]\label{fs:prop:rH1}
Let $Y$ be admissible and $X_i=Y(\alpha_i)+e_i$, with $\norm{D_he}_\infty\le c_Y/8$ and $\norm e_\infty\le1$. Assume
$a\le c_Yh/28$ and $(a/h)^3L\le1$. Then
\[
\norm{r[X]}_{H^1_h}\le CR+C\frac R{hL}\norm{D_he}_{\ell^2_h},\qquad R=C_R\abs Fa^3h^{-4}L^2 .
\]
\end{proposition}

\begin{proof}
By Lemma~\ref{fs:lem:A123}, every configuration of the form $Y(\alpha_\cdot+hk)+e$, $k\in\{0,(1,0),(0,1)\}$,
satisfies (A1$'$), (A2) and (A3) with $h_A=c_Yh/2$. We first note that $\norm r_{\ell^2_h}\le2\pi R$. For the
discrete derivative, relabeling gives $r_{i+k}[X]=r_i[X^{(k)}]$, where $X^{(k)}_j=X_{j+k}$, and we write
\[
r_i[X^{(k)}]-r_i[X]=\Big(r_i[Y^{(k)}+e^{(k)}]-r_i[Y^{(k)}+e]\Big)+\Big(r_i[Y^{(k)}+e]-r_i[Y+e]\Big),
\]
with $Y^{(k)}_j=Y(\alpha_j+hk)$ and $e^{(k)}_j=e_{j+k}$.
\begin{itemize}
\item In the first difference, the displacement is $e^{(k)}-e=hD_h^ke$, with
$\norm{hD_he}_\infty\le c_Yh/8=h_A/4$. Lemma~\ref{fs:lem:l2lip} then bounds its $\ell^2_h$ norm by
$C\frac R{hL}h\norm{D_he}_{\ell^2_h}$.
\item In the second one, the displacement is $\sigma_j=Y(\alpha_j+hk)-Y(\alpha_j)$. For $i\ne j$, with $l$
the minimal representative, Lemma~\ref{fs:lem:A123} gives
$\abs{\sigma_i-\sigma_j}\le h\norm{\nabla^2Y}_\infty\abs{hl}\le Ch\abs{d_{ij}}$. This is a strain with
$\vartheta\le Ch$, and Lemma~\ref{fs:lem:strain} provides the pointwise bound $ChR$; the $\ell^2_h$ norm is therefore $\le ChR$.
\end{itemize}
The result follows after dividing by $h$.
\end{proof}

\subsection{Removing the logarithms}\label{fs:sec:log}\label{fs:sec6}

With Proposition~\ref{fs:prop:rH1} at hand, the bootstrap closes for $a\le\delta_0h/L$. This
restriction comes from the following three logarithms.
\begin{enumerate}
\item[(L1)] The size $N_0=C\abs Fh^{-2}L$ of the strain on the balls, from the crude
sum $\sum_j\abs{d_{ij}}_\star^{-2}\le Ch^{-2}L$ in $g^{(0)}$.
\item[(L2)] The same crude sum in the $\mathsf B$-term of the chain representation,
in $\abs{r_i}$ and in the $\ell^2$-Lipschitz constant.
\item[(L3)] The bootstrap threshold $\norm{D_he}_\infty\le(C_qL)^{-1}$ forced by
Lemma~\ref{lem:quad}. Closing the bootstrap requires $\bar\tau/h\ll L^{-1}$ for the
residual $\bar\tau$, whereas $\bar\tau\ge\norm r_{H^1_h}\sim(a/h)^3h$. Hence, even a log-free bound $\abs r\lesssim\bar\rho ga^3h^{-2}$
would require $(a/h)^3\ll L^{-1}$.
\end{enumerate}
We remove (L1) by using odd multipliers on perturbed lattices
(Proposition~\ref{fs:prop:N0}). To remove (L2) and (L3), we proceed in three further steps:
\begin{itemize}
\item[(i)] a structure theorem for $r$ on smooth lattices (Section~\ref{fs:sec:stepi});
\item[(ii)] a third correction field that absorbs $r$ on the comparison sheet
(Proposition~\ref{fs:prop:W3});
\item[(iii)] a log-free Lipschitz estimate for $r[X]-r[Y_h]$ in $H^1_h$, obtained from the
dipole decomposition of $\mathsf B$ and the $\ell^2$ operator bound of Lemma~\ref{lem:dcz}
(Lemmas~\ref{fs:lem:Dr} and~\ref{fs:lem:mixed}).
\end{itemize}
Combining these steps, we obtain the result for $a\le\delta_0h$ (Theorem~\ref{fs:thm:main4}).

\subsubsection{Multipliers on perturbed lattices}

\begin{lemma}[Odd multipliers]\label{fs:lem:mult}
Let $K$ be smooth on $\R^3\setminus\{0\}$, odd and homogeneous of degree $-2$. Let $\chi_3$ be as in
Lemma~\ref{pr:lem:G}, let $Y'$ be admissible, and $X_i=Y'(\alpha_i)+e_i$ with $\norm{D_he}_\infty\le c_Y/8$.
Then, with $d_{ij}$ the minimal image of $X_i-X_j$,
\[
\Big|h^2\sum_{j\ne i}\chi_3(d_{ij})K(d_{ij})\Big|\le C\big(1+L\norm{D_he}_\infty\big).
\]
If $Y'_s$, $s\in[0,1]$, is a family of admissible sheets with $\norm{\partial_sY'_s}_{C^{k_*}}\le\vartheta$ (for a fixed
$k_*$), then the same sums for $X^s_i=Y'_s(\alpha_i)+e_i$ satisfy
\[
\Big|\frac{\dd}{\dd s}h^2\sum_{j\ne i}\chi_3(d^s_{ij})K(d^s_{ij})\Big|\le C\vartheta\big(1+L\norm{D_he}_\infty\big).
\]
\end{lemma}

\begin{proof}
At $e=0$ the kernel $\chi_3(\Phi(\alpha,\alpha-\beta))K(\Phi(\alpha,\alpha-\beta))$ is of geometric type (\eqref{eq:geomtype}, after replacing $\chi_3(\Phi)$ by $\chi(\alpha-\beta)$ up to a smooth kernel, as in Lemma~\ref{lem:kerdec}). The sum is the multiplier of Lemma~\ref{lem:dcz}, which is
bounded. For $e\ne0$, the path bound gives $\abs{e_{ij}}\le\sqrt2\abs{hl}\norm{D_he}_\infty\le\frac14c_Y\abs{hl}$, so that
$\abs{K(d_{ij})-K(\Phi_{ij})}\le C\abs{hl}^{-3}\abs{e_{ij}}\le C\abs{hl}^{-2}\norm{D_he}_\infty$. The change of $\chi_3$ is supported
where $\abs{hl}\sim1$ and can be bounded in the same way. The first claim then follows from $h^2\sum_{0<\abs l\le n}\abs{hl}^{-2}\le CL$.

For the second one, we write $\sigma^s=\partial_sY'_s$. At $e=0$, we have $\frac{\dd}{\dd s}K(\Phi_s(\alpha,\zeta))=\nabla K(\Phi_s)[\sigma^s(\alpha)-\sigma^s(\alpha-\zeta)]$,
where $\nabla K$ is even of degree $-3$, and $\sigma^s(\alpha)-\sigma^s(\alpha-\zeta)=\nabla \sigma^s(\alpha)\zeta+O(\vartheta\abs\zeta^2)$. Thus the
kernel is again of class $\mathcal C_{-2}$ (odd leading part of degree $-2$, remainder $O(\vartheta\abs\zeta^{-1})$), with
constants $\le C\vartheta$, and its multiplier is $\le C\vartheta$ by Lemma~\ref{lem:dcz}. For $e\ne0$, the
difference of the $s$-derivatives at $X^s$ and at $Y'_s(\alpha_\cdot)$ is bounded by
\[
\sum_jh^2\abs{\nabla^2K}\abs{e_{ij}}\abs{\sigma^s(\alpha_i)-\sigma^s(\alpha_j)}\le C\vartheta\sum_lh^2\abs{hl}^{-4}\abs{hl}\norm{D_he}_\infty\abs{hl}\le C\vartheta L\norm{D_he}_\infty .\qedhere
\]
\end{proof}

\begin{proposition}[The strain on the balls without logarithm]\label{fs:prop:N0}
Let $Y$ be admissible and $X_i=Y(\alpha_i)+e_i$, with $\norm{D_he}_\infty\le c_Y/8$, $L\norm{D_he}_\infty\le1$ and
$\norm e_\infty\le1$; assume $a\le c_Yh/28$ and $\kappa\le\frac12$ (so that (A1$'$)--(A3) hold by
Lemma~\ref{fs:lem:A123}). Then:
\begin{enumerate}
\item $\max_iN(g^{(0)}_i)\le N_0':=C\abs Fh^{-2}$, hence $\max_iN(g^{(\nu)}_i)\le\kappa^\nu N_0'$.
\item Let $Y_s$, $s\in[0,1]$, be admissible sheets (with uniform constants) with $\norm{\partial_sY_s}_{C^{k_*}}\le\vartheta$,
and $X^s=Y_s(\alpha_\cdot)+e$. Then $\max_iN(\partial_sg^{(0)}_i[X^s])\le C\vartheta N_0'$ for every $s$. In particular, for the
label shift $\sigma_j=Y(\alpha_j+hk)-Y(\alpha_j)$, the strains $g'$ of $X+\sigma$ satisfy $\max_iN(g'^{(0)}_i-g^{(0)}_i)\le ChN_0'$.
\end{enumerate}
\end{proposition}

\begin{proof}
(1) For $x\in B_i$, we have $e(u)(x)=e(u_i)(x)+\sum_{j\ne i}e(u_j)(x)$, with $\abs{e(u_i)}\le C\abs F$ on $B_i$.
Recall from Section~\ref{pr:sec:sheet} that $u_j=\frac1{8\pi}(1+\frac{a^2}6\Delta)G^{\rm per}(\cdot-X_j)Fe_3$ outside $B_j$. A Taylor expansion around $X_i$
and Lemma~\ref{fs:lem:kernel} then give, for $x\in B_i$,
\[
\Big|\sum_{j\ne i}e(u_j)(x)-\frac F{8\pi}\sum_{j\ne i}e\big(G^{\rm per}e_3\big)(d_{ij})\Big|
\le C\abs F\sum_{j\ne i}\big(a\,\abs{d_{ij}}_\star^{-3}+a^2\abs{d_{ij}}_\star^{-4}\big)\le C\abs Fh^{-2}\Big(\frac ah+\frac{a^2}{h^2}\Big).
\]
By Lemma~\ref{pr:lem:G}(1), $e(G^{\rm per}e_3)=\chi_3e(Ge_3)+{}$(smooth), and the smooth part sums to at most $Cn^2\le Ch^{-2}$.
As the kernel $e(Ge_3)$ is odd and homogeneous of degree $-2$, Lemma~\ref{fs:lem:mult}
bounds its sum by $Ch^{-2}(1+L\norm{D_he}_\infty)\le Ch^{-2}$. The second statement then follows from Proposition~\ref{pr:prop:contr}.

(2) We apply the second part of Lemma~\ref{fs:lem:mult} to the same decomposition as in~(1),
along the family $Y_s$. The $s$-derivatives of the Taylor remainders are bounded by $C\vartheta$ times
their size, since $\abs{\partial_sd^s_{ij}}=\abs{\partial_sY_s(\alpha_i)-\partial_sY_s(\alpha_j)}\le C\vartheta\abs{d^s_{ij}}$. For the label shift, we have $X+s\sigma=Y_s(\alpha_\cdot)+e$
with $Y_s(\alpha)=Y(\alpha)+s(Y(\alpha+hk)-Y(\alpha))$, which is an admissible family with $\vartheta\le Ch$, and it remains to integrate in $s$.
\end{proof}

\subsubsection{The remainder on smooth lattices}\label{fs:sec:stepi}

Let $Y'$ be admissible and smooth, with $C^{k_0}$ bounds for a fixed large $k_0$. For
$\beta\in\T^2$, let $X^\beta_j=Y'(\beta+hj)$, $j\in(\Z/n\Z)^2$, be the lattice shifted to $\beta$, and set
\[
\Psi(\beta)=r_0[X^\beta],
\]
the remainder of the particle with label $\beta$. Relabeling gives $r_i[X^0]=\Psi(\alpha_i)$. We
assume that the forces $F$ are identical (see Remark~\ref{fs:rem:stepiB2} for unequal forces).
As in Section~\ref{fs:sec5}, $\abs d_\star=\min(\abs d_{\rm per},1)$.

\begin{lemma}[Higher derivatives of the interaction operators]\label{fs:lem:opsk}
For $\abs d_{\rm per}\ge7a$ and $p\le4$,
\[
\begin{gathered}
N(\partial_d^pA(d)g)\le C_pa^3\abs d_\star^{-3-p}N(g),\qquad\abs{\partial_d^p\mathsf B(d)g}\le C_pa^3\big(\abs d_\star^{-2-p}+1\big)N(g),\\
N(\partial_d^pU(d))\le C_p\abs F\abs d_\star^{-2-p}.
\end{gathered}
\]
\end{lemma}

\begin{proof}
Recall that derivatives of Stokes solutions are Stokes solutions. Applying Lemma~\ref{pr:lem:interior} $p$ times on nested balls $B_{r2^{-q}}(x)$,
starting from Lemma~\ref{pr:lem:44}(2), gives
\[
\abs{\nabla^{p+1}w_g(x)}\le C_pa^{3/2}E_g\min(\abs x_{\rm per},1)^{-3-p}\qquad\text{for }\abs x_{\rm per}\ge6a .
\] The
rest of the proof is the same as for Lemma~\ref{fs:lem:ops}, and the bound on $U$ follows from Lemma~\ref{fs:lem:kernel}.
\end{proof}

\begin{lemma}[Interior bounds for biharmonic functions]\label{fs:lem:almansi}
Let $u$ be biharmonic in a neighborhood of $\overline{B_R}\subset\R^3$. Then for $p\ge0$,
\[
\sup_{B_{R/2}}\abs{\nabla^pu}\le C_pR^{-p}\Big(\sup_{\partial B_R}\abs u+R\sup_{\partial B_R}\abs{\nabla u}\Big).
\]
\end{lemma}

\begin{proof}
By scaling, we can assume $R=1$. We write $u=\psi_1+(\abs x^2-1)\psi_2$ with $\psi_1,\psi_2$ harmonic (Almansi decomposition):
we expand the harmonic function $\Delta u$ in homogeneous harmonic polynomials
$(\Delta u)_\ell$. Since $\Delta(\abs x^2q)=(6+4\ell)q$ for a homogeneous harmonic $q$ of degree $\ell$, the
choice $\psi_2=\sum_\ell(\Delta u)_\ell/(6+4\ell)$ gives $\Delta((\abs x^2-1)\psi_2)=\Delta u$, so that $\psi_1$ is harmonic.
On $\partial B_1$, we have $\psi_1=u$ and $\partial_r\psi_1+2\psi_2=\partial_ru$.

The Poisson kernel gives
$\sup_{B_{1/2}}\abs{\nabla^p\psi_1}\le C_p\sup_{\partial B}\abs u$. As the Dirichlet-to-Neumann map of the unit sphere
multiplies spherical harmonics of degree $\ell$ by $\ell$, we have
$\norm{\partial_r\psi_1}_{L^2(\partial B)}\le\norm u_{H^1(\partial B)}\le C(\sup\abs u+\sup\abs{\nabla u})$. This implies
$\norm{\psi_2}_{L^2(\partial B)}\le C(\sup\abs u+\sup\abs{\nabla u})$, and the Poisson kernel bounds the
derivatives of $\psi_2$ on $B_{1/2}$ by its $L^2(\partial B)$ norm. The claim then follows from the Leibniz rule applied to $u=\psi_1+(\abs x^2-1)\psi_2$.
\end{proof}

\begin{lemma}[Dipole decomposition of $\mathsf B$]\label{fs:lem:dipole}
There is a linear map $\Theta:\mathcal S\to\mathrm{Sym}(3)$ with $\abs{\Theta(g)}\le Ca^3N(g)$ such that, with
\[
\mathcal D(d)[\Theta]=-\frac1{8\pi}\chi_3(d)\sum_{p,q}\Theta_{pq}\,\partial_qG_{\cdot p}(d),
\]
which is odd and homogeneous of degree $-2$ on $\{\chi_3=1\}$, the remainder
$\mathsf R(d)g=\mathsf B(d)g-\mathcal D(d)[\Theta(g)]$ satisfies, for $\abs d_{\rm per}\ge7a$ and $p\le3$,
\[
\abs{\partial_d^p\mathsf R(d)g}\le C_pa^3N(g)\big(a\,\abs d_\star^{-3-p}+1\big).
\]
\end{lemma}

\begin{proof}
\emph{The force distribution.} Let $w=w_g$. Since $w$ lies in the orthogonal complement of
$W_0=\{\psi\in\Hs:e\psi=0\text{ in }B\}$, the functional $\langle f,\varphi\rangle:=(w,\varphi)$, $\varphi\in\Hs$, depends only on
$e\varphi|_B$, and $\abs{\langle f,\varphi\rangle}\le CE_g\norm{e\varphi}_{L^2(B)}$ by Lemma~\ref{pr:lem:32}. Thus $f$ is a bounded functional of
$e\varphi|_B\in L^2(B;\mathrm{Sym}(3))$, and the Riesz theorem provides $S\in L^2(B;\mathrm{Sym}(3))$ with
$\norm S_{L^2(B)}\le CE_g$ and
\[
\langle f,\varphi\rangle=\int_BS:\nabla\varphi\dd y .
\]
We use the right-hand side as the definition of $\langle f,\varphi\rangle$ for every divergence-free $\varphi\in W^{1,2}(B)$. In
particular, $\langle f,G(x-\cdot)b\rangle$ is defined for $\abs x\ge2a$ and $b\in\R^3$.

\emph{The free field.} Let $w^{\rm f}(x)=\frac1{8\pi}\int_BS(y):\nabla_y\big[G(x-y)\big]\dd y$, that is, $w^{\rm f}=\frac1{8\pi}G*(-\operatorname{div}(S\mathbf 1_B))$,
taken columnwise. Then $w^{\rm f}\in H^1_{\rm loc}(\R^3)$ is divergence-free, $\int\nabla w^{\rm f}:\nabla\varphi=\langle f,\varphi\rangle$ for
divergence-free $\varphi\in C_c^\infty(\R^3)$ (since $G/8\pi$ is the Stokes fundamental solution), and
$w^{\rm f}(x)=\frac1{8\pi}\langle f,G(x-\cdot)\rangle$ for $\abs x\ge2a$. A Taylor expansion of $y\mapsto G(x-y)$ at $y=0$ gives three pieces:
\begin{itemize}
\item the constant term vanishes, since $\nabla b=0$;
\item the linear term gives $-\frac1{8\pi}\sum\Theta_{pq}\partial_qG_{\cdot p}(x)$, where the matrix
$\Theta=\int_BS\dd y\in\mathrm{Sym}(3)$ satisfies $\abs\Theta\le\abs B^{1/2}\norm S_{L^2}\le Ca^{3/2}E_g=Ca^3N(g)$ (the trace of $\Theta$ plays no role, because $\sum_p\partial_pG_{\cdot p}=0$);
\item the remainder is bounded by
$\norm S_{L^2}\abs B^{1/2}\cdot a\sup_{\abs y\le a}\abs{\nabla^2G(x-y)}\le Ca^4N(g)\abs x^{-3}$, and in the same way for
$x$-derivatives with $\abs x^{-3-p}$.
\end{itemize}

\emph{The periodic correction.} The ball $B_{1/4}$ embeds isometrically in $\Omega$, and for a
divergence-free $\varphi\in C_c^\infty(B_{1/4})$, we have $\int\nabla w:\nabla\varphi=\langle f,\varphi\rangle=\int\nabla w^{\rm f}:\nabla\varphi$. Therefore,
$\omega=w-w^{\rm f}\in H^1(B_{1/4})$ is a weak, divergence-free solution of the homogeneous Stokes
system in $B_{1/4}$. By interior regularity, it is smooth there, and its
components are biharmonic. On $\partial B_{1/5}$, we have
$\abs\omega+\abs{\nabla\omega}\le Ca^{3/2}E_g$, by Lemma~\ref{pr:lem:44} for the normalized $w$ (there $\abs x\ge5a$) and the free
bound above for $w^{\rm f}$. Applying Lemma~\ref{fs:lem:almansi} with $R=1/5$, we obtain
$\abs{\nabla^p\omega}\le C_pa^{3/2}E_g\le C_pa^3N(g)$ on $B_{1/10}$ for all $p\ge0$.

\emph{Averaging.} For $7a\le\abs d\le1/20$, the sphere $\partial B_a(d)$ lies in $B_{1/10}\setminus B_{2a}$, and
$\mathsf B(d)g=\avg_{\partial B_a(d)}(w^{\rm f}+\omega)$. The average of the dipole term is
$(1+\frac{a^2}6\Delta)$ of itself (Lemma~\ref{pr:lem:pizzetti}), and the extra term
$a^2\Delta\nabla G$ is $O(a^2\abs d^{-4})\le O(a\abs d^{-3})$ for $\abs d\ge a$. Finally, for $\abs d_{\rm per}\ge1/20$, $\mathsf B$ and
its derivatives are bounded by $Ca^3N(g)$ (Lemma~\ref{fs:lem:opsk}), and the same holds for $\mathcal D$.
\end{proof}

\begin{proposition}[Strains on a smooth lattice]\label{fs:prop:Gamma}
There are functions $\Gamma^{(\nu)}:\T^2\to\mathcal S$ with $g^{(\nu)}_j[X^\beta]=\Gamma^{(\nu)}(\beta+hj)$, and for $p\le3$,
\[
\sup_\beta N\big(\partial^p_\beta\Gamma^{(\nu)}(\beta)\big)\le C_p(\nu+1)^p\kappa^\nu\abs Fh^{-2}.
\]
\end{proposition}

\begin{proof}
Relabeling gives $g^{(\nu)}_j[X^\beta]=g^{(\nu)}_0[X^{\beta+hj}]=:\Gamma^{(\nu)}(\beta+hj)$, and, with $d_j(\beta)=Y'(\beta)-Y'(\beta+hj)$, we have
\[
\Gamma^{(0)}(\beta)=U_{\rm self}+\sum_{j\ne0}U(d_j(\beta)),\qquad\Gamma^{(\nu+1)}(\beta)=-\sum_{j\ne0}A(d_j(\beta))\,\Gamma^{(\nu)}(\beta+hj).
\]
By admissibility, every $\beta$-derivative of $d_j$ is $O(\abs{hj})=O(\abs{d_j})$.
\begin{itemize}
\item \emph{$\nu=0$.} For $x\in B$, $U(d)(x)=e(u_0)(x+d)$, which we expand in $x$. The leading term
$\frac F{8\pi}\sum_j\chi_3e(Ge_3)(d_j(\beta))$ is $h^{-2}$ times the multiplier $\mu(\beta)=h^2\sum_j\mathcal M(\beta,\beta+hj)$ of the
kernel $\mathcal M(\alpha,\beta)=\frac F{8\pi}\chi_3e(Ge_3)(Y'(\alpha)-Y'(\beta))$. After replacing $\chi_3(\Phi)$ by $\chi(\alpha-\beta)$ up to a smooth
kernel, as in Lemma~\ref{lem:kerdec}, $\mathcal M$ is of geometric type \eqref{eq:geomtype} with $K=e(Ge_3)$ (odd,
homogeneous of degree $-2$) and $\varrho=1$. The derivative $\partial_\beta^p\mu(\beta)=h^2\sum_j\partial_\beta^p[\mathcal M(\beta,\beta+hj)]$ is the
multiplier of the kernel $\partial_\alpha^p[\mathcal M(\alpha,\alpha-\zeta)]$ (derivative at fixed $\zeta$), which is of class $\mathcal C_{-2}$
with constants depending on finitely many $C_k$ of $Y'$, by Lemma~\ref{lem:dczD}. Then,
Lemma~\ref{lem:dcz} bounds $\abs{\partial^p_\beta\mu}$ for $p\le3$, and the leading term together with its derivatives is
bounded by $C\abs Fh^{-2}$. The terms with a factor $x$ or $a^2$ are bounded by
$C\abs F\sum_j(a\abs{hj}^{-3}+a^2\abs{hj}^{-4})\le C\abs Fh^{-2}$, and the smooth periodic part contributes $C\abs Fn^2$.
\item \emph{Recursion.} By the Leibniz rule and Lemma~\ref{fs:lem:opsk},
\[
N(\partial^p\Gamma^{(\nu+1)})\le\sum_{p_1+p_2=p}\binom p{p_1}\sum_jC\abs{d_j}^{p_1}a^3\abs{d_j}_\star^{-3-p_1}\sup N(\partial^{p_2}\Gamma^{(\nu)}).
\]
As
$\sum_ja^3\abs{d_j}_\star^{-3}\le\kappa$, the bound follows by induction on $\nu$.\qedhere
\end{itemize}
\end{proof}

\begin{theorem}[The remainder on smooth lattices]\label{fs:thm:stepi}
Let $Y'$ be admissible with constants $(c_Y,C_k)$, $k\le k_0$ for a fixed $k_0$, and assume $a\le c_Yh/28$
(so that the lattices $X^\beta$ satisfy (A1$'$)--(A3) by Lemma~\ref{fs:lem:A123}) and $\kappa\le\frac12$. Then
\[
\norm\Psi_{C^2(\T^2)}\le C\abs Fa^3h^{-4}=C\bar\rho g\,a^3h^{-2},
\]
with no logarithm. In particular, $\abs{r_i[X^0]}$ and the discrete derivatives of $r[X^0]$ up to
order two are bounded by $C\bar\rho ga^3h^{-2}$.
\end{theorem}

\begin{proof}
By the chain representation (Lemma~\ref{fs:lem:chain}) and Lemma~\ref{fs:lem:dipole}, we have
\[
\Psi(\beta)=-\sum_{\nu\ge0}\Big(\mathsf S\Gamma^{(\nu)}(\beta)+\sum_{j\ne0}\mathcal D(d_j(\beta))\big[T_\nu(\beta+hj)\big]+\sum_{j\ne0}\mathsf R(d_j(\beta))\Gamma^{(\nu)}(\beta+hj)\Big),
\qquad T_\nu=\Theta\circ\Gamma^{(\nu)} .
\]
By Proposition~\ref{fs:prop:Gamma}, $\norm{T_\nu}_{C^3}\le C(\nu+1)^3\kappa^\nu a^3\abs Fh^{-2}$. We then estimate $\partial^p_\beta$, $p\le2$, term by term.
\begin{itemize}
\item $\mathsf S$-term: $\le Ca^3\sup N(\partial^p\Gamma^{(\nu)})$.
\item $\mathsf R$-term: by Lemma~\ref{fs:lem:dipole}, $\abs{d_j}^p\abs{\partial^p\mathsf R}\le Ca^3(a\,\abs{d_j}_\star^{-3}+1)N$, and
$\sum_j(a\,\abs{d_j}_\star^{-3}+1)\le C(ah^{-3}+h^{-2})\le Ch^{-2}$.
\item $\mathcal D$-term: write $T_\nu(\beta+hj)=T_\nu(\beta)+(T_\nu(\beta+hj)-T_\nu(\beta))$.
  \begin{itemize}
  \item The first part is $T_\nu(\beta)$ times the multiplier $\sum_j\mathcal D(d_j(\beta))$ of an odd
  kernel of degree $-2$ of geometric type. This multiplier, together with its $\beta$-derivatives, is
  bounded by $Ch^{-2}$ (Lemmas~\ref{lem:dcz}--\ref{lem:dczD}).
  \item In the second part, $\abs{\mathcal D(d_j)}\le C\abs{hj}^{-2}$ and
  $\abs{T_\nu(\beta+hj)-T_\nu(\beta)}\le\norm{\nabla T_\nu}_\infty\abs{hj}$, so that the sum is
  $\le C\norm{\nabla T_\nu}_\infty\sum_{0<\abs j\le n}h^{-1}\abs j^{-1}\le Ch^{-2}\norm{\nabla T_\nu}_\infty$.
  Each $\beta$-derivative falls either on $\mathcal D$ (gaining $\abs{d_j}^{-1}$ and losing $\abs{d_j}$) or on
  the difference (replacing $T_\nu$ by $\nabla T_\nu$); hence $p$ derivatives cost $\norm{T_\nu}_{C^{p+1}}$.
  \end{itemize}
\end{itemize}
Summing over $\nu$ and using $\kappa\le\frac12$, we get $\norm\Psi_{C^2}\le Ca^3h^{-2}\cdot\abs Fh^{-2}$. The term by term differentiation
is justified by the uniform convergence of the differentiated series.
\end{proof}

\begin{remark}[Scope of Theorem~\ref{fs:thm:stepi}]\label{fs:rem:stepiB2}
\begin{enumerate}
\item On a smooth lattice, both logarithms (L1) and (L2) disappear. The proof
involves only the full fields, and the zero modes, whose gradients in the slab of a
particle are of size $a^2\abs{eu}$, never appear separately. Indeed, by Lemma~\ref{pr:lem:44}(2) and Lemma~\ref{fs:lem:almansi}, they are compensated by the
nonzero modes away from the particle.
\item For unequal masses (Section~\ref{fs:sec:B2}), $F$ is replaced by $F(\beta+hj)$, which is a smooth function of the
label (see Lemma~\ref{fs:lem:B2r}).
\item On a perturbed lattice $Y'+e$, the dipole moments are not smooth in $j$ at
the level $L\norm{D_he}_\infty$. We therefore need step (ii), a correction field $W_3$ with
forcing $\Psi$, which requires precisely the $C^2$ bound of Theorem~\ref{fs:thm:stepi}, and step
(iii), a log-free Lipschitz bound for $r[X]-r[Y_h]$. Both are
carried out in Section~\ref{fs:sec:stepiii}.
\end{enumerate}
\end{remark}

\subsubsection{The natural regime $a\le\delta_0h$}\label{fs:sec:stepiii}

Throughout this subsection, $a=\delta h$ with $\delta\le\delta_0$, and $\bar r:=\bar\rho g\,a^3h^{-2}=\bar\rho g\,\delta^3h$ is the size given by
Theorem~\ref{fs:thm:stepi}. We denote by $\Psi^{Y'}$ the function of Section~\ref{fs:sec:stepi}
built on the sheet $Y'$. Let $k_*$ be the largest number of derivatives of the sheet needed in Proposition~\ref{prop:consist}, Lemma~\ref{lem:Wwp}, Theorem~\ref{fs:thm:stepi} (the integer $k_0$), and the class-$\mathcal C_{-2}$ constants
of Lemmas~\ref{lem:dcz}--\ref{lem:dczD} used in Lemmas~\ref{fs:lem:erreq}, \ref{fs:lem:mult}, \ref{fs:lem:dipop} and Proposition~\ref{fs:prop:N0}. Fix
$\gamma=\frac1{2(k_*+2)}$ and $\ell=h^\gamma$, and let $\phi_\ell$ be a symmetric mollifier on $\T^2$ at scale $\ell$.

\begin{lemma}[Dependence of $\Psi$ on the sheet]\label{fs:lem:PsiLip}
For admissible $Y'$ and $V$ with $\norm{\nabla V}_\infty\le\vartheta_0$ (small),
$\norm{\Psi^{Y'+V}-\Psi^{Y'}}_{C^0}\le C\norm{\nabla V}_\infty\,\bar rL^2$.
\end{lemma}

\begin{proof}
For each $\beta$, the lattices $X^\beta$ of $Y'$ and of $Y'+V$ differ by $\xi_j=V(\beta+hj)$. Then
$\abs{\xi_i-\xi_j}\le\norm{\nabla V}_\infty\abs{hl}\le C\norm{\nabla V}_\infty\abs{d_{ij}}$, which is a strain of size $C\norm{\nabla V}_\infty$, and Lemma~\ref{fs:lem:strain} gives
$\abs{\Psi^{Y'+V}(\beta)-\Psi^{Y'}(\beta)}\le C\norm{\nabla V}_\infty R$, with $R=C\abs Fa^3h^{-4}L^2=C\bar rL^2$.
\end{proof}

\begin{proposition}[The third correction field]\label{fs:prop:W3}
Let $\tilde Y=Y+hW+\frac{a^2}hW_2$ (Proposition~\ref{fs:prop:W2}), and let $\mathcal L(t)$ be the
operator of Lemma~\ref{lem:Wwp} at $Y(t)$ with density $\bar\rho$. For $h\le h_0$ there is a
unique $W_3\in C^1([0,T];C^{k_*})$ with $\sup_t\norm{W_3}_{C^{k_*}}\le h^{1/2}$ and
\[
\partial_tW_3=\mathcal L(t)W_3+\phi_\ell*\Psi^{\tilde Y+W_3}(t),\qquad W_3(0)=0.
\]
Moreover $\sup_t\norm{W_3}_{C^j}\le C_j\ell^{-j}\bar r$ for every $j\ge0$.
\end{proposition}

\begin{proof}
Let $\mathcal B=\{V\in C([0,T];C^{k_*}):\sup_t\norm V_{C^{k_*}}\le h^{1/2}\}$, and, for $V\in\mathcal B$, let $\mathcal T V$ be the solution of the linear equation with
forcing $\Psi_\ell[V]:=\phi_\ell*\Psi^{\tilde Y+V}$. The forcing is continuous in $t$ since the particle
velocities depend smoothly on the configuration (Lemma~\ref{fs:lem:ode}).
\begin{itemize}
\item \emph{Size.} By Lemma~\ref{lem:Wwp} and Sobolev embedding, $\norm{\mathcal TV}_{C^j}\le C_T\sup_t\norm{\Psi_\ell[V]}_{H^{j+2}}$.
For $\tilde Y+V$, Theorem~\ref{fs:thm:stepi} gives $\norm{\Psi^{\tilde Y+V}}_{C^2}\le C\bar r$, which implies
$\norm{\Psi_\ell[V]}_{H^{j+2}}\le C\ell^{-j}\bar r$ for $j\ge0$. In particular,
$\norm{\mathcal TV}_{C^{k_*}}\le C\ell^{-k_*}\bar r\le C\delta^3h^{1-k_*\gamma}\le h^{1/2}$ for $h$ small.
\item \emph{Contraction.} By Lemma~\ref{fs:lem:PsiLip},
$\norm{\Psi_\ell[V]-\Psi_\ell[V']}_{H^{k_*+2}}\le C\ell^{-k_*-2}\bar rL^2\norm{V-V'}_{C^1}$, and $\mathcal T$ has Lipschitz constant
$C_T\delta^3h^{1-(k_*+2)\gamma}L^2=C_T\delta^3h^{1/2}L^2<\frac12$.
\end{itemize}
The bounds on $W_3$ are given by the size estimates, which hold for every $j$ since Lemma~\ref{lem:Wwp}
holds for every Sobolev index, and uniqueness holds in $\mathcal B$. Note that the map $\mathcal T$ involves only the sheet, as
$\Psi^{\tilde Y+V}$ is built from exact mobility problems on the lattices of $\tilde Y+V$, and
not from the particle positions.
\end{proof}

\begin{lemma}[Residuals of the comparison sheet]\label{fs:lem:res3}
Let $Y_h=\tilde Y+W_3$. The residual $\tau$ of Lemma~\ref{fs:lem:erreq} satisfies
$\norm\tau_{H^1_h}\le Ch^{1+\gamma}$.
\end{lemma}

\begin{proof}
We divide the residuals into two groups.
\begin{itemize}
\item \emph{Point forces and Faxén.} By Proposition~\ref{fs:prop:W2}, the residual at $\tilde Y$ is
$O(h^2+a^2)=O(h^2)$, and Proposition~\ref{prop:consist} applies to $\tilde Y+W_3$ since $\norm{W_3}_{C^{k_*}}\le h^{1/2}$. Adding $W_3$
changes the point-force velocity by $\partial_YI[\tilde Y]W_3$ plus a quadratic remainder whose $C^1$ norm is
$O(\norm{W_3}_{C^{k_*+1}}\norm{W_3}_{C^1})$. The first term is equal to $\mathcal L(t)W_3$ up to an error whose $C^1$ norm is
$O((h+a^2/h)\norm{W_3}_{C^{k_*+1}})$, where we used that $k_*+1$ derivatives suffice for the kernel expansion of Lemma~\ref{lem:Wwp}. By Proposition~\ref{fs:prop:W3} ($\norm{W_3}_{C^j}\le C_j\ell^{-j}\bar r$ for every $j$) and since $(k_*+2)\gamma=\frac12$, both errors are
$O(\ell^{-k_*-2}\bar r^2+h\ell^{-k_*-1}\bar r)=O(h^{3/2})$ in $C^1$. The Faxén term changes in $C^1$ by
$Ca^2h^{-1}\norm{W_3}_{C^2}=O(h^{2-2\gamma})$ (Lemma~\ref{fs:lem:faxsum}, applied along $\tilde Y+sW_3$).
\item \emph{The forcing of $W_3$.} The contribution of $\partial_tW_3$ is $\mathcal L W_3+\phi_\ell*\Psi^{Y_h}$, and the particle remainder at
$Y_h(\alpha_\cdot)$ is $r_i[Y_h]=\Psi^{Y_h}(\alpha_i)$ (relabeling). The residual is equal to
$\Psi^{Y_h}-\phi_\ell*\Psi^{Y_h}$ at the lattice points, and Theorem~\ref{fs:thm:stepi} implies that its $C^1$ norm is $\le C\ell\norm{\Psi^{Y_h}}_{C^2}\le C\ell\bar r=O(h^{1+\gamma})$.
\end{itemize}
The $C^1$ bounds imply $H^1_h$ bounds by the mean value theorem. As $\gamma=\frac1{2(k_*+2)}\le\frac15$, we have $\frac32\ge1+\gamma$ and $2-2\gamma\ge1+\gamma$; hence all the residuals are $O(h^{1+\gamma})$.
\end{proof}

\begin{lemma}[Dipole operators on perturbed lattices]\label{fs:lem:dipop}
Let $X^s=Y'_s(\alpha_\cdot)+e$, $s\in[0,1]$, where $Y'_s$ is a family of admissible sheets with
$\norm{\partial_sY'_s}_{C^{k_*}}\le\vartheta$, and $\norm{D_he}_\infty\le c_Y/8$, $L\norm{D_he}_\infty\le1$. Let $d^s_{ij}$ be the link vectors of $X^s$,
$\sigma^s_j=\partial_sY'_s(\alpha_j)$, and for sequences $\Theta=(\Theta_j)$ in $\mathrm{Sym}(3)$ let
\[
(\mathcal K_s\Theta)_i=\sum_{j\ne i}\mathcal D(d^s_{ij})[\Theta_j],\qquad(\mathcal K'_s\Theta)_i=\sum_{j\ne i}\partial_d\mathcal D(d^s_{ij})[\sigma^s_i-\sigma^s_j][\Theta_j].
\]
Then $\norm{\mathcal K_s\Theta}_2\le Ch^{-2}\norm\Theta_2$ and $\norm{\mathcal K'_s\Theta}_2\le C\vartheta h^{-2}\norm\Theta_2$, where $\norm\Theta_2=(h^2\sum\abs{\Theta_j}^2)^{1/2}$.
\end{lemma}

\begin{proof}
At $e=0$, $\mathcal D(d_{ij})=-\frac1{8\pi}\chi_3\,\partial G(Y'_s(\alpha_i)-Y'_s(\alpha_j))$ is $h^{-2}$ times a kernel of geometric type
(odd, degree $-2$; \eqref{eq:geomtype}, with $\chi_3$ replaced by $\chi$ up to a smooth kernel as in
Lemma~\ref{lem:kerdec}), and Lemma~\ref{lem:dcz} gives the operator bound $Ch^{-2}$. The kernel of $\mathcal K'_s$ is
$h^{-2}\partial_s$ of that kernel. By the computation carried out in the proof of Lemma~\ref{fs:lem:mult}, it is again
of class $\mathcal C_{-2}$ (the leading part $\nabla^2G(A\zeta)[\nabla\sigma\,\zeta]$ is odd), with constants $\le C\vartheta$, and its
operator norm is $\le C\vartheta h^{-2}$. For $e\ne0$, the kernels change by at most
$C\abs{hl}^{-3}\abs{e_{ij}}\le C\abs{hl}^{-2}\norm{D_he}_\infty$, respectively $C\abs{hl}^{-4}\abs{e_{ij}}\abs{\sigma_i-\sigma_j}\le C\vartheta\abs{hl}^{-2}\norm{D_he}_\infty$. By Schur's
test, this costs $Ch^{-2}L\norm{D_he}_\infty\le Ch^{-2}$, respectively $C\vartheta h^{-2}$.
\end{proof}

\begin{lemma}[Log-free derivatives of the remainder]\label{fs:lem:Dr}
Let $X=Y'(\alpha_\cdot)+e$ satisfy the assumptions of Lemma~\ref{fs:lem:dipop} and of
Proposition~\ref{fs:prop:N0} (for each $Y'_s$), with $a\le c_Yh/28$ and $\kappa\le\frac12$. Let $\Lambda_0=\abs Fa^3h^{-5}$, let $\xi$ be
a displacement, and let $\sigma_j=\partial_sY'_s(\alpha_j)$ for a family as in Lemma~\ref{fs:lem:dipop} with
$\vartheta\le Ch$. Then the directional derivatives of $r$ in the configuration satisfy
\[
\norm{D_\xi r[X]}_{\ell^2_h}\le C\Lambda_0\norm\xi_{\ell^2_h},\qquad\norm{D_\xi D_\sigma r[X]}_{\ell^2_h}\le Ch\Lambda_0\norm\xi_{\ell^2_h}.
\]
\end{lemma}

\begin{proof}
The particle velocities depend smoothly on the configuration (Lemma~\ref{fs:lem:ode}), and so
does the RPY part; hence $r$ is smooth, and the chain representation
(Lemma~\ref{fs:lem:chain}) can be differentiated term by term, since the differentiated series
converge by the bounds below. We write $\norm g_\infty=\max_iN(g_i)$, $\norm g_2=(h^2\sum_iN(g_i)^2)^{1/2}$,
$N_0'=C\abs Fh^{-2}$ (Proposition~\ref{fs:prop:N0}), and $\xi_{ij}=\xi_i-\xi_j$, $\sigma_{ij}=\sigma_i-\sigma_j$. We use the bounds of
Lemmas~\ref{fs:lem:ops} and~\ref{fs:lem:opsk}, the decomposition $\mathsf B=\mathcal D\circ\Theta+\mathsf R$ of
Lemma~\ref{fs:lem:dipole}, and the Schur sums $\sum_j\abs{d_{ij}}_\star^{-p}\le Ch^{-p}$ ($p=3,4$), $\sum_j(a\,\abs{d_{ij}}_\star^{-3}+1)\le Ch^{-2}$.
Note that $a^3h^{-4}N_0'\le C\kappa\abs Fh^{-3}$ and $a^3h^{-3}N_0'=C\Lambda_0$. By Schur's test, the operator with kernel
$A(d_{ij})$ has norm at most $C'\kappa$ for $\norm\cdot_2$ as well as for $\norm\cdot_\infty$. Taking $\delta_0$ smaller if necessary, we
assume $C'\kappa\le\frac12$ and we write $\kappa$ for $C'\kappa$ below.

\emph{Derivatives of the strains $g^{(\nu)}$.}
\begin{itemize}
\item We have $D_\xi g^{(0)}_i=\sum_j\partial U(d_{ij})[\xi_{ij}]$ with $\abs{\partial U}\le C\abs F\abs{d_{ij}}_\star^{-3}$, so that $\norm{D_\xi g^{(0)}}_2\le C\abs Fh^{-3}\norm\xi_2$.
The recursion $D_\xi g^{(\nu+1)}=-\sum_j(A_{ij}D_\xi g^{(\nu)}_j+\partial A(d_{ij})[\xi_{ij}]g^{(\nu)}_j)$ then gives
$\norm{D_\xi g^{(\nu)}}_2\le C(\nu+1)\kappa^{\max(\nu-1,0)}\abs Fh^{-3}\norm\xi_2$.
\item Applying Proposition~\ref{fs:prop:N0}(2) to the family $Y'_s$ at the
current value of $s$, we get $\norm{D_\sigma g^{(0)}}_\infty\le ChN_0'$. As $\abs{\partial A(d)[\sigma_{ij}]}\le Ca^3\abs{d_{ij}}_\star^{-4}\cdot h\abs{d_{ij}}$,
the recursion yields $\norm{D_\sigma g^{(\nu)}}_\infty\le C(\nu+1)\kappa^\nu hN_0'$.
\item For the mixed derivative,
\[D_\xi D_\sigma g^{(0)}_i=\sum_j\partial^2U(d_{ij})[\sigma_{ij},\xi_{ij}],\]
with a kernel $\le C\abs F\abs{d_{ij}}_\star^{-4}h\abs{d_{ij}}$, which gives
$\norm{D_\xi D_\sigma g^{(0)}}_2\le Ch\abs Fh^{-3}\norm\xi_2$. The recursion contains the four terms $\partial^2A[\sigma,\xi]g$,
$\partial A[\sigma]D_\xi g$, $\partial A[\xi]D_\sigma g$ and $AD_\xi D_\sigma g$, which are respectively bounded by
$Cha^3h^{-4}\kappa^\nu N_0'\norm\xi_2$, $Ch\kappa\norm{D_\xi g}_2$, $Ca^3h^{-4}(\nu+1)\kappa^\nu hN_0'\norm\xi_2$ and $\kappa\norm{D_\xi D_\sigma g}_2$.
We obtain $\norm{D_\xi D_\sigma g^{(\nu)}}_2\le C(\nu+1)^2\kappa^{\max(\nu-1,0)}h\abs Fh^{-3}\norm\xi_2$.
\end{itemize}

\emph{First derivative of $r$.} We have
$D_\xi r_i=-\sum_\nu\big(\mathsf SD_\xi g^{(\nu)}_i+\sum_j\mathsf B(d_{ij})D_\xi g^{(\nu)}_j+\sum_j\partial\mathsf B(d_{ij})[\xi_{ij}]g^{(\nu)}_j\big)$.
\begin{itemize}
\item The first term is $\le Ca^3\norm{D_\xi g}_2$.
\item In the second one, we split $\mathsf B=\mathcal D\circ\Theta+\mathsf R$. The $\mathcal D$ part is $\mathcal K_0(\Theta(D_\xi g))$, which is bounded by
$Ch^{-2}a^3\norm{D_\xi g}_2$ (Lemma~\ref{fs:lem:dipop}). The $\mathsf R$ part has a kernel $\le Ca^3(a\,\abs{d_{ij}}_\star^{-3}+1)$, and Schur's test
gives the bound $Ca^3h^{-2}\norm{D_\xi g}_2$.
\item The third term is $\le Ca^3h^{-3}N_0'\norm\xi_2$.
\end{itemize}
Summing over $\nu$, we get the bound $C(a^3h^{-2}\abs Fh^{-3}+a^3h^{-3}N_0')\norm\xi_2\le C\Lambda_0\norm\xi_2$.

\emph{Mixed derivative of $r$.} The derivative $D_\xi D_\sigma r_i$ is a sum over $\nu$ of five kinds of terms:
\begin{itemize}
\item $\mathsf SD_\xi D_\sigma g_i$: $\le Ca^3h\abs Fh^{-3}\norm\xi_2$.
\item $\sum_j\mathsf B_{ij}D_\xi D_\sigma g_j$: as above, $\le Ca^3h^{-2}\cdot h\abs Fh^{-3}\norm\xi_2=Ch\Lambda_0\norm\xi_2$.
\item $\sum_j\partial\mathsf B(d_{ij})[\sigma_{ij}]D_\xi g_j$. Its $\mathcal D$ part is $\mathcal K'_0(\Theta(D_\xi g))$, which is bounded by
$Ch\,h^{-2}a^3\norm{D_\xi g}_2$ (Lemma~\ref{fs:lem:dipop} with $\vartheta\le Ch$). The $\mathsf R$ part has a kernel
$\le Ca^3(a\,\abs{d_{ij}}_\star^{-4}+1)h\abs{d_{ij}}$, whose Schur sums are $\le Cha^3h^{-2}$. Both parts are $\le Ch\Lambda_0\norm\xi_2$.
\item $\sum_j\partial\mathsf B(d_{ij})[\xi_{ij}]D_\sigma g_j$: its kernel is $\le Ca^3\abs{d_{ij}}_\star^{-3}(\abs{\xi_i}+\abs{\xi_j})$ times $\norm{D_\sigma g}_\infty\le ChN_0'$, hence it is
$\le Ca^3h^{-3}hN_0'\norm\xi_2=Ch\Lambda_0\norm\xi_2$.
\item $\sum_j\partial^2\mathsf B(d_{ij})[\sigma_{ij},\xi_{ij}]g_j$: its kernel is $\le Ca^3(\abs{d_{ij}}_\star^{-4}+1)h\abs{d_{ij}}(\abs{\xi_i}+\abs{\xi_j})$ times $\kappa^\nu N_0'$, so that it is
$\le Cha^3h^{-3}N_0'\norm\xi_2=Ch\Lambda_0\norm\xi_2$.
\end{itemize}
The factors $(\nu+1)^2\kappa^{\max(\nu-1,0)}$ are summable since $\kappa\le\frac12$.
\end{proof}

\begin{lemma}[The Lipschitz term]\label{fs:lem:mixed}
Assume $L\norm{D_he}_\infty\le1$, $\norm{D_he}_\infty\le c_Y/8$, $\norm e_\infty\le1$, and $a\le\delta_0h$ with $\delta_0$ small. Then
\[
\norm{r[X]-r[Y_h]}_{H^1_h}\le\Lambda\norm e_{H^1_h},\qquad\Lambda=C\Lambda_0=C\bar\rho g\,(a/h)^3\le C\bar\rho g\,\delta_0^3.
\]
\end{lemma}

\begin{proof}
\emph{$\ell^2$ part.} We have $r[X]-r[Y_h]=\int_0^1D_er[Y_h+te]\dd t$, and every configuration $Y_h+te$ satisfies the
assumptions of Lemma~\ref{fs:lem:Dr}. Consequently, the $\ell^2_h$ norm is $\le C\Lambda_0\norm e_{\ell^2_h}$.

\emph{Discrete derivative.} With $X^{(k)}_j=X_{j+k}$, relabeling gives $r_{i+k}[X]=r_i[X^{(k)}]$. Let us introduce
$Y_{h,s}=Y_h+s\big(Y_h(\cdot+hk)-Y_h\big)$, a family of admissible sheets with $\norm{\partial_sY_{h,s}}_{C^{k_*}}\le Ch$, and
$\sigma_j=Y_h(\alpha_j+hk)-Y_h(\alpha_j)$, so that
\[
h\big(D_h^k(r[X]-r[Y_h])\big)_i=\big(r_i[Y_{h,1}+e^{(k)}]-r_i[Y_{h,1}+e]\big)+\int_0^1\!\!\int_0^1D_eD_\sigma r_i[Y_{h,s}+te]\dd t\dd s .
\]
The first term is equal to $\int_0^1D_{hD_h^ke}r[Y_{h,1}+e+thD_h^ke]\dd t$. Since $\norm{hD_he}_\infty\le c_Yh/8$ keeps the configurations admissible,
its $\ell^2_h$ norm is $\le C\Lambda_0h\norm{D_he}_{\ell^2_h}$ by Lemma~\ref{fs:lem:Dr}. The second term
is $\le Ch\Lambda_0\norm e_{\ell^2_h}$, again by Lemma~\ref{fs:lem:Dr}. Dividing by $h$, we obtain
$\norm{D_h(r[X]-r[Y_h])}_{\ell^2_h}\le C\Lambda_0\norm e_{H^1_h}$. Note that $\Lambda_0=\bar\rho g\,a^3h^{-3}$ since $\abs F=\bar\rho gh^2$.
\end{proof}

\begin{theorem}[Rigid spheres converge to the particle sheet]\label{fs:thm:main4}
Assume (H). There are $\delta_0>0$, depending only on the admissibility constants of $Y$ on
$[0,T]$, and $h_0,C>0$, depending on $T$ and the data, such that if $a\le\delta_0h$ and $h\le h_0$,
then the spheres do not touch on $[0,T]$, and for $t\le T$
\[
\max_i\abs{X_i(t)-V_dte_3-Y(t,\alpha_i)}\le Ch,\qquad W_1\Big(\sum_i\bar\rho h^2\delta_{X_i(t)-V_dte_3},\mu_t\Big)\le Ch .
\]
\end{theorem}

\begin{proof}
Fix $k_*$ as at the beginning of Section~\ref{fs:sec:stepiii} and $\gamma=\frac1{2(k_*+2)}$. We apply Proposition~\ref{fs:prop:boot} with
$\mathcal Z=\frac{a^2}hW_2+W_3$ (Propositions~\ref{fs:prop:W2} and~\ref{fs:prop:W3}; $\norm{\mathcal Z}_{C^{k_*}}\le h^{1/2}$ for $h$ small). The
conditions of Lemma~\ref{fs:lem:erreq} hold for $\delta_0$ small. On the bootstrap set, we have
$L\norm{D_he}_\infty\le C_q^{-1}\le1$, and Lemma~\ref{fs:lem:mixed} gives $\Lambda\le C\bar\rho g\,\delta_0^3$, while
Lemma~\ref{fs:lem:res3} gives $\bar\tau=Ch^{1+\gamma}$. Then $\mathcal E=T\bar\tau e^{(C_0+\Lambda)T}\le C_Th^{1+\gamma}$, and \eqref{fs:eq:close}
holds for $h\le h_0$, since $L\mathcal E/h\le C_TLh^{\gamma}$ and $L^{1/2}\mathcal E/h\le C_TL^{1/2}h^{\gamma}$. The claims then follow from Proposition~\ref{fs:prop:boot}, together with
\[
\abs{X_i-V_dte_3-Y(\alpha_i)}\le h\abs W+\delta_0^2h\abs{W_2}+\abs{W_3}+C_sL^{1/2}\mathcal E\le Ch ,
\]
where we used $\abs{W_3}\le C\bar r\le C\delta_0^3h$ (Proposition~\ref{fs:prop:W3}).
\end{proof}

\begin{remark}[Interpretation]
In the frame falling with the uniform drift $V_d$ (dominated by the
isolated Stokes velocity $F/(6\pi a)$), identical spheres placed on a smooth
sheet with the Moser spacing follow the Lagrangian sheet of Proposition~\ref{prop:eullag} up to an error
$O(h)$, on the whole interval of existence of the continuum solution, and their
empirical horizontal density converges to $m(t)$.
The Faxén correction is $O(a^2/h)$ and the reflections are $O(a^3/h^2)$. As both
are $O(\delta_0^2h)$, the leading discreteness effect at order $h$ is the point-lattice
correction $hW$ of Section~\ref{sec:lattice}, together with the corrections $\frac{a^2}hW_2$ and $W_3$ of the
same order.
The constant $\delta_0$ depends on the sheet on $[0,T]$ only through its
admissibility constants, which enter through $\kappa\le\frac12$ and the separation
of the spheres.
\end{remark}

\section{Unequal masses and the instability of the particle systems}\label{sec:beyond}
In Section~\ref{fs:sec:B2}, we consider spheres of unequal masses on a uniform lattice, which settle at different speeds
(Theorem~D, second part). In Sections~\ref{sec:pinstab}--\ref{sec:sinstab2}, we combine Theorems~B, C and~D to prove the
Crowley instability of the falling lattice (Theorem~E).

\subsection{Unequal masses and differential settling}\label{fs:sec:B2}\label{fs:sec7}

\paragraph{Setting.} Let $\eta_0,\rho\in C^\infty(\T^2)$ with $\rho>0$. All spheres have radius $a$.
The sphere $i$ has excess mass $\rho(\alpha_i)h^2$ and initial center $X_i(0)=(\alpha_i,\eta_0(\alpha_i))$. Since the
labels are uniform and the density is carried by the masses, no Moser map
is needed. The forces are $F_i=-gh^2\rho(\alpha_i)$ (vertical), $\bar F=gh^2\max\rho$, and we set
\[
\varepsilon=gh^2\Big(\frac1{6\pi a}+c_K\Big),\qquad
\Fx^\rho_i[X]=h^2\sum_{j\ne i}\Delta G^{\rm per}(X_i-X_j)e_3\,\rho(\alpha_j).
\]
By Corollary~\ref{pr:cor:unequal}, as long as (A1)--(A3) of Section~\ref{sec:reflections} hold and $\kappa\le\frac12$, we have
\begin{equation}\label{fs:eq:B2rpy}
\dot X_i=-\varepsilon\rho(\alpha_i)e_3-c_gh^2\sum_{j\ne i}G^{\rm per}(X_i-X_j)e_3\,\rho(\alpha_j)-\frac{c_ga^2}3\Fx^\rho_i[X]+r_i[X;F],
\end{equation}
where $\abs{r_i}\le C\bar Fa^3h^{-4}L^2$ and $r[X;F]$ is linear in the forces $F=(F_j)$. In contrast with the case of identical spheres, the self term
$-\varepsilon\rho(\alpha_i)e_3$ is not uniform, since heavier parts of the sheet settle faster, and we
keep it in the continuum model.

\subsubsection{The $\varepsilon$-sheet}

The continuum model with differential settling is, in Lagrangian form,
\begin{equation}\label{fs:eq:epssheet}
\partial_tY(\alpha)=-c_g\int_{\T^2}G^{\rm per}\big(Y(\alpha)-Y(\beta)\big)e_3\,\rho(\beta)\dd\beta-\varepsilon\,\rho(\alpha)\,e_3 .
\end{equation}
To write it in Eulerian form, we introduce the label density $q$ carried by the horizontal flow
of $v'$, which leads to the system
\begin{equation}\label{fs:eq:epssys}
\partial_t\eta+v'\cdot\nabla\eta=v_3-\varepsilon q,\qquad\partial_tm+\nabla\cdot(mv')=0,\qquad\partial_tq+v'\cdot\nabla q=0,
\end{equation}
with $v=v^{\rm per}[\eta,m]$ as in Section~\ref{sec:model} and data $(\eta_0,\rho,\rho)$. The velocity does not depend on $q$,
and it depends on $\eta$ only through the differences $\eta(x)-\eta(y)$. The mean of $\eta$,
which is no longer conserved, thus plays no role, and the estimates of Section~\ref{sec:model} hold
for $\eta\in H^s(\T^2)$ with nonzero mean. For $\varepsilon=0$, where Theorem~\ref{thm:lwp} assumes zero mean, we apply
this result to $\eta_0-\bar\eta_0$. The solution with data $\eta_0$ is that solution plus the constant $\bar\eta_0$,
and the Lagrangian sheet is translated vertically by $\bar\eta_0$. The mean $\bar\rho$ of $m$ is conserved, and we write
$m=\bar\rho+\tilde m$.

\begin{proposition}[The $\varepsilon$-sheet]\label{fs:prop:epsLWP}
Let $(\eta,m)$ be the solution of \eqref{eq:sys} on $\T^2$ with data $(\eta_0,\rho)$, with maximal
time $T^*$, and fix $T<T^*$. There is $\varepsilon_*>0$, depending on $T$ and the data, such
that for $0\le\varepsilon\le\varepsilon_*$:
\begin{enumerate}
\item \eqref{fs:eq:epssys} has a unique smooth solution $(\eta^\varepsilon,m^\varepsilon,q^\varepsilon)$ on $[0,T]$, and for every
$s\ge4$,
\[
\sup_{t\le T}\big(\norm{\eta^\varepsilon}_{H^s}+\norm{\tilde m^\varepsilon}_{H^{s-1}}+\norm{q^\varepsilon}_{H^s}\big)\le C_s,\qquad
\sup_{t\le T}\big(\norm{\eta^\varepsilon-\eta}_{H^s}+\norm{m^\varepsilon-m}_{H^{s-1}}\big)\le C_s\varepsilon ,
\]
with $C_s$ independent of $\varepsilon$.
\item Let $X^\varepsilon$ be the flow of $v'^\varepsilon$ with $X^\varepsilon(0,x)=x$, and
$Y^\varepsilon(t,\alpha)=\big(X^\varepsilon(t,\alpha),\eta^\varepsilon(t,X^\varepsilon(t,\alpha))\big)$. Then $Y^\varepsilon$ solves \eqref{fs:eq:epssheet} with density $\rho$ and
$Y^\varepsilon(0,\alpha)=(\alpha,\eta_0(\alpha))$. It is admissible on $[0,T]$ with constants independent of $\varepsilon$, and
$\sup_t(\norm{Y^\varepsilon-(\cdot,0)}_{C^k}+\norm{\partial_tY^\varepsilon}_{C^k})\le C_k$. For $\varepsilon=0$, $Y^0$ is the sheet of Proposition~\ref{prop:eullag}, and
\[
\sup_{t\le T}\norm{Y^\varepsilon-Y^0}_{C^1}\le C\varepsilon .
\]
\end{enumerate}
\end{proposition}

\begin{proof}
We write $U^\varepsilon=(\eta^\varepsilon,\tilde m^\varepsilon)$ and $v^\varepsilon=v^{\rm per}[\eta^\varepsilon,m^\varepsilon]$, and take $\varepsilon\le1$.

\emph{Step 1: a priori bounds and existence.} For $s\ge4$ let
$\mathcal H_s=\norm\eta_{H^s}^2+\norm{\tilde m}_{H^{s-1}}^2+\norm q_{H^s}^2$ (on $\T^2$, $\dot H^{-1}$ is implied by $L^2$ for $\tilde m$). Compared to
the energy estimate of Theorem~\ref{thm:lwp}, two new terms appear.
\begin{itemize}
\item The transport of $q$, for which
$\frac{\dd}{\dd t}\norm q_{H^s}\le C\big(\norm{\nabla v'}_\infty\norm q_{H^s}+\norm{v'}_{H^s}\norm{\nabla q}_\infty\big)$.
\item The source $-\varepsilon q$, which contributes at most $\varepsilon\norm q_{H^s}\norm\eta_{H^s}$.
\end{itemize}
Both terms being tame, Lemma~\ref{lem:vel} and Sobolev embedding give, as in Lemma~\ref{lem:persist},
\begin{equation}\label{fs:eq:epsenergy}
\frac{\dd}{\dd t}\mathcal H_s\le C(\mathcal H_4)\,\mathcal H_s ,
\end{equation}
where $C(\mathcal H_4)$ is independent of $\varepsilon\le1$. The existence on an interval depending only on $\mathcal H_4(0)$
follows from the Friedrichs regularization of Theorem~\ref{thm:lwp}, to which we add
$\partial_tq=-J_\nu(v'\cdot\nabla J_\nu q)$, where $J_\nu$ is the Friedrichs mollifier of that proof. By Lemma~\ref{lem:lipv}(2), this is again a Lipschitz ODE.
By \eqref{fs:eq:epsenergy}, the solution is smooth and can be extended as long as $\mathcal H_4$ stays
bounded. The uniqueness of smooth solutions follows from Step~2 applied to two
solutions with the same $\varepsilon$, with $\norm{\delta q}_{H^k}^2$ added to the energy. Indeed, $\delta q=q_1-q_2$ solves
$\partial_t\delta q+v_1'\cdot\nabla\delta q=-\delta v'\cdot\nabla q_2$, whose right-hand side is controlled by $\norm{q_2}_{W^{k+1,\infty}}$, finite for smooth
solutions, and the source contributes $\varepsilon\,\delta q$, which is treated like the transport terms.

\emph{Step 2: the difference.} Let $(\eta^\varepsilon,m^\varepsilon,q^\varepsilon)$ and $(\eta,m)$ be smooth on $[0,T']$ with
$\sup_t\norm{U^\varepsilon}_{Y^{k+3}}+\sup_t\norm U_{Y^{k+3}}+\sup_t\norm{q^\varepsilon}_{H^k}\le R$, $k\ge4$. With $\delta\eta=\eta^\varepsilon-\eta$,
$\delta m=m^\varepsilon-m$ (zero mean) and $\delta v=v^\varepsilon-v$, we have
\[
\partial_t\delta\eta+v'^\varepsilon\cdot\nabla\delta\eta=\delta v_3-\delta v'\cdot\nabla\eta-\varepsilon q^\varepsilon,\qquad
\partial_t\delta m+\nabla\cdot(\delta m\,v'^\varepsilon)=-\nabla\cdot(m\,\delta v').
\]
Let $D_k=\norm{\delta\eta}_{H^k}^2+\norm{\delta m}_{H^{k-1}}^2$, and recall from Lemma~\ref{lem:lipv}(2) that $\norm{\delta v}_{H^k}\le C(R)D_k^{1/2}$. The
transport terms are treated with the commutator estimate of Theorem~\ref{thm:lwp}, and they contribute $C(\norm{v^\varepsilon}_{W^{k,\infty}})D_k$, where we used $\norm{\nabla\delta\eta}_\infty+\norm{\nabla\delta m}_\infty\le CD_k^{1/2}$ for $k\ge4$. The
right-hand sides are bounded by
\[
\norm{\delta v'\cdot\nabla\eta}_{H^k}+\norm{\nabla\cdot(m\,\delta v')}_{H^{k-1}}\le C\big(\norm\eta_{W^{k+1,\infty}}+\norm m_{W^{k,\infty}}\big)\norm{\delta v}_{H^k}\le C(R)D_k^{1/2},
\]
and by $\varepsilon\norm{q^\varepsilon}_{H^k}\le\varepsilon R$. This gives $\frac{\dd}{\dd t}D_k^{1/2}\le C(R)D_k^{1/2}+\varepsilon R$, and, since $D_k(0)=0$,
\begin{equation}\label{fs:eq:epsdiff}
\sup_{t\le T'}D_k^{1/2}\le C(R,T)\,\varepsilon .
\end{equation}

\emph{Step 3: existence on $[0,T]$.} By Lemma~\ref{lem:persist}, $M_s:=\sup_{t\le T}\norm{U(t)}_{Y^s}<\infty$ for
every $s$. Let $T_1\le T$ be maximal such that $U^\varepsilon$ exists on $[0,T_1)$ and
$\norm{U^\varepsilon-U}_{Y^4}\le1$ there.
On $[0,T_1)$, we have $\norm{U^\varepsilon}_{Y^4}\le M_4+1$, hence $\norm{v^\varepsilon}_{W^{1,\infty}\cap H^4}\le C(M_4)$ by Lemma~\ref{lem:vel}, and
the transport estimate gives $\norm{q^\varepsilon}_{H^4}\le e^{C(M_4)T}\norm\rho_{H^4}$. Thus $\mathcal H_4\le K_4$, with $K_4$
independent of $\varepsilon$. Then \eqref{fs:eq:epsenergy} with $s=7$ gives $\mathcal H_7\le K_7$,
and \eqref{fs:eq:epsdiff} with $k=4$ and $R=R(K_7,M_7)$ gives $\norm{U^\varepsilon-U}_{Y^4}\le C_1\varepsilon$.
Let $\varepsilon_*=\min(1,1/(2C_1))$. For $\varepsilon\le\varepsilon_*$, the bound $\norm{U^\varepsilon-U}_{Y^4}\le\frac12$ holds on $[0,T_1)$.
If $T_1<T$, then $\mathcal H_4$ is bounded up to $T_1$; the solution can then be extended beyond $T_1$
and, by continuity, $\norm{U^\varepsilon-U}_{Y^4}\le1$ on a longer interval, which contradicts
maximality. Hence, $T_1=T$, and \eqref{fs:eq:epsenergy} for every $s$ (with $\mathcal H_4\le K_4$) together with
\eqref{fs:eq:epsdiff} for every $k$ give~(1).

\emph{Step 4: the Lagrangian sheet.} As in
Proposition~\ref{prop:eullag}(1), the flow $X^\varepsilon$ is a periodic diffeomorphism.
\begin{itemize}
\item By the Liouville formula, $m^\varepsilon(t,X^\varepsilon)\det\nabla X^\varepsilon=\rho$, and, by transport, $q^\varepsilon(t,X^\varepsilon(t,\alpha))=\rho(\alpha)$;
hence $\partial_t[\eta^\varepsilon(t,X^\varepsilon)]=(\partial_t\eta^\varepsilon+v'^\varepsilon\cdot\nabla\eta^\varepsilon)(X^\varepsilon)=v^\varepsilon_3(X^\varepsilon)-\varepsilon\rho$, and $\partial_tY^\varepsilon=v^\varepsilon(X^\varepsilon)-\varepsilon\rho e_3$.
\item The change of variables $x'=X^\varepsilon(t,\beta)$ of Proposition~\ref{prop:eullag}(3) turns $v^\varepsilon(X^\varepsilon(\alpha))$
into the integral in \eqref{fs:eq:epssheet}.
\end{itemize}
The admissibility and the $C^k$ bounds follow as in Proposition~\ref{prop:eullag}(4), using the
uniform bounds of~(1). In particular, $c_Y\ge\exp(-T\sup_{t,\varepsilon}\norm{\nabla v'^\varepsilon}_\infty)$. For $\varepsilon=0$, $q$ is not
used and $Y^0$ is the sheet of Section~\ref{sec:lattice}. The difference $\delta X=X^\varepsilon-X^0$ satisfies
$\partial_t\delta X=(v'^\varepsilon-v')(X^\varepsilon)+v'(X^\varepsilon)-v'(X^0)$. Differentiating once in $\alpha$, using
$\norm{v^\varepsilon-v}_{C^1}\le C\norm{v^\varepsilon-v}_{H^3}\le C\varepsilon$ and $\sup\norm v_{C^2}\le C$, and applying Gronwall's inequality, we get
$\norm{\delta X}_{C^1}\le C\varepsilon$. It follows that
$Y^\varepsilon_3-Y^0_3=\delta\eta(X^\varepsilon)+\eta(X^\varepsilon)-\eta(X^0)$ has a $C^1$ norm $\le C\varepsilon$.
\end{proof}

\subsubsection{The Faxén term and the reflections with unequal forces}

\begin{lemma}[Weighted Faxén sums]\label{fs:lem:B2fax}
Let $Y$ be admissible and $\rho$ smooth, and let
$S^{\Delta,\rho}_h(\alpha)=h^2\sum_{j\ne0}\Delta G^{\rm per}(\Phi(\alpha,hj))e_3\,\rho(\alpha-hj)$. Then
\[
S^{\Delta,\rho}_h(\alpha)=h^{-1}\rho(\alpha)Z_\Delta(\nabla Y(\alpha))+R^\rho_h(\alpha),\qquad\sup\abs{R^\rho_h}+\sup\abs{\nabla_\alpha R^\rho_h}\le C .
\]
Lemma~\ref{fs:lem:faxlip} and Proposition~\ref{fs:prop:fallback} hold for $\Fx^\rho$ in place of $\bar\rho\,\Fx$.
\end{lemma}

\begin{proof}
We write $\rho(\alpha-\zeta)=\rho(\alpha)-\zeta\cdot\nabla\rho(\alpha)+\rho_2(\alpha,\zeta)$, with $\abs{\nabla_\alpha^p\rho_2}\le C\abs\zeta^2$ for $p\le1$, and we treat the three resulting terms separately.
\begin{itemize}
\item The term $\rho(\alpha)S^\Delta_h(\alpha)$ is given by Lemma~\ref{fs:lem:faxsum}(2).
\item For the term with $-hj\cdot\nabla\rho(\alpha)$, we use the expansion in the proof of
Lemma~\ref{fs:lem:faxsum}. The leading part $\chi(\zeta)s^{-3}H_0(\alpha,\theta)\,\zeta\cdot\nabla\rho(\alpha)$ is odd and homogeneous
of degree $-2$, so that its sum over the symmetric punctured lattice vanishes. The
next part is $O(\abs{hj}^{-1})$, which sums to $O(1)$, and the smooth periodic part is
bounded.
\item The term with $\rho_2$ is $O(\abs{hj}^{-1})$, which again sums to $O(1)$.
\end{itemize}
The $\alpha$-derivatives can be treated in the same way.

In the proof of Lemma~\ref{fs:lem:faxlip}, the weight $\rho(\alpha_{i-l})$ is bounded in the $\ell^2$ part.
In the first group of the discrete derivative, the increment in $\alpha$ also falls on
the weight, which produces a term bounded by $Ch\norm{\nabla\rho}_\infty$ times the $\ell^2$ bound,
that is, of order $h$ times the previous bound. The proof of Proposition~\ref{fs:prop:fallback} involves only
the bounds of Lemmas~\ref{fs:lem:faxsum}(1) and~\ref{fs:lem:faxlip}.
\end{proof}

\begin{lemma}[The reflection remainder with unequal forces]\label{fs:lem:B2r}
Let the forces be $F_j=F(\alpha_j)$, where $F=-gh^2\rho$ with $\rho$ smooth. Then the results of
Sections~\ref{fs:sec:rdep} and~\ref{fs:sec:log} hold with $\abs F$ replaced by $\bar F$, with
constants that depend also on $\norm\rho_{C^4}$, and with the following changes.
\begin{enumerate}
\item In Proposition~\ref{fs:prop:Gamma} and Theorem~\ref{fs:thm:stepi}, the lattice $X^\beta$ carries the
forces $F^\beta_j=F(\beta+hj)$, and $\Psi(\beta)=r_0[X^\beta;F^\beta]$. Then $r_i[X^0;F]=\Psi(\alpha_i)$ and
$\norm\Psi_{C^2}\le Cg\norm\rho_{C^4}a^3h^{-2}$.
\item Lemma~\ref{fs:lem:mixed} holds for $r[\,\cdot\,;F]$, with $\Lambda=Cg\norm\rho_{C^4}(a/h)^3\le Cg\norm\rho_{C^4}\delta_0^3$.
\end{enumerate}
\end{lemma}

\begin{proof}
\emph{Linearity.} The single-sphere field, and then $U(d)$ and $U_{\rm self}$, are linear in the
force. The chain representation (Lemma~\ref{fs:lem:chain}) holds with
$g^{(0)}_i=U_{\rm self}[F_i]+\sum_{j\ne i}U(d_{ij})[F_j]$ and the same recursion. Lemmas~\ref{fs:lem:ops},
\ref{fs:lem:opsk}, \ref{fs:lem:strain}, \ref{fs:lem:l2lip}, \ref{fs:lem:dipole} and~\ref{fs:lem:dipop} either bound absolute values term by term or do not
involve the forces, and therefore hold with $\abs{F_j}\le\bar F$.

\emph{Proposition~\ref{fs:prop:N0}.} In~(1), the leading sum becomes
\[
\frac1{8\pi}\sum_{j\ne i}F_j\,\chi_3e(Ge_3)(d_{ij})=\frac{F_i}{8\pi}\sum_{j\ne i}\chi_3e(Ge_3)(d_{ij})+\frac1{8\pi}\sum_{j\ne i}(F_j-F_i)\,\chi_3e(Ge_3)(d_{ij}).
\]
The first sum is bounded by Lemma~\ref{fs:lem:mult}. In the second one,
$\abs{F_j-F_i}\le gh^2\norm{\nabla\rho}_\infty\abs{hl}$ and $\abs{e(Ge_3)(d_{ij})}\le C\abs{hl}^{-2}$, so that it is bounded by
$Cgh^2\sum_{0<\abs l\le n}\abs{hl}^{-1}\le Cgh^2\cdot h^{-2}$. In~(2), the forces are fixed. The
$s$-derivative of the second sum has the kernel bound $C\abs{hl}^{-3}\abs{\sigma_i-\sigma_j}\le Ch\abs{hl}^{-2}$, and it is bounded by
$h$ times the bound above, whereas the first sum is treated by Lemma~\ref{fs:lem:mult}. The
Taylor remainders involve only $\abs{F_j}\le\bar F$.

\emph{Lemma~\ref{fs:lem:Dr}.} Its proof involves only the bounds listed above.

\emph{Item~1.} Relabeling shifts the forces together with the positions, so that
\[
g^{(\nu)}_j[X^\beta;F^\beta]=g^{(\nu)}_0[X^{\beta+hj};F^{\beta+hj}]=:\Gamma^{(\nu)}(\beta+hj),
\]
and $r_i[X^0;F]=\Psi(\alpha_i)$. Now,
$\Gamma^{(0)}(\beta)=U_{\rm self}[F(\beta)]+\sum_{j\ne0}U(d_j(\beta))[F(\beta+hj)]$, and we split the leading part as in the previous
step, with $F(\beta+hj)-F(\beta)$ in place of $F_j-F_i$. A $\beta$-derivative falls either on the
kernel, which is treated as in Proposition~\ref{fs:prop:Gamma}, or on $F(\beta+hj)-F(\beta)$, whose
derivatives of order $p$ are bounded by $\norm F_{C^{p+1}}\abs{hj}$. Hence
$\sup N(\partial^p\Gamma^{(0)})\le Cg\norm\rho_{C^{p+1}}$ for $p\le3$, and the recursion is unchanged. The proof of
Theorem~\ref{fs:thm:stepi} goes through with these bounds.

\emph{Item~2.} The $\ell^2$ part is treated as before, with fixed forces. For the discrete
derivative, relabeling gives $r_{i+k}[X;F]=r_i[X^{(k)};F^{(k)}]$ with $F^{(k)}_j=F(\alpha_j+hk)$. By
linearity, $r_i[X^{(k)};F^{(k)}]=r_i[X^{(k)};F]+r_i[X^{(k)};\delta F]$ with $\delta F=F^{(k)}-F$, and similarly for $Y_h$. We get
\[
h\big(D_h^k(r[X;F]-r[Y_h;F])\big)_i=\mathrm I_i+\mathrm{II}_i,\qquad\mathrm{II}_i=r_i[X^{(k)};\delta F]-r_i[Y_h^{(k)};\delta F],
\]
where $Y_h^{(k)}$ is the lattice $Y_h(\alpha_\cdot+hk)$. The term $\mathrm I_i$ carries the fixed forces $F$, and the
proof of Lemma~\ref{fs:lem:mixed} bounds it by $Ch\Lambda\norm e_{H^1_h}$. In $\mathrm{II}_i$, we have $\delta F_j=\delta\tilde F(\alpha_j)$ with
$\delta\tilde F=F(\cdot+hk)-F$ and $\norm{\delta\tilde F}_{C^p}\le h\norm F_{C^{p+1}}$, that is, the forces are smooth and $h$ times
smaller. As $X^{(k)}-Y_h^{(k)}=e^{(k)}$, Lemma~\ref{fs:lem:Dr} then gives
$\norm{\mathrm{II}}_{\ell^2_h}\le Ch\Lambda\norm{e^{(k)}}_{\ell^2_h}=Ch\Lambda\norm e_{\ell^2_h}$, and the claim follows after dividing by $h$.
\end{proof}

\subsubsection{The theorem}

Let $\varepsilon\le\varepsilon_*$, and let $Y^\varepsilon$ be as in Proposition~\ref{fs:prop:epsLWP}. We build the correction fields
around $Y^\varepsilon$ with the density $\rho$ as follows.
\begin{itemize}
\item $W^\varepsilon$ solves \eqref{eq:Wcorr} with $Y^\varepsilon$ and $\rho$.
\item $W^\varepsilon_2$ solves \eqref{fs:eq:W2} with $Y^\varepsilon$ in place of $Y$, the weight $\rho(\beta)$ in the
integral, and the forcing $-\frac{c_g}3\rho(\alpha)Z_\Delta(\nabla Y^\varepsilon(\alpha))$.
\item $W^\varepsilon_3$ is given by Proposition~\ref{fs:prop:W3}, with the operator $\mathcal L(t)$ at $Y^\varepsilon(t)$ with
density $\rho$, with $\Psi$ as in Lemma~\ref{fs:lem:B2r}(1), and with
$\tilde Y=Y^\varepsilon+hW^\varepsilon+\frac{a^2}hW^\varepsilon_2$.
\end{itemize}
Since the term $-\varepsilon\rho e_3$ does not depend on $Y$, it drops out of all the linearizations. We set
$Y^\varepsilon_h=\tilde Y+W^\varepsilon_3$. By Lemma~\ref{lem:Wwp} and Proposition~\ref{fs:prop:W3}, the $C^{k_*}$ norms of $W^\varepsilon$, $W^\varepsilon_2$ and
$W^\varepsilon_3$ are bounded uniformly in $\varepsilon\le\varepsilon_*$, since those of $Y^\varepsilon$ are (Proposition~\ref{fs:prop:epsLWP}).

\begin{theorem}[Unequal masses]\label{fs:thm:B2}
Let $\eta_0,\rho\in C^\infty(\T^2)$, $\rho>0$, let $T<T^*$, and let $\varepsilon_*$ be as in
Proposition~\ref{fs:prop:epsLWP}. Set $c_0=g/(3\pi\varepsilon_*)$. There are $\delta_0>0$, depending only on the
admissibility constants of the sheets $Y^\varepsilon$, $\varepsilon\le\varepsilon_*$, and $h_0,C>0$, depending on $T$ and the data,
such that the following holds. If
\[
c_0h^2\le a\le\delta_0h\qquad\text{and}\qquad h\le h_0,
\]
then $0<\varepsilon\le\varepsilon_*$, the spheres do not touch on $[0,T]$, and for $t\le T$
\[
\max_i\abs{X_i(t)-Y^\varepsilon(t,\alpha_i)}\le Ch,\qquad
\max_i\abs{X_i(t)-Y^0(t,\alpha_i)}\le C\Big(h+\frac{h^2}a\Big).
\]
The empirical measure $\sum_i\rho(\alpha_i)h^2\delta_{X_i(t)}$ is within $Ch$ of $Y^\varepsilon(t)_\#(\rho\dd\alpha)$ in the
bounded-Lipschitz distance. The constants do not depend on $a$ or $\varepsilon$.
\end{theorem}

\begin{proof}
\emph{The parameter.} $\frac{gh^2}{6\pi a}\le\frac g{6\pi c_0}=\frac{\varepsilon_*}2$, and $gh^2\abs{c_K}\le Cgh^2\le\frac{\varepsilon_*}2$ for $h\le h_0$
(Remark~\ref{pr:rem:cK}), while $\varepsilon\ge gh^2(\frac1{6\pi\delta_0h}-C)>0$. Thus $0<\varepsilon\le\varepsilon_*$, and all the constants below
are uniform in $\varepsilon$.

\emph{Error equation.} Let $e_i=X_i-Y^\varepsilon_h(\alpha_i)$, and note that $e(0)=0$ since $X_i(0)=Y^\varepsilon(0,\alpha_i)$ and the
correction fields vanish at $t=0$. We subtract \eqref{fs:eq:epssheet}, evaluated along $Y^\varepsilon_h$, from
\eqref{fs:eq:B2rpy}. The self terms $-\varepsilon\rho(\alpha_i)e_3$ cancel; no change of frame is
needed, and $e$ satisfies the equation of Lemma~\ref{fs:lem:erreq}, with the following changes:
\begin{itemize}
\item the linear and quadratic parts of the point-force system carry the weights
$\rho(\alpha_j)$ (Lemmas~\ref{lem:dcz}--\ref{lem:quad} allow a smooth density);
\item the Faxén difference is $-\frac{c_ga^2}3(\Fx^\rho[X]-\Fx^\rho[Y^\varepsilon_h])$;
\item the remainder difference is $r[X;F]-r[Y^\varepsilon_h;F]$;
\item the residual is
\[
\begin{aligned}
\tau_i=\partial_tY^\varepsilon_h(\alpha_i)-\Big(&-\varepsilon\rho(\alpha_i)e_3-c_gh^2\sum_{j\ne i}G^{\rm per}\big(Y^\varepsilon_h(\alpha_i)-Y^\varepsilon_h(\alpha_j)\big)e_3\rho(\alpha_j)\\
&-\frac{c_ga^2}3\Fx^\rho_i[Y^\varepsilon_h]+r_i[Y^\varepsilon_h;F]\Big).
\end{aligned}
\]
\end{itemize}
Lemma~\ref{fs:lem:A123} applies to $Y^\varepsilon_h$ with $H_0=\sup_{t,\varepsilon}\abs{Y^\varepsilon_3}+1$, and Lemma~\ref{fs:lem:B2fax} replaces
Proposition~\ref{fs:prop:fallback}. Lemma~\ref{fs:lem:erreq} and Proposition~\ref{fs:prop:boot} then hold without change,
with $V_d=0$ and $Y^\varepsilon_h$ in place of $Y_h$.

\emph{Residual.} The proofs of Proposition~\ref{fs:prop:W2} and
Lemma~\ref{fs:lem:res3} give $\norm\tau_{H^1_h}\le Ch^{1+\gamma}$, with the following inputs:
\begin{itemize}
\item Proposition~\ref{prop:consist} with density $\rho$;
\item Lemma~\ref{fs:lem:B2fax} in place of Lemma~\ref{fs:lem:faxsum}(2);
\item $r_i[Y^\varepsilon_h;F]=\Psi(\alpha_i)$ with $\norm\Psi_{C^2}\le C\delta_0^3h$ (Lemma~\ref{fs:lem:B2r}(1)).
\end{itemize}
The term $-\varepsilon\rho e_3$ is part of $\partial_tY^\varepsilon$ and of the bracket, and cancels.

\emph{Lipschitz term.} By Lemma~\ref{fs:lem:B2r}(2), $\Lambda\le Cg\norm\rho_{C^4}\delta_0^3$.

\emph{Conclusion.} As in the proof of Theorem~\ref{fs:thm:main4},
$\mathcal E=T\bar\tau e^{(C_0+\Lambda)T}\le C_Th^{1+\gamma}$, and \eqref{fs:eq:close} holds for $h\le h_0$. The bootstrap set is therefore $[0,T]$,
the spheres do not touch, and
\[
\abs{X_i-Y^\varepsilon(\alpha_i)}\le h\abs{W^\varepsilon}+\delta_0^2h\abs{W^\varepsilon_2}+\abs{W^\varepsilon_3}+C_sL^{1/2}\mathcal E\le Ch .
\]
The second estimate follows from $\norm{Y^\varepsilon-Y^0}_{C^0}\le C\varepsilon\le C(h^2/a+h^2)$
(Proposition~\ref{fs:prop:epsLWP}(2)). For the measures, let $\varphi$ satisfy $\norm\varphi_\infty+\mathrm{Lip}(\varphi)\le1$. We have
\[
\Big|\sum_i\rho(\alpha_i)h^2\varphi(X_i)-\int\rho\,\varphi(Y^\varepsilon)\dd\alpha\Big|\le C\max_i\abs{X_i-Y^\varepsilon(\alpha_i)}+\Big|h^2\sum_i(\rho\,\varphi\circ Y^\varepsilon)(\alpha_i)-\int\rho\,\varphi\circ Y^\varepsilon\Big| .
\]
The last term is the error of a Riemann sum of a Lipschitz function, hence is $\le Ch$.
\end{proof}

\begin{remark}[Size of the differential settling]
For $c_0h^2\le a\le\delta_0h$, the differential settling is
of order $\varepsilon\asymp h^2/a\in[ch/\delta_0,\varepsilon_*]$, and it is never $o(h)$ in the admissible range, so that the particles follow the
$\varepsilon$-sheet rather than the original one. The lower bound $a\ge c_0h^2$ only ensures that the $\varepsilon$-sheet exists on the
given interval $[0,T]$, by perturbation from $\varepsilon=0$.
For $a\ll h^2$, on the other hand, $\varepsilon\to\infty$: heavy spheres fall away from light ones before
the collective dynamics acts, and the sheet description breaks down.
\end{remark}

\begin{remark}[The regime $a\sim h^2$ and the linear instability]
For $a=c\,h^2$ with $c\ge c_0$, the differential settling $\varepsilon$ is of order one and Theorem~\ref{fs:thm:B2} applies.
For $c<c_0$, nothing is proved, and the following discussion is heuristic. Linearizing \eqref{fs:eq:epssys} about
$\eta=0$, $m=q=m_0$, we get
\[
\partial_t\eta=-a_*\abs D^{-1}\tilde m-\varepsilon\tilde q,\qquad\partial_t\tilde m=-a_*m_0^2\abs D\eta,\qquad\partial_t\tilde q=0,
\]
where $a_*=g/(4\mu)$. The perturbation $\tilde q$ of the label density is frozen and enters only as a
constant forcing. The Crowley rate $\lambda=a_*\abs{m_0}$ is thus unchanged, and the
steady state of the forced system ($\eta=0$, $\tilde m=-(\varepsilon/a_*)\abs D\tilde q$) differs from
the initial state $\tilde m=\tilde q$ by $O(\varepsilon\abs D\tilde q+\tilde q)$, which then grows at the rate $\lambda$.
\end{remark}

\begin{figure}[t]
\centering
\includegraphics[width=\textwidth]{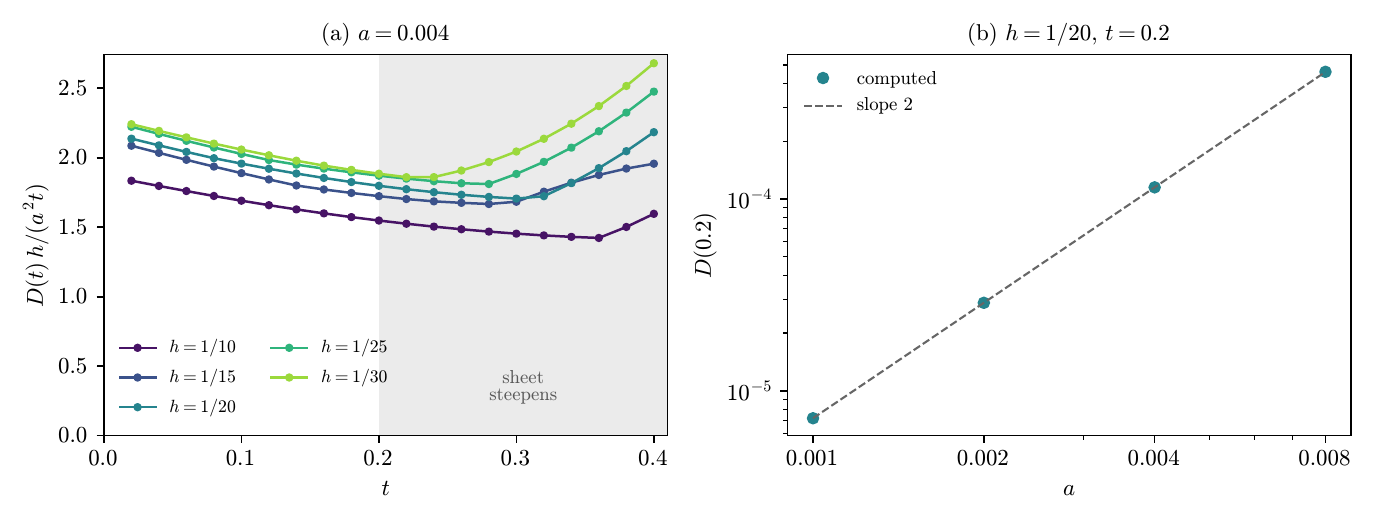}
\caption{RPY versus point-force dynamics for a free-space patch of particles with smoothly tapered masses
(Remark~\ref{fs:rem:rpynum}). $D(t)$ is the maximal deviation $\abs{(X^{\rm RPY}_i-X^{\rm PF}_i)-\text{mean}}$ in the
interior $\abs{x_k}<0.5$. (a) The normalized deviation $D(t)h/(a^2t)$ for $h=1/10,\dots,1/30$: it is of order one
and converges as $h\to0$ while the sheet is smooth on the lattice scale ($t\le0.2$), in agreement with the
Faxén contribution of size $a^2/h$; it grows only after the point-force sheet steepens (shaded). (b) At fixed $h$,
$D\propto a^2$.}
\label{fig:rpy}
\end{figure}

\begin{remark}[RPY numerics]\label{fs:rem:rpynum}
The script
\texttt{verify\_rpy\_sheet.py} integrates, in free space, an
$n\times n$ patch of identical particles on $[-1,1)^2$ with initial heights
$0.3e^{-\abs x^2/0.1}$, up to $T=0.4$. It runs the point-force dynamics and the RPY
dynamics (point force plus the Faxén term $\frac{a^2}3\Delta G$, the uniform self term being
dropped), and measures $D=\max_i\abs{(X^{\rm RPY}_i-X^{\rm PF}_i)-\text{mean}}$ (Figure~\ref{fig:rpy}).
\begin{itemize}
\item At fixed $h$, $D\propto a^2$ to three digits ($a=0.005,0.01$).
\item The instantaneous Faxén velocity at $t=0$ satisfies $h\max\abs{V^{\rm F}-\text{mean}}/a^2=1.87$,
$2.14$, $2.19$, $2.28$ for $h=0.1,0.067,0.05,0.04$, which is consistent with the convergence
$hS^\Delta_h\to Z_\Delta$ with an $O(h)$ error given by Lemma~\ref{fs:lem:faxsum}.
\item The accumulated deviation $Dh/(a^2T)$ in the interior $\abs{x_k}<0.5$ is $2.01$, $2.69$,
$3.24$, $3.71$ with a sharp patch edge, and $1.60$, $1.96$, $2.18$, $2.48$ when the masses are tapered smoothly to
$0$ at the edge. In every case, $D\ll h$ (e.g.\ $D=4\times10^{-4}$ for $h=0.04$,
$a=0.004$).
\end{itemize}
A second script, \texttt{diagnose\_rpy\_growth.py} (smooth
weights, $h=0.1,\dots,1/30$), shows that the growth of $Dh/a^2$ with $h$ is a late-time
effect.
\begin{itemize}
\item At $t=0.04$, the normalized deviation $Dh/(a^2t)$ is $1.80$, $2.04$, $2.09$, $2.17$, $2.20$,
and at $t=0.2$ it is $1.55$, $1.72$, $1.80$, $1.87$, $1.89$. Both sequences appear to converge, as expected for an $O(h)$ correction,
and the deviation grows only at $t=0.4$, where it takes the values $1.60,\dots,2.69$.
\item The lattice-scale part of the deviation is small: removing the modes with
wavelength $<4h$ changes its maximum by less than $6\%$.
\item The point-force solution itself becomes steep between $t=0.2$ and
$t=0.4$. At $t=0.2$, the maximal slope ($\approx0.5$) and the minimal spacing
($\approx0.78h$) are converged in $h$, whereas at $t=0.4$ the spacing has dropped to
$\approx0.42h$, the slope is $1.0$--$1.7$, and neither is converged.
\end{itemize}
This indicates that the continuum sheet approaches a strongly compressed and steep state
(Crowley-type clumping of the heavy bump), which the lattice no longer
resolves. The constants of Theorems~\ref{fs:thm:main4} and~\ref{fs:thm:B2} depend on
$\norm Y_{C^k}$ and $e^{CT}$, which become large in this regime. In the time window where
the solution is smooth, the scaling $D=O(a^2/h)$ predicted by
Proposition~\ref{fs:prop:fallback} holds with converged constants. This check does not test the higher reflections $O(a^3/h^2)$.
\end{remark}

\subsection{Crowley instability of the particle systems}\label{sec:pinstab}

The flat square lattice of identical point forces, or of identical rigid spheres, is an exact
solution of the particle dynamics: by the translation and reflection symmetries of the lattice, all
particles have the same velocity, and this velocity is vertical, so the lattice falls rigidly. We show that this state is
unstable at the continuum Crowley rate, by combining Theorem~\ref{thm:instabgen} with
Theorems~\ref{thm:conv} and~\ref{fs:thm:main4}. The instability develops on the time
$T_\varepsilon=\lambda^{-1}\log(\theta_0/\varepsilon)$, which tends to infinity as $\varepsilon\to0$. We therefore need
uniform bounds up to $T_\varepsilon$ along the unstable solutions
(Lemma~\ref{lem:unifinst}), and constants in the two derivation theorems that grow at most
exponentially in $T$, with a rate depending only on the geometry of the sheet
(Proposition~\ref{prop:Tdep}).

Throughout Sections~\ref{sec:pinstab}--\ref{sec:sinstab2}, $m_0>0$, $\lambda=a_*m_0$, and $U_*=(\eta_*,\tilde m_*)$ is a fixed pair of smooth functions on $\T^2$ with
zero mean whose growing part does not vanish, $P_+U_*\ne0$, that is, $\tilde m_*\ne m_0\abs D\eta_*$ (Theorem~\ref{thm:instabgen}). This condition holds
for an open and dense set of perturbations, for the growing modes of Theorem~\ref{thm:instab}, and for every pure
displacement $U_*=(\eta_*,0)$, $\eta_*\ne0$. Let $\theta_0$, $\varepsilon_0\le\theta_0$ and $d_0$ be as in Lemma~\ref{lem:unifinst} below, and note that
$\varepsilon_0=\theta_0$ for a growing mode. For $\varepsilon\in(0,\theta_0]$, we denote by $U^\varepsilon=(\eta^\varepsilon,\tilde m^\varepsilon)$ the solution with
data $\varepsilon U_*$, we write $m^\varepsilon=m_0+\tilde m^\varepsilon$, and we denote by $Y^\varepsilon$ its Lagrangian sheet
(Proposition~\ref{prop:eullag}), with label density $m_0+\varepsilon\tilde m_*$. As the particles considered below are identical, we
use uniform labels: let $X_0^\varepsilon$ be the Moser map of Lemma~\ref{fs:lem:moser} for the density $m_0+\varepsilon\tilde m_*$
(whose mean is $m_0$ since $\tilde m_*$ has zero mean), and set $Y^\varepsilon_u(t,\alpha)=Y^\varepsilon(t,X_0^\varepsilon(\alpha))$. The change of
variables $\beta=X_0^\varepsilon(\beta')$ shows that $Y^\varepsilon_u$ solves \eqref{eq:lagsheet} with the constant label density $m_0$
(Lemma~\ref{fs:lem:uniformlabels}). Throughout, $h=2\pi/n$ and $L=1+\log(1/h)$.

\begin{lemma}[Uniform bounds along the unstable solutions]\label{lem:unifinst}
There is $\theta_0\in(0,1]$, depending only on $m_0$ and $U_*$, such that for every $s\ge4$ there is $C_s$,
independent of $\varepsilon\in(0,\theta_0]$, with
\[
\mathcal N_s\big(U^\varepsilon(t)\big)\le C_s\,\varepsilon e^{\lambda t}\le C_s\theta_0\qquad(0\le t\le T_\varepsilon).
\]
Moreover $\norm{X_0^\varepsilon-\mathrm{id}}_{C^k}\le C_k\varepsilon$, and $Y^\varepsilon(t)$ and $Y^\varepsilon_u(t)$ are admissible for $t\le T_\varepsilon$ with
$c_Y\ge\frac14$ and constants $C_k$ independent of $\varepsilon$.
\end{lemma}

From now on, $\theta_0$ is fixed in this way, small enough for all the conditions `$\theta_0$ small' below (each depends only
on $m_0$ and $U_*$), and $\varepsilon_0$, $d_0$ are the constants of Theorem~\ref{thm:instabgen} for this $\theta_0$.

\begin{proof}
For $s=4$ the bound $\mathcal N_4(U^\varepsilon(t))\le2\varepsilon\mathcal N_4(U_*)e^{\lambda t}$ is part of
Theorem~\ref{thm:instabgen}, which holds for every smaller $\theta_0$ (with $\varepsilon_0$ and $d_0$ adapted). We also take
$\theta_0\norm{\tilde m_*}_\infty\le m_0/2$, so that the density $m_0+\varepsilon\tilde m_*$ is positive. Fix $s>4$ and compute $\frac{\dd}{\dd t}\mathcal N_s^2$ as in the proof of
Theorem~\ref{thm:instab}. The linear part
contributes at most $2\lambda\mathcal N_s^2$ (Lemma~\ref{lem:rate}), whereas the nonlinear terms are tame. More precisely, by
Lemma~\ref{lem:vel}, $\norm{v^B+v^Q}_{H^s}\le CM\,\mathcal N_s$ with $M\le C\mathcal N_4$ (Sobolev embedding) and
$\norm v_{H^s}\le C\mathcal N_s$; the transport commutators are bounded by
$C(\norm{\nabla v'}_\infty\mathcal N_s+\norm v_{H^s}\norm{\nabla\eta}_\infty)\le C\mathcal N_4\mathcal N_s$, and the product terms are estimated in the same way. Thus, as long as
$\mathcal N_4$ is below the smallness threshold in the proof of Theorem~\ref{thm:instab},
\[
\frac{\dd}{\dd t}\mathcal N_s\le(\lambda+C_s\mathcal N_4)\mathcal N_s ,
\]
which implies $\mathcal N_s(U^\varepsilon(t))\le\varepsilon\mathcal N_s(U_*)e^{\lambda t}\exp\big(C_s\int_0^t\mathcal N_4\big)$. The first claim then follows from
$\int_0^{T_\varepsilon}\mathcal N_4\le2\mathcal N_4(U_*)\theta_0/\lambda$.

For the sheets, Poincaré's inequality, Sobolev embedding and Lemma~\ref{lem:vel} give
$\norm{\eta^\varepsilon(t)}_{C^k}+\norm{v'(t)}_{C^k}\le C_k\varepsilon e^{\lambda t}$, whence $\int_0^{T_\varepsilon}\norm{v'}_{C^k}\le C_k\theta_0/\lambda$. As the flow $X$
of $v'$ satisfies $\partial_t\nabla X=\nabla v'(X)\nabla X$, we get $\norm{\nabla X(t)-I}_\infty\le\exp(\int_0^t\norm{\nabla v'}_\infty)-1\le C\theta_0$.
Differentiating $\partial_tX=v'(X)$ further and using an induction, we obtain $\norm{X(t)-\mathrm{id}}_{C^k}\le C_k\theta_0$. Since
$Y^\varepsilon=(X,\eta^\varepsilon\circ X)$, this yields $\norm{Y^\varepsilon(t)-(\cdot,0)}_{C^k}\le C_k\theta_0$ as well as
$\abs{Y^\varepsilon(\alpha)-Y^\varepsilon(\beta)}\ge\abs{X(\alpha)-X(\beta)}\ge(1-C\theta_0)\abs{\alpha-\beta}\ge\frac12\abs{\alpha-\beta}$ for $\theta_0$ small.
The construction of Lemma~\ref{fs:lem:moser} transports the uniform density to $m_0+\varepsilon\tilde m_*$ along a
velocity field $\nabla\psi/\varrho_s$ with $\Delta\psi=-\varepsilon\tilde m_*$, which is $O(\varepsilon)$ in every $C^k$ norm. This gives
$\norm{X_0^\varepsilon-\mathrm{id}}_{C^k}\le C_k\varepsilon$, and the composition $Y^\varepsilon_u$ is admissible with $c_Y\ge\frac14$ for $\theta_0$ small.
\end{proof}

\begin{proposition}[Dependence of the constants on $T$]\label{prop:Tdep}
Let $Y$ be a smooth solution of \eqref{eq:lagsheet} on $[0,T]$, admissible on $[0,T]$ with constants
$(c_Y,C_k)$, with label density $\rho$, $\norm\rho_{C^k}\le C_k$ (and $\rho\ge c_\rho>0$ in case (2)). There is $C_\sharp\ge1$,
depending only on $c_Y$, $c_\rho$ and finitely many $C_k$, and not on $T$, such that the following holds, with $L=1+\log(1/h)$.
\begin{enumerate}
\item The conclusions of Theorem~\ref{thm:conv} hold with $C=C_\sharp e^{C_\sharp T}$, provided $C_\sharp e^{C_\sharp T}hL\le1$.
\item In the setting (H) of Section~\ref{fs:sec:boot}, with $Y$ the sheet with uniform labels, the conclusions of
Theorem~\ref{fs:thm:main4} hold with $\delta_0$ depending only on $(c_Y,c_\rho,C_k)$ and with $C=C_\sharp e^{C_\sharp T}$, provided
$C_\sharp e^{C_\sharp T}h^\gamma L\le1$, where $\gamma$ is the exponent of Proposition~\ref{fs:prop:W3}.
\end{enumerate}
\end{proposition}

\begin{proof}
In the proofs of Theorems~\ref{thm:conv} and~\ref{fs:thm:main4}, the time $T$ enters only at the places
listed below. Everywhere else, the constants depend only on the admissibility constants of $Y$ and of
the comparison sheet $Y_h$, as well as on derivatives of $\rho$. We denote by $C$ any constant of this kind.

(a) \emph{Correction fields.} Recall that $W$ and $W_2$ solve linear equations $\partial_tV=\mathcal L(t)V+f$, $V(0)=0$, where
$\mathcal L(t)=L[Y(t)]$, with $\norm{\mathcal L(t)}_{H^k\to H^k}\le C_k$ (Lemma~\ref{lem:Wwp}) and $\sup_t\norm f_{H^k}\le C_k$ (Proposition~\ref{prop:consist} and
Lemma~\ref{fs:lem:faxsum}). Then $\norm{V(t)}_{H^k}\le C_kte^{C_kt}$, which gives $\sup_t(\norm W_{C^k}+\norm{W_2}_{C^k})\le Ce^{CT}$. The
solution operator used in Proposition~\ref{fs:prop:W3} satisfies the same bound, $C_T\le CTe^{CT}$. Since
$h^{-k_*\gamma}\bar r\le C\delta^3h^{1/2+2\gamma}$ there (the mollification scale being $h^\gamma$), the size and contraction conditions of that proposition read $Ce^{CT}h^{2\gamma}\le1$ and
$Ce^{CT}\delta^3h^{1/2}L^2\le\frac12$, and both of them follow from $C_\sharp e^{C_\sharp T}h^\gamma L\le1$ for $C_\sharp$ large.

(b) \emph{Comparison sheet and residual.} We deduce from (a) that $\norm{Y_h-Y}_{C^{k}}\le Ce^{CT}h^{\gamma}$ for $k\le k_*+2$ (with $\gamma=1$ in case (1), for all $k$);
thus $Y_h$ is admissible with constants $(c_Y/2,2C_k)$ under the stated condition. In particular, the
constants $C_0$ of the error equations (Lemmas~\ref{lem:dcz}, \ref{lem:dczD}, \ref{lem:quad} and
Lemma~\ref{fs:lem:erreq}) and $\Lambda\le C\bar\rho g\,\delta_0^3$ (Lemma~\ref{fs:lem:mixed}) do not depend on $T$, and neither
does $\delta_0$. The residuals are polynomial in the norms of the correction fields. This concerns the quadratic
term $I^{(2)}$ and $Z(\nabla Y_h)-Z(\nabla Y)$ in the proof of Theorem~\ref{thm:conv}, as well as the terms in the
proof of Lemma~\ref{fs:lem:res3}. This gives $\norm\tau_{H^1_h}\le Ce^{CT}h^2$ in case (1) and $\bar\tau\le Ce^{CT}h^{1+\gamma}$ in case (2).

(c) \emph{Gronwall and closing.} In case (1), we have $\norm{e(t)}_{H^1_h}\le Te^{C_0T}\sup\norm\tau_{H^1_h}\le Ce^{CT}h^2$, hence
$\norm{D_he}_\infty\le Ce^{CT}h\le\min(c_Y/32,1/(2L))$ (note that $c_{Y_h}\ge c_Y/2$), and the bootstrap closes. In case (2), we have
$\mathcal E=T\bar\tau e^{(C_0+\Lambda)T}\le Ce^{CT}h^{1+\gamma}$, and \eqref{fs:eq:close} holds since $L\mathcal E/h\le CLe^{CT}h^\gamma$.

(d) \emph{Conclusions.} We obtain $\abs{X_i-Y(\alpha_i)}\le h\abs W+\abs{e_i}\le Ce^{CT}h$ in case (1) and
$\abs{X_i-V_dte_3-Y(\alpha_i)}\le h\abs W+\delta_0^2h\abs{W_2}+\abs{W_3}+C_sL^{1/2}\mathcal E\le Ce^{CT}h$ in case (2). The measure
estimates follow as before, and the proposition is proved by taking $C_\sharp$ larger than all the constants $C$ above.
\end{proof}

\begin{theorem}[Crowley instability of sedimenting particles]\label{thm:pinstab}
Let $m_0>0$, $\lambda=gm_0/(4\mu)$, and let $U_*=(\eta_*,\tilde m_*)$ be smooth with zero mean and $\tilde m_*\ne m_0\abs D\eta_*$, as above; for
instance a growing mode of Theorem~\ref{thm:instab}, or $U_*=(\eta_*,0)$ with $\eta_*\ne0$. There are $\theta_0\ge\varepsilon_0>0$ and $d_1,c_*,h_0>0$ such that for $h\le h_0$ and
$h^{c_*}\le\varepsilon\le\theta_0$ the following holds, with $T_\varepsilon=\lambda^{-1}\log(\theta_0/\varepsilon)$ and
$S(t)=\max_i(X_i(t))_3-\min_i(X_i(t))_3$ the vertical spread of the particles.
\begin{enumerate}
\item \emph{Point forces.} $n^2$ identical point forces of mass $m_0h^2$, $h=2\pi/n$, evolve by \eqref{eq:particles} with the
periodic Stokeslet and without the self-settling term.
\item \emph{Rigid spheres.} $n^2$ identical rigid spheres of radius $a\le\delta_0h$ and excess mass
$m_0h^2$ settle in $\T^2\times\R$; here $\delta_0>0$ depends only on $m_0$ and $U_*$.
\end{enumerate}
In both cases the initial centers are $X_i(0)=\big(X_0^\varepsilon(\alpha_i),\varepsilon\eta_*(X_0^\varepsilon(\alpha_i))\big)$, a displacement of the flat
square lattice by $O(\varepsilon)$, since $\abs{X_0^\varepsilon(\alpha)-\alpha}\le C\varepsilon$. Then $S(0)\le2\varepsilon\norm{\eta_*}_\infty$, the particles do not collide on
$[0,T_\varepsilon]$, and
\[
S(t)\le C'\varepsilon e^{\lambda t}\quad(0\le t\le T_\varepsilon),\qquad S(T_\varepsilon)\ge d_1\quad\text{if }\varepsilon\le\varepsilon_0 ,
\]
with $C'$ independent of $\varepsilon$ and $h$; for a growing mode $\varepsilon_0=\theta_0$. For $\varepsilon=0$, $S\equiv0$.
\end{theorem}

\begin{proof}
By Lemma~\ref{lem:unifinst}, the sheets $Y^\varepsilon_u$ are admissible on $[0,T_\varepsilon]$ with constants
independent of $\varepsilon$, they have constant label density $m_0$, and $X_i(0)=Y^\varepsilon_u(0,\alpha_i)$. Both systems are thus in the setting of
Theorems~\ref{thm:conv} and~\ref{fs:thm:main4} (with $\bar\rho=m_0$).

Let $C_\sharp$ be the constant of Proposition~\ref{prop:Tdep} for these admissibility constants, enlarged so that
$C_\sharp\ge\lambda$, and let $\delta_0$ be the corresponding constant of Theorem~\ref{fs:thm:main4}. Let $\gamma\le1$ be the exponent of
Proposition~\ref{fs:prop:W3}, and set $c_*=\gamma\lambda/(2C_\sharp)\le\gamma/2$. For $\varepsilon\ge h^{c_*}$, $\theta_0\le1$ and $t\le T_\varepsilon$, we have
\[
e^{C_\sharp t}\le e^{C_\sharp T_\varepsilon}=(\theta_0/\varepsilon)^{C_\sharp/\lambda}\le h^{-\gamma/2},
\]
hence $C_\sharp e^{C_\sharp T_\varepsilon}h^\gamma L\le C_\sharp h^{\gamma/2}L\le1$ for $h\le h_0$. By Proposition~\ref{prop:Tdep} on $[0,T_\varepsilon]$,
there is no collision and
\[
\max_i\abs{X_i(t)-V\,te_3-Y^\varepsilon_u(t,\alpha_i)}\le C_\sharp h^{1-\gamma/2}\le C_\sharp\varepsilon\qquad(t\le T_\varepsilon),
\]
with $V=0$ for point forces and $V=V_d$ for spheres, where we used $c_*\le\gamma/2\le1-\gamma/2$ for the last inequality. A uniform
vertical translation does not change $S$.

\emph{Upper bound.} As the vertical coordinates of the sheet are given by $(Y^\varepsilon_u)_3=\eta^\varepsilon\circ X\circ X_0^\varepsilon$, their oscillation is
bounded by $2\norm{\eta^\varepsilon(t)}_\infty\le C\mathcal N_4(U^\varepsilon(t))\le C\varepsilon e^{\lambda t}$ (Lemma~\ref{lem:unifinst}). It follows that
$S(t)\le C\varepsilon e^{\lambda t}+2C_\sharp\varepsilon\le C'\varepsilon e^{\lambda t}$.

\emph{Lower bound.} Let $\varepsilon\le\varepsilon_0$. Then Theorem~\ref{thm:instabgen} gives $\norm{\eta^\varepsilon(T_\varepsilon)}_{L^2}\ge d_0$. Since $\eta^\varepsilon$ has zero mean and $\abs{\T^2}=4\pi^2$, its
oscillation is at least $\sup\abs{\eta^\varepsilon(T_\varepsilon)}\ge d_0/(2\pi)$. The map $X(T_\varepsilon,\cdot)\circ X_0^\varepsilon$ is a diffeomorphism of $\T^2$ with Lipschitz constant at most $2$, so the images of the lattice
points are $2h$-dense; since $\norm{\nabla\eta^\varepsilon}_\infty\le C\theta_0$, the vertical coordinates $(Y^\varepsilon_u)_3(T_\varepsilon,\alpha_i)$
have oscillation at least $d_0/(2\pi)-Ch$, which implies
\[
S(T_\varepsilon)\ge\frac{d_0}{2\pi}-Ch-2C_\sharp h^{1-\gamma/2}\ge\frac{d_0}{4\pi}=:d_1
\]
for $h\le h_0$. At $t=0$, $S(0)\le2\varepsilon\max\abs{\eta_*}$. If $\varepsilon=0$, the flat lattice falls rigidly, as noted at the beginning of this
section (the common velocity is vertical by the reflection $x'\mapsto-x'$), and $S\equiv0$.
\end{proof}

\begin{remark}
\begin{enumerate}
\item The spread grows from at most $2\varepsilon\norm{\eta_*}_\infty$ to at least $d_1=(d_1/\theta_0)\,\varepsilon e^{\lambda T_\varepsilon}$ in the time
$T_\varepsilon=\lambda^{-1}\log(\theta_0/\varepsilon)$ and, by the upper bound, no faster than $e^{\lambda t}$. It thus grows
at the continuum rate $\lambda=gm_0/(4\mu)$, for every $U_*$ outside the stable subspace $\tilde m_*=m_0\abs D\eta_*$ of the linearization,
which has infinite codimension. The perturbation is a smooth displacement of size $O(\varepsilon)$ of identical particles from the
square lattice. As in \cite{Crowley76}, the density perturbation comes from horizontal displacements of the particles.
If $\tilde m_*=0$, then $X_0^\varepsilon=\mathrm{id}$ and the initial
configuration is the vertical displacement $X_i(0)=(\alpha_i,\varepsilon\eta_*(\alpha_i))$ of the flat lattice.
\item The restriction $\varepsilon\ge h^{c_*}$, with the small exponent $c_*=\gamma\lambda/(2C_\sharp)$, is relaxed to
$\varepsilon\ge\exp(-h^{-1/4})$ for point forces (Section~\ref{sec:pinstab2}) and to $\varepsilon\ge\exp(-h^{-\gamma/4})$ for rigid spheres
(Section~\ref{sec:sinstab2}).
\item The constants $\theta_0,\varepsilon_0,d_1,C',c_*,h_0,\delta_0$ depend on $m_0$ and $U_*$ only.
\end{enumerate}
\end{remark}

\subsection{Point forces: arbitrarily small perturbations}\label{sec:pinstab2}

In Theorem~\ref{thm:pinstab}, the perturbation is required to be at least of size $h^{c_*}$ since the constants of
Theorems~\ref{thm:conv} and~\ref{fs:thm:main4} grow like $e^{C_\sharp T}$, where $C_\sharp$ may be much larger than the growth rate of the instability. For point forces,
we show that near the flat lattice the comparison error grows at the rate $\lambda$. The
condition on $\varepsilon$ becomes $\varepsilon\ge\exp(-h^{-1/4})$, which allows every power of $h$. The proof uses two facts: the
linearization of the particle system about the flat lattice is a Hermitian Fourier multiplier whose
spectrum lies below $\lambda$ (Lemmas~\ref{lem:disp} and~\ref{lem:dispbound}), and the consistency residual of the
comparison sheet vanishes on the flat lattice, hence is proportional to the amplitude of the
perturbation.

Throughout this section, the particles are identical, of mass $m_0h^2$, $h=2\pi/n$, and $x_i=(\alpha_i,0)$. As observed above,
$V_0e_3:=-c_gm_0h^2\sum_{j\ne i}G^{\rm per}(x_i-x_j)e_3$ does not depend on $i$ and is vertical, and $x_i+V_0te_3$ solves
\eqref{eq:particles} (periodic Stokeslet, without self-mobility). For $\omega\in\R^2\setminus2\pi\Z^2$, we introduce
\begin{equation}\label{eq:Sewald}
\mathcal S(\omega)=\sum_{j\ne0}j\,f(\abs j)\sin(\omega\cdot j)-2\pi\sum_{k\in\Z^2}\frac{q_k}{\abs{q_k}}\,\mathrm{erfc}\Big(\frac{\abs{q_k}}{2b}\Big),\qquad q_k=2\pi k-\omega,
\end{equation}
where $b=1.2$ and $f(r)=\mathrm{erfc}(br)r^{-3}+2b\pi^{-1/2}e^{-b^2r^2}r^{-2}$. Both series converge absolutely and $\mathcal S$ does not depend
on $b>0$; it is the Ewald form of the formal lattice sum $\sum_{j\ne0}j\sin(\omega\cdot j)\abs j^{-3}$, which is not absolutely convergent
(see the proof of Lemma~\ref{lem:disp}). We further set $\mathcal S(0)=0$. On
vectors $u=(u_i)\in(\mathbb C^3)^{n^2}$, we use the discrete Fourier transform $\hat u(k)=h^2\sum_iu_ie^{-ik\cdot\alpha_i}$, $k\in(\Z/n\Z)^2$,
represented with $\abs{k_1},\abs{k_2}\le n/2$, as well as the Hilbert norm
$\abs u_{1,h}^2=\norm u_{\ell^2_h}^2+\sum_{l=1,2}\norm{D_h^lu}_{\ell^2_h}^2$, which is equivalent to $\norm u_{H^1_h}$ with absolute constants and
is diagonal in $k$.

\begin{lemma}[Discrete dispersion relation]\label{lem:disp}
The linearization of the particle system at the flat lattice, in the frame moving with velocity $V_0e_3$,
is $\dot u=A_hu$ with
\[
\widehat{A_hu}(k)=c_gm_0\,\mathfrak A(hk)\,\hat u(k),\qquad
\mathfrak A(\omega)=\begin{pmatrix}0&0&-i\mathcal S_1(\omega)\\0&0&-i\mathcal S_2(\omega)\\i\mathcal S_1(\omega)&i\mathcal S_2(\omega)&0\end{pmatrix}.
\]
The matrix $\mathfrak A(\omega)$ is Hermitian, with eigenvalues $0$ and $\pm\abs{\mathcal S(\omega)}$. The flat-sheet limit is $\mathcal S(h\xi)\to2\pi\xi/\abs\xi$
as $h\to0$, and $2\pi c_gm_0=\lambda$.
\end{lemma}

\begin{proof}
For $u_i=X_i-x_i-V_0te_3$, we have $(A_hu)_i=-c_gm_0h^2\sum_{j\ne i}\nabla G^{\rm per}(x_i-x_j)[u_i-u_j]e_3$. Since the Stokes system is invariant under
the reflection $y_3\mapsto-y_3$, $G^{\rm per}_{33}$ is even and $G^{\rm per}_{\alpha3}$ ($\alpha=1,2$) is odd in $w_3$. Hence, at $w=(w',0)$, the
derivatives $\partial_\beta G^{\rm per}_{\alpha3}$ and $\partial_3G^{\rm per}_{33}$ vanish ($\beta=1,2$), and only $\partial_\beta G^{\rm per}_{33}$ and $\partial_3G^{\rm per}_{\alpha3}$ remain. For
the free Stokeslet, they are equal to $-w_\beta\abs w^{-3}$ and $w_\alpha\abs w^{-3}$. By \eqref{eq:Gper}, for $\xi\ne0$, the Fourier coefficients of
$w'\mapsto\partial_\beta G^{\rm per}_{33}(w',0)$ and $w'\mapsto\partial_3G^{\rm per}_{\alpha3}(w',0)$ are those of $-w_\beta\abs w^{-3}$ and $w_\alpha\abs w^{-3}$, and
their zero modes vanish. We split these periodic kernels as in Ewald's method. The part with $\mathrm{erfc}(b\abs w)$ is the
absolutely convergent image sum of a Gaussian-damped kernel, whereas the part with $\mathrm{erf}(b\abs w)$ is a smooth periodic
function whose Fourier coefficients are damped by $\mathrm{erfc}(\abs\xi/2b)$. For $u_i=ve^{ik\cdot\alpha_i}$, we have
$u_i-u_j=v(1-e^{-ihk\cdot l})e^{ik\cdot\alpha_i}$ with $\alpha_i-\alpha_j=hl$ on $\T^2$, and that $h^2\abs{hl}^{-3}hl=l\abs l^{-3}$. We sum the first part
over the lattice and the images, and the second one by aliasing (Poisson summation), using
$\int_{\R^2}e^{-iq\cdot x}\mathrm{erf}(b\abs x)\abs x^{-1}\dd x=2\pi\abs q^{-1}\mathrm{erfc}(\abs q/2b)$. This gives absolutely convergent series, in which the
terms with $1$ and with $\cos(hk\cdot l)$ cancel by oddness, and we obtain $\mathfrak A(hk)$ with $\mathcal S$ given by
\eqref{eq:Sewald}. For $k=0$, the right-hand side vanishes and $\mathfrak A(0)=0$. The matrix is Hermitian since $\mathcal S$ is real, and
$\mathfrak A\,(\mp i\mathcal S,\abs{\mathcal S})^T=\pm\abs{\mathcal S}(\mp i\mathcal S,\abs{\mathcal S})^T$, while $(\mathcal S_2,-\mathcal S_1,0)^T$ belongs to the kernel. The limit follows from Lemma~\ref{lem:dispbound}
below (region~I) and the oddness of $\mathcal S$.
\end{proof}

\begin{lemma}[Bound on the discrete dispersion relation]\label{lem:dispbound}
For $\omega\in[-\pi,\pi]^2\setminus\{0\}$,
\[
\abs{\mathcal S(\omega)}\le2\pi-1.7\min\big(\abs\omega,\tfrac14\big).
\]
In particular, $\mathrm{Re}\,\langle u,A_hu\rangle\le\lambda\abs u_{1,h}^2$ for the inner product of $\abs\cdot_{1,h}$, and the same holds for
$\norm\cdot_{\ell^2_h}$.
\end{lemma}

\begin{proof}
The proof is computer-assisted. The script \texttt{verify\_dispersion\_bound\_arb.py} (directory \texttt{anc})
works in ball arithmetic (Arb, through python-flint), so that every computed number is a rigorous enclosure. The
truncated tails of both series in \eqref{eq:Sewald} are bounded explicitly (by $10^{-37}$) and added to the radii. By
\eqref{eq:Sewald}, for $\omega\in[-\pi,\pi]^2\setminus\{0\}$,
\[
\mathcal S(\omega)=2\pi\frac{\omega}{\abs\omega}\,\mathrm{erfc}\Big(\frac{\abs\omega}{2b}\Big)+P(\omega),\qquad
P(\omega)=\sum_{j\ne0}j\,f(\abs j)\sin(\omega\cdot j)-2\pi\sum_{k\ne0}\frac{q_k}{\abs{q_k}}\mathrm{erfc}\Big(\frac{\abs{q_k}}{2b}\Big),
\]
where $P$ is smooth and odd since $\abs{q_k}\ge\pi$ for $k\ne0$.

\emph{Region I, $\abs\omega\le\frac14$.} By the lattice symmetries, $DP(0)=\mu_1I$, and Taylor's formula gives
$\abs{P(\omega)-\mu_1\omega}\le\frac16C_3\abs\omega^3$, with $C_3$ a bound for $D^3P$ on the disc. As $\omega/\abs\omega$ and $\mu_1\omega$ are parallel, we get
$\abs{\mathcal S(\omega)}\le2\pi\,\mathrm{erfc}(\abs\omega/2b)+\mu_1\abs\omega+\frac16C_3\abs\omega^3$. Using $\mathrm{erfc}(x)\le1-2x/\sqrt\pi+2x^3/(3\sqrt\pi)$, we obtain
\[
\frac{2\pi-\abs{\mathcal S(\omega)}}{\abs\omega}\ge\frac{2\sqrt\pi}b-\mu_1-\abs\omega^2\Big(\frac{\sqrt\pi}{6b^3}+\frac{C_3}6\Big),
\]
where the right-hand side is decreasing in $\abs\omega$. The script encloses $\mu_1\in1.00395729151\pm2\cdot10^{-12}$ and $C_3\le2.633$, and the right-hand side at
$\abs\omega=\frac14$ is at least $1.912$.

\emph{Region II, $\abs\omega\ge\frac14$.} By the symmetries $\mathcal S(R\omega)=R\mathcal S(\omega)$ of the square lattice, it suffices to treat the
triangle $0\le\omega_2\le\omega_1\le\pi$. The script covers it by squares, which are subdivided adaptively. On a square with center $c$ and
half-diagonal $\rho$, it encloses $\abs{\mathcal S(c)}$ and accepts the square if $\abs{\mathcal S(c)}+M_\square\rho<2\pi-1.7\cdot\frac14$, where $M_\square$ is either an explicit bound
for $\abs{D\mathcal S}$ on the square or an enclosure of $\sup\abs{\nabla\abs{\mathcal S}}$ obtained by evaluating $\mathcal S$ and $D\mathcal S$ on the whole square in
ball arithmetic. The squares inside the disc $\abs\omega<\frac14$ are left to region~I. The squares are slightly enlarged so that they
cover the triangle although their centers are floating-point numbers. About $3200$ squares are examined.

The last statement follows from Lemma~\ref{lem:disp}: the inner products are diagonal in $k$ and
$c_gm_0\abs{\mathcal S(hk)}\le2\pi c_gm_0=\lambda$.
\end{proof}

\begin{remark}
The script also gives $2\sqrt\pi/b-\mu_1=1.95013246000\pm10^{-12}$, which agrees to all computed digits with $-Z/2$, where $Z=4\zeta(\frac12)\beta(\frac12)$ is the lattice constant of
Section~\ref{sec:lattice}. Assuming this identity, we have $\abs{\mathcal S(\omega)}=2\pi+\frac12Z\abs\omega+O(\abs\omega^3)$, and the growth rate of the lattice mode with
wavevector $\xi$ is $\lambda\big(1+\frac Z{4\pi}h\abs\xi+O(h^3\abs\xi^3)\big)$, that is, below the continuum rate by $0.31\,\lambda h\abs\xi$. For $\xi=(1,0)$ and $n=16,24,32$, Lemma~\ref{lem:disp} predicts
the rates $0.878\lambda$, $0.919\lambda$, $0.939\lambda$, whereas the uncorrected lattice computations behind Remark~\ref{rem:sheetnum} give
$0.869\lambda$, $0.913\lambda$, $0.935\lambda$ (fitted on $1\le\lambda t\le2$; \texttt{anc/sheet\_runs/lin.log}). By Lemma~\ref{lem:dispbound}
and the expansion, the longest lattice waves are the most unstable for $h$ small, as in Crowley's lattice
analysis \cite{Crowley76} ($\abs{\mathcal S}$ is not monotone along every ray, however).
\end{remark}

\begin{proposition}[Comparison near the flat lattice]\label{prop:sharperr}
Let $\varepsilon\in(0,\theta_0]$ and let $X_i$ be the point forces of Theorem~\ref{thm:pinstab}(1), and
$\tilde X_i=X_i-V_0te_3$. There are $C,c,h_0>0$, independent of $\varepsilon$ and $h$, such that if $h\le h_0$ and
$hL(1+T_\varepsilon)^3\le c$, then the particles do not collide on $[0,T_\varepsilon]$ and
\[
\max_i\abs{\tilde X_i(t)-Y^\varepsilon_u(t,\alpha_i)}\le Ch(1+t)\,\varepsilon e^{\lambda t}\qquad(0\le t\le T_\varepsilon).
\]
\end{proposition}

\begin{proof}
Let us write $Y=Y^\varepsilon_u$ and $Y_0(\alpha)=(\alpha,0)$, and recall that the label density is $m_0$ (uniform labels). The constants $C$ depend only on
$m_0$, $U_*$ and the number of derivatives used.

\emph{Step 1: the sheet is close to flat.} Recall from the proof of Lemma~\ref{lem:unifinst} that $\norm{X(t)-\mathrm{id}}_{C^k}\le\int_0^t\norm{v'}_{C^k}\le C_k\varepsilon e^{\lambda t}$,
$\norm{\eta^\varepsilon(t)}_{C^k}\le C_k\varepsilon e^{\lambda t}$ and $\norm{X_0^\varepsilon-\mathrm{id}}_{C^k}\le C_k\varepsilon$. This implies $\norm{Y(t)-Y_0}_{C^k}\le C_k\varepsilon e^{\lambda t}$.

\emph{Step 2: the correction $W$ grows at the rate $\lambda$.} Let $W$ be the solution to
$\partial_tW=L[Y]W-c_gm_0\big(Z(\nabla Y)-Z(\nabla Y_0)\big)$, $W(0)=0$, which is \eqref{eq:Wcorr} written in the moving frame. At the flat sheet,
$L[Y_0]$ is the Fourier multiplier with symbol $c_gm_0\,2\pi\big(\begin{smallmatrix}0&-i\hat\xi\\ i\hat\xi^T&0\end{smallmatrix}\big)$, $\hat\xi=\xi/\abs\xi$ (the continuum
analogue of Lemma~\ref{lem:disp}, computed with Lemma~\ref{lem:FThom}). As it is Hermitian with norm $\lambda$, we have
$\langle W,L[Y_0]W\rangle_{H^k}\le\lambda\norm W_{H^k}^2$. The kernel of $L[Y]-L[Y_0]$ is the difference of two kernels of class $\mathcal C_{-2}$, and the polar
structure (Lemma~\ref{lem:polar}) along the segment $Y_0+s(Y-Y_0)$ implies that its coefficients are bounded by $C\norm{Y-Y_0}_{C^{k'}}$. The
proof of Lemma~\ref{lem:Wwp} involves nothing but the polar form $s^{-2}H$ of the kernel with $H(\alpha,0,\cdot)$ odd (a property that $H-H_0$
inherits); it gives $\norm{(L[Y]-L[Y_0])W}_{H^k}\le C\varepsilon e^{\lambda t}\norm W_{H^k}$. Moreover, the forcing is bounded by $C\varepsilon e^{\lambda t}$ in
$H^k$ since $A\mapsto Z(A)$ is smooth. We obtain
$\frac{\dd}{\dd t}\norm W_{H^k}\le(\lambda+C\varepsilon e^{\lambda t})\norm W_{H^k}+C\varepsilon e^{\lambda t}$ and, as $\int_0^{T_\varepsilon}\varepsilon e^{\lambda t}\dd t\le\theta_0/\lambda$,
\[
\norm{W(t)}_{H^k}\le C_kt\,\varepsilon e^{\lambda t}\le C_kT_\varepsilon\theta_0\qquad(t\le T_\varepsilon).
\]

\emph{Step 3: the residual is proportional to the amplitude.} Consider $Y_h=Y+hW$ and
$\tau_i=\partial_tY_h(\alpha_i)+c_gm_0h^2\sum_{j\ne i}G^{\rm per}\big(Y_h(\alpha_i)-Y_h(\alpha_j)\big)e_3+V_0e_3$. By Proposition~\ref{prop:consist},
$V_0e_3=-c_g\big(hm_0Z(\nabla Y_0)+\Upsilon_h[Y_0]\big)$, where $\Upsilon_h[Y]$ denotes the remainder of Proposition~\ref{prop:consist} for $Y$ and the
density $m_0$. The computation in the proof of Theorem~\ref{thm:conv} gives
\[
\tau=c_ghm_0\big(Z(\nabla Y_h)-Z(\nabla Y)\big)+c_g\big(\Upsilon_h[Y_h]-\Upsilon_h[Y_0]\big)+c_gh^2I^{(2)} ,
\]
evaluated at the lattice points. The first term is bounded by $Ch^2\norm W_{C^2}$ and the last one by $Ch^2\norm W_{C^2}^2$. For the
second one, the derivative of $\Upsilon_h$ along $Y_s=Y_0+s(Y_h-Y_0)$ is the remainder of the same lattice-sum comparison for the
kernel $\nabla G^{\rm per}(\Phi_s)[\Phi_h-\Phi_0]e_3m_0$, where $\Phi_h-\Phi_0$ is built from $Y_h-Y_0$ as in Lemma~\ref{lem:polar}. This kernel has the
polar structure used in the proof of Proposition~\ref{prop:consist}, with coefficients bounded by $C\norm{Y_h-Y_0}_{C^{k}}$. Its
$h$-term is $hm_0Z_\kappa$ with $\kappa(\zeta)=\nabla G(\nabla Y_s\zeta)[\nabla(Y_h-Y_0)\zeta]e_3$, which equals $\partial_s\big(hm_0Z(\nabla Y_s)\big)$ by the linearity
and continuity of $\kappa\mapsto Z_\kappa$, and the remaining terms of that proof are linear in the coefficients. Consequently, that proof
gives $\abs{\partial_s\Upsilon_h}+\abs{\nabla\partial_s\Upsilon_h}\le Ch^2\norm{Y_h-Y_0}_{C^k}$. Together with Steps~1 and~2, we get
\[
\abs{\tau(t)}_{1,h}\le Ch^2\big(\varepsilon e^{\lambda t}+\norm{W}_{C^k}+\norm W_{C^k}^2\big)\le Ch^2(1+T_\varepsilon)^2\varepsilon e^{\lambda t}.
\]

\emph{Step 4: the error grows at the rate $\lambda$.} For $hT_\varepsilon\theta_0$ small, $Y_h$ is admissible with constants independent of
$\varepsilon$ and $h$. The error $e_i=\tilde X_i-Y_h(\alpha_i)$, $e(0)=0$, solves the equation derived in the proof of Theorem~\ref{thm:conv},
$\dot e=\mathcal L_he+\mathcal Q_h[e]-\tau$ with $\mathcal L_he=\mu e-T_h[\mathcal M]e$, $\mathcal M$ built from $Y_h$. Note that, for $Y_h=Y_0$, we have $\mathcal L_h=A_h$. As in Step~2,
$\mathcal M-\mathcal M_0$ has the polar form of the class $\mathcal C_{-2}$, with coefficients bounded by $C\norm{Y_h-Y_0}_{C^k}\le C\varepsilon e^{\lambda t}$. The proofs of Lemmas~\ref{lem:dcz}
and~\ref{lem:dczD} rely on this polar form alone and give $\abs{(\mathcal L_h-A_h)e}_{1,h}\le C\varepsilon e^{\lambda t}\abs e_{1,h}$. Combined with Lemmas~\ref{lem:dispbound} and~\ref{lem:quad}, this yields
\[
\frac{\dd}{\dd t}\abs e_{1,h}\le\big(\lambda+C\varepsilon e^{\lambda t}+CL\norm{D_he}_\infty\big)\abs e_{1,h}+\abs\tau_{1,h}
\]
as long as $\norm{D_he}_\infty\le c_Y/16$. Let $T_1\le T_\varepsilon$ be maximal such that $L\norm{D_he(t)}_\infty\le\varepsilon e^{\lambda t}$ on $[0,T_1]$ (for $\theta_0$ small,
this also gives $\norm{D_he}_\infty\le c_Y/16$). On this interval, we have $\int_0^t(C\varepsilon e^{\lambda s}+CL\norm{D_he}_\infty)\dd s\le2C\theta_0/\lambda$, hence
\[
\abs{e(t)}_{1,h}\le e^{\lambda t+2C\theta_0/\lambda}\int_0^te^{-\lambda s}\abs{\tau(s)}_{1,h}\dd s\le C_eh^2(1+T_\varepsilon)^3\varepsilon e^{\lambda t}.
\]
By Lemma~\ref{lem:dsob}, $L\norm{D_he}_\infty\le CLh^{-1}\abs e_{1,h}\le CC_ehL(1+T_\varepsilon)^3\varepsilon e^{\lambda t}\le\frac12\varepsilon e^{\lambda t}$ if
$hL(1+T_\varepsilon)^3\le c$. By maximality, $T_1=T_\varepsilon$. Then $\abs{e_i}\le CL^{1/2}\abs e_{1,h}\le Ch\varepsilon e^{\lambda t}$, which implies
$\abs{\tilde X_i-Y(\alpha_i)}\le h\abs{W(\alpha_i)}+\abs{e_i}\le Ch(1+t)\varepsilon e^{\lambda t}$. Finally, as in Theorem~\ref{thm:conv},
$\abs{X_i-X_j}\ge\frac{c_Y}4\abs{\alpha_i-\alpha_j}$, and there are no collisions.
\end{proof}

\begin{theorem}[Crowley instability of point forces for arbitrarily small perturbations]\label{thm:pinstab2}
Let $m_0>0$, $\lambda=a_*m_0$, let $U_*$ be as in Theorem~\ref{thm:pinstab}, and let the point forces be as in Theorem~\ref{thm:pinstab}(1): $n^2$ identical
point forces of mass $m_0h^2$, $h=2\pi/n$, starting at $X_i(0)=\big(X_0^\varepsilon(\alpha_i),\varepsilon\eta_*(X_0^\varepsilon(\alpha_i))\big)$. There are
$\theta_0\ge\varepsilon_0>0$ and $d_1,C',h_0>0$ such that for $h\le h_0$ and
\[
\exp\big(-h^{-1/4}\big)\le\varepsilon\le\theta_0
\]
the particles do not collide on $[0,T_\varepsilon]$, $T_\varepsilon=\lambda^{-1}\log(\theta_0/\varepsilon)$, and
\[
S(t)\le C'\varepsilon e^{\lambda t}\quad(0\le t\le T_\varepsilon),\qquad S(T_\varepsilon)\ge d_1\quad\text{if }\varepsilon\le\varepsilon_0,
\]
and $\max_i\abs{X_i(t)-V_0te_3-Y^\varepsilon_u(t,\alpha_i)}\le C'h(1+t)\,\varepsilon e^{\lambda t}$ for $t\le T_\varepsilon$.
\end{theorem}

\begin{proof}
For $\varepsilon\ge\exp(-h^{-1/4})$, we have $T_\varepsilon\le\lambda^{-1}(h^{-1/4}+\log\theta_0)$, hence $hL(1+T_\varepsilon)^3\le Ch^{1/4}L\le c$ for $h\le h_0$. We apply
Proposition~\ref{prop:sharperr}, whose error bound is at most $C'h(1+T_\varepsilon)\theta_0\le C'h^{3/4}$ at $t=T_\varepsilon$, and at most
$C'\varepsilon e^{\lambda t}$ for all $t\le T_\varepsilon$. The upper and lower bounds on $S$ follow as in the proof of Theorem~\ref{thm:pinstab}.
\end{proof}

\begin{remark}
\begin{enumerate}
\item The last estimate means that the particle perturbation equals the continuum perturbation up to an
error $O(h(1+t))\,\varepsilon e^{\lambda t}$, uniformly on the linear phase. By Lemma~\ref{lem:disp}, a lattice mode with a fixed wavevector grows
at a rate differing from $\lambda$ by $O(h)$, which accounts for the relative deviation $O(ht)$.
\item The amplitude may be any power of $h$, in particular of the order of the lattice spacing. However, the
shape of the perturbation is still a fixed smooth profile, sampled on the lattice through the Moser map.
We do not treat random displacements of the particles: for them, Lemma~\ref{lem:dispbound} only shows that no lattice mode grows
faster than $e^{\lambda t}$ in the linearized dynamics, and that the long waves grow at rates close to $\lambda$.
\item For rigid spheres, the Faxén terms make the matrix $\mathfrak A$ non-Hermitian; they are treated in
Section~\ref{sec:sinstab2}.
\end{enumerate}
\end{remark}

\subsection{Rigid spheres: arbitrarily small perturbations}\label{sec:sinstab2}

We extend Proposition~\ref{prop:sharperr} to rigid spheres. Recall from \eqref{fs:eq:ode} that the velocity of a sphere is the sum of the
point-force velocity, the Faxén term and the reflection remainder $r$. In the linearization
about the flat lattice, the point-force part is the Hermitian multiplier of Lemma~\ref{lem:disp},
the Faxén part is skew-Hermitian (Lemma~\ref{lem:sdisp}(1)) and does not affect the growth bound, and the remainder part is
$O(\delta^3\abs\omega)$; for $\delta=a/h$ small, the latter is absorbed by the gap of
Lemma~\ref{lem:dispbound}. Near the flat lattice, the remaining estimates of Section~\ref{fs:sec:stepiii} are
proportional to the amplitude of the perturbation, as in Proposition~\ref{prop:sharperr}.

Throughout this section, the spheres are identical, of radius $a=\delta h$ with $\delta\le\delta_0$ (Theorem~\ref{fs:thm:main4}), and of
excess mass $m_0h^2$. Then $\abs F=m_0gh^2$ and
\[
\Lambda_0=\abs Fa^3h^{-5}=m_0g\,\delta^3,\qquad\bar r=\abs Fa^3h^{-4}=m_0g\,\delta^3h ,
\]
as in Lemma~\ref{fs:lem:Dr} and Section~\ref{fs:sec:stepiii}. We denote by $X^0_i=x_i=(\alpha_i,0)$ the
flat lattice and we set $Y_0(\alpha)=(\alpha,0)$. The constants of
Section~\ref{fs:sec:stepiii} (and $C$ below) depend on the sheets only through their admissibility constants, and
they are absolute for sheets close to $Y_0$. Since the Stokes problem in $\T^2\times\R$ is invariant under
translations and since relabeling gives $r_{i+k}[X]=r_i[X^{(k)}]$ with $(X^0)^{(k)}=X^0+(hk,0)$, all spheres of the flat lattice
have the same velocity in the laboratory frame,
\[
V_s=V_de_3+V^{\rm P}_i[X^0]+V^{\rm F}_i[X^0]+r_i[X^0]\in\R^3,
\]
where $V_d$ is the uniform drift of \eqref{fs:eq:ode} and $V^{\rm P}$, $V^{\rm F}$ are the point-force and Faxén velocities of \eqref{fs:eq:ode}. Thus $X^0+V_st$ is a
solution.

\begin{lemma}[Linearization of the sphere lattice]\label{lem:sdisp}
In the frame moving with velocity $V_s$, the linearization of the sphere dynamics at the flat lattice is
$\dot u=(A_h+A_{\rm F}+A_r)u$, where $A_h$ is the point-force operator of Lemma~\ref{lem:disp},
$A_{\rm F}u=-\frac{c_gm_0a^2}3D\Fx[X^0]u$ and $A_r=Dr[X^0]$. All three are Fourier multipliers,
$\widehat{A_{\rm F}u}(k)=\mathfrak B(hk)\hat u(k)$ and $\widehat{A_ru}(k)=\mathfrak R(hk)\hat u(k)$, and for $\omega\in[-\pi,\pi]^2$:
\begin{enumerate}
\item $\mathfrak B(\omega)^*=-\mathfrak B(\omega)$;
\item $\abs{\mathfrak R(\omega)}\le C_r\Lambda_0\abs\omega$, with $C_r$ depending only on the constants of
Lemmas~\ref{fs:lem:ops}, \ref{fs:lem:opsk}, \ref{fs:lem:dipole}, \ref{fs:lem:dipop} and Proposition~\ref{fs:prop:N0}.
\end{enumerate}
Then there is $\delta_1\in(0,\delta_0]$ such that for $\delta\le\delta_1$
\[
\mathrm{Re}\,\big\langle u,(A_h+A_{\rm F}+A_r)u\big\rangle\le\lambda\abs u_{1,h}^2 ,
\]
for the inner product of $\abs\cdot_{1,h}$, and likewise for $\norm\cdot_{\ell^2_h}$.
\end{lemma}

\begin{proof}
By the translation invariance noted above, the three operators commute with the lattice shifts, and they act on
$u_j=ve^{ik\cdot\alpha_j}$ by multiplication with a matrix. Let $\omega=hk$ and, for $i\ne j$, write $\alpha_i-\alpha_j=hl$ with $l$ the minimal
representative; then $u_i-u_j=v\,e^{ik\cdot\alpha_i}E(l)$ with $E(l)=1-e^{-i\omega\cdot l}$. Note that $\abs{E(l)}\le\min(2,\abs\omega\abs l)$.

(1) We have $(A_{\rm F}u)_i=-\frac{c_gm_0a^2}3h^2\sum_{j\ne i}\nabla(\Delta G^{\rm per}e_3)(x_i-x_j)[u_i-u_j]$. Away from the lattice points, $w=G^{\rm per}e_3$ is smooth and
divergence-free, and $\Delta w=\nabla\tilde p$ with $\tilde p$ smooth. Indeed, the uniform force layer removed with the zero mode is the
gradient of a function of $x_3$ alone and is absorbed into the pressure, as in the proof of Lemma~\ref{pr:lem:G}. Hence,
$(\Delta G^{\rm per})_{\alpha3}=\partial_\alpha\tilde p$ and $(\Delta G^{\rm per})_{33}=\partial_3\tilde p$, which gives
\[
\partial_3(\Delta G^{\rm per})_{\alpha3}=\partial_\alpha(\Delta G^{\rm per})_{33}=:k_\alpha\qquad(\alpha=1,2).
\]
As in the proof of Lemma~\ref{lem:disp}, $(\Delta G^{\rm per})_{\alpha3}$ is odd and $(\Delta G^{\rm per})_{33}$ is even in $w_3$; on $\{w_3=0\}$, the derivatives
$\partial_\beta(\Delta G^{\rm per})_{\alpha3}$ and $\partial_3(\Delta G^{\rm per})_{33}$ vanish. Since $G^{\rm per}$ is even, $k(w',0)$ is odd in $w'$, and
$\abs{k(w)}\le C\abs w_{\rm per}^{-4}$ by Lemma~\ref{fs:lem:kernel}. We obtain $\sum_{l\ne0}k(hl)E(l)=i\sum_{l\ne0}k(hl)\sin(\omega\cdot l)$, which is an absolutely convergent sum, and
\[
\mathfrak B(\omega)=\begin{pmatrix}0&i\tau(\omega)\\ i\tau(\omega)^T&0\end{pmatrix},\qquad\tau(\omega)=-\frac{c_gm_0a^2h^2}3\sum_{l\ne0}k(hl,0)\sin(\omega\cdot l)\in\R^2 .
\]
Therefore $\mathfrak B^*=\big(\begin{smallmatrix}0&-i\tau\\-i\tau^T&0\end{smallmatrix}\big)=-\mathfrak B$.\footnote{For the free kernel, $k(w)=-6w\abs w^{-5}$. The Rotne--Prager--Yamakawa
matrix $c_gm_0\mathfrak A+\mathfrak B$ is therefore not Hermitian, but its Hermitian part is $c_gm_0\mathfrak A$.}

(2) We differentiate the chain representation of Lemma~\ref{fs:lem:chain} term by term, as in the proof of
Lemma~\ref{fs:lem:Dr}. At $X^0$, the strains $g^{(\nu)}_j=\bar g^{(\nu)}$ do not depend on $j$, and we have $N(\bar g^{(\nu)})\le\kappa^\nu N_0'$, $N_0'=C\abs Fh^{-2}$, by
Proposition~\ref{fs:prop:N0}(1). For $\xi_j=ve^{ik\cdot\alpha_j}$, $\abs v=1$, the derivatives $D_\xi g^{(\nu)}_j=\gamma^{(\nu)}e^{ik\cdot\alpha_j}$ are given by
\[
\gamma^{(0)}=\sum_{l\ne0}\partial U(hl)[v]\,E(l),\qquad\gamma^{(\nu+1)}=-\hat A(\omega)\gamma^{(\nu)}-\sum_{l\ne0}\partial A(hl)[v]\,E(l)\,\bar g^{(\nu)},
\]
with $\hat A(\omega)=\sum_{l\ne0}A(hl)e^{-i\omega\cdot l}$, and
\[
\mathfrak R(\omega)v=-\sum_{\nu\ge0}\Big(\mathsf S\gamma^{(\nu)}+\hat{\mathsf B}(\omega)\gamma^{(\nu)}+\sum_{l\ne0}\partial\mathsf B(hl)[v]\,E(l)\,\bar g^{(\nu)}\Big),\qquad
\hat{\mathsf B}(\omega)=\sum_{l\ne0}\mathsf B(hl)e^{-i\omega\cdot l}.
\]
We use the following two elementary bounds, where $\abs{hl}_\star=\min(\abs{hl},1)$ and $l$ ranges over the minimal representatives:
\begin{itemize}
\item[(S1)] if $K(-d)=K(d)$ and $\abs{K(hl)}\le\abs{hl}_\star^{-3}$, then $\abs{\sum_lK(hl)E(l)}=\abs{\sum_lK(hl)(1-\cos\omega\cdot l)}\le Ch^{-3}\abs\omega$;
\item[(S2)] $\sum_l\big(\abs{hl}_\star^{-4}h+1\big)\abs\omega\abs l\le Ch^{-3}\abs\omega$.
\end{itemize}
For (S1), note that $1-\cos\omega\cdot l\le\min(2,\abs\omega^2\abs l^2)$ and
\[
h^{-3}\sum_{0<\abs l\le1/\abs\omega}\abs\omega^2\abs l^{-1}+2h^{-3}\sum_{\abs l>1/\abs\omega}\abs l^{-3}\le Ch^{-3}\abs\omega,
\]
while the
terms with $\abs{hl}\ge1$ contribute at most $n^2\min(2,\abs\omega^2n^2)\le Cn^3\abs\omega$. (S2) follows from $\sum_{0<\abs l\le n}\abs l^{-3}\le C$ and $\sum_{\abs l\le n}\abs l\le Cn^3$.

\emph{The initial strain.} By Lemma~\ref{fs:lem:kernel} and Lemma~\ref{pr:lem:G}(3), as in the proof of Lemma~\ref{fs:lem:ops}, the
single-sphere field satisfies $\abs{\nabla^pu_0(x)}\le C_p\abs F\abs x_\star^{-1-p}$ for $\abs x_{\rm per}\ge6a$, and $u_0$ is even since $G^{\rm per}$ is even.
We split $\partial U(d)=\nabla e(u_0)(d)+\big(\partial U(d)-\nabla e(u_0)(d)\big)$, where the first term is a constant field on $B$. As this term is
even in $d$ and bounded by $C\abs F\abs d_\star^{-3}$, (S1) bounds its contribution by $C\abs Fh^{-3}\abs\omega$. The second term is the field
$y\mapsto\nabla e(u_0)(y+d)-\nabla e(u_0)(d)$ on $B$, which is bounded by $Ca\abs F\abs d_\star^{-4}$. By (S2) and $a\le h$, its contribution is at most
$C\abs Fh^{-3}\abs\omega$. This gives $N(\gamma^{(0)})\le C\abs Fh^{-3}\abs\omega$.

\emph{Recursion.} By Schur's test, $\abs{\hat A(\omega)}\le\sum_l\norm{A(hl)}\le\kappa$, normalized as in the proof of Lemma~\ref{fs:lem:Dr}. By
Lemma~\ref{fs:lem:ops}, $\norm{\partial A(hl)}\le Ca^3\abs{hl}_\star^{-4}$, and by (S2) the second term is at most $Ca^3h^{-4}\abs\omega\,\kappa^\nu N_0'\le C\kappa^{\nu+1}\abs Fh^{-3}\abs\omega$.
By induction, $N(\gamma^{(\nu)})\le C(\nu+1)\kappa^{\max(\nu-1,0)}\abs Fh^{-3}\abs\omega$.

\emph{Velocities.}
\begin{itemize}
\item We have $\abs{\mathsf S\gamma^{(\nu)}}\le Ca^3N(\gamma^{(\nu)})$ by Lemma~\ref{fs:lem:ops}.
\item We split $\mathsf B=\mathcal D\circ\Theta+\mathsf R$ (Lemma~\ref{fs:lem:dipole}). The $\mathcal D$ part of $\hat{\mathsf B}(\omega)$ is the symbol of the operator $\mathcal K_0$ of
Lemma~\ref{fs:lem:dipop} at the flat lattice, composed with $\Theta$. Since the operator norm of a convolution on the lattice equals the supremum
of its symbol, this part is at most $Ch^{-2}\abs{\Theta}\le Ca^3h^{-2}N$. The $\mathsf R$ part is at most $Ca^3\sum_l(a\abs{hl}_\star^{-3}+1)N\le Ca^3h^{-2}N$.
Hence, $\abs{\hat{\mathsf B}(\omega)\gamma^{(\nu)}}\le Ca^3h^{-2}N(\gamma^{(\nu)})$.
\item In the last term, we write $\partial\mathsf B=\partial\mathcal D\circ\Theta+\partial\mathsf R$. The kernel $\partial\mathcal D$ is even, since $\mathcal D$ is odd ($\chi_3$ is even), and bounded by
$C\abs d_\star^{-3}$, so (S1) gives at most $Ch^{-3}\abs\omega\abs{\Theta(\bar g^{(\nu)})}\le Ca^3h^{-3}\abs\omega\,\kappa^\nu N_0'$. By Lemma~\ref{fs:lem:dipole},
$\abs{\partial\mathsf R(d)g}\le Ca^3(a\abs d_\star^{-4}+1)N(g)$, and (S2) gives the same bound.
\end{itemize}
Summing over $\nu$ and using $\kappa\le\frac12$, we get $\abs{\mathfrak R(\omega)}\le C\big(a^3h^{-2}\abs Fh^{-3}+a^3h^{-3}\abs Fh^{-2}\big)\abs\omega=C\Lambda_0\abs\omega$.

\emph{Conclusion.} The inner products are diagonal in $k$, and by Lemmas~\ref{lem:disp} and~\ref{lem:dispbound} and (1), the Hermitian part of
$c_gm_0\mathfrak A+\mathfrak B+\mathfrak R$ is $c_gm_0\mathfrak A+\frac12(\mathfrak R+\mathfrak R^*)$, whose eigenvalues are at most
$\lambda-1.7\,c_gm_0\min(\abs\omega,\frac14)+C_r\Lambda_0\abs\omega$. For $\omega\in[-\pi,\pi]^2$, we have $\min(\abs\omega,\frac14)\ge\abs\omega/18$. As $\Lambda_0=m_0g\delta^3=8\pi\mu\,c_gm_0\delta^3$, the
bound is at most $\lambda$ if $8\pi\mu C_r\delta^3\le1.7/18$.
\end{proof}

\begin{lemma}[Second derivatives of the remainder]\label{lem:rsecond}
Let $X=Y'(\alpha_\cdot)+e$ satisfy the assumptions of Lemma~\ref{fs:lem:Dr}, let $\xi,\zeta$ be displacements, and let $\sigma_j=\partial_sY'_s(\alpha_j)$ for a family of
admissible sheets as in Lemma~\ref{fs:lem:dipop}, with $\norm{\partial_sY'_s}_{C^{k_*}}\le\vartheta\le\vartheta_0$. Then
\begin{enumerate}
\item $\norm{D_\xi D_\sigma r[X]}_{\ell^2_h}\le C\vartheta\Lambda_0\norm\xi_{\ell^2_h}$;
\item $\norm{D_\xi D_\zeta r[X]}_{\ell^2_h}\le C\Lambda_0L\norm{D_h\zeta}_\infty\norm\xi_{\ell^2_h}$;
\item $\norm{D_\sigma D_\xi D_\zeta r[X]}_{\ell^2_h}\le C\vartheta\Lambda_0L\norm{D_h\zeta}_\infty\norm\xi_{\ell^2_h}$.
\end{enumerate}
\end{lemma}

\begin{proof}
(1) This is the second estimate of Lemma~\ref{fs:lem:Dr}: in its proof, the assumption $\vartheta\le Ch$ enters only linearly, through
Proposition~\ref{fs:prop:N0}(2), Lemma~\ref{fs:lem:dipop} and $\abs{\sigma_i-\sigma_j}\le C\vartheta\abs{d_{ij}}$, so the bound is $C\vartheta\Lambda_0\norm\xi_{\ell^2_h}$.

(2) We differentiate the chain representation twice, as in the proof of Lemma~\ref{fs:lem:Dr}, with the notation used there and
$\xi_{ij}=\xi_i-\xi_j$, $\zeta_{ij}=\zeta_i-\zeta_j$. By the path bound and admissibility, $\abs{\zeta_{ij}}\le C\abs{d_{ij}}\norm{D_h\zeta}_\infty$. Consequently, each derivative in the
direction $\zeta$ that falls on a kernel $\partial^pU$, $\partial^pA$ or $\partial^p\mathsf B$ (Lemma~\ref{fs:lem:opsk}) multiplies the kernel bound by $C\abs{d_{ij}}^{-1}\abs{d_{ij}}\norm{D_h\zeta}_\infty$,
and the Schur sums used in Lemma~\ref{fs:lem:Dr} apply unchanged. For the strains, we obtain
$\norm{D_\zeta g^{(\nu)}}_\infty\le C(\nu+1)\kappa^\nu N_0'L\norm{D_h\zeta}_\infty$ (from $\sum_j\abs{d_{ij}}_\star^{-3}\abs{d_{ij}}\le Ch^{-2}L$) and
$\norm{D_\xi D_\zeta g^{(\nu)}}_2\le C(\nu+1)^2\kappa^{\max(\nu-1,0)}\abs Fh^{-3}L\norm{D_h\zeta}_\infty\norm\xi_2$, where the four terms of the recursion are bounded as in the
mixed case of Lemma~\ref{fs:lem:Dr}, with $\norm{D_\zeta g}_\infty$ in place of $\norm{D_\sigma g}_\infty$. The derivative $D_\xi D_\zeta r$ contains the following terms.
\begin{itemize}
\item The terms $\mathsf SD_\xi D_\zeta g_i$ and $\sum_j\mathsf B_{ij}D_\xi D_\zeta g_j$ are, by the operator bound $Ca^3h^{-2}$ of the proof of Lemma~\ref{fs:lem:Dr}, at most
$Ca^3h^{-2}\cdot\abs Fh^{-3}L\norm{D_h\zeta}_\infty\norm\xi_2=C\Lambda_0L\norm{D_h\zeta}_\infty\norm\xi_2$.
\item For $\sum_j\partial\mathsf B(d_{ij})[\zeta_{ij}]D_\xi g_j$, the kernel is at most $Ca^3(\abs{d_{ij}}_\star^{-2}+1)\norm{D_h\zeta}_\infty$, with Schur sums $\le Ca^3h^{-2}L$.
\item The term $\sum_j\partial\mathsf B(d_{ij})[\xi_{ij}]D_\zeta g_j$ is at most $Ca^3h^{-3}\norm{D_\zeta g}_\infty\norm\xi_2\le C\Lambda_0L\norm{D_h\zeta}_\infty\norm\xi_2$.
\item For $\sum_j\partial^2\mathsf B(d_{ij})[\xi_{ij},\zeta_{ij}]g_j$, the kernel is at most $Ca^3(\abs{d_{ij}}_\star^{-3}+1)\norm{D_h\zeta}_\infty(\abs{\xi_i}+\abs{\xi_j})$, and the term is
at most $Ca^3h^{-3}\kappa^\nu N_0'\norm{D_h\zeta}_\infty\norm\xi_2$.
\end{itemize}
Summing over $\nu$ gives (2).

(3) We differentiate each term of (2) once more along the family. If the derivative falls on a kernel, the latter
acquires a factor $\partial_d[\sigma_{ij}]$ with $\abs{\sigma_{ij}}\le C\vartheta\abs{d_{ij}}$ (Lemma~\ref{fs:lem:opsk} with one more derivative, $p\le3$), which multiplies the kernel
bound by $C\vartheta$. Otherwise, it falls on a strain $D^qg$, $q\in\{0,\xi,\zeta,\xi\zeta\}$, whose $\sigma$-derivative obeys the bound of $D^qg$
times $C\vartheta$, by Proposition~\ref{fs:prop:N0}(2) for $q=0$ and by induction over the recursion for the others. The terms in which
the derivative falls on $\mathcal D$ inside $\mathsf B_{ij}$ are bounded using $\mathcal K'_s$ of Lemma~\ref{fs:lem:dipop}. In every case, the bound of (2) is
multiplied by $C\vartheta$.
\end{proof}

\begin{lemma}[The Faxén operator near the flat lattice]\label{lem:faxpert}
Let $B_{\rm F}[X]=\frac{c_gm_0a^2}3D\Fx[X]$. Let $Y'$ be admissible with $\vartheta:=\norm{Y'-Y_0}_{C^3}\le\vartheta_0$, and $X=Y'(\alpha_\cdot)+e$ with
$\norm{D_he}_\infty\le c_Y/8$. Then
\[
\begin{gathered}
\norm{(B_{\rm F}[Y']-B_{\rm F}[X^0])\xi}_{H^1_h}\le C\delta^2c_gm_0\vartheta\abs\xi_{1,h},\\
\frac{c_gm_0a^2}3\norm{\Fx[X]-\Fx[Y']-D\Fx[Y']e}_{H^1_h}\le C\delta^2c_gm_0\norm{D_he}_\infty\abs e_{1,h},
\end{gathered}
\]
where $\Fx[Y']$ and $D\Fx[Y']$ are taken at the lattice $Y'(\alpha_\cdot)$.
\end{lemma}

\begin{proof}
Let $K=\nabla(\Delta G^{\rm per}e_3)$, which satisfies $\abs{\nabla^pK(w)}\le C\abs w_{\rm per}^{-4-p}$ (Lemma~\ref{fs:lem:kernel}), and recall that
$(D\Fx[Y']\xi)_i=h^2\sum_lK(\Phi_l(\alpha_i))[\xi_i-\xi_{i-l}]$ with $\Phi_l(\alpha)=Y'(\alpha)-Y'(\alpha-hl)$. Since $\abs{\Phi_l-(hl,0)}\le\vartheta\abs{hl}$ and
$\abs{\Phi_l}_{\rm per}\ge c_Y\abs{hl}$, we have $\abs{K(\Phi_l)-K(hl,0)}\le C\vartheta\abs{hl}^{-4}$. Applying Schur's test with $h^2\sum_{l\ne0}\abs{hl}^{-4}\le Ch^{-2}$, we obtain the $\ell^2_h$ part of the first
bound, with $a^2h^{-2}=\delta^2$. For the discrete derivative, relabeling gives
$D_h^k(B_{\rm F}[Y']\xi)=B_{\rm F}[Y'^{(k)}]D_h^k\xi+h^{-1}(B_{\rm F}[Y'^{(k)}]-B_{\rm F}[Y'])\xi$, where $Y'^{(k)}=Y'(\cdot+hk)$, and the same identity holds for $X^0$,
for which the second term vanishes. Up to a horizontal translation, which does not change $B_{\rm F}$, $Y'^{(k)}$ is equal to $Y'+V^{(k)}$ with
$\norm{V^{(k)}}_{C^2}\le h\vartheta$. Hence, the second term is at most $C\delta^2c_gm_0\vartheta\norm\xi_{\ell^2_h}$, and the first one differs from its flat analogue by at
most $C\delta^2c_gm_0\vartheta\norm{D_h\xi}_{\ell^2_h}$. The quadratic remainder is equal to $h^2\sum_l\int_0^1(1-t)\nabla K(\Phi_l+tw_{i,l})[w_{i,l},w_{i,l}]\dd t$, $w_{i,l}=e_i-e_{i-l}$,
with $\abs{w_{i,l}}\le C\abs{hl}\norm{D_he}_\infty$. Its kernel is at most $C\abs{hl}^{-4}\norm{D_he}_\infty\abs{w_{i,l}}$, and the $\ell^2_h$ bound follows as in
Lemma~\ref{fs:lem:faxlip}. The discrete derivative is handled through the splitting used in the proof of Lemma~\ref{fs:lem:faxlip}.
\end{proof}

Recall that the reflection remainder on the comparison sheet is given by the function $\Psi^{Y'}$ of Section~\ref{fs:sec:stepi}. To treat
the residual below, we need to control its dependence on the sheet in $C^2$.

\begin{lemma}[Dependence of $\Psi$ on the sheet in $C^2$]\label{lem:PsiC2}
There is $k_1$ such that for every family $Y_s$, $s\in[0,1]$, of admissible sheets with uniform constants,
$\norm{\partial_s\Psi^{Y_s}}_{C^2}\le C\bar r\,\norm{\partial_sY_s}_{C^{k_1}}$.
\end{lemma}

\begin{proof}
In the proofs of Proposition~\ref{fs:prop:Gamma} and Theorem~\ref{fs:thm:stepi}, the derivatives $\partial_\beta^p$, $p\le3$, act through the lattice positions
$Y'(\beta+hj)$, that is, along the family of sheets $Y'(\cdot+\beta)$, whose $\beta$-derivative is a smooth field. Every estimate used
there (namely, the class $\mathcal C_{-2}$ bounds of Lemmas~\ref{lem:dcz}--\ref{lem:dczD} for kernels built from the sheet, Lemmas~\ref{fs:lem:opsk}
and~\ref{fs:lem:dipole}) is linear in the derivatives of the sheet once the admissibility constants are fixed, and
holds with one more derivative in $d$ and in the sheet. The derivative $\partial_s$ along $Y_s$ therefore satisfies the same bounds
with an extra factor $C\norm{\partial_sY_s}_{C^{k_1}}$, for $k_1=k_0+1$ plus the number of derivatives of the sheet used in
Lemma~\ref{lem:dczD}. The only point which is not a direct differentiation is the log-free treatment of the two
multipliers in those proofs, that is, the leading $U$-term $h^2\sum_j\mathcal M(\beta,\beta+hj)$ in Proposition~\ref{fs:prop:Gamma} and
$\sum_j\mathcal D(d_j(\beta))$ in Theorem~\ref{fs:thm:stepi}, which are bounded by Lemma~\ref{lem:dcz} because their kernels are of class
$\mathcal C_{-2}$. Their $s$-derivatives are again multipliers of class $\mathcal C_{-2}$ with constants $\le C\norm{\partial_sY_s}_{C^{k_1}}$: the leading
part of the differentiated kernel, $\nabla K(A\zeta)[\nabla\sigma\,\zeta]$ with $K$ odd of degree $-2$ and $\sigma=\partial_sY_s$, is odd of degree $-2$, as
in the proofs of Lemma~\ref{fs:lem:mult}(2) and Lemma~\ref{fs:lem:dipop}, and the $\beta$-derivatives of these kernels at fixed $\zeta$ stay in the class by
Lemma~\ref{lem:dczD}, as in Proposition~\ref{fs:prop:Gamma}. Thus the bound of Theorem~\ref{fs:thm:stepi} holds
for $\partial_s\Psi^{Y_s}$.
\end{proof}

From now on, we enlarge $k_*$ of Section~\ref{fs:sec:stepiii} so that $k_*\ge k_1+3$. This only decreases $\gamma=\frac1{2(k_*+2)}$, and
Theorem~\ref{fs:thm:main4} holds for every such $k_*$. We denote by $\phi$ the mollifier of Section~\ref{fs:sec:stepiii} at
scale $h^\gamma$, and we set $\bar\varepsilon(t):=\varepsilon e^{\lambda t}$.

\begin{proposition}[Spheres: comparison near the flat lattice]\label{prop:sharperrS}
Let $\varepsilon\in(0,\theta_0]$, and let $X_i$ be the rigid spheres of Theorem~\ref{thm:pinstab}(2), with $a=\delta h$, $\delta\le\delta_1$, and
$\tilde X_i=X_i-V_st$. There are $C,c,h_0>0$, independent of $\varepsilon$ and $h$, such that if $h\le h_0$ and
$h^\gamma L(1+T_\varepsilon)^3\le c$, then the spheres do not touch on $[0,T_\varepsilon]$ and
\[
\max_i\abs{\tilde X_i(t)-Y^\varepsilon_u(t,\alpha_i)}\le Ch(1+t)\,\bar\varepsilon(t)\qquad(0\le t\le T_\varepsilon).
\]
\end{proposition}

\begin{proof}
Let us write $Y=Y^\varepsilon_u$ and recall from Step~1 of the proof of Proposition~\ref{prop:sharperr} that $\norm{Y(t)-Y_0}_{C^k}\le C_k\bar\varepsilon(t)$. Note that
$hT_\varepsilon\le h^\gamma(1+T_\varepsilon)^3\le c$.

\emph{Step 1: the correction fields.} In the moving frame, $W$ solves the equation of Step~2 of the proof of
Proposition~\ref{prop:sharperr}, and $W_2$ solves \eqref{fs:eq:W2} with the forcing
$-\frac{c_gm_0}3\big(Z_\Delta(\nabla Y)-Z_\Delta(\nabla Y_0)\big)$. Both forcings are bounded by $C\bar\varepsilon$ in every $H^k$ since $Z$ and $Z_\Delta$ are smooth
(Lemma~\ref{fs:lem:faxsum}), and the operator is $\mathcal L(t)=L[Y(t)]$. The energy estimate of that Step~2 gives
\begin{equation}\label{eq:Lgrowth}
\norm{\mathcal U(t,s)}_{H^k\to H^k}\le C_ke^{\lambda(t-s)}\qquad(0\le s\le t\le T_\varepsilon)
\end{equation}
for the solution operator $\mathcal U(t,s)$ of $\partial_tV=\mathcal L(t)V$, which implies $\norm{W(t)}_{H^k}+\norm{W_2(t)}_{H^k}\le C_kt\,\bar\varepsilon(t)$. We set $\tilde Y=Y+hW+\frac{a^2}hW_2$; then
$\norm{\tilde Y-Y_0}_{C^k}\le C_k\bar\varepsilon$. To construct $W_3$, we solve
\[
\partial_tW_3=\mathcal L(t)W_3+\phi*\big(\Psi^{\tilde Y+W_3}-\Psi^{Y_0}\big),\qquad W_3(0)=0,
\]
by a fixed point in the space of $V\in C([0,T_\varepsilon];C^{k_*})$ with $\norm{V(t)}_{C^{k_*}}\le h^{1/2}\bar\varepsilon(t)$. Since $\Psi^{Y_0}=r_0[X^0]$ is a constant,
$\phi*\Psi^{Y_0}=\Psi^{Y_0}$. By Lemma~\ref{lem:PsiC2} along $Y_0+s(\tilde Y+V-Y_0)$ and $\norm{\phi*f}_{H^{j+2}}\le Ch^{-\gamma j}\norm f_{C^2}$,
the forcing is bounded in $H^{j+2}$ by $C_jh^{-\gamma j}\bar r\bar\varepsilon$. Together with \eqref{eq:Lgrowth} and Sobolev embedding, this yields
$\norm{\mathcal TV(t)}_{C^j}\le C_jh^{-\gamma j}\bar r\,t\,\bar\varepsilon(t)$. For $j=k_*$, the right-hand side is at most $C\delta^3h^{1/2+2\gamma}T_\varepsilon\bar\varepsilon\le h^{1/2}\bar\varepsilon$, since $(k_*+2)\gamma=\frac12$. By
Lemma~\ref{fs:lem:PsiLip}, $\mathcal T$ has Lipschitz constant at most $Ch^{-\gamma(k_*+2)}\bar rL^2T_\varepsilon=C\delta^3h^{1/2}L^2T_\varepsilon\le\frac12$ in the norm
$\sup_t\norm{V(t)}_{C^{k_*}}/\bar\varepsilon(t)$. By the contraction principle, $W_3$ exists and satisfies
\[
\norm{W_3(t)}_{C^j}\le C_jh^{-\gamma j}\bar r\,t\,\bar\varepsilon(t)\quad(j\ge0),\qquad\norm{W_3(t)}_{C^{k_*}}\le h^{1/2}\bar\varepsilon(t).
\]
We set $Y_h=\tilde Y+W_3$. Since $h^{-\gamma j}\bar r\le C\delta^3h^{1/2+\gamma}$ for $j\le k_*+1$ and $hT_\varepsilon\le c$, we have $\norm{Y_h-Y_0}_{C^{k_*+1}}\le C\bar\varepsilon$,
$\norm{Y_h-Y}_{C^j}\le Ch^{1-\gamma j}(1+t)\bar\varepsilon$ for $1\le j\le k_*+1$, and $Y_h$ is admissible with constants independent of $\varepsilon$ and $h$.

\emph{Step 2: the residual.} With $V_s$ subtracted, the residual of Lemma~\ref{fs:lem:erreq} is
$\tau=\partial_tY_h(\alpha_\cdot)-\big(V^{\rm P}[Y_h]+V^{\rm F}[Y_h]+r[Y_h]\big)+\big(V^{\rm P}[X^0]+V^{\rm F}[X^0]+r[X^0]\big)$, where $V^{\rm P}$ and $V^{\rm F}$ are the point-force
and Faxén velocities of \eqref{fs:eq:ode}. As in the proof of Lemma~\ref{fs:lem:res3}, we split it into three groups.
\begin{itemize}
\item \emph{Remainder.} Since $r_i[Y_h]=\Psi^{Y_h}(\alpha_i)$, this group is equal to $(\phi*f-f)(\alpha_i)$ with $f=\Psi^{Y_h}-\Psi^{Y_0}$, and its $C^1$ norm is at most
$Ch^\gamma\norm f_{C^2}\le Ch^\gamma\bar r\bar\varepsilon=C\delta^3h^{1+\gamma}\bar\varepsilon$ by Lemma~\ref{lem:PsiC2}.
\item \emph{Faxén.} By Lemma~\ref{fs:lem:faxsum}(2), $V^{\rm F}[Y']=-\frac{c_gm_0a^2}3\big(h^{-1}Z_\Delta(\nabla Y')+R^\Delta_h[Y']\big)$. The proof of
Lemma~\ref{fs:lem:faxsum}(2) is linear in the coefficients of the expansion. Thus, as for $\Upsilon_h$ in Step~3 of the proof of
Proposition~\ref{prop:sharperr}, $\norm{R^\Delta_h[Y_h]-R^\Delta_h[Y_0]}_{C^1}\le C\norm{Y_h-Y_0}_{C^k}\le C\bar\varepsilon$. We also have
$\norm{Z_\Delta(\nabla Y_h)-Z_\Delta(\nabla Y)}_{C^1}\le C\norm{Y_h-Y}_{C^2}\le Ch^{1-2\gamma}(1+t)\bar\varepsilon$. Taking into account the forcing of $W_2$, we obtain that this group is at most
$C(a^2+a^2h^{-2\gamma})(1+t)\bar\varepsilon\le C\delta^2h^{2-2\gamma}(1+t)\bar\varepsilon$ in $C^1$.
\item \emph{Point forces and the linear terms.} As in Step~3 of the proof of Proposition~\ref{prop:sharperr}, with $Y_h-Y=hW+\frac{a^2}hW_2+W_3$
in place of $hW$. The terms $c_ghm_0(Z(\nabla Y_h)-Z(\nabla Y))$ and $c_g(\Upsilon_h[Y_h]-\Upsilon_h[Y_0])$ are at most $Ch^{2-2\gamma}(1+t)\bar\varepsilon$ in $C^1$, and the
linear part of the expansion cancels against $\mathcal LW$, $\mathcal LW_2$ and $\mathcal LW_3$ in $\partial_tY_h$. As in the proof of
Lemma~\ref{fs:lem:res3}, the quadratic remainder of the expansion of the continuum velocity is at most
$C\norm{Y_h-Y}_{C^{k_*+1}}\norm{Y_h-Y}_{C^1}\le Ch^{1-\gamma(k_*+1)}h^{1-\gamma}(1+t)^2\bar\varepsilon^2\le Ch^{3/2}(1+t)^2\bar\varepsilon$ in $C^1$, since $(k_*+2)\gamma=\frac12$
and $\bar\varepsilon\le\theta_0$. The error of the expansion of the lattice velocity about the continuum one is bounded in the same way.
\end{itemize}
Since $C^1$ bounds give $\abs\cdot_{1,h}$ bounds and $2-2\gamma\ge1+\gamma$, we conclude that $\abs{\tau(t)}_{1,h}\le Ch^{1+\gamma}(1+t)^2\bar\varepsilon(t)$.

\emph{Step 3: the error.} The error $e_i=\tilde X_i-Y_h(\alpha_i)$, $e(0)=0$, satisfies by Lemma~\ref{fs:lem:erreq}
\[
\begin{aligned}
\dot e={}&(A_h+A_{\rm F}+A_r)e+\big[(\mathcal L_h-A_h)e+\mathcal Q_h[e]\big]\\&-\big[(B_{\rm F}[Y_h]-B_{\rm F}[X^0])e+Q_{\rm F}\big]+\big[(Dr[Y_h]-Dr[X^0])e+Q_r\big]-\tau,
\end{aligned}
\]
with $Q_{\rm F}$ the quadratic Faxén remainder of Lemma~\ref{lem:faxpert} and $Q_r=r[Y_h+e]-r[Y_h]-Dr[Y_h]e$. The first bracket has been bounded in
Step~4 of the proof of Proposition~\ref{prop:sharperr}, the second one is estimated by Lemma~\ref{lem:faxpert}, and the third one as follows.
\begin{itemize}
\item $(Dr[Y_h]-Dr[X^0])e=\int_0^1D_eD_\sigma r[Y_0+s(Y_h-Y_0)]\dd s$ with $\sigma=(Y_h-Y_0)(\alpha_\cdot)$, and, by Lemma~\ref{lem:rsecond}(1), its $\ell^2_h$ norm is at most
$C\Lambda_0\bar\varepsilon\norm e_{\ell^2_h}$. For its discrete derivative, relabeling gives, as in Lemma~\ref{lem:faxpert},
$D^k_h\big[(Dr[Y_h]-Dr[X^0])e\big]=(Dr[Y_h^{(k)}]-Dr[X^0])D^k_he+h^{-1}(Dr[Y_h^{(k)}]-Dr[Y_h])e$, and $Y_h^{(k)}$ is a horizontal translate of
$Y_h+V^{(k)}$ with $\norm{V^{(k)}}_{C^{k_*}}\le h\norm{Y_h-Y_0}_{C^{k_*+1}}\le Ch\bar\varepsilon$. Lemma~\ref{lem:rsecond}(1) then gives the bound
$C\Lambda_0\bar\varepsilon\abs e_{1,h}$.
\item As $Q_r=\int_0^1(1-t)D_eD_er[Y_h+te]\dd t$, we have $\norm{Q_r}_{\ell^2_h}\le C\Lambda_0L\norm{D_he}_\infty\norm e_{\ell^2_h}$ by Lemma~\ref{lem:rsecond}(2). For the discrete derivative, we write
$hD^k_hQ_r=\big(Q[Y_h^{(k)},e^{(k)}]-Q[Y_h^{(k)},e]\big)+\big(Q[Y_h^{(k)},e]-Q[Y_h,e]\big)$ in the notation $Q[Y',e]=r[Y'+e]-r[Y']-Dr[Y']e$. The first
difference is equal to $\int_0^1\big(Dr[Y_h^{(k)}+e+s\,hD^k_he]-Dr[Y_h^{(k)}]\big)hD_h^ke\dd s$, at most $C\Lambda_0L\norm{D_he}_\infty h\norm{D_he}_{\ell^2_h}$ by Lemma~\ref{lem:rsecond}(2),
and the second one is an integral of $D_\sigma D_eD_er$ along the family from $Y_h$ to $Y_h^{(k)}$ (with $\vartheta\le Ch$), at most $Ch\Lambda_0L\norm{D_he}_\infty\norm e_{\ell^2_h}$ by
Lemma~\ref{lem:rsecond}(3).
\end{itemize}
We deduce from Lemma~\ref{lem:sdisp} that, as long as $L\norm{D_he}_\infty\le\bar\varepsilon(t)$ and $\norm e_\infty\le c_Yh/16$ (which give \eqref{fs:eq:boot} for $\theta_0$ small),
\[
\frac{\dd}{\dd t}\abs e_{1,h}\le\big(\lambda+C\bar\varepsilon(t)\big)\abs e_{1,h}+\abs\tau_{1,h},\qquad\text{so}\qquad\abs{e(t)}_{1,h}\le C_eh^{1+\gamma}(1+T_\varepsilon)^3\bar\varepsilon(t),
\]
where we used $\int_0^{T_\varepsilon}\bar\varepsilon\le\theta_0/\lambda$. Then, $L\norm{D_he}_\infty\le CLh^{-1}\abs e_{1,h}\le CC_eh^\gamma L(1+T_\varepsilon)^3\bar\varepsilon\le\frac12\bar\varepsilon$ and, by Lemma~\ref{lem:dsob},
$\norm e_\infty\le CL^{1/2}\abs e_{1,h}\le c_Yh/32$ if $h^\gamma L(1+T_\varepsilon)^3\le c$. The continuity argument of Step~4 of the proof of Proposition~\ref{prop:sharperr} then shows that the bound holds on $[0,T_\varepsilon]$, and Lemma~\ref{fs:lem:erreq} ensures that
the spheres do not touch. Finally, $\abs{e_i}\le CL^{1/2}\abs e_{1,h}\le Ch\bar\varepsilon$ and
$\abs{\tilde X_i-Y(\alpha_i)}\le h\abs W+\delta^2h\abs{W_2}+\abs{W_3}+\abs{e_i}\le Ch(1+t)\bar\varepsilon$, since $\abs{W_3}\le C\bar rt\bar\varepsilon\le C\delta^3h\,t\,\bar\varepsilon$.
\end{proof}

\begin{theorem}[Crowley instability of rigid spheres for arbitrarily small perturbations]\label{thm:sinstab2}
Let $U_*$, $T_\varepsilon=\lambda^{-1}\log(\theta_0/\varepsilon)$ and the spheres be as in Theorem~\ref{thm:pinstab}(2), with radius $a\le\delta_1h$, and let $\gamma=\frac1{2(k_*+2)}$ be as above. There are
$\theta_0\ge\varepsilon_0>0$ and $d_1,C',h_0>0$ such that for $h\le h_0$ and
\[
\exp\big(-h^{-\gamma/4}\big)\le\varepsilon\le\theta_0
\]
the spheres do not touch on $[0,T_\varepsilon]$, $S(t)\le C'\varepsilon e^{\lambda t}$ for $t\le T_\varepsilon$, $S(T_\varepsilon)\ge d_1$ if $\varepsilon\le\varepsilon_0$, and
$\max_i\abs{X_i(t)-V_st-Y^\varepsilon_u(t,\alpha_i)}\le C'h(1+t)\,\varepsilon e^{\lambda t}$.
\end{theorem}

\begin{proof}
For $\varepsilon\ge\exp(-h^{-\gamma/4})$, we have $T_\varepsilon\le\lambda^{-1}(h^{-\gamma/4}+\log\theta_0)$, hence $h^\gamma L(1+T_\varepsilon)^3\le Ch^{\gamma/4}L\le c$ for $h\le h_0$. We apply
Proposition~\ref{prop:sharperrS}, whose error bound is at most $C'h(1+T_\varepsilon)\theta_0\le C'h^{1-\gamma/4}$ at $T_\varepsilon$ and at most $C'\varepsilon e^{\lambda t}$
for $t\le T_\varepsilon$. The bounds on $S$ follow as in the proof of Theorem~\ref{thm:pinstab}.
\end{proof}

\begin{remark}
As for point forces, the threshold $\exp(-h^{-\gamma/4})$ is smaller than every power of $h$, but it involves the small exponent $\gamma$
of Section~\ref{fs:sec:stepiii}. This exponent comes from the residual $O(h^{1+\gamma})$, which is limited by the mollification of the
reflection forcing in $W_3$, whereas the linear part of the argument (Lemma~\ref{lem:sdisp}) has no such loss. The smallness assumption
$\delta\le\delta_1$ is used only to absorb the remainder symbol $\mathfrak R$ into the gap of Lemma~\ref{lem:dispbound}.
\end{remark}

\appendix

\section{Three classical facts}\label{pr:app:classical}

Throughout this appendix, we work in $\R^3$ and $B_r(y)$ denotes the open ball. In each
statement, the closed ball is contained in the open set where the functions are defined.

\begin{lemma}[Mean value formula for biharmonic functions]\label{pr:lem:pizzetti}
Let $\phi$ be smooth with $\Delta^2\phi=0$ in an open set containing $\overline{B_a(c)}$. Then
\[
\avg_{\partial B_r(c)}\phi=\phi(c)+\frac{r^2}6\Delta\phi(c),\qquad
\avg_{B_r(c)}\phi=\phi(c)+\frac{r^2}{10}\Delta\phi(c)\qquad(0<r\le a).
\]
\end{lemma}

\begin{proof}
Let $M(r)=\avg_{\partial B_r(c)}\phi=\avg_{\partial B_1(0)}\phi(c+r\omega)\dd S(\omega)$. Differentiating under the
integral and applying the divergence theorem, we get
\[
M'(r)=\avg_{\partial B_r(c)}\partial_n\phi=\frac1{\abs{\partial B_r}}\int_{B_r(c)}\Delta\phi=\frac r3\avg_{B_r(c)}\Delta\phi=\frac r3\Delta\phi(c),
\]
where, in the last step, we used the mean value property of the harmonic function
$\Delta\phi$. Since $M(0^+)=\phi(c)$, the first formula follows by integration. For the
second one, we have $\avg_{B_r}\phi=\frac3{r^3}\int_0^r s^2M(s)\dd s=\phi(c)+\frac3{r^3}\cdot\frac{r^5}{30}\Delta\phi(c)$.
\end{proof}

\begin{lemma}[Interior gradient estimate for the Stokes system]\label{pr:lem:interior}
Let $w\in H^1(B_r(x))$ satisfy $\operatorname{div}w=0$ and $\int\nabla w:\nabla\varphi=0$ for all divergence-free
$\varphi\in C_c^\infty(B_r(x))$. Then $w$ is smooth in $B_r(x)$, each component is
biharmonic, and for every $c\in\R^3$,
\[
\abs{\nabla w(x)}\le\frac{C_0}r\sup_{B_r(x)}\abs{w-c},
\]
with an absolute constant $C_0$.
\end{lemma}

\begin{proof}
\emph{Regularity.} By de Rham's theorem, there exists $p\in L^2_{\rm loc}(B_r(x))$ such that
$-\Delta w+\nabla p=0$ in $\mathcal D'$. Taking the divergence, we get $\Delta p=\operatorname{div}\Delta w=\Delta\operatorname{div}w=0$, so that $p$
is harmonic, and smooth by Weyl's lemma. Then $\Delta w=\nabla p$ is smooth, which implies that $w$ is
smooth (Weyl's lemma, that is, hypoellipticity of $\Delta$), and $\Delta^2w=\nabla\Delta p=0$.

\emph{Estimate.} Replacing $w$ by $(w(x+r\,\cdot)-c)$, we may assume $x=0$, $r=1$ and $c=0$.
Let $M=\sup_{B_1}\abs w$, which we may assume to be finite, and fix a component $u$ of $w$;
then $q=\Delta u$ is harmonic.
(a) For $\abs y<\frac12$ and $s<\frac12$, we have $\overline{B_s(y)}\subset B_1$, and Lemma~\ref{pr:lem:pizzetti} gives
$\frac{s^2}6\abs{q(y)}=\abs{\avg_{\partial B_s(y)}u-u(y)}\le2M$. Letting $s\uparrow\frac12$, we obtain $\sup_{B_{1/2}}\abs q\le48M$.
(b) For a harmonic $\varpi$ and $\overline{B_s}\subset B_1$, the mean value property of $\partial_k\varpi$
and the divergence theorem give
$\partial_k\varpi(0)=\avg_{B_s}\partial_k\varpi=\abs{B_s}^{-1}\int_{\partial B_s}\varpi\,n_k$; hence $\abs{\partial_k\varpi(0)}\le\frac3s\sup_{\partial B_s}\abs \varpi$. Applying this
to $\varpi=q$ and letting $s\uparrow\frac12$, we get from (a) that $\abs{\nabla q(0)}\le\sqrt3\cdot6\cdot48M$.
(c) The derivative $\partial_ku$ is biharmonic. By the second formula of
Lemma~\ref{pr:lem:pizzetti} and the divergence theorem, we have, for $s<1$,
\[
\partial_ku(0)=\avg_{B_s}\partial_ku-\frac{s^2}{10}\partial_kq(0)=\frac1{\abs{B_s}}\int_{\partial B_s}u\,n_k-\frac{s^2}{10}\partial_kq(0).
\]
Taking $s\uparrow1$, we obtain $\abs{\partial_ku(0)}\le3M+\frac1{10}\abs{\nabla q(0)}$, which, together with (b), gives
$\abs{\nabla u(0)}\le C_0M$ with $C_0$ explicit.
\end{proof}

\begin{lemma}[A sphere under uniform surface force]\label{pr:lem:sphere}
For $\abs y<a$, $\avg_{\abs x=a}G(y-x)\dd S(x)=\frac4{3a}I$. Hence, the velocity
$\frac1{8\pi}\avg_{\partial B_a}G(\cdot-x)Fe_3\dd S(x)$ of the total force $Fe_3$ spread uniformly over
$\partial B_a$ equals $\frac F{6\pi a}e_3$ inside the ball.
\end{lemma}

\begin{proof}
Since $\nabla\nabla\abs w=\abs w^{-1}I-\abs w^{-3}w\otimes w$, we have
$G(w)=2\abs w^{-1}I-\nabla\nabla\abs w$. Let $s(y)=\avg_{\abs x=a}\abs{y-x}^{-1}\dd S(x)$ and
$t(y)=\avg_{\abs x=a}\abs{y-x}\dd S(x)$ for $\abs y<a$. Both functions are smooth and, by rotation
invariance, radial. As $s$ is harmonic, radial and regular at $0$, it is constant: $s\equiv s(0)=1/a$. Since $\Delta\abs w=2\abs w^{-1}$, we
get $\Delta t=2s=2/a$. Thus $t-\abs y^2/(3a)$ is radial and harmonic, hence constant,
and $t(y)=a+\abs y^2/(3a)$. We then obtain
$\avg G(y-x)\dd S(x)=2sI-\nabla\nabla t=\frac2aI-\frac2{3a}I=\frac4{3a}I$, and it remains to note that
$\frac1{8\pi}\cdot\frac4{3a}=\frac1{6\pi a}$.
\end{proof}

\section*{Acknowledgments}
XL is supported by PRIN 2022 ``Turbulent effects vs Stability in Equations from Oceanography'' (TESEO), project
number 2022HSSYPN.

\section*{Statement on the use of AI tools}
This work was carried out with use of the AI assistant Claude (Anthropic). The assistant was used to search the literature, to write and run the numerical code in the supplementary material (including the ball-arithmetic verification of Lemma~\ref{lem:dispbound}), to prepare the figures, and to edit the language. Several rounds of internal consistency checks of the proofs were also performed with the assistant. The author has checked all mathematical arguments, computations and references and takes full responsibility for the content of the paper.

\end{document}